\documentclass[aos,preprint]{imsart}
\usepackage{amsmath,amsthm,mathtools,eucal}
\usepackage{amssymb,mathabx}
\usepackage{enumitem,booktabs,array,tabularx,graphicx,placeins}
\usepackage{commath}
\usepackage[authoryear,round]{natbib}
\usepackage{bibunits}
\defaultbibliographystyle{plainnat}
\usepackage[dvipsnames]{xcolor}
\usepackage{hyperref}
\definecolor{Oxblood}{HTML}{803F3E}
\definecolor{Slate}{HTML}{3A577C}
\hypersetup{colorlinks=true,urlcolor=Slate,citecolor=Slate,linkcolor=Oxblood}
\usepackage{appendix}
\usepackage[nameinlink,capitalize,noabbrev,nosort]{cleveref}
\usepackage{crossreftools}
\ExplSyntaxOn
\tl_put_right:Nn \l_text_case_exclude_arg_tl { \cref \Cref \crefrange \Crefrange }
\ExplSyntaxOff
\AddToHook{begindocument/end}{\renewcommand{\doi}[1]{doi:\ \href{https://doi.org/#1}{#1}}}
\crefformat{equation}{(#2#1#3)}
\crefrangeformat{equation}{(#3#1#4) to~(#5#2#6)}
\crefmultiformat{equation}{(#2#1#3)}{ and~(#2#1#3)}{, (#2#1#3)}{ and~(#2#1#3)}
\allowdisplaybreaks
\numberwithin{equation}{section}
\newtheorem{theorem}{Theorem}[section]
\makeatletter\@ifundefined{iflatexml}{\let\iflatexml\iffalse}{}\makeatother
\iflatexml
	\newcommand{\sharedtheorem}[2]{\newtheorem{#1}[theorem]{#2}}
\else
	\usepackage{aliascnt}
	\newcommand{\sharedtheorem}[2]{\newaliascnt{#1}{theorem}\newtheorem{#1}[#1]{#2}\aliascntresetthe{#1}}
\fi
\sharedtheorem{proposition}{Proposition}
\sharedtheorem{lemma}{Lemma}
\sharedtheorem{corollary}{Corollary}
\theoremstyle{definition}
\sharedtheorem{definition}{Definition}
\sharedtheorem{assumption}{Assumption}
\crefname{assumption}{Assumption}{Assumptions}
\sharedtheorem{example}{Example}
\sharedtheorem{remark}{Remark}

\newcommand{\R}{\mathbb{R}}
\newcommand{\E}{\mathbb{E}}
\newcommand{\F}{\mathcal{F}}
\newcommand{\nrm}[1]{\|#1\|_n}

\begin{document}

\begin{frontmatter}
\title{Adaptive deep credible sets}
\runtitle{Adaptive deep credible sets}

\begin{aug}
\author[A]{\fnms{Ilsang} \snm{Ohn}\ead[label=e1]{ilsang.ohn@inha.ac.kr}}
\address[A]{Department of Statistics, Inha University, \printead[presep={\ }]{e1}}
\end{aug}
\runauthor{I. Ohn}

\begin{abstract}
We study when credible balls of a Bayesian neural network with adaptive architecture are honest confidence sets for the regression function and shrink at the oracle rate. Honest adaptive sets exist only under a condition on the regression function, which for neural networks is hard to verify, since it needs lower bounds on the approximation errors of this function over the whole neural network sieve. We formalize a neural network version of the excessive-bias restriction, called complexity polish, which requires in particular that neural networks of much lower complexity than the oracle be far from the regression function. We verify it for typical H\"older and compositional regression functions by a counting argument that weighs the entropy of the sieve against the small-ball probabilities of a random function. Under complexity polish, the posterior selects about the oracle complexity, but its credible radius is set by the posterior spread, on which no lower bound is known for deep neural networks, and at some complexity-polished functions it is too small by a factor of order $\sqrt{\log n}$. We therefore add to the squared credible radius a multiple of the complexity term of the selected neural networks. Over typical H\"older and compositional functions, the corrected ball is honest with a fixed inflation factor and shrinks at the minimax rate, which for compositional functions is set by the input dimensions of the components rather than the ambient dimension. The correction can also be built into the prior through a Gaussian perturbation whose dimension grows with the number of parameters of the neural network, in which case the credible ball of the posterior itself is honest with a fixed inflation factor.
\end{abstract}

\begin{keyword}[class=MSC2020]
\kwd[Primary ]{62G15}
\kwd{62G20}
\kwd[; secondary ]{62F15}
\kwd{68T07}
\end{keyword}

\begin{keyword}
\kwd{Bayesian neural networks}
\kwd{credible sets}
\kwd{frequentist coverage}
\kwd{adaptation}
\kwd{deep ReLU neural networks}
\kwd{compositional functions}
\end{keyword}

\end{frontmatter}
\begin{bibunit}
\addtocontents{toc}{\protect\setcounter{tocdepth}{-1}}

\section{Introduction}\label{sec:intro}

Credible sets of Bayesian neural networks are used to quantify the uncertainty of a fitted regression function \citep{MacKay1992,Neal1996,BlundellEtAl2015,IzmailovEtAl2021}, but it is not known when they are valid confidence sets. Let $Y_i=f_\star(x_i)+\epsilon_i$, $i=1,\dots,n$, be observations of an unknown regression function $f_\star$ at design points $x_i\in[0,1]^d$, with independent standard normal errors $\epsilon_i$, and write $\nrm{g}^2:=n^{-1}\sum_{i=1}^ng(x_i)^2$. We study credible sets of the form
	\begin{align}\label{eq:intro:ball}
		\mathsf C_n(\tilde f,\hat\rho):=\cbr{f:\nrm{f-\tilde f}\le\hat\rho},
	\end{align}
whose center $\tilde f$ and radius $\hat\rho$ are computed from the posterior of a Bayesian deep ReLU neural network. The basic example is the credible ball, whose center is a data-dependent function such as the posterior mean, and whose radius is the posterior $(1-\alpha)$-quantile $\mathsf r_\alpha(\tilde f)$ of $\nrm{f-\tilde f}$. Under suitable priors, such as the prior of \cref{sec:honest}, the posterior contracts at the oracle rate
	\begin{align}\label{eq:intro:oracle}
		\varepsilon_n(f_\star)^2:=\min_{s\ge1}\cbr{\varpi^\circ_n(s;f_\star)^2+\frac{s\log n}{n}},
	\end{align}
where $\varpi^\circ_n(s;f_\star)$ is the error of the best approximation of $f_\star$ by neural networks with at most $s$ parameters and bounded weights. We call the minimizing $s$ the oracle complexity and $s\log n/n$ the complexity term. This rate reflects the smoothness and the compositional structure of $f_\star$. The ball is honest and adaptive over a class $\mathcal F^\star$ of regression functions if, for some constants $B$ and $C$,
	\begin{align}\label{eq:intro:goal}
		\inf_{f_\star\in\mathcal F^\star}\mathsf P_{f_\star}\del{f_\star\in\mathsf C_n(\tilde f,B\hat\rho)}\to1,\qquad\inf_{f_\star\in\mathcal F^\star}\mathsf P_{f_\star}\del{\hat\rho\le C\varepsilon_n(f_\star)}\to1.
	\end{align}

For neural network priors, the goal \cref{eq:intro:goal} has remained open because of two obstacles. The first concerns the class $\mathcal F^\star$. Since honest confidence sets that adapt over a wide range of smoothness levels do not exist \citep{Li1989,CaiLow2006,RobinsvanderVaart2006,HoffmannNickl2011,BullNickl2013}, the class $\mathcal F^\star$ must exclude some functions. In the Gaussian sequence model, the class $\mathcal F^\star$ is described by self-similarity or polished tail conditions on the coefficients of $f_\star$ in a fixed basis \citep{SzaboVaartZanten2015} and by the more general excessive-bias restriction \citep{Belitser2017}. For sparse models, linear regression and general projection structures, versions of the latter are used \citep{vanderPasSzaboVaart2017,BelitserNurushev2020,CastilloSzabo2020,BelitserNurushev2019,BelitserGhosal2020}. \citet{RousseauSzabo2020} state the polished tail condition for general sieve priors through the decay of the best approximation error of $f_\star$ with the model complexity. All these conditions involve approximation errors. For linear models, ordered or not, these are distances to linear subspaces and can be computed explicitly. For deep neural networks, they are distances to nonconvex sets of functions and cannot be computed explicitly. A neural network with $s$ parameters can fit a feature at any scale and position, which makes lower bounds on its approximation errors hard to prove, and \citet{SteffenTrabs2022} remark that self-similarity conditions stated through the neural network parametrization seem infeasible. Yet even the excessive-bias restriction can be verified only through a lower bound on the approximation errors of $f_\star$ itself, whereas the known lower bounds for neural networks concern the worst case over a class \citep{BolcskeiGrohsKutyniokPetersen2019,PetersenVoigtlaender2018}.

The second obstacle concerns the radius. Credible balls of adaptive posteriors can be too small by a factor that grows with $n$, and then no fixed inflation makes them honest. As \citet{RousseauSzabo2020} explain for sieve priors, a posterior that selects about the first $s$ basis functions has a spread of order at most $s/n$, while this choice is penalized by $s\log n/n$, which is also the order of the squared bias when bias and penalty balance. For some sieve priors, credible balls centered at the posterior mean must therefore be inflated by a factor of order $\sqrt{\log n}$ at self-similar truths \citep{RousseauSzabo2020}. For Gaussian process priors with a squared exponential kernel and an estimated lengthscale, every inflation of smaller order fails as well \citep{HadjiSzabo2021}. Remedies for this mismatch inflate the credible radius by a factor of this order, adjust the estimated hyperparameter \citep{HadjiSzabo2021}, or substitute an explicit radius of the order of the selected model's complexity \citep{BelitserNurushev2019,BelitserGhosal2020}. For deep neural networks, the difficulty is compounded. An inflated radius is still a multiple of the credible radius, which is set by the posterior spread. Since the parametrization of a deep neural network is singular and not identifiable, this spread is not determined by the number of parameters, and no lower bound on it is known. It has therefore not been shown that any deterministic inflation of their credible balls suffices, whether fixed or growing with $n$.

Adaptive contraction of neural network posteriors is well understood, for sparse priors on the weights or the nodes \citep{PolsonRockova2018,KongEtAl2023}, for priors with Gaussian or heavy-tailed weights and no sparsity \citep{KongKim2025,CastilloEgels2025}, and for variational approximations \citep{OhnLin2024,CastilloEgels2025}. The available coverage results, however, give up adaptation: they rely on sample splitting with known smoothness \citep{FranssenSzabo2022}, on a critical value computed for the correct sparsity pattern \citep{SteffenTrabs2022}, or on a shallow architecture whose width is set by the smoothness \citep{Bieringer2026}. \citet{Bieringer2026} describe coverage for Bayesian neural networks as a long-standing open problem. We prove the lower bounds on approximation errors that the first obstacle calls for, and we avoid the second by a correction to the radius that does not use the posterior spread. To our knowledge, the resulting balls are the first confidence sets for the regression function built from posteriors under deep neural network priors that are honest and adapt to both the smoothness and the compositional structure of $f_\star$. With a perturbed prior, these sets are the credible balls of the posterior itself.

\paragraph{Complexity polish} A ball whose squared radius is of the order of the complexity term at the selected complexity covers $f_\star$ with a fixed inflation when the posterior selects about the oracle complexity and the squared bias at the oracle is not much larger than the complexity term. To ensure both, we formalize a neural network version of the excessive-bias restriction, which we call complexity polish. It is stated through the approximation errors of neural networks with at most $s$ parameters and has two parts. The first, balance, requires the squared oracle rate to be at most a multiple of its complexity term, and it is the excessive-bias restriction of \citet{Belitser2017} for the neural network oracle. The second part, separation, requires the neural networks with a small fraction of the oracle complexity to be far from $f_\star$, so that the posterior does not select complexities far below the oracle. Polished tail conditions imply separation for ordered linear sieves. In linear models, however, such a condition is not needed, since a comparison of closed-form marginal likelihoods keeps the posterior away from complexities far below the oracle at every $f_\star$ \citep{BelitserNurushev2019,BelitserGhosal2020}. No such comparison is available for neural networks.

\paragraph{Lower bounds on approximation errors} Verifying complexity polish runs into the first obstacle. Both parts follow when $f_\star$ has matching approximation rates, that is, when the upper and lower bounds on its approximation errors near the oracle complexity decay as the same power of $s$ (\cref{prop:mr}). Upper bounds come from known approximants, but the lower bounds must hold for $f_\star$ itself and over the whole sieve, at every depth that the prior allows. We prove such bounds for most H\"older functions drawn from a random wavelet expansion (\cref{thm:generic}) and for compositional truths with a random component (\cref{thm:compgen}). Both follow from a counting bound that weighs the entropy of the sieve against the small-ball probabilities of the random truth (\cref{prop:count}). The entropy of the path-norm constrained sieve replaces the weight quantization in the lower bounds of \citet{GrohsKlotzVoigtlaender2023}, so that the bounds hold for real weights at every depth. Near the oracle complexity, they match the upper bounds of the fixed-depth approximants of \citet{Nagler2026}, and typical H\"older and compositional truths are therefore complexity-polished with bounded constants.

\paragraph{Honest and adaptive balls with a complexity-matched correction} The second obstacle concerns the posterior spread. We consider a prior that selects the architecture of a fully connected ReLU neural network and draws Gaussian weights, with a path-norm constraint that allows the depth to grow polynomially in $n$. Its posterior contracts at the oracle rate and, under complexity polish, selects about the oracle complexity, and what its squared credible radius may lack is a term of order $s\log n/n$ for a selected neural network with $s$ parameters. We add the posterior mean of this term to the squared credible radius, which gives a credible ball with a data-driven inflation, like the selected-model radii of \citet{BelitserNurushev2019} and \citet{BelitserGhosal2020} in linear models. We prove that the corrected ball is honest and shrinks at the oracle rate~\cref{eq:intro:oracle}, with an inflation factor that depends only on the constants of the condition and is fixed when they are bounded (\cref{thm:corr}). The inflation grows as the square root of the product of the balance constant and the separation profile, and no honest procedure avoids either factor. Every confidence set that is honest over the complexity-polished truths with a bounded profile and a growing balance constant is wider than the oracle rate at some of them by a factor of the order of the square root of this constant (\cref{dec:thm-lower}), as in sparse regression and sequence models \citep{NicklvandeGeer2013,NicklSzabo2016,CastilloSzabo2020}. For suitable one-dimensional designs, the same holds with the roles of the two constants exchanged (\cref{sep:thm-lower}). For a random design, the corrected ball computed from the sample also covers $f_\star$ in the $\mathcal L^2$-norm of the design distribution (\cref{thm:rd}).

\paragraph{Rates at typical truths} At typical H\"older truths, the corrected balls are therefore honest with a fixed inflation and shrink at the minimax rate, uniformly over smoothness levels away from the integers (\cref{cor:generic}). At typical compositional truths, including single-index and generalized additive models with a link whose derivative does not vanish, they shrink at the rate set by the input dimension of the components (\cref{cor:comp}). The posteriors under mean-zero Gaussian process priors, by contrast, contract at a polynomially slower rate in the worst case over some generalized additive classes \citep{GiordanoRaySchmidtHieber2022}, and we deduce that their honest credible balls are wider than the minimax rate of these classes by a polynomial factor. The functions used in this lower bound are ReLU neural networks with two hidden layers, at which the corrected radius is $O_{\mathsf P}((\log n/n)^{1/2})$ (\cref{rem:gpcomp}).

\paragraph{Without a correction} We also show that a correction is needed. We prove that the uncorrected credible balls of the neural network posterior fail at broken lines whose slope changes at one point, by an amount that tends to zero at a suitable rate. At these functions, the posterior selects the architecture with a single hidden unit, which fits a line. The credible radius is then of order $n^{-1/2}$, while the error of the posterior mean is of order $(\log n/n)^{1/2}$. The credible balls therefore fail for every inflation of order $o(\sqrt{\log n})$ and every maximal depth (\cref{deep:prop:line}), while a fixed inflation suffices for the corrected ball.

\paragraph{A correction built into the prior} The correction can also be built into the prior. We add to the neural network a Gaussian perturbation whose dimension is proportional to $s\log n$ for a neural network with $s$ parameters. Since a high-dimensional Gaussian distribution puts little mass on any small ball, the perturbation bounds the credible radius from below, whatever the center and the spread of the network part, and the credible ball of the posterior itself is then honest with a fixed inflation, even when it is centered at the posterior mean of the network part (\cref{thm:main}).

\paragraph{Additional related work} \citet{WangRockova2020} prove Bernstein--von Mises theorems for linear and quadratic functionals under spike-and-slab ReLU priors with a Gaussian output layer, including priors on the width and the sparsity, but their credible sets concern these functionals rather than the regression function. \citet{CastilloRockova2021} obtain adaptive sup-norm confidence bands from Bayesian CART posteriors under self-similarity. In multivariate regression with tensor-product B-spline priors and known smoothness, \citet{YooGhosal2016} obtain credible sets in the $\mathcal L^2$ and supremum norms with guaranteed coverage and optimal size. For deep Gaussian processes, adaptive contraction over compositional classes is proved by \citet{FinocchioSchmidtHieber2023} and \citet{CastilloRandrianarisoa2025}, and the latter leave uncertainty quantification for future work. Our upper bounds on the approximation errors use the fixed-depth approximants of \citet{Nagler2026} and the composition argument of \citet{SchmidtHieber2020}.

\paragraph{Organization} \Cref{sec:setting} introduces the neural networks, the oracle rate and the credible balls. \Cref{sec:cp} explains what a ball built from the posterior requires of $f_\star$ and introduces complexity polish. \Cref{sec:eo} proves the lower bounds on the approximation errors and verifies complexity polish for typical H\"older truths. \Cref{sec:honest} defines the prior and proves that the posterior contracts, that it selects about the oracle complexity, and that the balls with a corrected radius are honest and adaptive, for fixed and random designs. \Cref{sec:comp} treats compositional truths. \Cref{sec:head} shows that the uncorrected credible balls need a growing inflation, and \cref{sec:pert} builds the correction into the prior. \Cref{sec:sim} reports simulations, and \cref{sec:disc} discusses open problems. The appendices contain the proofs, the lower bounds on the size of honest confidence sets and further results.

\paragraph{Notation} For real numbers $a$ and $b$, $a\wedge b:=\min\{a,b\}$ and $a\vee b:=\max\{a,b\}$. For positive sequences, $a_n\lesssim b_n$ means that $a_n\le Cb_n$ for a constant $C$ that does not depend on $n$, and $a_n\asymp b_n$ means $a_n\lesssim b_n\lesssim a_n$. We write $|\cdot|_1$, $|\cdot|_2$ and $|\cdot|_\infty$ for the $\ell_1$, Euclidean and maximum norms of a vector, $\|\cdot\|_\infty$ for the sup norm of a function, $\|A\|_{\infty\to\infty}$ for the largest absolute row sum of a matrix $A$, $\texttt{N}(\mu,\Sigma)$ for the normal distribution, and $\mathcal N(\varepsilon,\mathcal B,\|\cdot\|)$ for the smallest number of balls of radius $\varepsilon$ in the norm $\|\cdot\|$ that cover a set $\mathcal B$. We identify a function $f$ with the vector $F:=(f(x_i))_{i=1}^n\in\R^n$, so that $\nrm{f}^2=n^{-1}|F|_2^2$, and put $\langle f,g\rangle_n:=n^{-1}\sum_{i=1}^nf(x_i)g(x_i)$. We write $\mathsf P_{f_\star}$ and $\E_{f_\star}$ for the distribution of $Y=(Y_1,\dots,Y_n)$ and the expectation under it, and, for a prior $\Pi$, $\Pi(\cdot\mid Y)$ for the posterior distribution given $Y$ and $\E_\Pi\sbr[0]{\,\cdot\mid Y}$ for the posterior expectation. For a matrix $X$, $\mathrm{col}\,X$ is its column space, and for a linear subspace $\mathcal V$ of $\R^n$, $Q_{\mathcal V}$ is the orthogonal projection onto $\mathcal V$. For $\beta>0$ and $K>0$, the H\"older ball $\mathcal C^\beta([0,1]^d,K)$ is the set of functions $f$ on $[0,1]^d$ with
	\begin{align}\label{eq:holder}
		\sum_{\gamma\in\mathbb N_0^d:|\gamma|_1<\beta}\|\partial^\gamma f\|_\infty+\sum_{\gamma\in\mathbb N_0^d:|\gamma|_1=\lceil\beta\rceil-1}\ \sup_{x\ne y}\frac{|\partial^\gamma f(x)-\partial^\gamma f(y)|}{|x-y|_\infty^{\beta-\lceil\beta\rceil+1}}\le K.
	\end{align}
\section{Neural networks and credible balls}\label{sec:setting}

In this section, we make the goal \cref{eq:intro:goal} precise for neural networks whose depth may grow polynomially in $n$. We consider the regression model of \cref{sec:intro} with fixed design points $x_1,\dots,x_n\in[0,1]^d$.

\paragraph{Fully connected ReLU neural networks} An \emph{architecture} is $\mathfrak a=(L;N_1,\dots,N_L)$ with depth $1\le L\le L_n:=\lceil n^{T_L}\rceil$ and widths $1\le N_l\le n^{T_N}$, for fixed constants $T_L,T_N>0$. We put $N_0:=d$ and $N_{L+1}:=1$, and write $\mathcal A$ for the set of these architectures. For $l=1,\dots,L+1$, layer $l$ has weight matrix $W_l$ of size $N_l\times N_{l-1}$ and bias vector $v_l\in\R^{N_l}$. The neural network with architecture $\mathfrak a$ and parameter $\theta=(W_l,v_l)_{l=1}^{L+1}$ is
	\begin{align}\label{eq:net}
		f_\theta(x):=W_{L+1}x^{(L)}-v_{L+1},\qquad x^{(l)}:=\sigma(W_lx^{(l-1)}-v_l),\quad l=1,\dots,L,\qquad x^{(0)}:=x,
	\end{align}
where $\sigma$ is the coordinatewise ReLU. The neural network is \emph{fully connected}: all entries of $\theta$ are free real parameters, and a zero weight is a parameter value, not a structural constraint. The complexity of an architecture is its parameter count, and $\mathcal A_s$ is the set of architectures with at most $s$ parameters:
	\begin{align*}
		P(\mathfrak a):=\sum_{l=1}^{L+1}N_l(N_{l-1}+1),\qquad\mathcal A_s:=\cbr{\mathfrak a\in\mathcal A:P(\mathfrak a)\le s}.
	\end{align*}
We write $\check f_\theta:=\mathrm{clip}(f_\theta)$ for the neural network whose outputs are clipped at level $C_{\rm clip}$ by the $1$-Lipschitz map $\mathrm{clip}(u):=\max\{-C_{\rm clip},\min\{C_{\rm clip},u\}\}$.

\paragraph{Path norm} For $1\le l\le m\le L+1$, let $|W|_{m:l}:=|W_m|\,|W_{m-1}|\cdots|W_l|$ be the product of the entrywise absolute values of the weight matrices, and let $|W|_{l-1:l}:=I$. The \emph{blockwise maximal path norm}, or \emph{path norm} for short, is
	\begin{align}\label{eq:pathgain}
		\Gamma(\theta):=\max_{1\le l\le m+1\le L+2}\big\||W|_{m:l}\big\|_{\infty\to\infty},
	\end{align}
the largest total absolute weight of the paths that end at the same node and run through a block of consecutive layers, that is, the largest $\ell_1$ path norm \citep{NeyshaburTomiokaSrebro2015} of such a block. The biases do not enter $\Gamma$, and since a single edge is a path, every weight $w$ of $\theta$ satisfies $|w|\le\Gamma(\theta)$. Moreover,
	\begin{align*}
		1\le\Gamma(\theta)\le\prod_{l=1}^{L+1}\max\cbr{1,\|W_l\|_{\infty\to\infty}},
	\end{align*}
where the right-hand side is the layerwise product of norms.

We use the path norm rather than the layerwise product because it does not multiply the norms of layers that act on disjoint sets of nodes. It also controls the sensitivity of a neural network to its parameters without a factor exponential in the depth (see \cref{lem:sens} for the precise bound), so that the depth may grow polynomially in $n$.

\paragraph{Sieve and regular neural networks} Fix constants $T_0\ge1$ and $T_\Gamma\ge T_0+1$. For an architecture $\mathfrak a$, let
	\begin{align}\label{eq:Theta}
		\Theta(\mathfrak a):=\cbr{\theta\in\R^{P(\mathfrak a)}:\Gamma(\theta)\le n^{T_\Gamma}},
	\end{align}
a constraint only on the weights, and let
	\begin{align}
		\Theta_s&:=\cbr{\theta\in\Theta(\mathfrak a):\mathfrak a\in\mathcal A_s,\ \max_l|v_l|_\infty\le n},&\F_s&:=\cbr{\check f_\theta:\theta\in\Theta_s},\label{eq:sieve}\\
		\Theta_s^\circ&:=\cbr{\theta\in[-1,1]^{P(\mathfrak a)}:\mathfrak a\in\mathcal A_s,\ \Gamma(\theta)\le n^{T_0}},&\F_s^\circ&:=\cbr{\check f_\theta:\theta\in\Theta_s^\circ}.\label{eq:regular}
	\end{align}
We have $\Theta^\circ_s\subseteq\Theta_s$, hence $\F^\circ_s\subseteq\F_s$, and both classes increase with $s$. The class $\F_s$ is the \emph{sieve}: the prior of \cref{sec:honest} draws $\theta\in\Theta(\mathfrak a)$, and $\Theta_s$ excludes only the parameters with a bias larger than $n$ in absolute value, which have negligible prior and posterior mass (see \cref{lem:A,lem:sievepost} for the explicit bounds). The class $\F^\circ_s$ is the set of \emph{regular} neural networks, which serve as approximants.

\paragraph{Approximation errors and oracle rate} The sieve and the regular approximation errors of $f_\star$ are
	\begin{align}\label{eq:approxnumbers}
		\varpi_n(s;f_\star):=\inf_{f\in\F_s}\nrm{f-f_\star},\qquad \varpi^\circ_n(s;f_\star):=\inf_{f\in\F_s^\circ}\nrm{f-f_\star},
	\end{align}
with $\inf\emptyset=\infty$, so that $\varpi_n(s;f_\star)\le \varpi^\circ_n(s;f_\star)$. The oracle rate and the oracle complexity are
	\begin{align}\label{eq:oracle}
	\begin{split}
		\varepsilon_n(f_\star)^2&:=\min_{s\ge1}\cbr{\varpi^\circ_n(s;f_\star)^2+s\log n/n},\\
		s^*(f_\star)&:=\min\cbr{s\ge1:\varpi^\circ_n(s;f_\star)^2+s\log n/n=\varepsilon_n(f_\star)^2}.
	\end{split}
	\end{align}
When $f_\star$ is fixed, we write $\varpi_n(s)$, $\varpi^\circ_n(s)$, $\varepsilon_n$ and $s^*$. By definition, $s^*\log n/n\le\varepsilon_n^2$, $\varpi^\circ_n(s^*)\le\varepsilon_n$ and $n\varepsilon_n^2\ge\log n$. Since $\F^\circ_s$ changes only at the parameter counts of architectures, $s^*$ is the parameter count $P(\mathfrak a)$ of some architecture. The oracle rate is defined through regular approximants because the proof of contraction needs prior mass near the approximant, and the prior puts enough mass near neural networks whose weights and path norm are bounded (see \cref{lem:A}).

Neural networks approximate many function classes at near-optimal rates, among them H\"older and Sobolev functions \citep{Yarotsky2017,LuShenYangZhang2021}, piecewise smooth functions \citep{PetersenVoigtlaender2018} and compositions of H\"older functions, whose rates are set by the input dimensions of the components \citep{SchmidtHieber2020,KohlerLanger2021}. To bound the oracle rate, however, the approximants must be regular. The fixed-depth constructions of \citet{Nagler2026} meet this requirement, since their weights and biases are bounded. For H\"older functions of smoothness $\beta$ on $[0,1]^d$ with sup norm at most $C_{\rm clip}$, they give $\varpi^\circ_n(s)\lesssim(s\log s)^{-\beta/d}$ for $C\le s\le n^{T_N}$, and hence $\varepsilon_n^2\lesssim n^{-2\beta/(2\beta+d)}$, the minimax rate for quasi-uniform designs, without logarithmic factors.

\paragraph{Credible balls} For a data-dependent center $\tilde f=\tilde f(Y)\in\R^n$ and a data-dependent radius $\hat\rho\ge0$, we write $\mathsf C_n(\tilde f,\hat\rho)$ for the ball \cref{eq:intro:ball}. For $\alpha\in(0,1)$ and the posterior $\Pi(\cdot\mid Y)$ under a prior $\Pi$, such as the prior of \cref{sec:honest}, the credible radius is
	\begin{align}\label{A:eq:ball}
		\mathsf r_\alpha(\tilde f):=\inf\cbr{r\ge0:\Pi\del{\nrm{f-\tilde f}\le r\mid Y}\ge1-\alpha},
	\end{align}
and $\mathsf C_n(\tilde f,B\,\mathsf r_\alpha(\tilde f))$ is the credible ball inflated by a factor $B\ge1$. With the posterior mean as center, we write
	\begin{align}\label{A:eq:mainball}
		\hat f:=\E_\Pi\sbr{f\mid Y},\qquad \mathsf r_\alpha:=\mathsf r_\alpha(\hat f),
	\end{align}
and the posterior spread is
	\begin{align}\label{eq:spread}
		\widehat V:=\E_\Pi\sbr{\nrm{f-\hat f}^2\mid Y}.
	\end{align}

\section{Complexity polish}\label{sec:cp}

Since honest and adaptive confidence sets do not exist over all regression functions, a ball built from a posterior can have both properties only under a restriction on $f_\star$. In this section, we identify what such a ball requires of $f_\star$, formulate this requirement as a condition that lower bounds on approximation errors can verify, and explain why the conditions used for linear models are not available for neural networks.

\subsection{Decomposition of the error-to-radius ratio}\label{sec:cp:need}

Consider a ball with center $\tilde f$ and radius $\hat\rho$, both computed from a posterior over neural networks, and let $\hat s$ be a complexity that this posterior selects, such as a posterior quantile of the parameter count. The ball inflated by $B$ contains $f_\star$ if and only if $\nrm{\tilde f-f_\star}^2\le B^2\hat\rho^2$. To find when this holds with a fixed $B$, we decompose the squared error-to-radius ratio into four factors,
	\begin{align}\label{eq:factors}
		\frac{\nrm{\tilde f-f_\star}^2}{\hat\rho^2}=\frac{\nrm{\tilde f-f_\star}^2}{\varepsilon_n^2}\times\frac{\varepsilon_n^2}{s^*\log n/n}\times\frac{s^*}{\hat s}\times\frac{\hat s\log n/n}{\hat\rho^2}.
	\end{align}
A fixed inflation therefore suffices when the four factors are bounded, and \cref{tab:factors} lists what bounds each of them. The first and the fourth factors do not restrict $f_\star$. Posterior contraction bounds the first at every bounded $f_\star$, since the posterior mean then attains the oracle rate, and a correction to the radius bounds the fourth, which can grow like $\log n$ without one. The second and the third factors depend on $f_\star$. The second equals $1+\varpi^\circ_n(s^*)^2/(s^*\log n/n)$, one plus the ratio of the squared bias to the complexity term at the oracle. The bias shifts the posterior without widening it, so that a radius computed from the posterior does not reflect a squared bias that is much larger than the complexity term. The third factor is bounded when the posterior does not select complexities far below the oracle complexity.

\begin{table}[t]
\caption{The four factors of \cref{eq:factors} and what bounds them.}\label{tab:factors}
\centering\renewcommand{\arraystretch}{1.25}
\begin{tabularx}{\textwidth}{@{}l@{\qquad}>{\hsize=.85\hsize\raggedright\arraybackslash}X@{\qquad}>{\hsize=1.15\hsize\raggedright\arraybackslash}X@{}}
\toprule
Factor & Compares & Bounded by\\
\midrule
$\nrm{\tilde f-f_\star}^2/\varepsilon_n^2$ & error of the center and oracle rate & posterior contraction (\cref{thm:contr})\\
$\varepsilon_n^2/(s^*\log n/n)$ & oracle rate and its complexity term & balance part \cref{eq:cp:balance}\\
$s^*/\hat s$ & oracle and selected complexity & separation part \cref{eq:cp:sep}, through \cref{lem:complexity}\\
$(\hat s\log n/n)/\hat\rho^2$ & complexity term and squared radius & correction to the radius (\cref{thm:corr,thm:main}); can be of order $\log n$ without it (\cref{deep:prop:line})\\
\bottomrule
\end{tabularx}
\end{table}

\subsection{The condition}\label{sec:cp:cond}

Complexity polish bounds the second and the third factors of \cref{eq:factors}.

\begin{definition}[Complexity polish]\label{def:cp}
Let $\Lambda_n\ge1$ and $R_n:[1,\infty)\to[1,\infty)$, which may depend on $n$. A truth $f_\star$ satisfies $\mathrm{CP}(R_n,\Lambda_n)$ if
	\begin{align}
		\varepsilon_n(f_\star)^2&\le\Lambda_n\,s^*(f_\star)\log n/n,\label{eq:cp:balance}\\
		\varpi_n(s;f_\star)&\ge\iota\,\varepsilon_n(f_\star)\qquad\text{for all }\iota\ge1\text{ and all integers }1\le s\le s^*(f_\star)/R_n(\iota).\label{eq:cp:sep}
	\end{align}
We call $\Lambda_n$ the balance constant and $R_n$ the separation profile, and we also write $\mathrm{CP}(R_n,\Lambda_n)$ for the set of these truths.
\end{definition}

The balance part \cref{eq:cp:balance} bounds the second factor by $\Lambda_n$, that is, it bounds the squared bias at the oracle by $\Lambda_n-1$ times the complexity term. The separation part \cref{eq:cp:sep} bounds the third factor through the posterior. For a constant $M>0$, the posterior concentrates on neural networks within distance $M\varepsilon_n$ of $f_\star$ (\cref{thm:contr}). At level $\iota=2(M+3)$, the separation part places every neural network with at most $s^*/R_n(\iota)$ parameters at distance at least $\iota\varepsilon_n$ from $f_\star$, so that the posterior puts vanishing mass on these complexities (\cref{lem:complexity}) and the third factor is at most of the order of $R_n(\iota)$. The separation part uses the errors $\varpi_n$ of the whole sieve rather than the regular errors $\varpi^\circ_n$, because the posterior may charge every neural network of the sieve, regular or not. Together, the two parts bound the product of the second and the third factors by a multiple of $R_n(\iota)\Lambda_n$, which determines the inflation of the corrected ball (\cref{thm:corr}). A correction to the radius cannot replace the separation part, since it is matched to the selected complexity and is too small when that complexity is too low.

\begin{remark}[Size of the balance constant]\label{rem:balance}
Since the zero function is a regular neural network with $d+3$ parameters, we have
	\begin{align}\label{eq:epsbound}
		\varepsilon_n^2\le\varpi^\circ_n(d+3)^2+(d+3)\log n/n\le\nrm{f_\star}^2+(d+3)\log n/n,
	\end{align}
so that every truth with $\nrm{f_\star}\le C_{\rm clip}$ satisfies the balance part with some $\Lambda_n$ of order $n/\log n$. The condition is therefore meaningful only when $\Lambda_n$ is small, and with a bounded $\Lambda_n$ it states that $\varepsilon_n^2\asymp s^*\log n/n$. For a bounded separation profile, the inflation in \cref{thm:corr,thm:main} grows as $\Lambda_n^{1/2}$, and \cref{dec:thm-lower} shows that every confidence set that is honest over the complexity-polished truths with balance constant $\Lambda_n$ is wider than the oracle rate by a factor of this order at some of them, for $\Lambda_n$ up to order $\sqrt n/\log n$. The widening occurs at a regular neural network $g$ of bounded complexity, and it is caused by truths obtained by adding many small components with random signs to $g$, which no test separates from $g$ uniformly over the sign patterns (see \cref{app:dec} for the construction).
\end{remark}

\begin{remark}[Size of the separation profile]\label{rem:profile}
A value $R_n(\iota)>s^*$ makes the separation part at level $\iota$ vacuous. \Cref{thm:corr,thm:main} bound the diameter of the inflated balls by a multiple of $(R_n(2(M+3))\Lambda_n)^{1/2}\varepsilon_n$. The dependence on the profile cannot be removed either: \cref{sep:thm-lower} shows that, for suitable designs, there are truths with a bounded balance constant and a separation profile of order $q$ such that every confidence set that is honest over them has diameter at least of order $q^{1/2}\varepsilon_n(0)$ at the zero function.
\end{remark}

\begin{remark}[Levels of the separation profile]\label{rem:levels}
The proofs of coverage use the profile only at level $2(M+3)$, where $M$ is the constant of \cref{thm:contr}, and at level $\iota_0$ of \cref{thm:rd} for random designs. Since $M$ depends on the prior and is not explicit, the definition asks for the separation part at every level, so that complexity polish depends on the prior only through the sieve.
\end{remark}

\subsection{Conditions for linear models}\label{sec:cp:rel}

In linear models, the excessive-bias restriction of \citet{Belitser2017} bounds the second factor: it bounds the squared bias at the oracle by a multiple of the variance term. The balance part of complexity polish is this restriction for the oracle of \cref{eq:oracle}, with the complexity term playing the role of the variance term. Under this restriction, empirical Bayes credible balls attain a prescribed coverage uniformly when they are inflated by a constant that depends on this coverage and on the constant of the restriction, for sparse sequences \citep{BelitserNurushev2020}, general projection structures \citep{BelitserNurushev2019} and linear and sparse additive regression \citep{BelitserGhosal2020}, the last two with an oracle defined through an inflated penalty. Nothing is assumed about the third factor, which is bounded at every truth: the marginal likelihoods of the models are available in closed form, and comparing a model with a larger model that contains the oracle shows that the posterior puts little mass on models of much lower complexity than the oracle (\citealp[Theorem~4.2]{BelitserNurushev2019}; \citealp[Lemma~2]{BelitserGhosal2020}).

Polished tail conditions bound both factors at once. For a sieve prior, let $b(s)$ be the squared distance from $f_\star$ to the model of complexity $s$, and let $s^{\rm tail}_n$ be the smallest $s$ with $b(s)\le s\log n/n$. \citet[Definition~1]{RousseauSzabo2020} say that $f_\star$ satisfies the general polished tail condition if, for some integers $s^{\rm tail}_0$ and $R_0\ge2$ and some $\Lambda>1$,
	\begin{align*}
		b(R_0s)\le(1-1/\Lambda)\,b(s)\qquad\text{for all }s^{\rm tail}_0\le s\le s^{\rm tail}_n,
	\end{align*}
and the polished tail condition of \citet{SzaboVaartZanten2015} for ordered bases implies it. The condition requires the approximation errors to decrease geometrically at every scale up to the oracle complexity. Iterated below the oracle complexity, it shows that the models with a small fraction of the oracle complexity are far from $f_\star$, so that the trade-off between the approximation error and the complexity term is optimized only at complexities not much smaller than the oracle complexity \citep[Lemma~1]{RousseauSzabo2020}. This bounds the third factor. Together with the minimality of the oracle complexity, the condition also bounds the squared approximation error there by a multiple of the complexity term, which bounds the second.

For an ordered linear sieve, $\varpi_n(s)^2=\varpi^\circ_n(s)^2=b(s)$, and the general polished tail condition implies both parts of complexity polish, the separation part with a profile that grows polynomially in the level (see \cref{A:app:tails}). The converse fails at a given sample size, because complexity polish asks only for lower bounds on the approximation errors relative to $\varepsilon_n$, and the errors may stay flat between $s^*/R_n(\iota)$ and $s^*$. For approximation errors that do not change with $n$, however, we show in \cref{lem:balance-pt} that the balance part with a bounded constant for all sufficiently large $n$ implies the polished tail condition. Conditions with a lower-bound part also appear for linear models. For sparse sequences, \citet{vanderPasSzaboVaart2017} and \citet{CastilloSzabo2020} use a version of the excessive-bias restriction with two parts, an upper bound on the energy of the small coordinates and a lower bound on the number of large coordinates. For the effective dimension of a sequence, \citet{Belitser2025} shows that two-sided inference is impossible in general and becomes possible under a condition on the coefficients beyond the effective dimension or on those below it, at all scales. The separation part is an analogue, for the approximation errors, of the condition on the coefficients before the effective dimension.

Neither route is available for neural networks. First, the marginal likelihoods have no closed form, and low complexities can be excluded only through posterior contraction (\cref{lem:complexity}), which needs the separation part. Second, even the excessive-bias restriction cannot be verified from known results. Let $s_U$ balance an upper bound $\varpi^\circ_n(s)\le Cs^{-r}$ against the complexity term. Then $\varepsilon_n^2\lesssim s_U\log n/n$, and the second factor of \cref{eq:factors} is at most of the order of $s_U/s^*$. The upper bound does not exclude $s^*\ll s_U$, which occurs when a small neural network approximates $f_\star$ unusually well and additional parameters reduce the remainder only slowly. A lower bound $\varpi^\circ_n(s^*)\ge c\,(s^*)^{-r}$ excludes it, since it implies $s^*\gtrsim s_U$, but such a bound must hold for $f_\star$ itself rather than only for the worst case over a class. A geometric decrease at every scale is further out of reach, because the upper and the lower bounds that we can prove match only near the oracle complexity. Complexity polish therefore assumes the two properties directly, in a form that such bounds can verify (\cref{sec:eo}).

\section{Approximation lower bounds over neural networks}\label{sec:eo}

Complexity polish asks for bounds on the approximation errors of $f_\star$ itself: upper and lower bounds of the same order at the oracle complexity for the balance part (\cref{sec:cp:rel}), and lower bounds over the whole sieve below it for the separation part. We first reduce both parts to upper and lower bounds of the same order near the oracle complexity. We then prove the lower bounds by a counting argument, which weighs the entropy of the sieve against the small-ball probabilities of a random truth, and apply it to H\"older functions. Throughout this section, \cref{sec:rd}, \cref{sec:comp} and their proofs, we take $T_N$ sufficiently large, and then $T_L$ and $T_0$ sufficiently large given $T_N$ and the constants of the assumptions at hand.

\subsection{Matching approximation rates}\label{A:sec:eo}

We say that a truth has \emph{matching approximation rates}, or \emph{matching rates} for short, if its approximation errors near the oracle complexity are bounded from above and from below by multiples of the same power $(s\ell_n)^{-r}$, up to a gap $\gimel_n$ in the lower bound. The factor $\ell_n$ rescales the complexity: $\ell_n=\log n$ for the random functions of \cref{sec:generic}, whose approximation errors are of the order of $(s\log n)^{-r}$. The gap accommodates approximants that do not attain the lower bound. For the typical H\"older truths of \cref{sec:generic} with $d\ge3$ and $\beta<(d+3)/2$, for instance, the shallow approximants of \citet{YangZhou2024} give the upper bound $Cs^{-\beta/d}$ against a lower bound of the order of $(s\log n)^{-\beta/d}$, which corresponds to $\ell_n=1$ and $\gimel_n=\log n$. The rates match exactly when $\gimel_n=1$. A lower bound $r_0$ on the exponent lets one class contain truths of all exponents $r\ge r_0$.

\begin{definition}[Matching approximation rates]\label{def:eo}
Let $r_0>0$, $0<c\le C$, $\ell_n\ge1$ and $\gimel_n\ge1$. A truth $f_\star$ satisfies $\mathrm{MR}(r_0;c,C;\ell_n,\gimel_n)$ if there is $r\ge r_0$ such that, for all integers $s\in[s^*/(\gimel_n\log n),\,s^*]\cup\{s_U\}$,
	\begin{align}\label{eq:mr}
		c\,(s\ell_n\gimel_n)^{-r}\ \le\ \varpi_n(s)\ \le\ \varpi^\circ_n(s)\ \le\ C\,(s\ell_n)^{-r},
	\end{align}
where $s_U$ is the smallest minimizer of $s\mapsto C^2(s\ell_n)^{-2r}+s\log n/n$ over integers $s\ge1$. We write $\mathrm{MR}(r_0;c,C;\ell_n)$ for $\mathrm{MR}(r_0;c,C;\ell_n,1)$, and we use the same notation for the set of these truths.
\end{definition}

Matching rates imply complexity polish, with a profile and a balance constant whose product at each level is at most of the order of the gap. Comparing the upper bound at $s_U$ with the lower bound at $s^*$ places the oracle complexity between a constant fraction of $s_U/\gimel_n$ and a constant multiple of $s_U$, which bounds the balance constant. The lower bound also shows that every neural network with at most a fixed fraction of $s_U/\gimel_n$ parameters is farther from $f_\star$ than a fixed multiple of $\varepsilon_n$, giving the separation part. A larger oracle complexity leads to a smaller balance constant and a larger profile, and conversely.

\begin{proposition}[Matching rates imply complexity polish]\label{prop:mr}
There is $n_2\in\mathbb N$ such that, for all $r_0>0$, $0<c\le C$, $n\ge n_2$, $\ell_n\ge1$ and $\gimel_n\ge1$, every $f_\star$ with $\|f_\star\|_\infty\le C_{\rm clip}$ that satisfies $\mathrm{MR}(r_0;c,C;\ell_n,\gimel_n)$ lies in $\mathrm{CP}(R_n,\Lambda_n)$ for a separation profile $R_n$ and a constant $\Lambda_n\ge1$ with
	\begin{align}
		\Lambda_n&\le3\gimel_n\Big(\frac{\sqrt3\,C}{c}\Big)^{1/r_0},\label{eq:mr:bal}\\
		R_n(\iota)\Lambda_n&\le3\gimel_n\Big(\frac{\sqrt3\,C\iota}{c}\Big)^{1/r_0}\qquad\text{for all }\iota\ge1\text{ with }3\Big(\frac{\sqrt3\,C\iota}{c}\Big)^{1/r_0}\le\tfrac12\log n.\label{eq:mr:prod}
	\end{align}
\end{proposition}

\subsection{A counting bound}\label{sec:count}

An upper bound on an approximation error is proved by constructing a single approximant, and constructions are available for many function classes (\cref{sec:setting}). A lower bound, by contrast, must hold for every neural network of the sieve at once, and for a fixed function it is hard to prove. We therefore take $f_\star$ random and show that the bound holds with high probability, and we call a property of truths \emph{typical} if it holds outside a set whose probability under the distribution of the random truth tends to zero. The argument weighs two quantities against each other. The first is the entropy of the sieve: by \cref{lem:A}\ref{it:A3}, there is a constant $c_4\ge2$ such that, for all $n\ge2$, $s\ge1$ and $\varepsilon\ge n^{-1}$,
	\begin{align}\label{eq:entropy}
		\log\mathcal N(\varepsilon,\F_s,\|\cdot\|_\infty)\le c_4\,s\log n,
	\end{align}
with centers of the cover in $\F_s$. The bound holds at every depth, as if each parameter carried $O(\log n)$ bits, and this is where the path-norm constraint is used. Covering numbers in the empirical norm derived from the pseudo-dimension bounds of \citet{BartlettHarveyLiawMehrabian2019} need no constraint on the weights, but their logarithm is bounded only by a multiple of $sL\log(s)\log n$ at depth $L$, a factor $L\log s$ larger than \cref{eq:entropy}. The second quantity is the probability that the random truth lies in a small ball around a fixed function.

\begin{proposition}[Counting bound]\label{prop:count}
Let $f_\star$ be a random function with distribution $\mu$. Then, for all $n\ge2$, all integers $s\ge1$ and all $\varepsilon\ge n^{-1}$,
	\begin{align}\label{eq:count}
		\mu\del{\varpi_n(s;f_\star)<\varepsilon}\le n^{c_4s}\sup_{h\in\F_s}\mu\del{\nrm{f_\star-h}\le2\varepsilon}.
	\end{align}
\end{proposition}

\begin{proof}
By \cref{eq:entropy}, there are $h_1,\dots,h_N\in\F_s$ with $N\le n^{c_4s}$ such that every $f\in\F_s$ satisfies $\nrm{f-h_k}\le\|f-h_k\|_\infty\le\varepsilon$ for some $k$. If $\varpi_n(s;f_\star)<\varepsilon$, then $\nrm{f_\star-f}<\varepsilon$ for some $f\in\F_s$, and hence $\nrm{f_\star-h_k}<2\varepsilon$ for some $k$. The claim follows from a union bound over $k$.
\end{proof}

Suppose that $\mu(\nrm{f_\star-h}\le t)\le\mathrm e^{-\phi(t)}$ for every fixed $h$, with a nonincreasing function $\phi$. If $\varepsilon_s\ge n^{-1}$ satisfies $\phi(2\varepsilon_s)\ge2c_4s\log n$, then the right-hand side of \cref{eq:count} at $\varepsilon=\varepsilon_s$ is at most $n^{-c_4s}$, and a union bound over $s$ gives, with high probability, $\varpi_n(s;f_\star)\ge\varepsilon_s$ for all $s$ in a given range at once. The lower bound on the approximation error is thus the inverse of the small-ball exponent $\phi$, evaluated at twice the entropy of the sieve. \citet{GrohsKlotzVoigtlaender2023} use a counting argument of this kind for approximating random functions in Besov and Sobolev balls by neural networks with quantized weights. Here the entropy of the path-norm constrained sieve takes the place of the quantization, so that the bound applies to the real-valued weights that the prior draws, at every depth.

\subsection{Typical H\"older truths}\label{sec:generic}

We apply the counting bound to random functions in a H\"older ball.

\paragraph{Random H\"older truths} Fix $0<\beta_-\le\beta_+$. Let $\psi_{j\nu}$, $j\ge0$, $\nu\in\mathcal I_j$, be the wavelets, without the scaling functions, of the boundary-corrected tensor-product Daubechies basis of $\mathcal L^2([0,1]^d)$ \citep{CohenDaubechiesVial1993} with regularity greater than $\beta_+$, where $\mathcal I_j$ is the set of indices of the wavelets at level $j$. This basis is orthonormal and compactly supported. Level $j$ has $|\mathcal I_j|=(2^d-1)2^{jd}$ wavelets, where the levels below the coarsest scale of the construction are filled with orthonormal functions from its scaling space. For $\beta\in[\beta_-,\beta_+]$, let $u_{j\nu}$ be independent and uniform on $[-1,1]$, and let
	\begin{align}\label{eq:random}
		f_\star:=\sum_{j\ge0}\sum_{\nu\in\mathcal I_j}2^{-j(\beta+d/2)}u_{j\nu}\psi_{j\nu}.
	\end{align}
We write $\mu$ for its distribution, which depends on $\beta$. Under $\mu$, the energy of the wavelet coefficients at each sufficiently fine level is bounded from above and from below by multiples of $2^{-2j\beta}$, so that $\mu$ is carried by self-similar functions, which are the norm rather than the exception in H\"older classes \citep{GineNickl2010,Bull2012}. In the same spirit, the conditions under which the credible sets of \citet{SniekersvanderVaart2015} and the $\mathcal L^2$ credible sets of \citet{Ray2017} cover the truth hold with probability one under their priors. Self-similarity concerns the coefficients in one basis, however, and does not bound the approximation errors of the whole neural network sieve from below. To make the results uniform in the smoothness, we restrict $\beta$ as follows.

\begin{assumption}[Smoothness levels]\label{A:smooth}
Let $K>0$ and $C_{\rm clip}\ge K$. The smoothness $\beta\in[\beta_-,\beta_+]$ is not an integer, and every array of coefficients $u_{j\nu}\in[-1,1]$ gives a function \cref{eq:random} in $\mathcal C^\beta([0,1]^d,K)$.
\end{assumption}

Under \cref{A:smooth}, $\|f_\star\|_\infty\le K\le C_{\rm clip}$. Since the largest H\"older norm of \cref{eq:random} over these arrays is unbounded as $\beta$ approaches an integer, the assumption excludes a neighborhood of each integer, which shrinks as $K$ grows. The design must also make the coefficients at each level identifiable.

\begin{assumption}[Design]\label{A:design}
There are constants $C_D,c_D>0$ such that for every level $j$ with $2^{jd}\le n/C_D$, the discrete Gram matrix of level $j$ satisfies
	\begin{align}
		\Sigma_j\succeq c_DI,\qquad\text{where }\Sigma_j:=\del{\langle\psi_{j\nu},\psi_{j\nu'}\rangle_n}_{\nu,\nu'\in\mathcal I_j}.
	\end{align}
\end{assumption}

The assumption holds, for example, for equispaced tensor grids with $n=m^d$ points and $C_D$ sufficiently large: since the wavelets are compactly supported and H\"older continuous of some order $\eta\in(0,1]$, each row of $\Sigma_j-I$ has a bounded number of nonzero entries, each of order $(2^j/m)^\eta$ by a Riemann-sum approximation. Under this assumption, $\mu$ puts little mass on every small ball.

\begin{lemma}[Small-ball probability]\label{lem:smallball}
Suppose that \cref{A:design} holds, and let $C_1:=2^\beta\cdot2.07\,\mathrm e/\sqrt{c_D}$. Then for every fixed $h\in\R^n$ and every $t>0$ with $C_1t\le1$ and $2^d(C_1t)^{-d/\beta}\le n/C_D$,
	\begin{align}\label{eq:smallball}
		\mu\del{\nrm{f_\star-h}\le t}\le\exp\{-(C_1t)^{-d/\beta}\}.
	\end{align}
\end{lemma}

The proof conditions on all levels but the level $j$ at which $2^{-j\beta}$ is of the order of $t$. At this level, the truth has about $t^{-d/\beta}$ independent uniform coefficients, and a ball of radius $t$ around any $h$ covers only a small fraction of their cube. In \cref{prop:count}, the exponent $(C_1t)^{-d/\beta}$ gives the lower bound $(2C_1)^{-1}(2c_4s\log n)^{-\beta/d}$.

For $\beta$ satisfying \cref{A:smooth} and constants $0<c_\varpi\le C_\varpi$ and $c_{\rm win},C_{\rm win}>0$, let $\mathcal F^{\text{\upshape H\"ol}}_n(\beta;c_\varpi,C_\varpi,c_{\rm win},C_{\rm win})$ be the set of functions \cref{eq:random} with coefficients $u_{j\nu}\in[-1,1]$ such that, for all integers $s$ with $C_{\rm win}\log n\le s\le c_{\rm win}\,n^{d/(2\beta)\wedge d/(d+\beta)}/\log n$,
	\begin{align}\label{eq:gen:window}
		c_\varpi\,(s\log n)^{-\beta/d}\le\varpi_n(s;f_\star)\le\varpi^\circ_n(s;f_\star)\le C_\varpi\,(s\log s)^{-\beta/d}.
	\end{align}

\begin{theorem}[Matching rates of typical H\"older truths]\label{thm:generic}
Suppose that \cref{A:smooth,A:design} hold. Then there are constants $0<c_\varpi\le C_\varpi$, $c_{\rm win},C_{\rm win}>0$, $c'\ge2$ and $n_1\in\mathbb N$ such that, for every $\beta$ that satisfies \cref{A:smooth} and every $n\ge n_1$,
	\begin{align}\label{eq:gen:prob}
		\mu\big(f_\star\in\mathcal F^{\text{\upshape H\"ol}}_n(\beta;c_\varpi,C_\varpi,c_{\rm win},C_{\rm win})\big)\ge1-2n^{-c'}.
	\end{align}
Moreover, for $n\ge n_1$, every $f_\star$ in this set satisfies $\mathrm{MR}(\beta_-/d;c_\varpi,C_{\rm mr};\log n)$ with $C_{\rm mr}:=C_\varpi(2(2\beta_+/d+1))^{\beta_+/d}$, and
	\begin{align}\label{eq:gen:rate}
		\varepsilon_n(f_\star)^2\le3\,C_{\rm mr}^{2d/(2\beta+d)}\,n^{-2\beta/(2\beta+d)}.
	\end{align}
\end{theorem}

The upper bound comes from the fixed-depth approximants of \citet{Nagler2026}, and the lower bound from \cref{prop:count} and \cref{lem:smallball}. The lower bound relies on the path-norm constraint. For $\beta<1$, very deep neural networks with unrestricted weights approximate every function in $\mathcal C^\beta([0,1]^d,K)$ with $s$ parameters within a multiple of $(s/\log s)^{-2\beta/d}$ \citep{Yarotsky2018,LuShenYangZhang2021}, which is of smaller order than the lower bound when $s$ grows as a power of $n$ (see \cref{rem:trunc}). If \cref{A:design} holds for every $n$, the Borel--Cantelli lemma shows that $\mu$-almost every $f_\star$ lies in $\mathcal F^{\text{\upshape H\"ol}}_n(\beta;c_\varpi,C_\varpi,c_{\rm win},C_{\rm win})$ for all sufficiently large $n$.

The two bounds match. The oracle complexity is of order $n^{d/(2\beta+d)}/\log n$ and lies in the window for all sufficiently large $n$. Near it, $s$ grows as a power of $n$, hence $\log s\asymp\log n$, and both bounds are of the order of $(s\log n)^{-\beta/d}$. The factor $\log n$ of the lower bound is the entropy of the sieve per parameter, and the approximants of \citet{Nagler2026}, which store about $\log s$ bits in each parameter, attain it. The constant $T_0$ grows with $\beta_+$, as does the depth of these approximants, so that a sieve with fixed constants serves smoothness levels in a bounded range. By \cref{prop:mr}, the functions in $\mathcal F^{\text{\upshape H\"ol}}_n(\beta;c_\varpi,C_\varpi,c_{\rm win},C_{\rm win})$ are complexity-polished, with $\Lambda_n$ and, at every fixed level $\iota$, $R_n(\iota)\Lambda_n$ bounded by constants that depend neither on $n$ nor on $\beta$.

\section{Honest credible balls with a complexity-matched correction}\label{sec:honest}

In this section, we consider a prior on neural networks that selects the architecture, and we bound the remaining factors of \cref{eq:factors}: the first by contraction of the posterior at the oracle rate, the third by a lower bound on the selected complexity under the separation part, and the fourth by a term that we add to the squared credible radius. The corrected balls are honest under complexity polish, and they shrink at the minimax rate at typical H\"older truths.

\subsection{Prior and posterior contraction}\label{A:sec:prior}

The prior selects an architecture through its parameter count and draws Gaussian weights within the path-norm constraint. The parameter count $s$, the architecture $\mathfrak a$ and the parameter $\theta$ are drawn as
	\begin{align}\label{eq:prior}
	\begin{split}
		s&\sim\pi(s)\propto\mathrm e^{-\lambda s\log n}\ \ (s\in P(\mathcal A)),\\
		\mathfrak a\mid s&\sim\texttt{Unif}\{\mathfrak a\in\mathcal A:P(\mathfrak a)=s\},\\
		\theta\mid \mathfrak a&\sim \texttt{N}\big(0,\tau^2I_{P(\mathfrak a)}\big)\ \text{truncated to}\ \Theta(\mathfrak a),
	\end{split}
	\end{align}
where $\lambda>0$ and $\tau>0$ are fixed, and the draw is $f:=\check f_\theta$. We write $\Pi$ for this prior and $\Pi_s$ for the conditional prior of $(\mathfrak a,\theta)$ given $s$, and the quantities \cref{A:eq:ball,A:eq:mainball,eq:spread} refer to the posterior $\Pi(\cdot\mid Y)$. We call $\Pi$ the \emph{network-only} prior when we compare it with the prior of \cref{sec:pert}.

\begin{remark}[The path-norm constraint in practice]\label{rem:pathnorm}
At bounded depth and for $T_\Gamma$ sufficiently large, the path-norm constraint excludes only a set of parameters of negligible prior mass, whereas at growing depth it is needed for the entropy bound. \Cref{rem:trunc} gives the details.
\end{remark}

\begin{remark}[Properties of the prior used in the proofs]\label{rem:conditions}
The proofs of \cref{thm:contr}, \cref{lem:complexity} and~\cref{thm:corr} use the prior only through four properties: lower and tail bounds on the complexity prior, prior mass near regular neural networks, the entropy of the sieve, and negligible mass outside the sieve (see \cref{lem:A} for their precise form). \Cref{rem:unif,rem:joint} describe other priors with these properties.
\end{remark}

With these properties, the posterior contracts at the oracle rate, uniformly over bounded regression functions.

\begin{theorem}[Oracle contraction]\label{thm:contr}
There are constants $M>0$ and $n_0\in\mathbb N$ such that, for all $n\ge n_0$,
	\begin{align}
		\sup_{f_\star:\|f_\star\|_\infty\le C_{\rm clip}}\mathsf P_{f_\star}\Big(\Pi\big(\nrm{f-f_\star}>M\varepsilon_n(f_\star)\mid Y\big)>\mathrm e^{-n\varepsilon_n(f_\star)^2}\Big)\le5\,n^{-1/2}.
	\end{align}
\end{theorem}

Under the separation part of complexity polish, the posterior also avoids neural networks with far fewer parameters than the oracle complexity, since these are farther from $f_\star$ than the contraction radius $M\varepsilon_n$. Let $\Upsilon>0$ be a fixed constant, which sets the size of the correction to the radius in \cref{A:sec:corr}. The following statement uses the level $2(M+3)$ and profiles with values at least $4\Upsilon$, and we take $M$ large enough for \cref{thm:contr} to hold for the prior $\Pi^+$ of \cref{sec:pert} as well. With these margins, its proof also covers $\Pi^+$, so that \cref{thm:corr,thm:main} concern the same class.

\begin{proposition}[Complexity lower bound]\label{lem:complexity}
Let $M$ be the constant of \cref{thm:contr}, and for $R^\dagger\ge4\Upsilon$ let
	\begin{align}\label{eq:Fsep}
	\begin{split}
		\mathcal F^{\rm sep}_{R^\dagger}:=\big\{f_\star:\|f_\star\|_\infty\le C_{\rm clip}\text{ and }\varpi_n(s;f_\star)\ge2(M+3)\varepsilon_n(f_\star)\\
		\text{for all integers }1\le s\le s^*(f_\star)/R^\dagger\big\}.
	\end{split}
	\end{align}
Then, for all sufficiently large $n$,
	\begin{align}
		\sup_{R^\dagger\ge4\Upsilon}\ \sup_{f_\star\in\mathcal F^{\rm sep}_{R^\dagger}}\mathsf P_{f_\star}\Big(\Pi\big(s\le s^*(f_\star)/R^\dagger\mid Y\big)>2\mathrm e^{-n\varepsilon_n(f_\star)^2}\Big)\le7n^{-1/2}.
	\end{align}
\end{proposition}

\subsection{Honest and adaptive corrected balls}\label{A:sec:corr}

Contraction bounds the first factor of \cref{eq:factors}, and the complexity lower bound bounds the third. The fourth factor requires a squared radius at least of the order of the complexity term $\hat s\log n/n$. The credible radius is not known to have this property, since no lower bound on the spread of a posterior over neural networks is available. We therefore add a term of the order of the complexity term to the squared credible radius. Let $\hat f$ and $\mathsf r_\alpha$ be the posterior mean and the credible radius of \cref{A:eq:mainball}, and put
	\begin{align}
		J(s)&:=\min\cbr{n,\lceil \Upsilon\,s\log n\rceil},\label{eq:J}\\
		\mathsf r^\sharp_\alpha&:=\del{\mathsf r_\alpha^2+\frac{\E_\Pi\sbr{J(s)\mid Y}}{2n}}^{1/2}.\label{eq:corr}
	\end{align}
The added term is the posterior mean of $J(s)/(2n)\approx \Upsilon s\log n/(2n)$, which is of the order of the complexity term of the selected neural networks. We call it the complexity-matched correction and $\mathsf C_n(\hat f,B\,\mathsf r^\sharp_\alpha)$ the corrected ball. The correction is computed from the posterior of the parameter count, and $J(s)/(2n)$ is the expected squared norm of the centered Gaussian vector that the perturbation of \cref{sec:pert} adds to a posterior draw given $s$. For a separation profile $R_n$, put
	\begin{align}\label{eq:Rbar}
		\bar R_n:=\max\{R_n(2(M+3)),4\Upsilon\}.
	\end{align}
By \cref{eq:cp:sep} at level $2(M+3)$, the bounded functions in $\mathrm{CP}(R_n,\Lambda_n)$ lie in $\mathcal F^{\rm sep}_{\bar R_n}$, and \cref{lem:complexity} shows that the posterior selects $s>s^*/\bar R_n$. The corrected radius is then at least of the order of
	\begin{align*}
		\cbr{\frac{\Upsilon s^*\log n}{n\bar R_n}}^{1/2}\ge\del{\frac{\Upsilon}{\bar R_n\Lambda_n}}^{1/2}\varepsilon_n,
	\end{align*}
where the inequality follows from \cref{eq:cp:balance}.

\begin{theorem}[Honest adaptive corrected balls]\label{thm:corr}
Let $\alpha\in(0,1)$, let $M$ be the constant of \cref{thm:contr}, and for $\bar\Lambda\ge4\Upsilon$ put
	\begin{align}
		\mathcal F^{\rm CP}_n(\bar\Lambda)&:=\cbr{f_\star:\|f_\star\|_\infty\le C_{\rm clip}}\cap\bigcup\cbr{\mathrm{CP}(R_n,\Lambda_n):\ \bar R_n\Lambda_n\le\bar\Lambda},\label{eq:FCP}\\
		\kappa(\bar\Lambda)^2&:=\min\cbr{\frac{\Upsilon}{4\bar\Lambda},\ \frac1{4(C_{\rm clip}^2+1)}},\qquad B(\bar\Lambda):=\frac{2M}{\kappa(\bar\Lambda)},\label{eq:kappaB}
	\end{align}
where the union is over separation profiles $R_n$ and constants $\Lambda_n\ge1$. Then there are constants $M^\sharp>0$ and $n_1\in\mathbb N$ such that, for all $n\ge n_1$ and all $\bar\Lambda\ge4\Upsilon$,
	\begin{align}
		\inf_{f_\star\in\mathcal F^{\rm CP}_n(\bar\Lambda)}\mathsf P_{f_\star}\big(f_\star\in\mathsf C_n(\hat f,B(\bar\Lambda)\mathsf r^\sharp_\alpha),\ \mathsf r^\sharp_\alpha\ge\kappa(\bar\Lambda)\varepsilon_n(f_\star)\big)&\ge1-7n^{-1/2},\label{eq:corr:cov}\\
		\inf_{f_\star:\|f_\star\|_\infty\le C_{\rm clip}}\mathsf P_{f_\star}\big(\mathsf r^\sharp_\alpha\le M^\sharp\varepsilon_n(f_\star)\big)&\ge1-7n^{-1/2}.\label{eq:corr:size}
	\end{align}
\end{theorem}

The profile and the balance constant may vary with $f_\star$, but they enter the theorem only through the bound $\bar\Lambda$ on the product $\bar R_n\Lambda_n$, which determines the inflation $B(\bar\Lambda)$ and the lower bound $\kappa(\bar\Lambda)$ on the ratio of the radius to the oracle rate. The bound may depend on $n$, and the inflation is of the order of $\bar\Lambda^{1/2}$. When $\bar\Lambda$ is bounded, the corrected balls are honest with a fixed inflation and shrink at the rate $\varepsilon_n(f_\star)$. The proof uses contraction and the complexity lower bound, but not the spread of the posterior.

Since $\mathsf r^\sharp_\alpha\ge\mathsf r_\alpha$, the corrected ball has posterior probability at least $1-\alpha$, and it is the credible ball with the data-driven inflation $\mathsf r^\sharp_\alpha/\mathsf r_\alpha$. Its radius is of the same kind as the explicit radii that \citet{BelitserNurushev2019} and \citet{BelitserGhosal2020} use for projection structures and linear regression. These radii are of the order of the complexity of the selected model. Such a radius can exceed the posterior quantile by a logarithmic factor, and the two papers note that their credible ball is too concentrated to have guaranteed coverage.

\begin{remark}[The class in terms of one complexity]\label{rem:ssep}
For a bounded $f_\star$, let $s^{\rm sep}=s^{\rm sep}(f_\star):=\min\{s\ge1:\varpi_n(s;f_\star)<2(M+3)\varepsilon_n(f_\star)\}$ be the smallest complexity at which the sieve approximates $f_\star$ within $2(M+3)\varepsilon_n$. Since $\varpi_n(s^*)\le\varpi^\circ_n(s^*)<\varepsilon_n$, we have $s^{\rm sep}\le s^*$. As shown at the end of \cref{A:app:corr}, the class of \cref{thm:corr} is
	\begin{align}\label{eq:FCP:ssep}
		\mathcal F^{\rm CP}_n(\bar\Lambda)=\cbr{f_\star:\ \|f_\star\|_\infty\le C_{\rm clip},\quad\varepsilon_n^2<\bar\Lambda\,\frac{s^{\rm sep}\log n}{n},\quad4\Upsilon\varepsilon_n^2\le\bar\Lambda\,\frac{s^*\log n}{n}}.
	\end{align}
The strict inequality in \cref{eq:FCP:ssep} expresses the separation part: a neural network of the sieve whose error is below $2(M+3)\varepsilon_n$ has more than $n\varepsilon_n^2/(\bar\Lambda\log n)$ parameters.
\end{remark}

\subsection{Minimax rates at typical H\"older truths}\label{A:sec:holderrates}

For truths with matching rates, the bound $\bar\Lambda$ of \cref{thm:corr} is explicit. Let
	\begin{align}\label{eq:Lambdabar}
		\bar\Lambda^{\rm MR}(r_0,c,C;\gimel_n):=3\gimel_n\max\cbr{\Big(\frac{2\sqrt3\,(M+3)C}{c}\Big)^{1/r_0},\ 4\Upsilon\Big(\frac{\sqrt3\,C}{c}\Big)^{1/r_0}},
	\end{align}
and write $\bar\Lambda^{\rm MR}(r_0,c,C)$ when $\gimel_n=1$. If $f_\star$ is bounded and satisfies $\mathrm{MR}(r_0;c,C;\ell_n,\gimel_n)$, \cref{prop:mr} gives complexity polish with $\bar R_n\Lambda_n=\max\{R_n(2(M+3))\Lambda_n,4\Upsilon\Lambda_n\}\le\bar\Lambda^{\rm MR}(r_0,c,C;\gimel_n)$, so that
	\begin{align}\label{eq:mr:incl}
		\cbr{f_\star:\|f_\star\|_\infty\le C_{\rm clip}}\cap\mathrm{MR}(r_0;c,C;\ell_n,\gimel_n)\subseteq\mathcal F^{\rm CP}_n\big(\bar\Lambda^{\rm MR}(r_0,c,C;\gimel_n)\big)
	\end{align}
for all $n\ge n_3$, where $n_3\ge n_2$ is such that $\log n\ge6(2\sqrt3(M+3)C/c)^{1/r_0}$ for $n\ge n_3$. By \cref{thm:corr}, the corrected balls inflated by $B(\bar\Lambda^{\rm MR}(r_0,c,C;\gimel_n))\asymp\gimel_n^{1/2}$ are honest over these functions, with diameter $O_{\mathsf P}(\gimel_n^{1/2}\varepsilon_n)$. If the rates match exactly, the inflation $B(\bar\Lambda^{\rm MR}(r_0,c,C))$ does not depend on $n$. For a given prior, it depends only on $(r_0,c,C)$: one fixed inflation serves all exponents $r\ge r_0$ and every rescaling $\ell_n$, just as the inflation for polished tails serves all smoothness levels \citep{SzaboVaartZanten2015,RousseauSzabo2020}.

\begin{corollary}[Corrected balls at typical H\"older truths]\label{cor:generic}
Under the assumptions and with the constants of \cref{thm:generic}, let $\alpha\in(0,1)$ and $B:=B(\bar\Lambda^{\rm MR}(\beta_-/d,c_\varpi,C_{\rm mr}))$. Then there are constants $c,C>0$ and $n_1'\in\mathbb N$ such that, for every $\beta$ that satisfies \cref{A:smooth} and every $n\ge n_1'$,
	\begin{align}
		\inf_{f_\star\in\mathcal F^{\text{\upshape H\"ol}}_n(\beta;c_\varpi,C_\varpi,c_{\rm win},C_{\rm win})}\mathsf P_{f_\star}\big(f_\star\in\mathsf C_n(\hat f,B\,\mathsf r^\sharp_\alpha),\ c\,n^{-\beta/(2\beta+d)}\le\mathsf r^\sharp_\alpha\le C\,n^{-\beta/(2\beta+d)}\big)&\nonumber\\
		\ge1-14n^{-1/2}.&
	\end{align}
\end{corollary}

The corrected radius is thus of the exact order of the minimax rate over $\mathcal C^\beta([0,1]^d,K)$, with a fixed inflation.

\subsection{Random designs}\label{sec:rd}

The results above concern the empirical norm at fixed design points, and they apply to a random design given the design points. When the design points are a random sample, the corrected ball, computed from the data as before, also covers $f_\star$ in the norm of the design distribution. Let $X_1,\dots,X_n$ be i.i.d.\ with distribution $\mathsf P_X$ on $[0,1]^d$ and independent of the errors, let $x_i=X_i$ in the definitions above, and write $\|f\|_{\mathcal L^2(\mathsf P_X)}^2:=\int f^2\,\mathrm d\mathsf P_X$. We write $\varpi^X_n(s;f_\star)$, $\varpi^{\circ,X}_n(s;f_\star)$, $\varepsilon^X_n(f_\star)$ and $s^X(f_\star)$ for the approximation errors \cref{eq:approxnumbers}, the oracle rate and the oracle complexity \cref{eq:oracle} with $\|\cdot\|_{\mathcal L^2(\mathsf P_X)}$ in place of $\nrm{\cdot}$, and $\mathrm{CP}^X(R_n,\Lambda_n)$ and $\mathrm{MR}^X$ for \cref{def:cp} and \cref{def:eo} stated with these quantities. The posterior mean $\hat f$, as a function on $[0,1]^d$, and the corrected radius $\mathsf r^\sharp_\alpha$ are those of \cref{A:eq:mainball,eq:corr}. In this subsection, $\mathsf P_{f_\star}$ is the joint distribution of the design points and the observations.

\begin{theorem}[Corrected balls under random designs]\label{thm:rd}
Let $\alpha\in(0,1)$, let $M$ be the constant of \cref{thm:contr} and $c_4$ that of \cref{eq:entropy}, and put
	\begin{align}\label{eq:rd:const}
		\iota_0:=\cbr{8M^2\del{\tfrac32+\tfrac{112}3C_{\rm clip}^2}+16}^{1/2},\qquad C_X:=\tfrac{28}3C_{\rm clip}^2(c_4+2)+1.
	\end{align}
For $\bar\Lambda\ge\max\{4\Upsilon,C_X\}$, let $\kappa(\bar\Lambda)$ be as in \cref{eq:kappaB}, and put
	\begin{align}
		\bar R^X_n&:=\max\{R_n(\iota_0),4\Upsilon,C_X\},\\
		\mathcal F^{{\rm CP},X}_n(\bar\Lambda)&:=\cbr{f_\star:\|f_\star\|_\infty\le C_{\rm clip}}\cap\bigcup\cbr{\mathrm{CP}^X(R_n,\Lambda_n):\ \bar R^X_n\Lambda_n\le\bar\Lambda},
	\end{align}
where the union is over separation profiles $R_n$ and constants $\Lambda_n\ge1$. Then there are constants $C_{\rm cov},M^X>0$ and $n_1\in\mathbb N$, which do not depend on $\mathsf P_X$, such that, with $B^X(\bar\Lambda):=C_{\rm cov}/\kappa(\bar\Lambda)$, for all $n\ge n_1$ and all $\bar\Lambda\ge\max\{4\Upsilon,C_X\}$,
	\begin{align}
		\inf_{f_\star\in\mathcal F^{{\rm CP},X}_n(\bar\Lambda)}\mathsf P_{f_\star}\big(\|\hat f-f_\star\|_{\mathcal L^2(\mathsf P_X)}\le B^X(\bar\Lambda)\mathsf r^\sharp_\alpha,\ \mathsf r^\sharp_\alpha\ge\kappa(\bar\Lambda)\varepsilon^X_n(f_\star)\big)&\nonumber\\
		\ge1-10n^{-1/2},&\label{eq:rd:cov}\\
		\inf_{f_\star:\|f_\star\|_\infty\le C_{\rm clip}}\mathsf P_{f_\star}\big(\mathsf r^\sharp_\alpha\le M^X\varepsilon^X_n(f_\star)\big)\ge1-10n^{-1/2}.&\label{eq:rd:size}
	\end{align}
\end{theorem}

The proof conditions on the design points and works on a design event on which two norm comparisons hold (see \cref{lem:normcomp}). The first bounds the empirical oracle rate by a multiple of $\varepsilon^X_n$. By the second, the squared empirical norm dominates a multiple of the squared $\mathcal L^2(\mathsf P_X)$-norm over the whole sieve up to an additive term of order $s\log n/n$, so that the neural networks that the separation part excludes in $\mathcal L^2(\mathsf P_X)$ are farther than $M\varepsilon_n$ from $f_\star$ in the empirical norm. Typical H\"older truths satisfy the conditions of \cref{thm:rd} when the design distribution has a density that is bounded away from zero, and no condition on the discrete Gram matrices is then needed.

\begin{corollary}[Typical H\"older truths under random designs]\label{cor:rd}
Let $\alpha\in(0,1)$. Suppose that \cref{A:smooth} holds and $\mathsf P_X$ has a density that is at least $p_{\min}>0$ on $[0,1]^d$. For $\beta$ satisfying \cref{A:smooth}, let $\mathcal F^{\text{\upshape H\"ol},X}_n(\beta;c_\varpi,C_\varpi,c_{\rm win},C_{\rm win})$ be the set of functions \cref{eq:random} with coefficients $u_{j\nu}\in[-1,1]$ that satisfy \cref{eq:gen:window}, for the same integers $s$, with $\varpi^X_n$ and $\varpi^{\circ,X}_n$ in place of $\varpi_n$ and $\varpi^\circ_n$. Then there are constants $0<c_\varpi\le C_\varpi$, $c_{\rm win},C_{\rm win}>0$, $c'\ge2$, $B,c,C>0$ and $n_1\in\mathbb N$ such that, for every such $\beta$ and every $n\ge n_1$,
	\begin{align}
		\mu\big(f_\star\in\mathcal F^{\text{\upshape H\"ol},X}_n(\beta;c_\varpi,C_\varpi,c_{\rm win},C_{\rm win})\big)\ge1-2n^{-c'}
	\end{align}
and
	\begin{align}
		\inf_{f_\star\in\mathcal F^{\text{\upshape H\"ol},X}_n(\beta;c_\varpi,C_\varpi,c_{\rm win},C_{\rm win})}\mathsf P_{f_\star}\big(\|\hat f-f_\star\|_{\mathcal L^2(\mathsf P_X)}\le B\,\mathsf r^\sharp_\alpha,&\nonumber\\
		c\,n^{-\beta/(2\beta+d)}\le\mathsf r^\sharp_\alpha\le C\,n^{-\beta/(2\beta+d)}\big)\ge1-20n^{-1/2}.&
	\end{align}
\end{corollary}

\section{Compositional truths}\label{sec:comp}

Compositional structure is widely assumed in the approximation and estimation theory of deep neural networks as a way to avoid the curse of dimensionality \citep{KohlerKrzyzak2017,PoggioEtAl2017,BauerKohler2019,SchmidtHieber2020,KohlerLanger2021}. Compositional truths have a minimax rate set by the input dimensions of their components rather than by the ambient dimension. Neural network posteriors contract at this faster rate, while the posteriors under mean-zero Gaussian process priors contract at a polynomially slower rate in the worst case over generalized additive classes (\cref{rem:gpcomp}). We show that matching rates are also typical for compositional truths, by combining the counting bound of \cref{prop:count} with a small-ball estimate for a random component. The corrected balls of \cref{sec:honest} are therefore honest with a fixed inflation and adapt to the compositional structure.

\subsection{Compositional classes}\label{B:sub:class}

To identify the rate at which the balls shrink, we first recall the compositional classes of \citet{SchmidtHieber2020} and bound the oracle rate over them. Let $q\ge0$, $\mathbf d=(d_0,\dots,d_{q+1})$ with $d_0=d$ and $d_{q+1}=1$, $\mathbf t=(t_0,\dots,t_q)$ with $t_i\le d_i$, $\boldsymbol\beta=(\beta_0,\dots,\beta_q)\in(0,\infty)^{q+1}$, and $K>0$. The class $\mathcal G(q,\mathbf d,\mathbf t,\boldsymbol\beta,K)$ consists of the functions
	\begin{align*}
		f=g_q\circ\cdots\circ g_0,\qquad g_i=(g_{ij})_{j=1}^{d_{i+1}}:[a_i,b_i]^{d_i}\to[a_{i+1},b_{i+1}]^{d_{i+1}},
	\end{align*}
where each $g_{ij}$ depends on at most $t_i$ coordinates and, as a function of these, lies in $\mathcal C^{\beta_i}([a_i,b_i]^{t_i},K)$, where $[a_0,b_0]=[0,1]$, $|a_i|,|b_i|\le K$ and $b_i-a_i\ge1/K$. Put
	\begin{align}\label{eq:rstar}
		\beta_i^*:=\beta_i\prod_{l=i+1}^q(\beta_l\wedge1),\qquad r^*:=\min_{0\le i\le q}\beta_i^*/t_i .
	\end{align}
The rate $n^{-2r^*/(2r^*+1)}$ is a lower bound on the minimax risk over $\mathcal G$ in random-design regression under the conditions of \citet[Theorem~3]{SchmidtHieber2020}, and neural network estimators attain it up to logarithmic factors \citep[Theorem~1]{SchmidtHieber2020}. For $K\le C_{\rm clip}$, every $f\in\mathcal G(q,\mathbf d,\mathbf t,\boldsymbol\beta,K)$ satisfies $\varpi^\circ_n(s;f)\lesssim(s\log s)^{-r^*}$ for $C\le s\le n^{T_N}$ (see \cref{lem:comp} for the construction). This gives
	\begin{align}\label{eq:comprate}
		\varepsilon_n^2\lesssim n^{-2r^*/(2r^*+1)}
	\end{align}
for every $f_\star\in\mathcal G(q,\mathbf d,\mathbf t,\boldsymbol\beta,K)$ with $K\le C_{\rm clip}$. By \cref{thm:contr}, the posterior contracts at the rate $n^{-r^*/(2r^*+1)}$, although the prior uses $(q,\mathbf d,\mathbf t,\boldsymbol\beta)$ only by requiring its constants to be large enough. It remains to show that the corrected balls are honest and shrink at this rate.

\subsection{A random component}\label{B:sub:random}

As in the H\"older case, we define typical truths through a random model. We randomize the component that determines the rate and keep the others fixed. Fix $k\ge1$, and let $\beta$ satisfy \cref{A:smooth} with $k$ in place of $d$. Let $\mu_k$ be the distribution of the random H\"older series \cref{eq:random} on $[0,1]^k$, so that $\|g\|_\infty\le C_\mu$ almost surely for $g\sim\mu_k$, with a constant $C_\mu$ that depends only on $\beta_-$ and the wavelet basis. Fix maps $H:[0,1]^d\to[0,1]^k$ and $G:[-C_\mu,C_\mu]\times[0,1]^d\to\R$, and let
	\begin{align}\label{eq:bottleneck}
		f_\star(x):=G\big(g(H(x)),x\big),\qquad g\sim\mu_k .
	\end{align}
If $G(v,x)$ does not depend on $x$, then $f_\star$ is the composition of $H$, $g$ and $G$.

\begin{assumption}[Random component]\label{A:bottleneck}\leavevmode
\begin{enumerate}[label=(\roman*),leftmargin=*]
\item\label{it:comp-rate}There are $(q,\mathbf d,\mathbf t,\boldsymbol\beta,K_{\mathcal G})$ with $K_{\mathcal G}\le C_{\rm clip}$ such that $f_\star\in\mathcal G(q,\mathbf d,\mathbf t,\boldsymbol\beta,K_{\mathcal G})$ for every $g$ in the support of $\mu_k$. In this representation, $g$ is a coordinate $g_{ij}$ of some level $i$ with $t_i=k$ and $\beta_i=\beta$, and $r^*=\beta/k$ in \cref{eq:rstar}.
\item\label{it:comp-monotone}There is $c_G>0$ such that, for every $x\in[0,1]^d$, the map $G(\cdot,x)$ is continuous and $|G(u,x)-G(v,x)|\ge c_G|u-v|$ for all $u,v\in[-C_\mu,C_\mu]$.
\end{enumerate}
\end{assumption}

\Cref{A:bottleneck}\ref{it:comp-rate} ensures that the random component determines the rate, while part \ref{it:comp-monotone} makes the outer map monotone in that component, increasing or decreasing for each $x$. We may take $G(v,x)=v$, in which case $g$ is the outermost component (\cref{ex:singleindex}), or let $G$ carry fixed additive components through its second argument (\cref{ex:gam}). The random coefficients must also be identifiable from the values at the design points. Since $g$ is evaluated at the points $H(x_i)$, we require these points to be spread over a cube.

\begin{assumption}[Push-forward design]\label{A:pf}
There are constants $C_D,c_D,c_{\mathcal Q},\rho_{\mathcal Q}>0$ and a dyadic cube $\mathcal Q\subseteq[0,1]^k$ with $\mathrm{side}(\mathcal Q)\ge\rho_{\mathcal Q}$ such that, for every level $j$ with $2^{-j}\le c_{\mathcal Q}\,\mathrm{side}(\mathcal Q)$ and $2^{jk}\le n/(C_D\log n)$, the index set $\mathcal I_j(\mathcal Q)$ of the level-$j$ wavelets supported in $\mathcal Q$ and the Gram matrix $\Sigma^{\mathcal Q}_j$ satisfy
	\begin{align}
		|\mathcal I_j(\mathcal Q)|&\ge c_{\mathcal Q}2^{jk},\\
		\Sigma^{\mathcal Q}_j&\succeq c_DI,\qquad\text{where }\Sigma^{\mathcal Q}_j:=\del{\langle\psi_{j\nu}\circ H,\psi_{j\nu'}\circ H\rangle_n}_{\nu,\nu'\in\mathcal I_j(\mathcal Q)}.
	\end{align}
\end{assumption}

For i.i.d.\ uniform designs and affine maps $H(x)=Ax+b$ of rank $k$, \cref{A:pf} holds with probability at least $1-n^{-2}$, with constants that depend on $A$ only through bounds on its singular values (see \cref{lem:index} for the precise conditions).

\subsection{Matching rates and honest balls}\label{B:sub:thm}

We now show that matching rates (\cref{def:eo}) are typical for compositional truths with a random component, where the effective smoothness $\beta/k$ replaces $\beta/d$. For $\beta$ satisfying \cref{A:smooth} with $k$ in place of $d$, and for constants $0<c_\varpi\le C_\varpi$ and $c_{\rm win},C_{\rm win}>0$, let $\mathcal F^{\rm comp}_n(\beta;c_\varpi,C_\varpi,c_{\rm win},C_{\rm win})$ be the set of functions \cref{eq:bottleneck}, with $g$ in the support of $\mu_k$, such that, for all integers $s$ with $C_{\rm win}\log n\le s\le c_{\rm win}\,n^{k/(2\beta)\wedge k/(k+\beta)}/\log^2n$,
	\begin{align}\label{eq:comp:window}
		c_\varpi\,(s\log n)^{-\beta/k}\le\varpi_n(s;f_\star)\le\varpi^\circ_n(s;f_\star)\le C_\varpi\,(s\log s)^{-\beta/k}.
	\end{align}

\begin{theorem}[Matching rates of typical compositional truths]\label{thm:compgen}
Suppose that \cref{A:smooth}, with $k$ in place of $d$, and \cref{A:bottleneck,A:pf} hold. Then there are constants $0<c_\varpi\le C_\varpi$, $c_{\rm win},C_{\rm win}>0$, $c'\ge2$ and $n_1\in\mathbb N$ such that, for every $\beta$ and every $(H,G)$ that satisfy these assumptions with given constants, and every $n\ge n_1$,
	\begin{align}\label{eq:comp:prob}
		\mu_k\big(f_\star\in\mathcal F^{\rm comp}_n(\beta;c_\varpi,C_\varpi,c_{\rm win},C_{\rm win})\big)\ge1-2n^{-c'}.
	\end{align}
Moreover, for $n\ge n_1$, every $f_\star$ in this set satisfies $\mathrm{MR}(\beta_-/k;c_\varpi,C_{\rm mr};\log n)$ with $C_{\rm mr}:=C_\varpi(2(2\beta_+/k+1))^{\beta_+/k}$, and
	\begin{align}\label{eq:comp:rate}
		\varepsilon_n(f_\star)^2\le3\,C_{\rm mr}^{2k/(2\beta+k)}\,n^{-2\beta/(2\beta+k)}.
	\end{align}
\end{theorem}

The upper bound comes from neural network approximants of compositions. For the lower bound, the proof removes the outer map by a monotonicity argument under \cref{A:bottleneck}\ref{it:comp-monotone} and carries out the small-ball estimate of \cref{lem:smallball} at the push-forward design (see \cref{lem:pfsmall} for details). \Cref{prop:count} then gives the lower bound.

\begin{corollary}[Corrected balls at typical compositional truths]\label{cor:comp}
Under the assumptions and with the constants of \cref{thm:compgen}, let $\alpha\in(0,1)$ and $B:=B(\bar\Lambda^{\rm MR}(\beta_-/k,c_\varpi,C_{\rm mr}))$. Then there are constants $c,C>0$ and $n_1'\in\mathbb N$ such that, for every $\beta$ and every $(H,G)$ that satisfy these assumptions with given constants, and every $n\ge n_1'$,
	\begin{align}
		\inf_{f_\star\in\mathcal F^{\rm comp}_n(\beta;c_\varpi,C_\varpi,c_{\rm win},C_{\rm win})}\mathsf P_{f_\star}\big(f_\star\in\mathsf C_n(\hat f,B\,\mathsf r^\sharp_\alpha),\ c\,n^{-\beta/(2\beta+k)}\le\mathsf r^\sharp_\alpha\le C\,n^{-\beta/(2\beta+k)}\big)&\nonumber\\
		\ge1-14n^{-1/2}.&
	\end{align}
\end{corollary}

The rate $n^{-\beta/(2\beta+k)}$ is set by the input dimension $k$ of the random component rather than by $d$. Single-index and generalized additive models correspond to $k=1$.

\begin{example}[Single-index models]\label{ex:singleindex}
Let the design points be i.i.d.\ uniform on $[0,1]^d$. For a direction $w\in\mathbb S^{d-1}$, set $a_w:=\sum_{i=1}^d\min(w_i,0)$ and $H_w(x):=(w^\top x-a_w)/|w|_1$, which maps $[0,1]^d$ into $[0,1]$, and let $f_\star:=g\circ H_w$ with a random link $g\sim\mu_1$. This is \cref{eq:bottleneck} with $k=1$, $H=H_w$ and $G(v,x)=v$, which satisfies \cref{A:bottleneck}\ref{it:comp-monotone} with $c_G=1$. Moreover, \cref{A:pf} holds with probability at least $1-n^{-2}$ and constants independent of $w$. For Lipschitz wavelets, the corrected balls inflated by a fixed factor are then honest over all directions, with diameter $O_{\mathsf P}(n^{-\beta/(2\beta+1)})$, a rate that does not depend on the ambient dimension $d$ (see \cref{cor:singleindex} for the precise statement).
\end{example}

\begin{example}[Generalized additive models]\label{ex:gam}
Let the design points be i.i.d.\ uniform on $[0,1]^d$, and let $f_\star(x):=\varphi\big(\sum_{j=1}^dg_j(x_j)\big)$, where $g_1\sim\mu_1$ is a random component, $g_2,\dots,g_d$ are fixed components in $\mathcal C^\beta([0,1],K)$ with sup norm at most $C_\mu$, and $\varphi$ is a smooth link satisfying $|\varphi'|\ge c_G>0$ on $[-dC_\mu,dC_\mu]$. This is \cref{eq:bottleneck} with $k=1$, $H(x)=x_1$ and $G(v,x)=\varphi\big(v+\sum_{j=2}^dg_j(x_j)\big)$. For $C_{\rm clip}$ sufficiently large, the two-level representation (first the components, then the link) yields \cref{A:bottleneck}\ref{it:comp-rate}, and the lower bound on $|\varphi'|$ gives \cref{A:bottleneck}\ref{it:comp-monotone}. Finally, \cref{A:pf} holds with probability at least $1-n^{-2}$. The corrected balls inflated by a fixed factor are then honest, with diameter $O_{\mathsf P}(n^{-\beta/(2\beta+1)})$, uniformly over the other components (see \cref{cor:gam} for the precise statement).
\end{example}

\begin{remark}[Comparison with Gaussian processes]\label{rem:gpcomp}
In the white noise model, \citet[Theorem~1]{GiordanoRaySchmidtHieber2022} consider generalized additive functions $\varphi(\sum_{j=1}^dg_j(x_j))$ on $[0,1]^d$ whose components and link have sup norms and Lipschitz constants at most one. They show that the posterior under every mean-zero Gaussian process prior, possibly depending on $n$, does not contract uniformly faster than $\rho_n:=C_dn^{-(2+d)/(4+4d)}$. For $d\ge3$, this rate is polynomially slower than the minimax rate $n^{-1/3}$. Honest credible balls of these priors are therefore wide. If they have credibility $1-\alpha$ and coverage at least $1-\gamma$ with $\alpha+\gamma<\frac14$, then, with probability bounded away from zero, their radius is at least $\rho_n/2$ at some function in the class, whatever their center and inflation.

The functions in the proof of this lower bound are $f_a(x):=(1/(2k)-|x-a|_1)_+$, with $a$ in a grid of $[0,1]^d$ and $k\asymp n^{1/(2d+2)}$ \citep[Lemma~8]{GiordanoRaySchmidtHieber2022}. Each of them is a regular neural network with two hidden layers and a number of parameters that depends only on $d$, and these functions are therefore complexity-polished with bounded constants. By \cref{thm:corr}, for $C_{\rm clip}\ge\frac12$ and all sufficiently large $n$, the corrected balls with a fixed inflation are honest over them and have radius $O_{\mathsf P}((\log n/n)^{1/2})$. In regression with the empirical norm instead of white noise with the $\mathcal L^2$-norm, the neural network balls are thus smaller by a polynomial factor at the functions where honest Gaussian process balls are wide. \Cref{D:sub:gp} gives the details and discusses other Gaussian process priors.
\end{remark}

\section{Credible balls without a correction}\label{sec:head}

This section shows that the correction of \cref{sec:honest} is needed and that its order is right. Without a correction, the fourth factor of \cref{eq:factors} compares the complexity term with the squared credible radius of a posterior that selects about $s^*$ parameters. Such a posterior is expected to have a spread of order at most $s^*/n$, whereas $\varepsilon_n^2\asymp s^*\log n/n$ at a balanced truth, so that the credible ball is expected to miss $f_\star$ unless it is inflated by a factor of order $\sqrt{\log n}$. For sieve priors in sequence models, an inflation of this order is necessary on self-similar subclasses and sufficient over polished tail classes \citep{RousseauSzabo2020}. Showing that coverage fails combines a lower bound on the error of the center with an upper bound on the posterior spread.

For neural networks, the posterior has no closed form, but the error of the posterior mean and the credible radius can still be computed asymptotically at truths of bounded complexity. We consider broken lines whose slope changes at one point by an amount that tends to zero at a suitable rate. At these truths, the posterior concentrates on the architecture with a single hidden unit, which fits a line.

Throughout this section, $d=1$, $x_i=(i-\frac12)/n$, and $\Pi$ is the prior \cref{eq:prior}, which mixes over all architectures in $\mathcal A$, with any $\lambda>0$. For $0<b<\min\{1,C_{\rm clip}\}$ and $0<\gamma<\min\{\frac23,4\lambda\}$, let
	\begin{align}\label{eq:line}
		f_{\star,n}(x):=bx+\delta_n\big(x-\tfrac12\big)_+,\qquad\delta_n:=\Big(\frac{192\,\gamma\log n}{n}\Big)^{1/2},
	\end{align}
a broken line whose slope increases from $b$ to $b+\delta_n$ at $x=\frac12$. The smallest architecture $(1;1)$ has four parameters, and each of its neural networks $x\mapsto u\,\sigma(wx-v_1)-v_2$ is either affine on $[0,1]$ or constant on one side of a knot and affine on the other. None of them has the two slopes of $f_{\star,n}$. The closest affine function is the least squares line $g_n$ fitted to $f_{\star,n}$ on the design, and $\delta_n$ is chosen such that (see \cref{line:eq:res} for the exact computation)
	\begin{align*}
		n\nrm{f_{\star,n}-g_n}^2=\gamma\log n+O(\log n/n).
	\end{align*}
Every other architecture has at least six parameters, and the architecture $(1;2)$, which has seven, represents $f_{\star,n}$, since
	\begin{align*}
		f_{\star,n}(x)=\sigma(bx)+\delta_n\,\sigma\big(x-\tfrac12\big)\qquad\text{for all }x\in[0,1].
	\end{align*}
However, the expected gain in the log-likelihood, about $\gamma\log n/2$, is smaller than the penalty of at least $2\lambda\log n$ that the prior induces on every other architecture, since $\gamma<4\lambda$. Within the architecture $(1;1)$, a neural network whose hidden unit is inactive at some design points is constant on an interval at one end of $[0,1]$. Near $f_{\star,n}$, the prior probability of such neural networks is smaller than that of the lines by a factor at most of order $(\log n/n)^{1/3}$, which outweighs any gain in the log-likelihood over the lines since $\gamma<\frac23$. The posterior therefore concentrates on the neural networks of the architecture $(1;1)$ near $f_{\star,n}$ whose hidden unit is active at every design point. On the design points, they form a linear model with a slope and an intercept: the posterior spread is of order $1/n$, without a logarithmic factor, while the posterior mean misses the change in slope.

\begin{proposition}[Uncorrected balls at broken lines with a small change in slope]\label{deep:prop:line}
Let $\alpha\in(0,1)$, $0<b<\min\{1,C_{\rm clip}\}$ and $0<\gamma<\min\{\frac23,4\lambda\}$, and let $f_{\star,n}$ be as in \cref{eq:line}. Then, in $\mathsf P_{f_{\star,n}}$-probability,
	\begin{align}
		\Pi\big(\mathfrak a=(1;1),\ wx_i>v_1\text{ for all }i\mid Y\big)&\to1,\label{eq:line:arch}\\
		n\widehat V&\to2,\label{eq:line:spread}\\
		n\,\mathsf r_\alpha^2&\to2\log(1/\alpha),\label{eq:line:radius}\\
		\frac{n\nrm{\hat f-f_{\star,n}}^2}{\log n}&\to\gamma,\label{eq:line:error}
	\end{align}
where $w$ and $v_1$ are the weight and the bias of the hidden unit of the architecture $(1;1)$. Consequently, for every sequence of inflation factors $B_n\ge1$,
	\begin{align}
		\mathsf P_{f_{\star,n}}\big(f_{\star,n}\in\mathsf C_n(\hat f,B_n\mathsf r_\alpha)\big)&\to0&&\text{if }\limsup_{n\to\infty}\frac{B_n^2}{\log n}<\frac{\gamma}{2\log(1/\alpha)},\label{eq:line:fail}\\
		\mathsf P_{f_{\star,n}}\big(f_{\star,n}\in\mathsf C_n(\hat f,B_n\mathsf r_\alpha)\big)&\to1&&\text{if }\liminf_{n\to\infty}\frac{B_n^2}{\log n}>\frac{\gamma}{2\log(1/\alpha)}.\label{eq:line:cover}
	\end{align}
\end{proposition}

The limit in \cref{eq:line:radius} is the $(1-\alpha)$-quantile of the $\chi^2_2$ distribution, the limiting posterior distribution of $n\nrm{f-\hat f}^2$. The inflation must be of order $\sqrt{\log n}$, since the prior's penalty of $\log n$ per parameter enters the squared error through the selected architecture, but not the spread around it. Since $\Pi$ mixes over all architectures in $\mathcal A$, this holds for every maximal depth.

\paragraph{Comparison with the corrected ball} For all sufficiently large $n$, the least squares line $g_n$ is a regular neural network with four parameters, so that $n\varepsilon_n(f_{\star,n})^2\le4\log n+n\nrm{f_{\star,n}-g_n}^2<6\log n$. Since $s^*(f_{\star,n})\log n\le n\varepsilon_n(f_{\star,n})^2$ and every other architecture has at least six parameters, the oracle complexity is $s^*(f_{\star,n})=4$. The posterior thus selects the oracle complexity with probability tending to one, yet its credible radius is of smaller order than the distance $\nrm{f_{\star,n}-g_n}$ from $f_{\star,n}$ to the selected lines. The truths $f_{\star,n}$ are complexity-polished with constants that do not depend on $n$: the balance part \cref{eq:cp:balance} holds with $\Lambda_n=2$, and the separation part \cref{eq:cp:sep} holds vacuously for the profile $R_n\equiv5$. Hence $f_{\star,n}\in\mathcal F^{\rm CP}_n(\bar\Lambda)$ with $\bar\Lambda=2\max\{5,4\Upsilon\}$. By \cref{thm:corr}, the corrected balls with a fixed inflation therefore cover $f_{\star,n}$ with probability tending to one. The inflation that the corrected ball needs is explicit here. Since the posterior selects four parameters, we have $n(\mathsf r^\sharp_\alpha)^2/\log n\to2\Upsilon$ in probability, and by \cref{eq:line:error}, the corrected ball with inflation $B$ covers $f_{\star,n}$ with probability tending to one if $B^2>\gamma/(2\Upsilon)$ and with probability tending to zero if $B^2<\gamma/(2\Upsilon)$ (see the end of \cref{line:sub:proof}). In particular, it needs no inflation when $\Upsilon\ge\frac13$.

\section{A correction built into the prior}\label{sec:pert}

The corrected ball enlarges the credible ball by a factor that depends on the data, and \cref{sec:head} shows that the credible ball itself needs an inflation that grows with $n$. In this section, we show that the correction can instead be built into the prior. We add to the neural network a Gaussian perturbation whose dimension is matched to the parameter count, and we call it a complexity-matched perturbation. The credible radius then bounds the fourth factor of \cref{eq:factors} itself, and the credible ball of the posterior is honest with an inflation that does not depend on the data.

\subsection{The prior with a complexity-matched perturbation}\label{A:sec:priorplus}

Let $\Psi\in\R^{n\times n}$ be any fixed matrix with $\Psi^\top\Psi=nI$, let $\Psi_J$ be the matrix of its first $J$ columns, and put $Q_J:=n^{-1}\Psi_J\Psi_J^\top$. Since the columns of $\Psi_J$ are orthonormal in $\nrm{\cdot}$, we have $Q_J=Q_{\mathrm{col}\,\Psi_J}$. The prior $\Pi^+$ perturbs a neural network with $s$ parameters along the first $J(s)$ columns of $\Psi$, with $J(s)$ as in \cref{eq:J}. Under $\Pi^+$,
	\begin{align}\label{eq:priorplus}
		s\sim\pi^+(s)\propto\pi(s)\,\mathrm e^{c_{\rm neut}J(s)},\qquad(\mathfrak a,\theta)\mid s\sim\Pi_s,\qquad f\mid(s,\theta)\sim\texttt{N}\big(\check f_\theta,Q_{J(s)}\big),
	\end{align}
where $c_{\rm neut}:=\tfrac12\log2-\tfrac14\approx0.097$, and we assume that $\lambda>c_{\rm neut}\Upsilon$. We call $\Pi^+$ the perturbed prior, $\check f_\theta$ the network part of the draw and $f-\check f_\theta$ the perturbation. A superscript $+$ indicates this prior: $\Pi^+(\cdot\mid Y)$, $\hat f^+$ and $\mathsf r^+_\alpha(\tilde f)$ are the posterior, the posterior mean and the credible radius under $\Pi^+$, and $\mathsf r^+_\alpha:=\mathsf r^+_\alpha(\hat f^+)$.

Since $Q_{J(s)}$ is a projection of rank $J(s)$, the perturbation has expected squared norm $J(s)/n\asymp\min\{1,s\log n/n\}$, which is at most a multiple of the complexity term $s\log n/n$ in \cref{eq:oracle}. Given $(s,\theta)$, the prior on the perturbation is conjugate:
	\begin{align}\label{eq:cond}
		f\mid(s,\theta,Y)\sim\texttt{N}\del{\check f_\theta+\tfrac12Q_{J(s)}(Y-\check f_\theta),\ \tfrac12Q_{J(s)}}.
	\end{align}

\begin{remark}[The perturbation-neutral factor]\label{rem:neutral}
When the perturbation is integrated out, each of its coordinates that carries only noise lowers the expected log-likelihood by $c_{\rm neut}$. Without the factor $\mathrm e^{c_{\rm neut}J(s)}$, the perturbation would therefore act as an extra complexity penalty $c_{\rm neut}J(s)$, which would push the posterior toward smaller $s$. The factor cancels this penalty in expectation, and the condition $\lambda>c_{\rm neut}\Upsilon$ keeps the net penalty $\lambda s\log n-c_{\rm neut}J(s)$ of order $s\log n$. The results for $\Pi^+$ also hold without it, for every $\lambda>0$ and with the same proofs.
\end{remark}

\subsection{Credible balls under the perturbed prior}\label{A:sec:cpthm}

\Cref{thm:contr} holds for $\Pi^+$ as well, with the same constant $M$, and for $f_\star\in\mathcal F^{\rm sep}_{R^\dagger}$ the posterior under $\Pi^+$ also puts vanishing mass on complexities at most $s^*/R^\dagger$ (see \cref{A:eq:lowcomp}). A posterior draw is now the sum of a neural network and a perturbation, which could compensate for the error of a neural network with too few parameters. By \cref{eq:cond}, however, the posterior mean of the perturbation removes at most half of this error, and for $s\le s^*/(4\Upsilon)$ the noise and the Gaussian fluctuation in the $J(s)$ perturbation directions have norm less than $3\varepsilon_n$ with high probability (see \cref{lem:head}). A neural network at distance at least $2(M+3)\varepsilon_n$ from $f_\star$ therefore gives a draw at distance more than $M\varepsilon_n$, which contraction excludes.

By \cref{eq:cond}, given $(s,\theta)$, a posterior draw under $\Pi^+$ is its conditional mean plus an independent Gaussian vector with distribution $\texttt{N}(0,\frac12Q_{J(s)})$, whose squared norm is distributed as $\chi^2_{J(s)}/(2n)$. For every center $\tilde f$, every $\delta>0$ and every $S\ge1$, Anderson's inequality therefore gives (see \cref{lem:spread} for the detailed derivation)
	\begin{align*}
		\Pi^+(\nrm{f-\tilde f}\le\delta\mid Y)\le\Pi^+(s<S\mid Y)+\mathsf P\del{\chi^2_{J(S)}\le2n\delta^2}.
	\end{align*}
Since the posterior selects $s>s^*/\bar R_n$ and $\chi^2_{J(s)}/(2n)$ concentrates around $J(s)/(2n)\approx \Upsilon s\log n/(2n)$, the credible radius has the lower bound that the corrected radius has by construction, which bounds the fourth factor of \cref{eq:factors}. This lower bound holds for every center and does not use the spread of the network part, so that the ball may also be centered at the posterior mean of the network part. By \cref{eq:cond}, given $(s,\theta)$, the posterior mean of the perturbation is $\frac12Q_{J(s)}(Y-\check f_\theta)$, which contains half of the noise projected onto the $J(s)$ perturbation directions. The posterior mean $\hat g:=\E_{\Pi^+}\sbr[0]{\check f_\theta\mid Y}$ of the network part leaves this term out.

\begin{theorem}[Honest adaptive credible balls under the perturbed prior]\label{thm:main}
Let $\alpha\in(0,1)$, let $M$ be the constant of \cref{thm:contr}, and let $\mathcal F^{\rm CP}_n(\bar\Lambda)$, $\kappa(\bar\Lambda)$ and $B(\bar\Lambda)$ be as in \cref{eq:FCP,eq:kappaB}. Then there are constants $C_g,M'>0$ and $n_1\in\mathbb N$ such that, with $B'(\bar\Lambda):=C_g/\kappa(\bar\Lambda)$, the following hold under $\Pi^+$ for all $n\ge n_1$ and all $\bar\Lambda\ge4\Upsilon$.
\begin{enumerate}[label=(\roman*),leftmargin=*]
\item\label{it:main-mean}The credible ball centered at the posterior mean satisfies
	\begin{align}
		\inf_{f_\star\in\mathcal F^{\rm CP}_n(\bar\Lambda)}\mathsf P_{f_\star}\big(f_\star\in\mathsf C_n(\hat f^+,B(\bar\Lambda)\mathsf r^+_\alpha),\ \mathsf r^+_\alpha\ge\kappa(\bar\Lambda)\varepsilon_n(f_\star)\big)&\ge1-8n^{-\min\{1/2,\,0.8\Upsilon\}},\label{eq:main:cov}\\
		\inf_{f_\star:\|f_\star\|_\infty\le C_{\rm clip}}\mathsf P_{f_\star}\big(\mathsf r^+_\alpha\le3M\varepsilon_n(f_\star)\big)&\ge1-8n^{-\min\{1/2,\,0.8\Upsilon\}}.\label{eq:main:size}
	\end{align}
\item\label{it:main-net}The credible ball centered at the posterior mean $\hat g$ of the network part satisfies
	\begin{align}
		\inf_{f_\star\in\mathcal F^{\rm CP}_n(\bar\Lambda)}\mathsf P_{f_\star}\big(f_\star\in\mathsf C_n(\hat g,B'(\bar\Lambda)\mathsf r^+_\alpha(\hat g)),\ \mathsf r^+_\alpha(\hat g)\ge\kappa(\bar\Lambda)\varepsilon_n(f_\star)\big)&\ge1-8n^{-\min\{1/2,\,0.8\Upsilon\}},\\
		\inf_{f_\star:\|f_\star\|_\infty\le C_{\rm clip}}\mathsf P_{f_\star}\big(\mathsf r^+_\alpha(\hat g)\le M'\varepsilon_n(f_\star)\big)&\ge1-8n^{-\min\{1/2,\,0.8\Upsilon\}}.
	\end{align}
\end{enumerate}
\end{theorem}

The credible balls under $\Pi^+$ are thus honest over the same class as the corrected balls of \cref{thm:corr}, with an inflation of the same order. By the same proofs, \cref{cor:generic} and \cref{cor:comp} hold under $\Pi^+$ with $\hat f^+$ and $\mathsf r^+_\alpha$ in place of $\hat f$ and $\mathsf r^\sharp_\alpha$, and with probability at least $1-16n^{-\min\{1/2,\,0.8\Upsilon\}}$. Since the broken lines $f_{\star,n}$ of \cref{sec:head} lie in $\mathcal F^{\rm CP}_n(\bar\Lambda)$ for a fixed $\bar\Lambda$, \cref{thm:main} and \cref{rem:neutral} show that the credible balls under the prior obtained by adding the perturbation to $\Pi$ (that is, $\Pi^+$ without the factor $\mathrm e^{c_{\rm neut}J(s)}$) cover them with a fixed inflation.

\section{Simulations}\label{sec:sim}

On simulated data in five dimensions, we compare the credible ball of a Bayesian neural network posterior with its two corrections, the corrected ball \cref{eq:corr} and the credible ball under the perturbed prior, and with four standard procedures for uncertainty quantification. \Cref{app:sim} describes the samplers and reports further results.

\begin{figure}[t]
\centering
\includegraphics[width=\textwidth]{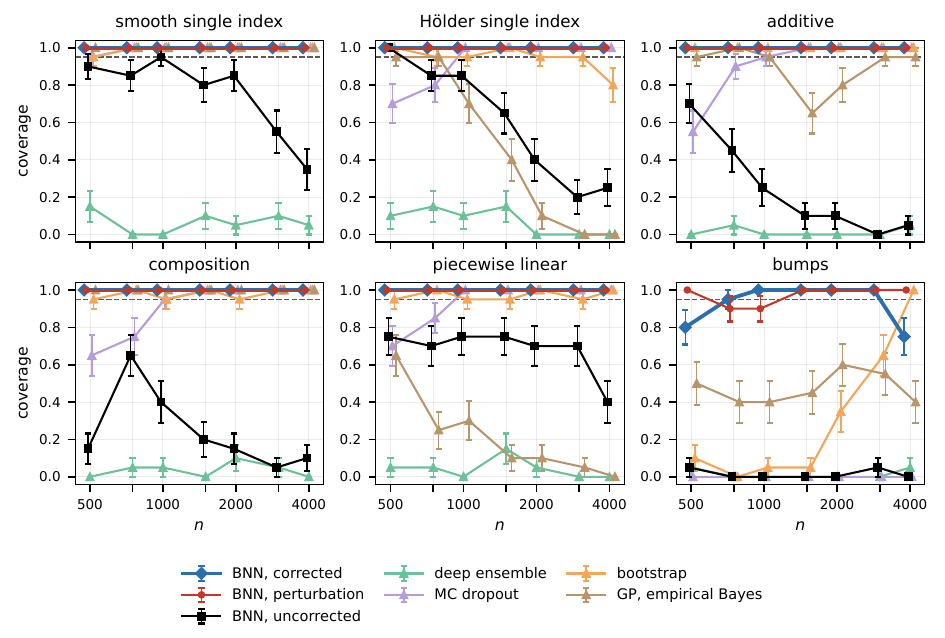}
\caption{Coverage at $B=1$ against $n$ of the corrected, perturbation and uncorrected balls and of the four competing procedures, over $20$ data sets per $n$. Error bars show $\pm1$ standard error, and the thin dashed line is the nominal level $0.95$.}
\label{F:fig:main}
\end{figure}

\begin{figure}[t]
\centering
\includegraphics[width=\textwidth]{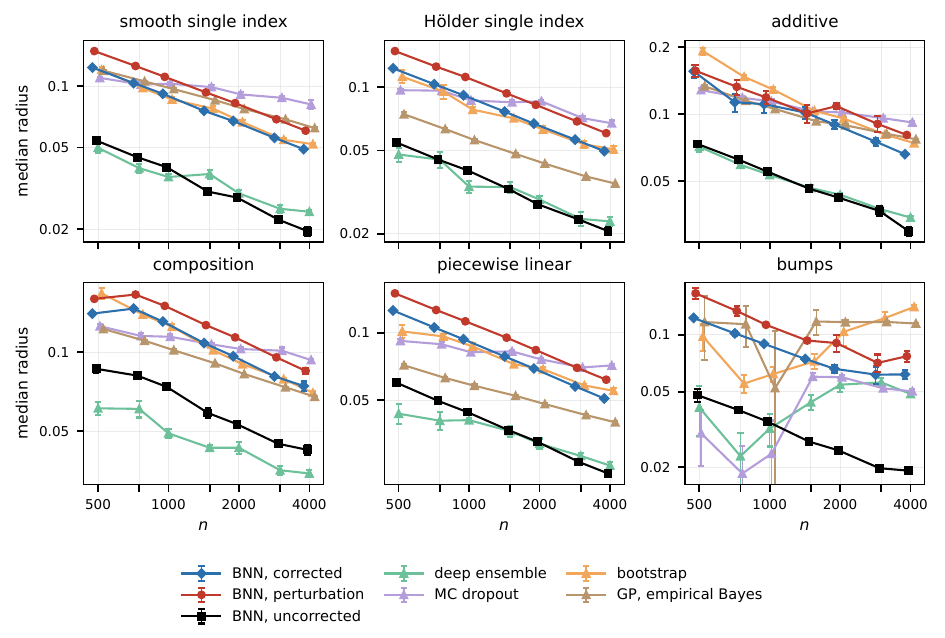}
\caption{Median radius against $n$ of the corrected, perturbation and uncorrected balls and of the four competing procedures, over $20$ data sets per $n$, on a log--log scale. Error bars show $\pm1$ bootstrap standard error of the median.}
\label{F:fig:rates}
\end{figure}

\paragraph{Truths} The design points are i.i.d.\ uniform on $[0,1]^5$, and we use six regression functions: two single-index functions, one with a smooth link and one with a link that mimics a random H\"older function of smoothness $\beta=1.5$, an additive function, a composition, a piecewise linear function that a small ReLU neural network represents exactly, and a sum of $22$ hat functions of an index with decreasing amplitudes and random signs, which we call the bumps (see \cref{F:app:main} for their exact form). For each function and each $n\in\{500,750,1000,1500,2000,3000,4000\}$, we draw $20$ data sets. The noise standard deviation $\sigma_\epsilon=0.2$ is known, and on the original scale the variance of the perturbation and the term added to the squared radius carry the factor $\sigma_\epsilon^2$.

\paragraph{Priors} Both neural network priors have two hidden layers of a common width $N\in\{4,6,8,12,16\}$, $\texttt{N}(0,1)$ inner weights and biases, and $\texttt{N}(0,3^2)$ output weights and output bias, which are integrated out. The prior mass of a width is proportional to $\mathrm e^{-0.1P\log n}$, where $P$ is the parameter count. The perturbed prior adds a Gaussian vector in the span of the first $J(P)$ columns of a randomized discrete cosine transform basis (see \cref{F:app:samplers}), with $\Upsilon=1$ in \cref{eq:J}, and includes the perturbation-neutral factor of \cref{eq:priorplus}. Relative to the priors of \cref{sec:honest,sec:pert}, the depth is fixed, the output layer has a larger variance, and the outputs are not clipped, so that the output layer can be integrated out in closed form. The path-norm constraint is not enforced, since at fixed depth it excludes only a set of parameters of negligible prior probability. For each width, the posterior is computed by tempered sequential Monte Carlo \citep{DelMoralDoucetJasra2006} with Hamiltonian Monte Carlo moves \citep{Neal2011}, and the widths are weighted by their prior mass times the estimated marginal likelihood.

\paragraph{Balls} We consider three balls at level $1-\alpha=0.95$, all without inflation, labeled ``BNN, uncorrected'', ``BNN, corrected'' and ``BNN, perturbation'' in the figures: the credible ball $\mathsf C_n(\hat f,\mathsf r_\alpha)$ under $\Pi$, the corrected ball $\mathsf C_n(\hat f,\mathsf r^\sharp_\alpha)$ of \cref{eq:corr} with $\Upsilon=1$, and the credible ball $\mathsf C_n(\hat g,\mathsf r^+_\alpha(\hat g))$ under $\Pi^+$, centered at the posterior mean of its network part (\cref{thm:main}\ref{it:main-net}).

\paragraph{Competing procedures} We compare the three balls with four procedures, computed on the same data sets: a deep ensemble of five neural networks trained from independent initializations \citep{LakshminarayananPritzelBlundell2017}, Monte Carlo dropout \citep{GalGhahramani2016}, the pairs bootstrap \citep{Efron1979} of a neural network fit, and an isotropic Mat\'ern-$5/2$ Gaussian process whose lengthscale and amplitude are chosen by marginal likelihood. The radius of each procedure is the $95\%$ quantile of the distances of its draws (ensemble members, dropout passes, bootstrap refits or posterior draws) to its center.

\paragraph{Results} \Cref{F:fig:main} shows the coverage. With either correction, the balls have high coverage: the corrected ball covers $f_\star$ in all but ten of the $840$ data sets and the perturbation ball in all but four, and every miss occurs for the bumps. Five of the misses of the corrected ball occur at $n=4000$, in data sets in which the posterior selects the smallest width. The uncorrected ball covers $f_\star$ in fewer than half of the data sets, and its coverage is below the nominal level for every function from $n=1500$ on. The corrected and uncorrected balls have the same center, and the center of the perturbation ball is about as accurate, so that the difference lies in the radii (\cref{F:fig:rates}). The radius of the uncorrected ball is comparable to the error of its center, and the ratio of the error to the radius grows with $n$ (\cref{F:fig:ratio} in \cref{F:app:main}). The corrected radius is about twice as large, and the radius of the perturbation ball is larger by about another fifth, since the distance from a posterior draw to $\hat g$ also contains the posterior mean of the perturbation. All three radii decrease at about the same rate over these sample sizes. Inflated by $\sqrt{\log n}$, the order that \cref{deep:prop:line} shows to be necessary at broken lines with a vanishing change in slope, the uncorrected ball covers $f_\star$ about as often as the corrected ball. Its radius is then larger than the corrected radius in most data sets, and the theory does not give the constant in front of $\sqrt{\log n}$ for these functions.

Among the competing procedures, the deep ensemble is overconfident throughout, with a radius close to that of the uncorrected ball (\cref{F:fig:rates}). Monte Carlo dropout and the bootstrap attain coverage close to the nominal level for the five functions other than the bumps, except Monte Carlo dropout at small $n$, and for these functions the bootstrap radius is close to the corrected radius. At the bumps, Monte Carlo dropout never covers $f_\star$, and the bootstrap covers it in most data sets only at the two largest values of $n$. The Gaussian process covers the smooth single-index function and the composition in all data sets, and the additive function in most. For the H\"older and piecewise linear functions, the marginal likelihood selects a long lengthscale, and the coverage collapses as $n$ grows, an instance of the oversmoothing that makes empirical Bayes Gaussian processes overconfident \citep{HadjiSzabo2021}.

\section{Discussion}\label{sec:disc}

We formulated complexity polish, a neural network version of the excessive-bias restriction, and verified it for typical H\"older and compositional truths through lower bounds on the approximation errors of the whole sieve. Under this condition with bounded constants, a correction to the credible radius by a term of the order of the complexity term, added to the squared radius or built into the prior by a Gaussian perturbation, makes the balls honest and adaptive with a fixed inflation, whereas without a correction the credible balls require an inflation of order $\sqrt{\log n}$ at broken lines with a vanishing change in slope.

The truths of \cref{deep:prop:line} have bounded complexity. The main open problem is whether uncorrected credible balls also require a growing inflation at complexity-polished truths with bounded constants whose oracle complexity grows with $n$, such as the typical H\"older truths of \cref{sec:generic}. This would follow if one could show that the spread of the posterior is at most of order $s^*/n$, while the error of its mean is of the order of the oracle rate. Heuristically, bounding the spread this tightly calls for comparing posterior masses to precision $\mathrm e^{-O(s^*)}$, one logarithmic factor finer in the exponent than prior-mass, entropy and testing arguments provide. A proof would need local asymptotics for a singular, non-identifiable model of growing dimension, and we are not aware of such results even for least squares over a fixed deep architecture. Conversely, for those truths that stay away from the clipping levels $\pm C_{\rm clip}$, where the prior has atoms at the constant functions, it is open whether an inflation of order $\sqrt{\log n}$ suffices for the credible ball, which would follow from a lower bound of order $s^*/n$ on its squared radius.

We assumed the noise level known. A plug-in estimate that is accurate up to a constant factor changes the correction by a bounded factor, which a fixed inflation can absorb, but its effect on the posterior over complexities has to be controlled uniformly over $f_\star$. Under a prior on the noise variance, its posterior is coupled to the selected complexity, since neural networks with more parameters leave smaller residuals. Honesty with a fixed inflation under an estimated noise variance, or under a prior on it, therefore requires a separate argument. The size of the correction is set by $\Upsilon$. Our results hold for every fixed $\Upsilon>0$ and the simulations use $\Upsilon=1$ without inflation, but calibrating $\Upsilon$ to a prescribed coverage level is open.

As for the conditions on $f_\star$, allowing outer maps with critical points, such as non-monotone links in generalized additive models, calls for a finer small-ball argument than in the monotone case. A condition beyond the balance part is needed, since for suitable designs a bounded balance constant alone does not allow honest confidence sets whose diameter is of the order of the oracle rate, and on the equispaced design the two corrections fail with a fixed inflation at truths whose separation profile is unbounded (\cref{app:sep}). We do not know whether the separation part is the weakest such condition. For Gaussian process priors, a lower bound for single-index functions that applies to hyperparameters chosen from the data, in the spirit of \citet{GiordanoRaySchmidtHieber2022}, would sharpen the comparison of \cref{rem:gpcomp}. Under random designs, we verified complexity polish in the $\mathcal L^2$-norm of the design distribution only for typical H\"older truths, and the perturbed prior would require a perturbation that is a function on $[0,1]^d$. Finally, our results concern the exact posterior. Variational and stochastic-gradient approximations change both its center and its spread, and therefore require a separate analysis.

\begin{funding}
This work was supported by the National Research Foundation of Korea (NRF) grant funded by the Korea government (MSIT) (RS-2026-25486448) and by an INHA UNIVERSITY Research Grant.
\end{funding}

\begin{acks}[Statement on AI use]
The author used the AI assistants Claude Code (Anthropic), Codex (OpenAI), and Gemini (Google) to edit the text, to check the proofs and the literature, and to write and run the code for the numerical experiments. The author reviewed all AI-assisted content and takes full responsibility for the paper.
\end{acks}

\begin{supplement}
\stitle{Supplement to ``Adaptive deep credible sets''}
\sdescription{Proofs of all results, further results on the lower bounds, and details of the numerical experiments.}
\end{supplement}

\putbib[refs]
\end{bibunit}

\newpage

\setcounter{page}{1}
\renewcommand{\thepage}{S-\arabic{page}}

\begin{appendices}
\begin{bibunit}
\crefalias{section}{appendix}
\crefalias{subsection}{appendix}
\crefalias{subsubsection}{appendix}

	\begin{center}
		{\large \textsc{Supplement to ``Adaptive deep credible sets''}} \\
		\medskip
		{Ilsang Ohn}
		\medskip
	\end{center}

\setcounter{tocdepth}{2}
\begingroup
\makeatletter
\def\@pnumwidth{2.5em}
\makeatother
\tableofcontents
\endgroup
\addtocontents{toc}{\protect\setcounter{tocdepth}{2}}

\section{Prior conditions and regular approximants}\label{app:prior}

\subsection{Path-norm sensitivity}\label{A:app:sens}

The path norm controls the sensitivity of a neural network to its parameters, without a factor exponential in the depth.

\begin{lemma}[Path-norm sensitivity]\label{lem:sens}
Let $\theta,\theta'\in\R^{P(\mathfrak a)}$ have the same architecture $\mathfrak a$. Let $s_{\rm row}$ bound the number of free entries in every row of every $(W_l,v_l)$, and let $B_v\ge1$ bound the biases of both, $\max_l|v_l|_\infty\le B_v$ and $\max_l|v'_l|_\infty\le B_v$. Suppose that $|\theta-\theta'|_\infty\le\delta\le1/(s_{\rm row}(L+1)\Gamma(\theta))$. Then
	\begin{align}
		\Gamma(\theta')&\le\mathrm e\,\Gamma(\theta),\\
		\|f_\theta-f_{\theta'}\|_\infty&\le4\,\delta\,s_{\rm row}\,(L+1)^2\,\Gamma(\theta)^2B_v .
	\end{align}
For fully connected architectures one may take $s_{\rm row}=P(\mathfrak a)$.
\end{lemma}

\begin{proof}
Write $\Gamma:=\Gamma(\theta)$, let $x^{(l)}$ and ${x'}^{(l)}$ be the activations \cref{eq:net} of $\theta$ and $\theta'$, and let $E_l$ be the $0/1$ matrix of the free entries of $W_l$. Absolute values and inequalities between vectors and matrices are entrywise, and $\mathbf 1$ is the vector of ones.

\emph{Step 1: Activations.} We have $|x^{(l)}|\le|W_l||x^{(l-1)}|+|v_l|$, because $|\sigma(u)|\le|u|$. By induction, and since $|x|_\infty\le1$, $|v_k|_\infty\le B_v$ and $B_v\ge1$, we obtain
	\begin{align*}
		|x^{(l)}|&\le|W|_{l:1}|x|+\sum_{k=1}^l|W|_{l:k+1}|v_k|,\\
		|x^{(l)}|_\infty&\le(1+lB_v)\Gamma\le(l+1)\Gamma B_v.
	\end{align*}

\emph{Step 2: Path norm of $\theta'$.} The matrix $|W'|_{m:l}$ is bounded by the product $(|W_m|+\delta E_m)\cdots(|W_l|+\delta E_l)$, since $|W'_k|\le|W_k|+\delta E_k$. In the expansion of this product, a term with $j$ factors $\delta E_k$ splits into at most $j+1$ contiguous blocks of $|W|$-factors, each of $\infty\to\infty$ norm at most $\Gamma$, and $j$ factors of norm at most $\delta s_{\rm row}$. Since $\delta\le1/(s_{\rm row}(L+1)\Gamma)$, we obtain
	\begin{align*}
		\Gamma(\theta')\le\Gamma\sum_{j=0}^{L+1}\binom{L+1}{j}(\delta s_{\rm row}\Gamma)^j=\Gamma(1+\delta s_{\rm row}\Gamma)^{L+1}\le\mathrm e\,\Gamma.
	\end{align*}
The biases of $\theta'$ are also bounded by $B_v$, so that Step~1, applied to $\theta'$, gives $|{x'}^{(l)}|_\infty\le\mathrm e(l+1)\Gamma B_v$.

\emph{Step 3: Recursion.} Put $\Delta_l:=|x^{(l)}-{x'}^{(l)}|$. By the $1$-Lipschitz property of $\sigma$, we have
	\begin{align*}
		\Delta_l&\le|W_l|\Delta_{l-1}+|W_l-W'_l||{x'}^{(l-1)}|+|v_l-v'_l|\le|W_l|\Delta_{l-1}+\delta\big(s_{\rm row}|{x'}^{(l-1)}|_\infty+1\big)\mathbf 1,\\
		\Delta_L&\le\delta\sum_{k=1}^L\big(s_{\rm row}|{x'}^{(k-1)}|_\infty+1\big)|W|_{L:k+1}\mathbf 1,
	\end{align*}
where the second line follows by iterating the first from $\Delta_0=0$.

\emph{Step 4: Output.} By Steps~2 and~3, and since $|W_{L+1}|\,|W|_{L:k+1}=|W|_{L+1:k+1}$ has norm at most $\Gamma$ and $s_{\rm row},\Gamma,B_v\ge1$, we have
	\begin{align*}
		|f_\theta-f_{\theta'}|&\le|W_{L+1}|\Delta_L+\delta s_{\rm row}|{x'}^{(L)}|_\infty+|v_{L+1}-v'_{L+1}|\\
		&\le\delta\Gamma\sum_{k=1}^{L}\big(\mathrm e\,s_{\rm row}\,k\,\Gamma B_v+1\big)+\mathrm e\,\delta s_{\rm row}(L+1)\Gamma B_v+\delta\\
		&\le\delta s_{\rm row}\Gamma^2B_v(L+1)^2\big(\tfrac{\mathrm e}2+\tfrac12+\tfrac{\mathrm e}2+\tfrac14\big)\le4\,\delta s_{\rm row}(L+1)^2\Gamma^2B_v.
	\end{align*}
\end{proof}

\subsection{Conditions on the prior}\label{A:sec:conditions}

\Cref{lem:A} collects the properties of the prior that the proofs use. It is stated for the prior $\Pi^+$ of \cref{sec:pert}, and the prior $\Pi$ is the case without the perturbation (see \cref{A:rem:netprior}).

\begin{lemma}[Conditions (A1)--(A4)]\label{lem:A}
Let $\bar\lambda:=\lambda-c_{\rm neut}\Upsilon$. There are constants $c_1,\dots,c_4>0$, with $c_4\ge2$, such that the following hold for $n\ge\max\{3,2^{1/\bar\lambda}\}$, and \ref{it:A3} holds for all $n\ge2$.
\begin{enumerate}[label=(A\arabic*),leftmargin=*]
\item\label{it:A1}The complexity prior $\pi^+$ of \cref{eq:priorplus} satisfies
	\begin{align}
		\pi^+(s)&\ge\tfrac12\mathrm e^{-c_1s\log n},&&s\in P(\mathcal A),\\
		\sum_{s>S}\pi^+(s)&\le2\mathrm e^{-c_2S\log n},&&\text{integers }S\ge2(d+2).
	\end{align}
\item\label{it:A2}For all $s$, every $\theta^\circ\in\Theta^\circ_s$ whose architecture has $s$ parameters, $g:=\check f_{\theta^\circ}$ and all $\varepsilon\ge n^{-1}$,
	\begin{align}
		\Pi_s\del{\|\check f_\theta-g\|_\infty\le\varepsilon}\ge\mathrm e^{-c_3s\log n}.
	\end{align}
\item\label{it:A3}For all $s$ and $\varepsilon\ge n^{-1}$, the class $\F_s$ has a sup-norm $\varepsilon$-cover with centers in $\F_s$ and at most $n^{c_4s}$ elements, so that
	\begin{align}
		\log \mathcal N(\varepsilon,\F_s,\|\cdot\|_\infty)\le c_4\,s\log n.
	\end{align}
\item\label{it:A4}The prior mass outside the sieve satisfies
	\begin{align}
		\Pi^+\del{\theta\notin\Theta_{P(\mathfrak a)}}=\Pi^+\Big(\theta\notin\bigcup\nolimits_{s'}\Theta_{s'}\Big)\le n^{T_L+T_N+1}\mathrm e^{-n^2/(2\tau^2)} .
	\end{align}
\end{enumerate}
Conditions \ref{it:A2} and \ref{it:A3} also hold with $\nrm{\cdot}$ in place of $\|\cdot\|_\infty$, since $\nrm{\cdot}\le\|\cdot\|_\infty$.
\end{lemma}

\begin{proof}
Every $\mathfrak a\in\mathcal A_s$ has depth $L\le s$, widths $N_l\le s$ and $N_1+\dots+N_L\le s$, because $P(\mathfrak a)\ge2(N_1+\dots+N_L)$. Since there are $2^{m-1}$ sequences of positive integers with sum $m$, we have
	\begin{align}\label{A:eq:archcount}
		|\mathcal A_s|\le\sum_{m=1}^{s}2^{m-1}\le2^s,\qquad\log|\mathcal A_s|\le s\log2.
	\end{align}

\emph{Step 1: Complexity prior \ref{it:A1}.} The smallest parameter count is $s_{\min}:=\min P(\mathcal A)=d+3$, attained at $L=1$ and $N_1=1$. Since $x\mapsto\min\{n,\lceil x\rceil\}$ is nondecreasing and increases by at most $x-y+1$ from $y$ to $x\ge y$, we have, for all $s\ge s'$,
	\begin{align}\label{A:eq:Jdiff}
		0\le J(s)-J(s')\le \Upsilon(s-s')\log n+1.
	\end{align}
Put $q(s):=n^{-\lambda(s-s_{\min})}\mathrm e^{c_{\rm neut}(J(s)-J(s_{\min}))}$, so that $\pi^+(s)=q(s)/\sum_{s'\in P(\mathcal A)}q(s')$ and $q(s_{\min})=1$. By \cref{A:eq:Jdiff}, for all $s\in P(\mathcal A)$,
	\begin{align}\label{A:eq:qbounds}
		n^{-\lambda(s-s_{\min})}\le q(s)\le\mathrm e^{c_{\rm neut}}n^{-\bar\lambda(s-s_{\min})}.
	\end{align}
For $n\ge2^{1/\bar\lambda}$, the geometric series below has ratio $n^{-\bar\lambda}\le\frac12$, so that
	\begin{align*}
		1\le\sum_{s\in P(\mathcal A)}q(s)\le1+\mathrm e^{c_{\rm neut}}\sum_{t\ge1}n^{-\bar\lambda t}\le1+\mathrm e^{c_{\rm neut}}\le3.
	\end{align*}
Therefore $\pi^+(s)\ge\frac13n^{-\lambda(s-s_{\min})}\ge\frac12\mathrm e^{-\lambda s\log n}$, since $n^{\lambda s_{\min}}\ge2^{s_{\min}}\ge\frac32$. For integers $S\ge2(d+2)$, we have $S-d-2\ge S/2$ and $S\ge4$, and hence
	\begin{align*}
		\sum_{s>S}\pi^+(s)&\le\mathrm e^{c_{\rm neut}}\sum_{s>S}n^{-\bar\lambda(s-s_{\min})}\le2\mathrm e^{c_{\rm neut}}n^{-\bar\lambda(S-d-2)}\\
		&\le2\mathrm e^{c_{\rm neut}}n^{-\bar\lambda S/4}n^{-\bar\lambda}\le2\mathrm e^{-(\bar\lambda/4)S\log n},
	\end{align*}
where the last inequality uses $n^{\bar\lambda}\ge2\ge\mathrm e^{c_{\rm neut}}$. Thus \ref{it:A1} holds with $c_1=\lambda$ and $c_2=\bar\lambda/4$.

\emph{Step 2: Prior mass \ref{it:A2}.} Let $\mathfrak a$ be the architecture of $\theta^\circ$, of depth $L\le s$, and put
	\begin{align*}
		\delta:=\min\cbr{\frac1{s(L+1)n^{T_0}},\ \frac{\varepsilon}{8s(L+1)^2n^{2T_0}}}\le1 .
	\end{align*}
Let $\theta$ have architecture $\mathfrak a$ and $|\theta-\theta^\circ|_\infty\le\delta$. Then $\theta\in[-2,2]^{P(\mathfrak a)}$, and the biases of $\theta$ and $\theta^\circ$ are bounded by $2$. The conditions of \cref{lem:sens} hold for the pair $(\theta^\circ,\theta)$ with $s_{\rm row}=s$ and $B_v=2$, since $\Gamma(\theta^\circ)\le n^{T_0}$. By \cref{lem:sens}, we have
	\begin{align*}
		\|f_\theta-f_{\theta^\circ}\|_\infty\le8\delta s(L+1)^2\Gamma(\theta^\circ)^2\le\varepsilon,\qquad\Gamma(\theta)\le\mathrm e\,\Gamma(\theta^\circ)\le\mathrm e\,n^{T_0}\le n^{T_\Gamma},
	\end{align*}
where the last inequality holds because $n\ge3$ and $T_\Gamma\ge T_0+1$. Every point $\theta$ of the $\delta$-box around $\theta^\circ$ therefore lies in $\Theta(\mathfrak a)\cap[-2,2]^{P(\mathfrak a)}$ and, since clipping is $1$-Lipschitz, satisfies $\|\check f_\theta-g\|_\infty\le\varepsilon$.

The density of $\texttt{N}(0,\tau^2I_s)$ truncated to $\Theta(\mathfrak a)$ is at least $((2\pi\tau^2)^{-1/2}\mathrm e^{-2/\tau^2})^{s}$ on $\Theta(\mathfrak a)\cap[-2,2]^{s}$, because $P(\mathfrak a)=s$ and the Gaussian measure of $\Theta(\mathfrak a)$ is at most $1$. Since the box has volume $(2\delta)^s$ and, given $s$, the architecture $\mathfrak a$ has probability at least $|\mathcal A_s|^{-1}$, we obtain
	\begin{align*}
		\Pi_s\del{\|\check f_\theta-g\|_\infty\le\varepsilon}\ge|\mathcal A_s|^{-1}\del{2\delta(2\pi\tau^2)^{-1/2}\mathrm e^{-2/\tau^2}}^s\ge\mathrm e^{-c_3s\log n},
	\end{align*}
where the last inequality holds because, for $\varepsilon\ge n^{-1}$ and $n\ge3$, each of $s^{-1}\log|\mathcal A_s|$, $\log(1/\delta)$ and $|\log((2\pi\tau^2)^{1/2}\mathrm e^{2/\tau^2})|$ is $\lesssim\log n$, by \cref{A:eq:archcount} and since $L\le s\le\max P(\mathcal A)$.

\emph{Step 3: Entropy \ref{it:A3}.} Since covering numbers are nonincreasing in $\varepsilon$, and $\F_s=\F_{\max P(\mathcal A)}$ for $s\ge\max P(\mathcal A)$, it suffices to consider $n^{-1}\le\varepsilon\le1$ and $s\le\max P(\mathcal A)$. Fix $\mathfrak a\in\mathcal A_s$, of depth $L\le s$, and let $\Theta_{s,\mathfrak a}$ be the set of $\theta\in\Theta_s$ with architecture $\mathfrak a$. Every $\theta\in\Theta_s$ has weights bounded by $n^{T_\Gamma}$ and biases bounded by $n$, so that
	\begin{align*}
		\Theta_{s,\mathfrak a}\subseteq[-n^{T_\Gamma},n^{T_\Gamma}]^{P(\mathfrak a)}.
	\end{align*}
Put
	\begin{align*}
		\delta:=\frac{\varepsilon}{4s(L+1)^2n^{2T_\Gamma+1}}\le\frac1{s(L+1)n^{T_\Gamma}}.
	\end{align*}
Partition $[-n^{T_\Gamma},n^{T_\Gamma}]^{P(\mathfrak a)}$ into at most $(2n^{T_\Gamma}/\delta+1)^{P(\mathfrak a)}$ cubes of side $\delta$, and in every cube that meets $\Theta_{s,\mathfrak a}$ pick one point $\theta'\in\Theta_{s,\mathfrak a}$. Let $\theta\in\Theta_{s,\mathfrak a}$ lie in the same cube. Then $|\theta-\theta'|_\infty\le\delta\le1/(s(L+1)\Gamma(\theta))$, and the biases of both are bounded by $n$. By \cref{lem:sens} with $s_{\rm row}=s$ and $B_v=n$, and since clipping is $1$-Lipschitz, we have
	\begin{align*}
		\|\check f_\theta-\check f_{\theta'}\|_\infty\le\|f_\theta-f_{\theta'}\|_\infty\le4\delta s(L+1)^2\Gamma(\theta)^2n\le4\delta s(L+1)^2n^{2T_\Gamma+1}=\varepsilon.
	\end{align*}
Thus
	\begin{align*}
		\F_{s,\mathfrak a}:=\{\check f_\theta:\theta\in\Theta_{s,\mathfrak a}\}
	\end{align*}
has a sup-norm $\varepsilon$-cover with centers in $\F_{s,\mathfrak a}$ and log-cardinality at most $s\log(2n^{T_\Gamma}/\delta+1)\lesssim s\log n$. By \cref{A:eq:archcount}, the union of these covers over $\mathfrak a\in\mathcal A_s$ is a sup-norm $\varepsilon$-cover of $\F_s$ by at most $n^{c_4s}$ elements of $\F_s$, and we may take $c_4\ge2$.

\emph{Step 4: Mass outside the sieve \ref{it:A4}.} Since $\theta\in\Theta(\mathfrak a)$ almost surely, each of the events $\theta\notin\Theta_{P(\mathfrak a)}$ and $\theta\notin\bigcup_{s'}\Theta_{s'}$ occurs if and only if some bias exceeds $n$ in absolute value. Given $\mathfrak a$, the biases are independent $\texttt{N}(0,\tau^2)$, because the constraint \cref{eq:Theta} involves only the weights, and there are $\sum_{l=1}^{L+1}N_l\le L_nn^{T_N}+1\le3n^{T_L+T_N}$ of them. By a union bound and the Gaussian tail bound $\mathsf P(|\texttt{N}(0,\tau^2)|>n)\le\mathrm e^{-n^2/(2\tau^2)}$, we have, for every $\mathfrak a$,
	\begin{align*}
		\Pi^+\Big(\theta\notin\bigcup\nolimits_{s'}\Theta_{s'}\ \Big|\ \mathfrak a\Big)\le3n^{T_L+T_N}\mathrm e^{-n^2/(2\tau^2)}\le n^{T_L+T_N+1}\mathrm e^{-n^2/(2\tau^2)}.
	\end{align*}
Integrating over $(s,\mathfrak a)$, we obtain \ref{it:A4}.
\end{proof}

\begin{remark}[The network-only prior]\label{A:rem:netprior}
The prior $\Pi$ of \cref{A:sec:prior} is the prior $\Pi^+$ of \cref{eq:priorplus} without the perturbation: $f=\check f_\theta$, and $\pi^+$ is replaced by $\pi$. Conditions \ref{it:A2}--\ref{it:A4} do not involve the perturbation, and Step~1 of the proof of \cref{lem:A} applies with $c_{\rm neut}$ replaced by $0$. Therefore \cref{lem:A} holds for $\Pi$ with $\bar\lambda=\lambda$, for every $\lambda>0$.
\end{remark}

\begin{remark}[Uniform weights]\label{rem:unif}
The Gaussian distribution of the weights is not essential. Let $\Pi$ and $\Pi^+$ be defined with the third line of \cref{eq:prior} replaced by
	\begin{align*}
		\theta\mid \mathfrak a\sim\texttt{Unif}\big(\Theta(\mathfrak a)\cap[-1,1]^{P(\mathfrak a)}\big),
	\end{align*}
and otherwise unchanged. For these priors, let $\F_s$ denote the support at complexity at most $s$,
	\begin{align*}
		\F_s:=\{\check f_\theta:\theta\in\Theta(\mathfrak a)\cap[-1,1]^{P(\mathfrak a)},\ \mathfrak a\in\mathcal A_s\},
	\end{align*}
and $\varpi_n(s)$ the approximation errors over it. The class $\F_s$ contains $\F^\circ_s$ and is contained in the sieve \cref{eq:sieve}. Then \cref{lem:A} holds with constants that do not depend on $\tau$, and \ref{it:A4} and \cref{lem:sievepost} hold trivially, because the prior is supported on $\bigcup_s\Theta_s$. The results of \cref{sec:cp,sec:eo,sec:honest,sec:comp,sec:pert} hold for these priors with the same proofs, and those of \cref{app:dec} for this sieve.
\end{remark}

\begin{proof}[Proof of the claims in \cref{rem:unif}]
Condition \ref{it:A1} does not involve the distribution of the weights. For \ref{it:A2}, we argue as in Step~2 of the proof of \cref{lem:A}, with $B_v=1$ and, for the depth $L$ of $\mathfrak a$,
	\begin{align*}
		\delta:=\min\cbr{\frac1{s(L+1)n^{T_0}},\ \frac{\varepsilon}{4s(L+1)^2n^{2T_0}}}.
	\end{align*}
Because $\theta^\circ\in[-1,1]^{P(\mathfrak a)}$, the $\delta$-box around $\theta^\circ$ meets $[-1,1]^{P(\mathfrak a)}$ in a set of volume at least $\delta^{P(\mathfrak a)}$, whose points have biases bounded by $1$. By \cref{lem:sens}, these points satisfy $\|\check f_\theta-g\|_\infty\le\varepsilon$ and $\Gamma(\theta)\le\mathrm e\,\Gamma(\theta^\circ)\le n^{T_\Gamma}$, and hence lie in $\Theta(\mathfrak a)\cap[-1,1]^{P(\mathfrak a)}$. On this set the uniform density is at least $2^{-P(\mathfrak a)}$, the density of $\texttt{Unif}([-1,1]^{P(\mathfrak a)})$. Therefore
	\begin{align*}
		\Pi_s\del{\|\check f_\theta-g\|_\infty\le\varepsilon}\ge|\mathcal A_s|^{-1}(\delta/2)^s\ge\mathrm e^{-c_3s\log n}.
	\end{align*}
For \ref{it:A3}, we argue as in Step~3 of the proof of \cref{lem:A}, with $\Theta(\mathfrak a)\cap[-1,1]^{P(\mathfrak a)}$ in place of $\Theta_{s,\mathfrak a}$, the box $[-1,1]^{P(\mathfrak a)}$ in place of $[-n^{T_\Gamma},n^{T_\Gamma}]^{P(\mathfrak a)}$, $B_v=1$ and $\delta:=\varepsilon/(4s(L+1)^2n^{2T_\Gamma})$. The constants obtained in this way do not depend on $\tau$.
\end{proof}

\begin{remark}[Joint truncation, as implemented by rejection]\label{rem:joint}
In \cref{eq:prior}, the Gaussian distribution is renormalized within each architecture by
	\begin{align*}
		p_{\mathfrak a}:=\mathsf P_{\theta\sim \texttt{N}(0,\tau^2I)}(\Gamma(\theta)\le n^{T_\Gamma}).
	\end{align*}
A sampler that rejects proposals $(\mathfrak a,\theta)$ with $\Gamma(\theta)>n^{T_\Gamma}$ instead targets, for $f=\check f_\theta+\Psi_{J(s)}z$, the jointly truncated prior
	\begin{align*}
		\Pi^{\rm J}(\mathrm d\mathfrak a,\mathrm d\theta,\mathrm dz)\ &\propto\ \pi^+(s)\,|\{\mathfrak a':P(\mathfrak a')=s\}|^{-1}\,\texttt{N}(0,\tau^2I_{P(\mathfrak a)})(\mathrm d\theta)\\
		&\quad\mathbf 1\{\Gamma(\theta)\le n^{T_\Gamma}\}\,\texttt{N}(0,n^{-1}I_{J(s)})(\mathrm dz),
	\end{align*}
which is $\Pi^+$ with the distribution of the architecture reweighted by $p_{\mathfrak a}$, and $p_{\mathfrak a}$ never has to be computed. The same holds for $\Pi$, with $\pi$ in place of $\pi^+$ and without the last factor. The results of \cref{sec:cp,sec:eo,sec:honest,sec:comp,sec:pert} hold for the jointly truncated priors as well, with larger constants. Indeed, let $N:=\max_{0\le l\le L}N_l$, with $N_0=d$. If every weight is at most $1/N$ in absolute value, then every row sum of $|W_l|$ is at most $1$, and hence $\Gamma(\theta)\le1$. Since $N\le s\le n^{C}$, every architecture with $s$ parameters satisfies
	\begin{align*}
		p_{\mathfrak a}\ge\big(\mathsf P(|\texttt{N}(0,\tau^2)|\le1/N)\big)^{s}\ge\mathrm e^{-C_\tau s\log n}.
	\end{align*}
Moreover, $p_{\mathfrak a}\le1$ for all $\mathfrak a$. For the architecture with $L=1$ and $N_1=1$, we have $p_{\mathfrak a}\ge\frac12$ for all sufficiently large $n$, and by Step~1 of the proof of \cref{lem:A} it has probability at least $\frac13$ under $\Pi^+$. Hence the probability of $s$ under $\Pi^{\rm J}$ lies between $\mathrm e^{-C_\tau s\log n}\pi^+(s)$ and $6\pi^+(s)$, and the probability of an architecture given $s$ is at least $\mathrm e^{-C_\tau s\log n}$ times that under $\Pi^+$. Consequently, \ref{it:A1} and \ref{it:A2} hold with larger constants. Condition \ref{it:A3} does not involve the prior, and \ref{it:A4} follows because its bound holds given every $\mathfrak a$.
\end{remark}

\begin{remark}[The path-norm constraint]\label{rem:trunc}
If the depth is at most $L_0$, $T_\Gamma\ge(L_0+1)(T_N+1)$ and $d\le n^{T_N}$, then
	\begin{align*}
		\Gamma(\theta)\le\prod_{l=1}^{L+1}\max\{1,\|W_l\|_{\infty\to\infty}\}\le n^{T_\Gamma}
	\end{align*}
whenever all weights are at most $n$ in absolute value. Hence the unrestricted Gaussian puts mass at most $n^{C}\mathrm e^{-n^2/(2\tau^2)}$ outside $\Theta(\mathfrak a)$. By the argument of \cref{lem:sievepost}, for all sufficiently large $n$ and all $f_\star$ with $\nrm{f_\star}\le C_{\rm clip}$, the posterior puts mass at most $\mathrm e^{-n^2/(4\tau^2)}$ there with $\mathsf P_{f_\star}$-probability at least $1-\mathrm e^{-n\varepsilon_n^2/2}$.

At growing depth the constraint is needed. For a chain architecture of width one and depth $L$, under the unrestricted Gaussian all weights exceed $2$ in absolute value with probability $p_\tau^{L+d}$, where $p_\tau:=\mathsf P(|\texttt{N}(0,\tau^2)|\ge2)$, and then $\Gamma(\theta)\ge2^{L+1}$. For $L+1>T_\Gamma\log_2n$ with $L=o(n\varepsilon_n^2)$, the set $\{\Gamma>n^{T_\Gamma}\}$ therefore has conditional mass at least $p_\tau^{L+d}=\mathrm e^{-o(n\varepsilon_n^2)}$ given this architecture. The constraint makes the map from parameters to functions polynomially Lipschitz on the sieve, which implies the entropy bound \ref{it:A3} of \cref{lem:A}. Without this constraint, when all weights and biases are at most $n$ in absolute value, \ref{it:A3} holds at bounded depth by the bound above and with $s\log^2n$ in place of $s\log n$ at depth $L\le C\log n$, and this order cannot be improved at depth of order $\log n$. Indeed, the neural networks of \citet[Theorem~3.1]{Nagler2026} with weights in $[-1,1]$, width of order $n^a$ for a small $a>0$ and depth of order $\log n$ have $s$ parameters and approximate a H\"older ball within $\delta\ge n^{-1}$ with $\delta^{-d/\beta}\asymp s\log^2n$, and a class that approximates a H\"older ball within $\delta$ has $\delta$-entropy at least of the order of $\delta^{-d/\beta}$. Thus \ref{it:A3} fails without the constraint at this depth. The constraint also excludes the super-convergent approximants of very deep neural networks \citep{Yarotsky2018,LuShenYangZhang2021}, which for $\beta\le1$ use $s$ parameters to approximate every $f\in \mathcal C^\beta([0,1]^d,K)$ with $\|f\|_\infty\le C_{\rm clip}$ within $O((s/\log s)^{-2\beta/d})$. For $\beta<1$, the lower bound of \cref{thm:generic} therefore fails without the constraint. On the other hand, regular approximants have weights and biases in $[-1,1]$ and $\Gamma\le n^{T_0}$. By \cref{lem:sens}, nearby neural networks have $\Gamma\le\mathrm e\,n^{T_0}\le n^{T_\Gamma}$, so that the constraint does not bind near them, and the prior density is bounded below there.
\end{remark}

\subsection{Regular approximants}\label{A:app:approx}

The next lemma realizes the fixed-depth approximants of \citet{Nagler2026} as regular neural networks. The condition $\|f\|_\infty\le C_{\rm clip}$ ensures that clipping leaves $f$ unchanged.

\begin{lemma}[Regular approximation of H\"older functions]\label{lem:approx}
Let $0<\beta_-\le\beta_+$ and $K>0$, let $T_N$ be sufficiently large, and let $T_L$ and $T_0$ be sufficiently large given $(T_N,\beta_-,\beta_+,K)$. Then there are constants $C>0$ and $L_0\in\mathbb N$, which do not depend on $T_N$, $T_L$ or $T_0$, such that for all $n\ge2$, $\beta\in[\beta_-,\beta_+]$, $f\in \mathcal C^\beta([0,1]^d,K)$ and integers $C\le s\le n^{T_N}$, some $\theta\in\Theta^\circ_s$ of depth at most $L_0$ and with output bias zero satisfies
	\begin{align}
		\|f_\theta-f\|_\infty\le C\,(s\log s)^{-\beta/d}.
	\end{align}
Consequently, if $\|f\|_\infty\le C_{\rm clip}$, then $\varpi_n(s;f)\le\varpi^\circ_n(s;f)\le C\,(s\log s)^{-\beta/d}$.
\end{lemma}

\begin{proof}
Let $A$ and $C_{\rm Na}$ be the constants of \citet[Theorem~3.1]{Nagler2026} for the smoothness $\beta$ and the dimension $d$. The proof of that theorem (Appendix~C.1 there) uses $\beta$ through the integers $\lceil\beta\rceil$ and $\lceil5\beta/d\rceil$, which take finitely many values for $\beta\in[\beta_-,\beta_+]$, through finitely many Hermite interpolation constants, and through powers $h^{\beta-\lceil\beta\rceil+1}\le h$ of integers $h\ge1$. Therefore $A\le A_+$ and $C_{\rm Na}\le C_+$ for all $\beta\in[\beta_-,\beta_+]$, where $A_+$ and $C_+$ depend only on $(d,\beta_-,\beta_+)$. The norm \cref{eq:holder} bounds the H\"older norm of \citet[Definition~2.1]{Nagler2026}, so that $f/K$ lies in its unit ball. For every integer $N\ge2$, Theorem~3.1 there, with $L=1$, provides a neural network $\phi$ with all weights and biases in $[-1,1]$, at most $A$ hidden layers of width at most $AN$, and output $u^\top x^{(A)}+v$, where $x^{(A)}$ is its last hidden layer, such that
	\begin{align*}
		\|\phi-f/K\|_\infty\le C_{\rm Na}(N^2\log N)^{-\beta/d}.
	\end{align*}
We replace its output layer by a hidden layer of $2\lceil K\rceil$ units ($\lceil K\rceil$ copies each of $\sigma(u^\top x^{(A)}+v)$ and $\sigma(-u^\top x^{(A)}-v)$), followed by output weights $K/\lceil K\rceil$ and $-K/\lceil K\rceil$ and output bias zero. The resulting neural network $f_\theta$ computes $K\phi$, its weights and biases lie in $[-1,1]$, and its depth is at most $A_++1$. Let $N\ge\max\{2,2\lceil K\rceil,d\}$. Then all widths are at most $AN$, and every row of the weight matrices has $\ell_1$-norm at most $AN$ except the output row, whose $\ell_1$-norm is $2K$. Hence, with $P_+:=4(A_++2)A_+^2$,
	\begin{align*}
		P(\mathfrak a)&\le(A+2)(AN+1)^2\le P_+N^2,\qquad\Gamma(\theta)\le\max\{1,2K\}(A_+N)^{A_++1},\\
		\|f_\theta-f\|_\infty&\le KC_+(N^2\log N)^{-\beta/d},
	\end{align*}
where we bound $\Gamma$ by the layerwise product of norms.

Now let $s$ be an integer with $C\le s\le n^{T_N}$, where
	\begin{align*}
		C:=\max\cbr{P_+(2\lceil K\rceil+d+2)^2,\ 16P_+^2,\ KC_+(16P_+)^{\beta_+/d}},
	\end{align*}
and put $N:=\lfloor(s/P_+)^{1/2}\rfloor$. Then $N\ge\max\{2,2\lceil K\rceil,d\}$ and $P(\mathfrak a)\le s$. Since $N\ge(s/P_+)^{1/2}/2$ and $s\ge16P_+^2$, we have
	\begin{align*}
		N^2\ge\frac s{4P_+},\qquad\log N\ge\tfrac12\log(s/P_+)-\log2\ge\tfrac14\log s,
	\end{align*}
and therefore
	\begin{align*}
		\|f_\theta-f\|_\infty\le KC_+\Big(\frac{s\log s}{16P_+}\Big)^{-\beta/d}\le C\,(s\log s)^{-\beta/d}.
	\end{align*}
Moreover, the widths are at most $P(\mathfrak a)\le s\le n^{T_N}$, and $N\le s^{1/2}\le n^{T_N/2}$. For $T_0\ge(A_++1)(T_N/2+\log_2A_+)+\log_2\max\{1,2K\}$, we have
	\begin{align*}
		\Gamma(\theta)\le\max\{1,2K\}(A_+n^{T_N/2})^{A_++1}\le n^{T_0}.
	\end{align*}
The depth is at most $L_0:=A_++1\le2^{T_L}\le L_n$ for $T_L\ge\log_2(A_++1)$. Hence $\theta\in\Theta^\circ_s$. If $\|f\|_\infty\le C_{\rm clip}$, then clipping fixes $f$, and since clipping is $1$-Lipschitz, $\varpi_n(s;f)\le\varpi^\circ_n(s;f)\le\|f_\theta-f\|_\infty$.
\end{proof}

\section{Relation to polished tails}\label{A:app:tails}

We relate complexity polish to the polished tail conditions of \cref{sec:cp:rel}. If the model of complexity $s$ is spanned by the first $s$ functions of an orthonormal basis, in which $f_\star$ has coefficients $\theta_{\star,j}$, then $b(s)=\sum_{j>s}\theta_{\star,j}^2$. The polished tail condition of \citet{SzaboVaartZanten2015},
	\begin{align*}
		\sum_{j\ge s}\theta_{\star,j}^2\le\Lambda\sum_{s\le j\le R_1s}\theta_{\star,j}^2\qquad\text{for all }s\ge s^{\rm tail}_0,
	\end{align*}
with a constant $R_1\ge2$, then implies the general polished tail condition for every integer $R_0\ge2R_1$. The general condition implies the balance part with $\Lambda_n=\Lambda R_0s^{\rm tail}_0$. Indeed, put $t_n:=\log n/n$ and $m:=\max\{s^*,s^{\rm tail}_0\}\le s^{\rm tail}_0s^*$. By the minimality of $\varepsilon_n^2$ in \cref{eq:oracle} and the definition of $s^{\rm tail}_n$, we have
	\begin{align*}
		\varepsilon_n^2\le b(s^{\rm tail}_n)+s^{\rm tail}_nt_n\le2s^{\rm tail}_nt_n,
	\end{align*}
which is less than $2mt_n$ if $m>s^{\rm tail}_n$. Otherwise, by the minimality of $s^*$, the general condition at $m$ and $b(m)\le b(s^*)$, we have
	\begin{align*}
		b(s^*)+s^*t_n\le b(R_0m)+R_0mt_n\le(1-1/\Lambda)\,b(s^*)+R_0mt_n,
	\end{align*}
and hence $\varepsilon_n^2\le\Lambda(R_0m-s^*)t_n+s^*t_n\le\Lambda R_0mt_n$. In both cases, $\varepsilon_n^2\le\Lambda R_0s^{\rm tail}_0s^*t_n$.

Since $s^*t_n\le\varepsilon_n^2\le2s^{\rm tail}_nt_n$, the complexities $\lfloor s^*/R_0^j\rfloor$, $j\ge1$, are at most $s^{\rm tail}_n$, and the general condition applies to those that are at least $s^{\rm tail}_0$. Iterating it over $j\le j_0$ shows that whenever $\lfloor s^*/R_0^{j_0}\rfloor\ge s^{\rm tail}_0$, the models of complexity at most $s^*/R_0^{j_0}$ are at distance at least $\iota\varepsilon_n$ from $f_\star$, with a level $\iota$ that grows geometrically in $j_0$. This yields the separation part with the profile $R_n(\iota)=s^{\rm tail}_0R_0^{j_0(\iota)}$, where $j_0(\iota)$ is the smallest $j_0$ that gives the level $\iota$. This profile grows polynomially in $\iota$, and the factor $s^{\rm tail}_0$ makes the condition vacuous if $\lfloor s^*/R_0^{j_0}\rfloor<s^{\rm tail}_0$. The first of the following lemmas makes the iteration precise, and the second gives a converse. The first is stated for neural networks: the general condition applied to the regular errors implies the separation part when the best regular neural network is near-optimal among all neural networks with at most $s^*/\rho^{j_0}$ parameters.

\begin{lemma}[From polished tails to separation]\label{lem:growth}
Let $\rho\ge2$ be an integer, let $\Lambda>1$, $C_\circ\ge1$ and $j_0\in\mathbb N$, and put $s_j:=\lfloor s^*/\rho^j\rfloor$. Suppose that
	\begin{align}\label{eq:growth:hyp}
		\varpi^\circ_n(\rho s_j)^2\le(1-1/\Lambda)\varpi^\circ_n(s_j)^2\qquad\text{for all }2\le j\le j_0\text{ with }s_j\ge1,
	\end{align}
and that $\varpi^\circ_n(s_{j_0})\le C_\circ\varpi_n(s_{j_0})$ if $s_{j_0}\ge1$. Then
	\begin{align}\label{eq:growth:sep}
		\varpi_n(s)\ge C_\circ^{-1}\Big(\frac{\Lambda}{\Lambda-1}\Big)^{(j_0-1)/2}(1-1/\rho)^{1/2}\varepsilon_n\qquad\text{for all integers }1\le s\le s^*/\rho^{j_0}.
	\end{align}
\end{lemma}

\begin{proof}
If $s_{j_0}=0$, there is no integer $s$ with $1\le s\le s^*/\rho^{j_0}$, so we may assume that $s_{j_0}\ge1$. By the minimality of $\varepsilon_n^2$ in \cref{eq:oracle} and $s_1\log n/n\le s^*\log n/(\rho n)\le\varepsilon_n^2/\rho$, we have the first line of
	\begin{align*}
		\varpi^\circ_n(s_1)^2&\ge\varepsilon_n^2-s_1\log n/n\ge(1-1/\rho)\varepsilon_n^2,\\
		\varpi^\circ_n(s_{j+1})^2&\ge\frac{\Lambda}{\Lambda-1}\varpi^\circ_n(\rho s_{j+1})^2\ge\frac{\Lambda}{\Lambda-1}\varpi^\circ_n(s_j)^2\qquad(1\le j<j_0),
	\end{align*}
and the second line follows from the assumption, $\rho s_{j+1}\le s_j$ and the monotonicity of $s\mapsto \varpi^\circ_n(s)$. By induction, $\varpi^\circ_n(s_{j_0})^2\ge\big(\tfrac{\Lambda}{\Lambda-1}\big)^{j_0-1}(1-1/\rho)\varepsilon_n^2$. Finally, $\varpi_n(s_{j_0})\ge C_\circ^{-1}\varpi^\circ_n(s_{j_0})$ by assumption. The claim follows, because every integer $s\le s^*/\rho^{j_0}$ satisfies $s\le s_{j_0}$ and $s\mapsto\varpi_n(s)$ is nonincreasing.
\end{proof}

\begin{lemma}[Balance at all sample sizes]\label{lem:balance-pt}
Let $b:\mathbb N\to[0,\infty)$ be nonincreasing, and for $n\ge3$ let $\varepsilon_n^2$ and $s^*_n$ be defined by \cref{eq:oracle} with $b(s)$ in place of $\varpi^\circ_n(s;f_\star)^2$. Suppose that there are $\Lambda\ge1$ and $n_0\in\mathbb N$ such that $\varepsilon_n^2\le \Lambda s^*_n\log n/n$ for all $n\ge n_0$. Then there is $s^{\rm tail}_0\in\mathbb N$ such that
	\begin{align}\label{eq:balance-pt}
		b(\lceil1+4\Lambda\rceil s)\le\big(1-1/(2\Lambda)\big)\,b(s)\qquad\text{for all }s\ge s^{\rm tail}_0 .
	\end{align}
\end{lemma}

\begin{proof}
Let $t_n:=\log n/n$, which decreases for $n\ge3$, tends to zero and satisfies $t_n/t_{n-1}\ge\frac34$ for $n\ge4$. If $b(s)=0$, the claim holds. Otherwise, put $a:=b(s)/(4\Lambda s)\le b(1)/(4\Lambda s)$. For all sufficiently large $s$, we have $2a<t_3$, and the smallest $n$ with $t_n\le2a$ satisfies $a<t_n\le2a$ and $n\ge n_0$. By the minimality of $\varepsilon_n^2$ and by the assumption,
	\begin{align*}
		s^*_nt_n\le\varepsilon_n^2\le b(s)+st_n\le(1+4\Lambda)st_n,\qquad b(s^*_n)=\varepsilon_n^2-s^*_nt_n\le(1-1/\Lambda)\,\varepsilon_n^2 .
	\end{align*}
Therefore $s^*_n\le(1+4\Lambda)s$. Since $b$ is nonincreasing and $st_n\le b(s)/(2\Lambda)$,
	\begin{align*}
		b(\lceil1+4\Lambda\rceil s)\le b(s^*_n)\le(1-1/\Lambda)\big(1+1/(2\Lambda)\big)\,b(s)\le\big(1-1/(2\Lambda)\big)\,b(s).
	\end{align*}
\end{proof}

\section{Deceptive truths}\label{app:dec}

This appendix makes precise the cost of a growing balance constant. We define the deceptive truths and show that, when they are built on a neural network of fixed complexity, they are complexity-polished with a bounded profile and a balance constant that grows with their energy. We then prove that every confidence set that is honest over a regular neural network $g$ and the deceptive truths built on it is wider than the oracle rate of $g$ by a factor of the order of the square root of this constant (\cref{dec:thm-lower}). For a function $f$, $F\in\R^n$ denotes its vector of values at the design points, and similarly $G$ for $g$ and $F'$ for $f'$. We write $\langle\cdot,\cdot\rangle$ for the Euclidean inner product on $\R^n$ and $\mathsf p_F$ for the density of $\texttt{N}(F,I)$, $F\in\R^n$.

\subsection{Construction and incoherent sign patterns}\label{D:sub:def}\label{D:sub:truths}

The truths that cause this cost add many small components with random signs to a regular neural network. We call them deceptive, following \citet{Belitser2017}.

\begin{definition}[Deceptive truths]\label{dec:def}
Let $g\in\F^\circ_{s_0}$ be a regular neural network, where $s_0$ may grow with $n$, let $\Phi_1,\dots,\Phi_m\in\R^n$ be nonzero and pairwise orthogonal, and put $C_\Phi:=\max_j|\Phi_j|_2^2/\min_j|\Phi_j|_2^2$. For $\xi\in\{\pm1\}^m$ and an energy $E>0$, set
	\begin{align}
		H_\xi:=A\sum_{j=1}^m\xi_j\Phi_j,\qquad A:=\Big(E\Big/\sum_{j=1}^m|\Phi_j|_2^2\Big)^{1/2},\qquad f_\xi:=g+h_\xi,\qquad \eta:=E/m,
	\end{align}
where $h_\xi$ is a function on $[0,1]^d$ with $(h_\xi(x_i))_{i=1}^n=H_\xi$. Then $|H_\xi|_2^2=n\nrm{h_\xi}^2=E$ for every $\xi$.
\end{definition}

In the rest of this appendix, we write $H=H_\xi$ and $h=h_\xi$. The results below hold for sign patterns that are incoherent with the neural networks of the sieve.

By \ref{it:A3} of \cref{lem:A} at $\varepsilon=n^{-1}$, for every $s\in P(\mathcal A)$ there is a set $\mathcal N_s\subseteq\F_s$ with $|\mathcal N_s|\le n^{c_4s}$ such that every $f\in\F_s$ satisfies $\|f-f'\|_\infty\le n^{-1}$ for some $f'\in\mathcal N_s$.

Put
	\begin{align*}
		\delta_s^2:=\frac{2C_\Phi\,((c_4+2)s+2)\log n}{m},
	\end{align*}
and let $\Xi^{\rm net}_n\subseteq\{\pm1\}^m$ be the set of $\xi$ that satisfy
	\begin{align}
		|\langle H_\xi,F'-G\rangle|\le\delta_s\,|H_\xi|_2\,|F'-G|_2\qquad\text{for all }s\in P(\mathcal A)\text{ and }f'\in\mathcal N_s.\label{eq:incoh:net}
	\end{align}
We call these sign patterns \emph{incoherent with neural networks}. \Cref{dec:lem-incoh} shows that a uniform $\xi$ lies outside $\Xi^{\rm net}_n$ with probability at most $4n^{-4}$.

For instance, smooth components on an equispaced grid give functions $h_\xi$ that lie in a fixed H\"older ball and have a squared norm of the order of the squared minimax rate of that ball (see \cref{D:ex:holder} for the construction). For sign patterns in $\Xi^{\rm net}_n$, the deceptive truths satisfy complexity polish with the following constants.

\begin{proposition}[Complexity polish of deceptive truths]\label{dec:prop-cp}
Let $n\ge25$ and $\xi\in\Xi^{\rm net}_n$, and suppose that $\eta\le(8C_\Phi(c_4+4))^{-1}$, where $c_4$ is the entropy constant of \cref{lem:A}. Then $f_\xi\in\mathrm{CP}(R_n,\Lambda_n)$ for
	\begin{align}
		R_n(\iota):=\tfrac43s_0+2\quad\text{for }\iota\ge1,\qquad\Lambda_n:=s_0+\frac E{\log n},
	\end{align}
and $f_\xi\notin\mathrm{CP}(R_n',\Lambda')$ for every separation profile $R_n'$ and every $\Lambda'<(E-2)/((\frac43s_0+1)\log n)$.
\end{proposition}

\subsection{Random signs and oracle quantities}\label{D:app:signs}

\begin{example}[H\"older bumps]\label{D:ex:holder}
For design points on an equispaced grid in $[0,1]^d$, let $\Phi_j=(\varphi(m^{1/d}(x_i-c_j)))_i$, where $\varphi$ is an infinitely differentiable bump supported in $[-\frac12,\frac12]^d$ and the $c_j$ are the centers of $m$ congruent cells, and let $h_\xi:=A\sum_{j\le m}\xi_j\varphi(m^{1/d}(\cdot-c_j))$. Suppose that $m/n\to0$. Then Riemann sums show that $|\Phi_j|_2^2=(1+o(1))(n/m)\int\varphi^2$ uniformly in $j$, and hence $C_\Phi=1+o(1)$ and $\|h_\xi\|_\infty\asymp\sqrt{E/n}$. If $E=\eta m$ and $m\le c\,(n/\eta)^{d/(2\beta+d)}$, then $h_\xi\in \mathcal C^\beta([0,1]^d,K)$ for a fixed $K$. For fixed $\eta$ and $m=c\,(n/\eta)^{d/(2\beta+d)}$, we have $\nrm{h_\xi}^2=\eta m/n\asymp n^{-2\beta/(2\beta+d)}$, the squared minimax rate of that H\"older ball.
\end{example}
\begin{lemma}[Most sign patterns are incoherent with neural networks]\label{dec:lem-incoh}
Let $\xi$ be uniform on $\{\pm1\}^m$. Then $\mathsf P(\xi\notin\Xi^{\rm net}_n)\le4n^{-4}$ for every $n\ge2$.
\end{lemma}

\begin{proof}
Fix $v\in\R^n\setminus\{0\}$. Then $\langle H,v\rangle=\sum_{j=1}^mA\langle\Phi_j,v\rangle\xi_j$ is a Rademacher sum. By Bessel's inequality for the orthogonal $\Phi_j$ and $|H|_2^2=A^2\sum_{j=1}^m|\Phi_j|_2^2\ge A^2m\min_{j\le m}|\Phi_j|_2^2$, its variance proxy satisfies
	\begin{align*}
		A^2\sum_{j=1}^m\langle\Phi_j,v\rangle^2\le A^2\max_{j\le m}|\Phi_j|_2^2\,|v|_2^2\le\frac{C_\Phi|H|_2^2|v|_2^2}{m}.
	\end{align*}
By Hoeffding's inequality \citep{Hoeffding1963}, we have, for every $t\ge0$,
	\begin{align}\label{dec:hoeff}
		\mathsf P\del{\langle H,v\rangle\ge t|H|_2|v|_2}\le\exp\del{-\frac{t^2m}{2C_\Phi}}.
	\end{align}

Fix $s\in P(\mathcal A)$ and $f'\in\mathcal N_s$. The inequality in \cref{eq:incoh:net} is trivial when $F'=G$. Otherwise, by \cref{dec:hoeff} with $v=\pm(F'-G)$ and $t=\delta_s$, we have
	\begin{align*}
		\mathsf P\del{|\langle H,F'-G\rangle|>\delta_s|H|_2|F'-G|_2}\le2\exp\del{-\frac{\delta_s^2m}{2C_\Phi}}=2n^{-(c_4+2)s-2}.
	\end{align*}
Since $|\mathcal N_s|\le n^{c_4s}$, a union bound over $f'\in\mathcal N_s$ and $s\ge1$ shows that \cref{eq:incoh:net} fails with probability at most $\sum_{s\ge1}2n^{-2s-2}\le4n^{-4}$.
\end{proof}

\begin{lemma}[Oracle quantities of deceptive truths]\label{dec:lem-oracle}
Suppose that $\xi\in\Xi^{\rm net}_n$, $\eta\le(8C_\Phi(c_4+4))^{-1}$ and $n\ge25$. Then the following hold.
\begin{enumerate}[label=(\alph*),leftmargin=*]
\item\label{it:dec:lem-oracle-a}For every $s$, we have $\varpi_n(s;f_\xi)\ge(1-\delta_s^2)_+^{1/2}\nrm{h_\xi}-n^{-1}$ and $\delta_s^2\nrm{h_\xi}^2\le\frac14s\log n/n$.
\item\label{it:dec:lem-oracle-b}The oracle rate satisfies $\nrm{h_\xi}^2-2/n\le\varepsilon_n(f_\xi)^2\le\nrm{h_\xi}^2+s_0\log n/n$.
\item\label{it:dec:lem-oracle-c}The oracle complexity satisfies $s^*(f_\xi)\le\frac43s_0+1$.
\item\label{it:dec:lem-oracle-d}The balance ratio satisfies $\varepsilon_n(f_\xi)^2/(s^*\log n/n)\ge(E-2)/((\frac43s_0+1)\log n)$.
\end{enumerate}
\end{lemma}

\begin{proof}
\ref{it:dec:lem-oracle-a} Since $\F_s=\F_t$ and $\delta_t\le\delta_s$ for the largest $t\in P(\mathcal A)$ with $t\le s$, and $\F_s=\emptyset$ if there is no such $t$, we may assume that $s\in P(\mathcal A)$. Let $f\in\F_s$, and choose $f'\in\mathcal N_s$ with $\|f-f'\|_\infty\le n^{-1}$, so that $|F-F'|_2\le n^{-1/2}$. By \cref{eq:incoh:net}, we have
	\begin{align*}
		|F'-G-H|_2^2&=|F'-G|_2^2-2\langle H,F'-G\rangle+|H|_2^2\\
		&\ge|F'-G|_2^2-2\delta_s|H|_2|F'-G|_2+|H|_2^2\ge(1-\delta_s^2)|H|_2^2 .
	\end{align*}
It follows that $|F-G-H|_2\ge(1-\delta_s^2)_+^{1/2}|H|_2-n^{-1/2}$. Dividing by $\sqrt n$ and taking the infimum over $f\in\F_s$, we obtain the first bound. By the definition of $\delta_s$, the bound on $\eta$ and $s\ge1$, we have
	\begin{align*}
		\delta_s^2\nrm{h}^2=2C_\Phi\eta((c_4+2)s+2)\log n/n\le2C_\Phi\eta(c_4+4)s\log n/n\le\tfrac14s\log n/n .
	\end{align*}

\ref{it:dec:lem-oracle-b} The upper bound holds because $g\in\F^\circ_{s_0}$ implies $\varpi^\circ_n(s_0;f_\xi)\le\nrm{h}$. For the lower bound, fix $s$ and put $x:=(1-\delta_s^2)_+^{1/2}\nrm{h}$. Since $m\le n$, we have $\nrm{h}^2=\eta m/n\le\eta\le1$, and hence $x\le1$. By \ref{it:dec:lem-oracle-a}, we have $\varpi_n(s)\ge(x-n^{-1})_+$, which implies
	\begin{align*}
		\varpi_n(s)^2\ge x^2-2x/n\ge x^2-2/n.
	\end{align*} Combining this with $\varpi^\circ_n(s)\ge \varpi_n(s)$ and the bound on $\delta_s^2\nrm{h}^2$ in \ref{it:dec:lem-oracle-a}, we obtain, for every $s$,
	\begin{align}\label{dec:oracle-lower}
		\varpi^\circ_n(s)^2\ge \varpi_n(s)^2\ge(1-\delta_s^2)\nrm{h}^2-\frac2n\ge\nrm{h}^2-\tfrac14s\log n/n-\frac2n .
	\end{align}
Therefore
	\begin{align*}
		\varpi^\circ_n(s)^2+s\log n/n\ge\nrm{h}^2+\frac34s\log n/n-2/n\ge\nrm{h}^2-2/n
	\end{align*}
for every $s$, and the lower bound follows by minimizing over $s$.

\ref{it:dec:lem-oracle-c} Let $s^*=s^*(f_\xi)$. By \cref{dec:oracle-lower} at $s=s^*$ and the upper bound in \ref{it:dec:lem-oracle-b}, we have
	\begin{align*}
		\nrm{h}^2+\tfrac34s^*\log n/n-\frac2n\le\varpi^\circ_n(s^*)^2+s^*\log n/n=\varepsilon_n^2\le\nrm{h}^2+s_0\log n/n .
	\end{align*}
It follows that $s^*\le\frac43s_0+8/(3\log n)\le\frac43s_0+1$, where the last inequality uses $n\ge25$.

\ref{it:dec:lem-oracle-d} This part follows from the lower bound in \ref{it:dec:lem-oracle-b}, $\nrm{h}^2=E/n$ and \ref{it:dec:lem-oracle-c}.
\end{proof}

\begin{proof}[Proof of \cref{dec:prop-cp}]
By \cref{dec:lem-oracle}\ref{it:dec:lem-oracle-c}, we have $s^*(f_\xi)\le\frac43s_0+1<R_n(\iota)$. Thus no integer $s\ge1$ satisfies $s\le s^*/R_n(\iota)$, and the separation part of \cref{def:cp} holds vacuously. By \cref{dec:lem-oracle}\ref{it:dec:lem-oracle-b}, $s^*\ge1$ and $n\nrm{h_\xi}^2=E$, we have
	\begin{align*}
		\frac{\varepsilon_n(f_\xi)^2}{s^*\log n/n}\le\frac E{\log n}+s_0=\Lambda_n,
	\end{align*}
and, by \cref{dec:lem-oracle}\ref{it:dec:lem-oracle-d}, this ratio is at least $(E-2)/((\frac43s_0+1)\log n)$. The claim follows, because the balance part of $\mathrm{CP}(R_n',\Lambda')$ requires the ratio to be at most $\Lambda'$.
\end{proof}

\subsection{A lower bound for every honest procedure}\label{D:sub:lower}

When $C_\Phi$ is bounded and the energy of the components is $c_{\rm dec}\sqrt m$ with a sufficiently small fixed $c_{\rm dec}>0$, no test separates $g$ from the deceptive truths uniformly over the sign patterns. Every confidence set that is honest over $g$ and the deceptive truths with sign patterns in $\Xi^{\rm net}_n$ therefore has diameter at least as large as the norm of the components, with $\mathsf P_g$-probability bounded away from zero, even though $g$ has a fast oracle rate. For $\mathsf C\subseteq\R^n$, let $\mathrm{diam}_n(\mathsf C):=\sup\{\nrm{f-f'}:f,f'\in\mathsf C\}$.

\begin{theorem}[Lower bound for honest confidence sets]\label{dec:thm-lower}
Let $\alpha\in(0,\frac12)$, $c_{\rm dec}>0$ and $p\in[0,1)$, and let the deceptive truths have energy $E=c_{\rm dec}\sqrt m$. Let $\Xi'\subseteq\{\pm1\}^m$ with $|\Xi'|\ge(1-p)2^m$, put $\mathcal F^{\rm dec}_n:=\{g\}\cup\{f_\xi:\xi\in\Xi'\}$, and let $\mathsf C=\mathsf C(Y)\subseteq\R^n$ be a random set with $\inf_{f\in\mathcal F^{\rm dec}_n}\mathsf P_f(f\in \mathsf C)\ge1-\alpha$. Then
	\begin{align}
		\mathsf P_g\big(\mathrm{diam}_n(\mathsf C)\ge(c_{\rm dec}\sqrt m/n)^{1/2}\big)\ge1-2\alpha-\tfrac12\big(\mathrm e^{C_\Phi c_{\rm dec}^2/2}-1\big)^{1/2}-p .
	\end{align}
\end{theorem}

For $\Xi'=\Xi^{\rm net}_n$, $p=4n^{-4}$, bounded $C_\Phi$, a sufficiently small constant $c_{\rm dec}>0$ and $m\gg(s_0\log n)^2$, the diameter is therefore of larger order than the oracle rate $\varepsilon_n(g)\le(s_0\log n/n)^{1/2}$ with $\mathsf P_g$-probability bounded away from zero, so that honest adaptation at $g$ is impossible over deceptive classes. When $m\asymp n$, the bound is of order $n^{-1/4}$, as in \citet{Li1989} and \citet{Baraud2004}. This obstruction parallels the impossibility results for sparse regression \citep{NicklvandeGeer2013} and for relaxations of the excessive-bias restriction in the sparse sequence model \citep[Theorem~4]{CastilloSzabo2020}.

For fixed $s_0$ and $m\gg\log^2n$, these deceptive truths satisfy the separation part with a bounded profile, whereas the balance part holds only with a constant of order $E/\log n$ (\cref{dec:prop-cp}). With $E=c_{\rm dec}\sqrt m$, this constant is $\Lambda_n=s_0+c_{\rm dec}\sqrt m/\log n$, and since $\varepsilon_n(g)^2\le s_0\log n/n$, the bound of \cref{dec:thm-lower} becomes
	\begin{align*}
		\del{\frac{c_{\rm dec}\sqrt m}{n}}^{1/2}=\del{\frac{(\Lambda_n-s_0)\log n}{n}}^{1/2}\ge\del{\frac{\Lambda_n-s_0}{s_0}}^{1/2}\varepsilon_n(g).
	\end{align*}
For fixed $s_0$, every confidence set that is honest over $g$ and these deceptive truths is thus wider than the oracle rate of $g$ by a factor of order $\Lambda_n^{1/2}$, the order of the inflation in \cref{thm:corr,thm:main}, although $g$ itself satisfies the balance part with the constant $s_0$. These deceptive truths can be taken bounded for every design with distinct points. Take $g=0$, which is a regular neural network with $s_0=d+3$ parameters, let $\Phi_j$ be the $j$th coordinate vector of $\R^n$ for $j\le m\le n$, and let $h_\xi:=A\sum_{j=1}^m\xi_jb_j$, where the bumps $b_j$ satisfy $b_j(x_j)=\|b_j\|_\infty=1$ and have disjoint supports that contain no other design point. Then $C_\Phi=1$ and $\|f_\xi\|_\infty=(E/m)^{1/2}=(c_{\rm dec}/\sqrt m)^{1/2}\to0$, so that, for all sufficiently large $m$, the truths $f_\xi$ with $\xi\in\Xi^{\rm net}_n$ lie in the class $\mathcal F^{\rm CP}_n(\bar\Lambda)$ of \cref{thm:corr} with $\bar\Lambda=\max\{\frac43s_0+2,4\Upsilon\}\Lambda_n$.

\begin{proof}[Proof of \cref{dec:thm-lower}]
Let $\tilde{\mathsf P}$ be the uniform mixture of the distributions $\mathsf P_{f_\xi}$ over $\xi\in\Xi'$, and let $r:=(E/n)^{1/2}$ be the common distance from the $f_\xi$ to $g$. Put $\mathcal D:=\{\mathrm{diam}_n(\mathsf C)\ge r\}$, and let $\mathcal W$ be the event that $\mathsf C$ contains $f_\xi$ for some $\xi\in\Xi'$. By honesty, we have $\tilde{\mathsf P}(\mathcal W)\ge1-\alpha$ and $\mathsf P_g(g\notin\mathsf C)\le\alpha$. Since $\mathcal D$ holds whenever $\mathsf C$ contains $g$ and some $f_\xi$, comparing $\tilde{\mathsf P}$ with $\mathsf P_g$ in total variation as in \citet{Li1989} gives
	\begin{align*}
		\mathsf P_g(\mathcal D)\ge\mathsf P_g(\mathcal W)-\mathsf P_g(g\notin\mathsf C)\ge1-2\alpha-\mathrm{TV}(\tilde{\mathsf P},\mathsf P_g).
	\end{align*}

Let $\bar{\mathsf P}$ be the uniform mixture of the $\mathsf P_{f_\xi}$ over $\xi\in\{\pm1\}^m$. Then $\mathrm{TV}(\tilde{\mathsf P},\bar{\mathsf P})\le p$ and $\mathrm{TV}(\bar{\mathsf P},\mathsf P_g)\le\frac12\chi^2(\bar{\mathsf P},\mathsf P_g)^{1/2}$. Put $c_j:=A^2|\Phi_j|_2^2$, and let $\xi,\xi'$ be independent and uniform on $\{\pm1\}^m$. Since, for $U,V\in\R^n$,
	\begin{align*}
		\int\frac{\mathsf p_{G+U}(y)\,\mathsf p_{G+V}(y)}{\mathsf p_G(y)}\,\mathrm dy=\mathrm e^{\langle U,V\rangle},
	\end{align*}
we have
	\begin{align*}
		1+\chi^2(\bar{\mathsf P},\mathsf P_g)&=\E_{\xi,\xi'}\sbr{\mathrm e^{\sum_{j=1}^mc_j\xi_j\xi'_j}}=\prod_{j=1}^m\cosh c_j\\
		&\le\mathrm e^{\frac12\max_{j\le m}c_j\sum_{j=1}^mc_j}\le\mathrm e^{C_\Phi E^2/(2m)}=\mathrm e^{C_\Phi c_{\rm dec}^2/2}.
	\end{align*}
The claim follows from the bound on $\mathsf P_g(\mathcal D)$, since $r^2=c_{\rm dec}\sqrt m/n$ and $\mathrm{TV}(\tilde{\mathsf P},\mathsf P_g)\le p+\mathrm{TV}(\bar{\mathsf P},\mathsf P_g)$.
\end{proof}

\section{Growing separation profiles}\label{app:sep}

\Cref{app:dec} shows that the balance constant enters the diameter of every honest confidence set. This appendix shows that the same holds for the separation profile. For suitable designs, every confidence set that is honest over a class of truths with a bounded balance constant and a separation profile of order $q$ is wider than the oracle rate of the zero function by a factor of order $q^{1/2}$ (\cref{sep:thm-lower}). On the equispaced design, the balls of \cref{thm:corr,thm:main} with a fixed inflation do not cover truths with a bounded balance constant whose separation profile is of logarithmic order (\cref{sep:prop-ramp}). Throughout this appendix, $d=1$ and $t_n:=\log n/n$.

\subsection{A lower bound under bounded balance}\label{sep:sub:lower}

The values of the truths of this subsection are determined by the positions of the design points within their cells. For a word $b=(b_1,\dots,b_r)$ of $r\ge0$ bits, put $e(b):=\sum_{k=1}^r3b_k4^{-k}\in[0,1)$. Let $n=2^\ell$, let $q\le n$ be a power of two, and for words $b_1,\dots,b_n\in\{0,1\}^p$ let
	\begin{align}\label{sep:eq:design}
		x_i:=\frac{i-1+e(b_i)/2}{n},\qquad j(i):=\Big\lfloor\frac{q(i-1)}n\Big\rfloor,\qquad1\le i\le n,
	\end{align}
so that $x_i$ lies in the first half of the cell $[(i-1)/n,i/n)$ and each block $\{i:j(i)=j\}$, $0\le j<q$, has $n/q$ points. For a seed $\omega=(\omega_0,\dots,\omega_{q-1})\in(\{0,1\}^p)^q$ and $a_n>0$, let $F_\omega\in\R^n$ be the vector with entries
	\begin{align}\label{sep:eq:F}
		F_\omega(i):=a_n(-1)^{\omega_{j(i)}\cdot b_i},\qquad1\le i\le n,
	\end{align}
where $\omega_j\cdot b:=\sum_{r=1}^p\omega_{j,r}b_r$. For the choices of $p$, $q$ and $a_n$ below, a regular neural network with $O(q)$ parameters takes these values at the design points.

\begin{lemma}[Neural networks that read the design]\label{sep:lem-net}
Let $n=2^\ell$, let $\ell+1\le p<q\le n$ with $q$ a power of two, and let $0<a_n\le\min\{\frac12,C_{\rm clip}\}$. Suppose that $5p+2\ell+5\le L_n$ and $\max\{2q-1,17\}\le n^{T_N}$. Then there is an architecture $\mathfrak a\in\mathcal A$ of depth $5p+2\ell+5$ and widths at most $\max\{2q-1,17\}$ such that, for all words $b_1,\dots,b_n$ and every seed $\omega$, some $\theta_\omega\in[-1,1]^{P(\mathfrak a)}$ satisfies
	\begin{align}
		\check f_{\theta_\omega}(x_i)=F_\omega(i)\quad(1\le i\le n),\qquad P(\mathfrak a)\le487q,\qquad\Gamma(\theta_\omega)\le2q\,6^{\ell+1}112^p.
	\end{align}
\end{lemma}
\begin{proof}
All weights below are $0$ or $\pm1$ unless stated otherwise, all biases lie in $[-1,1]$, and a sum of copies of a coordinate replaces a multiplication by an integer.

\emph{Step 1: Block words.} Put $u_j:=e(\omega_j)$ and $h:=1/(2n)$, and let
	\begin{align*}
		\bar u(x):=hu_0+\sum_{j=1}^{q-1}(u_j-u_{j-1})\cbr{\sigma(x-j/q+h)-\sigma(x-j/q)}.
	\end{align*}
The $j$th summand vanishes for $x\le j/q-h$ and equals $(u_j-u_{j-1})h$ for $x\ge j/q$. Since $j/q$ is an endpoint of a cell and the design points lie in the first halves of their cells, no design point lies in $(j/q-h,j/q)$, and hence
	\begin{align*}
		\bar u(x_i)=hu_{j(i)},\qquad1\le i\le n.
	\end{align*}
The first hidden layer computes the $2(q-1)$ hinges and $\sigma(x)=x$, with biases in $[0,1]$. The second computes $\sigma(\bar u(x))$, which equals $\bar u(x)$ at the design points, with weights $\pm(u_j-u_{j-1})\in[-1,1]$ and bias $-hu_0$, and copies $x$.

\emph{Step 2: Position words.} Let $\mathrm{tent}(t):=2\sigma(t)-4\sigma(t-\frac12)$. Since $\mathrm{dist}(2\,\mathrm{dist}(y,\mathbb Z),\mathbb Z)=\mathrm{dist}(2y,\mathbb Z)$ for all $y$, we have
	\begin{align*}
		\mathrm{tent}(t)=2\,\mathrm{dist}(t,\mathbb Z),\qquad\mathrm{tent}^{\circ k}(t)=2\,\mathrm{dist}(2^{k-1}t,\mathbb Z)\qquad\text{for }t\in[0,1]\text{ and }k\ge1.
	\end{align*}
One update $(y,t)\mapsto(2y,\mathrm{tent}(t))$ takes two layers: a layer of width $8$ with two copies of $y$, two copies of $t$ and four copies of $\sigma(t-\frac12)$, and a layer of width $2$ that sums them with weights $\pm1$. Since the fractional part of $nx_i$ is $e(b_i)/2<\frac12$ and $2^{\ell+1}h=1$, after $\ell+1$ updates the two coordinates at $x_i$ are
	\begin{align*}
		2^{\ell+1}\bar u(x_i)=u_{j(i)}=e(\omega_{j(i)}),\qquad\mathrm{tent}^{\circ(\ell+1)}(x_i)=2\,\mathrm{dist}(nx_i,\mathbb Z)=e(b_i).
	\end{align*}

\emph{Step 3: Parity.} Let $\mathrm{bit}(z):=2\sigma(z-\frac14)-2\sigma(z-\frac34)$. For a word $b=(b_1,\dots,b_r)$ with $r\ge1$, we have $e(b)<\frac14$ if $b_1=0$ and $e(b)\ge\frac34$ if $b_1=1$, so that
	\begin{align*}
		\mathrm{bit}(e(b))=b_1,\qquad4e(b)-3\,\mathrm{bit}(e(b))=e(b_2,\dots,b_r).
	\end{align*}
For bits $\beta,\beta',c\in\{0,1\}$, we have
	\begin{align*}
		\sigma(\beta+\beta'-1)=\beta\beta',\qquad\sigma(c-\beta\beta')+\sigma(\beta\beta'-c)=|c-\beta\beta'|\equiv c+\beta\beta'\pmod2.
	\end{align*}
One round maps $(u,z,c)$ to
	\begin{align*}
		\big(4u-3\,\mathrm{bit}(u),\ 4z-3\,\mathrm{bit}(z),\ \sigma(c-\mathrm{bit}(u)\mathrm{bit}(z))+\sigma(\mathrm{bit}(u)\mathrm{bit}(z)-c)\big)
	\end{align*}
using five layers of widths $17$, $15$, $4$, $4$ and $3$. The first holds four copies of each of $u$ and $z$, two copies of each of the four hinges of $\mathrm{bit}(u)$ and $\mathrm{bit}(z)$, and $c$. The second holds the four copies of $u$ and of $z$, three copies of each of $\mathrm{bit}(u)$ and $\mathrm{bit}(z)$, and $c$. The third holds the two new words, the product $\mathrm{bit}(u)\mathrm{bit}(z)$ and $c$, and the last two form the new value of $c$ and carry the words. At the design points all these coordinates are nonnegative, so that $\sigma$ acts as the identity on the copies. Starting from $(u_{j(i)},e(b_i),0)$, which takes one layer of width $3$, $p$ rounds give $c\equiv\omega_{j(i)}\cdot b_i\pmod2$, and the output layer, with weight $-2a_n$ and bias $-a_n$, returns
	\begin{align*}
		a_n(1-2c)=a_n(-1)^{\omega_{j(i)}\cdot b_i}=F_\omega(i),
	\end{align*}
which clipping does not change because $a_n\le C_{\rm clip}$.

\emph{Step 4: Size.} Layer $l$ has $N_l(N_{l-1}+1)$ parameters. Counting the two layers of Step~1, the $\ell+1$ updates of Step~2, the layer that appends $c=0$, the $p$ rounds of Step~3 and the output layer, we obtain
	\begin{align*}
		L&=2+2(\ell+1)+1+5p=5p+2\ell+5,\\
		P(\mathfrak a)&=(8q-2)+42(\ell+1)+9+437p+4\le487q,
	\end{align*}
where the inequality follows from $\ell+1\le p\le q-1$. The absolute row sums of the weight matrices are at most $1$ and $2q$ in Step~1, $1$ and $6$ in an update, $1$, $4$, $7$, $2$ and $2$ in a round, and $1$ in the remaining layers, and the product bound after \cref{eq:pathgain} gives
	\begin{align*}
		\Gamma(\theta_\omega)\le2q\cdot6^{\ell+1}\cdot(4\cdot7\cdot2\cdot2)^p=2q\,6^{\ell+1}112^p.
	\end{align*}
\end{proof}

The values $\pm a_n$ of $F_\omega$ are set by the parities of the inner products of the seed words with the words of the design. For random words these parities are nearly independent across seeds, so that the mixture of the distributions $\texttt{N}(F_\omega,I)$ over the seeds is close to $\texttt{N}(0,I)$, although all but a vanishing fraction of the truths are far from every small neural network.

\begin{theorem}[Lower bound for honest confidence sets under bounded balance]\label{sep:thm-lower}
Let $T_N\ge1$ and $\alpha\in(0,\frac12)$, put
	\begin{align}\label{sep:eq:const}
		C_{\rm net}:=487,\qquad C_{\rm sep}:=17C_{\rm net},\qquad T_{\rm bit}:=\frac{C_{\rm sep}+2}{\log2},
	\end{align}
and suppose that $T_0\ge5T_{\rm bit}+4$. Let $n=2^\ell$, and let $q=q_n$ be powers of two with $q>\lceil T_{\rm bit}\log n\rceil$ and $q\log n=o(\sqrt n)$. Then there are a constant $\Lambda_0\ge1$, which does not depend on $(q_n)$, and a sequence $\vartheta_n\to0$ such that, for all sufficiently large $\ell$, there are design points $x_i\in[(i-1)/n,(i-\frac12)/n)$, $1\le i\le n$, and a finite set $\mathcal H_n$ of functions with $0\in\mathcal H_n$ and
	\begin{align}
		\mathcal H_n\subseteq\cbr{f:\|f\|_\infty\le C_{\rm clip}}\cap\mathrm{CP}(R_n,\Lambda_0)\qquad\text{for }R_n\equiv C_{\rm net}q+1,\label{sep:eq:class}
	\end{align}
for which every random set $\mathsf C=\mathsf C(Y)\subseteq\R^n$ with $\inf_{f\in\mathcal H_n}\mathsf P_f(f\in\mathsf C)\ge1-\alpha$ satisfies
	\begin{align}
		\mathsf P_0\Big(\mathrm{diam}_n(\mathsf C)\ge\big(C_{\rm sep}\,q\log n/n\big)^{1/2}\Big)\ge1-2\alpha-\vartheta_n.\label{sep:eq:lower}
	\end{align}
\end{theorem}

Since $\varepsilon_n(0)^2=4\log n/n$, the diameter at the zero function exceeds its oracle rate by a factor of order $q^{1/2}$, which is of order $n^{1/6}$ for $q\asymp n^{1/3}$. A bounded balance constant alone therefore does not allow honest confidence sets whose diameter is of the order of the oracle rate. The order $q^{1/2}$ is attained: by \cref{sep:eq:class}, we have $\mathcal H_n\subseteq\mathcal F^{\rm CP}_n(\bar\Lambda)$ with $\bar\Lambda=\max\{C_{\rm net}q+1,4\Upsilon\}\Lambda_0$, and \cref{thm:corr} gives corrected balls that are honest over this class with an inflation of order $q^{1/2}$, whose diameter at the zero function is at most of the order of $q^{1/2}\varepsilon_n(0)$. The design is specific to the construction.

\begin{proof}[Proof of \cref{sep:thm-lower}]
Let $C_{\rm net}$, $C_{\rm sep}$ and $T_{\rm bit}$ be as in \cref{sep:eq:const}, put
	\begin{align*}
		p:=\lceil T_{\rm bit}\log n\rceil,\qquad a_n^2:=C_{\rm sep}\,qt_n,
	\end{align*}
so that $a_n\to0$ and $na_n^2=C_{\rm sep}\,q\log n$, and let $\ell$ be so large that
	\begin{align*}
		&\ell+1\le p<q\le n,\qquad5p+2\ell+5\le L_n,\\
		&\max\{2q-1,17\}\le n^{T_N},\qquad\frac{12}n\le a_n\le\min\cbr{\tfrac12,C_{\rm clip}}.
	\end{align*}

\emph{Step 1: Design.} For given words, let $\bar{\mathsf P}_b$ be the uniform mixture of the distributions $\texttt{N}(F_\omega,I)$ over the seeds. As in the proof of \cref{dec:thm-lower}, for independent uniform seeds $\omega$ and $\omega'$, we have
	\begin{align*}
		1+\chi^2(\bar{\mathsf P}_b,\mathsf P_0)=\E\sbr{\mathrm e^{\langle F_\omega,F_{\omega'}\rangle}},\qquad\langle F_\omega,F_{\omega'}\rangle=a_n^2\sum_{i=1}^n(-1)^{(\omega_{j(i)}+\omega'_{j(i)})\cdot b_i}.
	\end{align*}
Let the words $b_i$ be independent, uniform and independent of the seeds. If $\omega_j=\omega'_j$, which occurs with probability $2^{-p}$, all signs in block $j$ equal one, and the block contributes $a_n^2n/q=C_{\rm sep}\log n$ to the inner product. In every other block, the signs are independent and symmetric given the seeds. Since $\cosh x\le\mathrm e^{x^2/2}$, $2^{-p}\le n^{-C_{\rm sep}-2}$ and $q\le n$, the average over the words satisfies
	\begin{align*}
		\E_b\sbr{1+\chi^2(\bar{\mathsf P}_b,\mathsf P_0)}&=\cbr{2^{-p}n^{C_{\rm sep}}+(1-2^{-p})\cosh(a_n^2)^{n/q}}^q\\
		&\le\exp\cbr{\frac{C_{\rm sep}^2q^2\log^2n}{2n}+\frac1n}=:1+d_n,
	\end{align*}
and $d_n\to0$ because $q\log n=o(\sqrt n)$. We fix words with $\chi^2(\bar{\mathsf P}_b,\mathsf P_0)\le d_n$ and the design \cref{sep:eq:design}.

\emph{Step 2: Seeds without a small approximant.} Let $\omega,\omega'$ be independent and uniform, and fix $z\in\R^n$. If $\nrm{F_\omega-z}\le a_n/3$ and $\nrm{F_{\omega'}-z}\le a_n/3$, then, since $|F_\omega|_2^2=|F_{\omega'}|_2^2=na_n^2$,
	\begin{align*}
		|F_\omega-F_{\omega'}|_2^2\le\tfrac49na_n^2\qquad\text{and}\qquad\langle F_\omega,F_{\omega'}\rangle=na_n^2-\tfrac12|F_\omega-F_{\omega'}|_2^2\ge\tfrac79na_n^2.
	\end{align*}
By Step~1 and the independence of the seeds, we therefore have
	\begin{align*}
		\mathsf P\big(\nrm{F_\omega-z}\le a_n/3\big)^2\,\mathrm e^{7na_n^2/9}&\le\E\sbr{\mathrm e^{\langle F_\omega,F_{\omega'}\rangle}}\le1+d_n,\\
		\mathsf P\big(\nrm{F_\omega-z}\le a_n/3\big)&\le(1+d_n)^{1/2}n^{-7C_{\rm sep}q/18}.
	\end{align*}
Let $c_4$ be the constant of \cref{lem:A}\ref{it:A3}, and put
	\begin{align*}
		c_{\rm low}:=\min\cbr{\tfrac12,\frac{7C_{\rm sep}}{36c_4}},\qquad k:=\lfloor c_{\rm low}q\rfloor.
	\end{align*}
By \ref{it:A3}, the class $\F_k$ has a sup-norm $n^{-1}$-cover with at most $n^{c_4k}$ elements. If $\varpi_n(k;F_\omega)<a_n/4$, then $F_\omega$ is within $a_n/4+n^{-1}\le a_n/3$ of an element of this cover in the empirical norm. By a union bound, the fraction $\eta_n$ of such seeds satisfies
	\begin{align*}
		\eta_n\le(1+d_n)^{1/2}n^{c_4k-7C_{\rm sep}q/18}\le(1+d_n)^{1/2}n^{-7C_{\rm sep}q/36}\to0.
	\end{align*}

\emph{Step 3: Complexity polish.} Let $\theta_\omega$ be as in \cref{sep:lem-net}, and put $f_\omega:=\check f_{\theta_\omega}$. For all sufficiently large $\ell$,
	\begin{align*}
		\Gamma(\theta_\omega)\le2q\,6^{\ell+1}112^p\le2n\cdot6n^{\log_26}\cdot112\,n^{T_{\rm bit}\log112}\le n^{5T_{\rm bit}+4}\le n^{T_0},
	\end{align*}
and hence
	\begin{align*}
		f_\omega\in\F^\circ_{C_{\rm net}q},\qquad\|f_\omega\|_\infty\le C_{\rm clip},\qquad\varepsilon_n(f_\omega)^2\le C_{\rm net}\,qt_n.
	\end{align*}
Let $\omega$ be a seed with $\varpi_n(k;F_\omega)\ge a_n/4$. For every $s\le k$, we have
	\begin{align*}
		\varpi^\circ_n(s;f_\omega)^2\ge\varpi_n(k;f_\omega)^2\ge\frac{a_n^2}{16}=\frac{17}{16}C_{\rm net}qt_n>\varepsilon_n(f_\omega)^2,
	\end{align*}
so that $s^*(f_\omega)>k$, and therefore
	\begin{align*}
		c_{\rm low}q<s^*(f_\omega)\le\frac{\varepsilon_n(f_\omega)^2}{t_n}\le C_{\rm net}q.
	\end{align*}
Thus $f_\omega$ satisfies the balance part with $\Lambda_0:=C_{\rm net}/c_{\rm low}$, and the separation part holds vacuously for $R_n\equiv C_{\rm net}q+1$. The zero function is a regular neural network with four parameters, so that $s^*(0)=4$ and $\varepsilon_n(0)^2=4t_n$, and it satisfies both parts with the same constants. The set
	\begin{align*}
		\mathcal H_n:=\{0\}\cup\cbr{f_\omega:\ \varpi_n(k;F_\omega)\ge a_n/4}
	\end{align*}
therefore satisfies \cref{sep:eq:class}.

\emph{Step 4: Diameter.} Let $\tilde{\mathsf P}$ be the uniform mixture of the distributions $\mathsf P_{f_\omega}$ over the seeds retained in $\mathcal H_n$. Then
	\begin{align*}
		\mathrm{TV}(\tilde{\mathsf P},\mathsf P_0)\le\mathrm{TV}(\tilde{\mathsf P},\bar{\mathsf P}_b)+\mathrm{TV}(\bar{\mathsf P}_b,\mathsf P_0)\le\eta_n+\tfrac12d_n^{1/2}=:\vartheta_n.
	\end{align*}
Every $f_\omega$ is at distance $\nrm{f_\omega}=a_n$ from the zero function, and the first display of the proof of \cref{dec:thm-lower}, with the zero function in place of $g$, gives \cref{sep:eq:lower}.
\end{proof}

The profile of the functions $f_\omega\in\mathcal H_n$ is necessarily at least of order $q$. Put $\iota_{\rm sep}:=(C_{\rm sep}/c_{\rm low})^{1/2}$. Since $\varepsilon_n(f_\omega)^2\ge s^*(f_\omega)t_n>c_{\rm low}qt_n$, the zero neural network, which has four parameters, gives
	\begin{align*}
		\varpi_n(4;f_\omega)\le\nrm{f_\omega}=a_n=(C_{\rm sep}\,qt_n)^{1/2}<\iota_{\rm sep}\,\varepsilon_n(f_\omega).
	\end{align*}
By \cref{eq:cp:sep}, every separation profile $R_n$ of $f_\omega$ therefore satisfies $R_n(\iota_{\rm sep})>s^*(f_\omega)/4>c_{\rm low}q/4$. If $2(M+3)\ge\iota_{\rm sep}$, which we may assume by increasing $M$, then $s^{\rm sep}(f_\omega)=4$, with $s^{\rm sep}$ as in \cref{rem:ssep}, and $f_\omega\in\mathcal F^{\rm CP}_n(\bar\Lambda)$ only if $\bar\Lambda>c_{\rm low}q/4$.

\subsection{The corrected balls at a steep ramp}\label{sep:sub:ramp}

This subsection uses the notation and the results of \cref{app:honest,app:pert}. On the equispaced design, truths with a bounded balance constant can have an unbounded separation profile, because a small neural network with a large weight represents a function whose regular approximants need many parameters. At such a function, the posterior contracts faster than the oracle rate and selects fewer parameters than the oracle, and the corrected radius, which follows the selected complexity, is too small for nearby truths. Let $x_i=(i-\frac12)/n$, $A_n:=2^{\lfloor(\log_2n)/2\rfloor}$ and $m:=\lfloor n/4\rfloor$, and for $\xi\in\{\pm1\}^m$ let
	\begin{align}\label{sep:eq:ramp}
		g_n(x):=\mathrm{clip}\big(A_n(x-\tfrac12)_+\big),\qquad f_{\xi,n}(x):=g_n(x)+\frac{\log n}{\sqrt m}\sum_{i=1}^m\xi_i\,(1-4n|x-x_i|)_+ .
	\end{align}
The added tents are supported in $[0,\frac13]$, where $g_n=0$, each of them equals one at its design point and vanishes at the others, and $\nrm{f_{\xi,n}-g_n}^2=\log^2n/n$.

\begin{lemma}[Oracle quantities at the ramp]\label{sep:lem-oracle}
For all sufficiently large $n$ and every $f_\star\in\{g_n\}\cup\{f_{\xi,n}:\xi\in\{\pm1\}^m\}$, we have $\|f_\star\|_\infty\le C_{\rm clip}$ and
	\begin{align}
		\tfrac14\log n<s^*(f_\star)\le6\log n,\quad\varepsilon_n(f_\star)^2\le24\,s^*(f_\star)\,\frac{\log n}n,\quad\varpi_n(4;f_\star)\le\frac{\log n}{\sqrt n}<2\varepsilon_n(f_\star).\label{sep:eq:oracle}
	\end{align}
\end{lemma}

These truths satisfy the balance part with the constant $24$. Since $\varpi_n(4;f_\star)<2\varepsilon_n(f_\star)$, we have $s^{\rm sep}(f_\star)=4$ in \cref{rem:ssep}, and every profile and balance constant of $f_\star$ satisfy
	\begin{align*}
		R_n(\iota)>\frac{s^*(f_\star)}4\quad\text{for all }\iota\ge2,\qquad\text{and hence}\qquad\bar R_n\Lambda_n>\tfrac1{16}\log n.
	\end{align*}
The inflation that \cref{thm:corr,thm:main} supply at these truths therefore grows with $n$, and it is of order $\sqrt{\log n}$ for the profile $R_n\equiv s^*(f_\star)/4+1$.

\begin{proof}
Put $k:=\lfloor(\log_2n)/2\rfloor$ and $\rho_n:=\log n/\sqrt n$. For all sufficiently large $n$, we have $\log n/\sqrt m\le C_{\rm clip}$, and then $\|f_\star\|_\infty\le C_{\rm clip}$, since the tents have disjoint supports on which $g_n=0$.

\emph{Step 1: Upper bounds.} Consider the neural network with $k$ hidden layers of width two, with the first layer $x\mapsto(\sigma(x-\frac12),\sigma(x-\frac12))$, all further weights equal to one and all further biases equal to zero. This neural network equals $2^k\sigma(x-\frac12)$, it has $6k+1$ parameters, all in $[-1,1]$, and its path norm is $A_n\le\sqrt n$. Hence $g_n\in\F^\circ_{6k+1}$, and since $\nrm{f_\star-g_n}\le\rho_n$ and $6k+1+\log n\le6\log n$, we obtain
	\begin{align*}
		s^*(f_\star)\,t_n\le\varepsilon_n(f_\star)^2\le\rho_n^2+(6k+1)t_n\le6\log^2n/n.
	\end{align*}
The parameter $(W_1,v_1,W_2,v_2)=(1,\frac12,A_n,0)$ of the smallest architecture has path norm $A_n\le n^{T_\Gamma}$, and its clipped neural network is $g_n$. Hence
	\begin{align*}
		g_n\in\F_4,\qquad\varpi_n(4;f_\star)\le\nrm{f_\star-g_n}\le\rho_n.
	\end{align*}

\emph{Step 2: Lower bound on the oracle complexity.} Let $\theta$ be regular with $P(\mathfrak a)\le s\le\frac14\log n$. Since the weights lie in $[-1,1]$, the function $\check f_\theta$ is Lipschitz with constant at most
	\begin{align*}
		\prod_{l=1}^LN_l\le\mathrm e^{N_1+\dots+N_L}\le\mathrm e^s\le n^{1/4}.
	\end{align*}
Put $u:=C_{\rm clip}n^{-1/4}/8$. For all sufficiently large $n$, we have $f_\star=0$ on $[\frac12-2u,\frac12-u]$ and $f_\star=C_{\rm clip}$ on $[\frac12+u,\frac12+2u]$, and each of the two intervals contains at least $nu/2$ design points. For design points $x_i$ in the first interval and $x_{i'}$ in the second,
	\begin{align*}
		\big|\check f_\theta(x_i)-\check f_\theta(x_{i'})\big|&\le4un^{1/4}=\tfrac12C_{\rm clip},\\
		(\check f_\theta-f_\star)(x_i)^2+(\check f_\theta-f_\star)(x_{i'})^2&\ge\tfrac18C_{\rm clip}^2,
	\end{align*}
where the second line follows from the first and $f_\star(x_{i'})-f_\star(x_i)=C_{\rm clip}$.
Pairing the points of the two intervals gives
	\begin{align*}
		\varpi^\circ_n(s;f_\star)^2\ge\frac{u}{2}\cdot\frac{C_{\rm clip}^2}8=\frac{C_{\rm clip}^3}{128}\,n^{-1/4}>6\log^2n/n\qquad\text{for all }s\le\tfrac14\log n.
	\end{align*}
By Step~1, no such $s$ attains the minimum in \cref{eq:oracle}, and hence
	\begin{align*}
		s^*(f_\star)>\tfrac14\log n,\qquad\varepsilon_n(f_\star)^2\le\frac{6\log^2n}n<24\,s^*(f_\star)\,t_n,\qquad\varepsilon_n(f_\star)^2\ge s^*(f_\star)\,t_n>\tfrac14\rho_n^2.
	\end{align*}
Together with Step~1, this gives \cref{sep:eq:oracle}.
\end{proof}

The next lemma extends \cref{thm:contr} to rates faster than the oracle rate. The proposition after it applies the lemma at $g_n$, near which the prior puts enough mass on deep neural networks of width one with weights of order $\sqrt{\log n}$.

\begin{lemma}[Contraction at a rate with enough prior mass]\label{sep:lem-fast}
Let $C_0>0$. There are constants $M_0\ge8$, $K_0>0$ and $n_0\in\mathbb N$ such that, for all $n\ge n_0$, every $f_\star$ and every $\delta>0$ with $\log n\le n\delta^2\le n$ and $\Pi^+(\nrm{f-f_\star}\le2\delta)\ge\mathrm e^{-C_0n\delta^2}$,
	\begin{align}
		\mathsf P_{f_\star}\big(Z_{F_\star}<\mathrm e^{-(C_0+4)n\delta^2}\big)&\le n^{-1/2},\\
		\mathsf P_{f_\star}\Big(\Pi^+\big(\cbr{\nrm{f-f_\star}>M_0\delta}\cup\cbr{s>\lceil K_0n\delta^2/\log n\rceil}\mid Y\big)>\mathrm e^{-n\delta^2}\Big)&\le5n^{-1/2}.
	\end{align}
\end{lemma}
\begin{proof}
Steps~2 and~3 of the proof of \cref{thm:contr} use the oracle rate only through the prior mass bound \cref{A:eq:priormass} and the inequalities $\log n\le n\varepsilon_n^2\le(C_{\rm clip}^2+1)n$. They apply with $\delta$ and $C_0$ in place of $\varepsilon_n$ and $C_{\rm pm}$.
\end{proof}

\begin{proposition}[The two corrections at the ramp]\label{sep:prop-ramp}
Let $\alpha\in(0,1)$. Then there are signs $\xi_n\in\{\pm1\}^m$ such that, for every sequence of inflation factors $B_n\ge1$ with $B_n=o(\sqrt{\log\log n})$, the corrected ball under $\Pi$ and the credible balls under $\Pi^+$ satisfy
	\begin{align}
		\mathsf P_{f_{\xi_n,n}}\Big(f_{\xi_n,n}\in\mathsf C_n(\hat f,B_n\mathsf r^\sharp_\alpha)\cup\mathsf C_n(\hat f^+,B_n\mathsf r^+_\alpha)\cup\mathsf C_n\big(\hat g,B_n\mathsf r^+_\alpha(\hat g)\big)\Big)\to0.
	\end{align}
\end{proposition}
\begin{proof}
Put
	\begin{align*}
		D_n:=\Big\lceil\frac{2\log A_n}{\log\log n}\Big\rceil\le\frac{\log n}{\log\log n}+1,\qquad\delta_n^2:=D_nt_n=\frac{D_n\log n}n.
	\end{align*}

\emph{Step 1: Prior mass near $g_n$.} Let $\theta^{\rm ramp}$ be the parameter of the architecture with $D_n$ hidden layers of width one that has
	\begin{align*}
		(W_1,v_1)=(1,\tfrac12),\qquad(W_l,v_l)=(A_n^{1/D_n},0)\quad\text{for }2\le l\le D_n+1.
	\end{align*}
Its neural network is $A_n\sigma(x-\frac12)$, it has $s_n:=2(D_n+1)\le4D_n$ parameters, and
	\begin{align*}
		|\theta^{\rm ramp}|_\infty=A_n^{1/D_n}\le\sqrt{\log n},\qquad\Gamma(\theta^{\rm ramp})=A_n\le\sqrt n.
	\end{align*}
By \cref{lem:sens} with $s_{\rm row}=2$ and $B_v=1$, every $\theta$ with $|\theta-\theta^{\rm ramp}|_\infty\le n^{-4}$ satisfies, for all sufficiently large $n$,
	\begin{align*}
		\Gamma(\theta)\le\mathrm eA_n\le n^{T_\Gamma},\qquad\|\check f_\theta-g_n\|_\infty\le8n^{-4}(D_n+1)^2A_n^2\le\delta_n.
	\end{align*}
Under $\texttt{N}(0,\tau^2)$, an interval of length $2n^{-4}$ centered at a point of absolute value at most $\sqrt{\log n}$ has probability at least $n^{-C_\tau}$, for a constant $C_\tau$ and all sufficiently large $n$, and the restriction to $\Theta(\mathfrak a)$ does not decrease the probability of the cube. By \ref{it:A1} of \cref{lem:A} and \cref{A:eq:archcount}, the parameter count $s_n$ and the architecture have probability at least $\frac12n^{-c_1s_n}2^{-s_n}$. Given $s=s_n$, the perturbation satisfies $|z|_2\le\delta_n$ with probability $\mathsf P(\chi^2_{J(s_n)}\le n\delta_n^2)\ge\mathrm e^{-Cn\delta_n^2}$ for a constant $C$, by the small-ball bound in Step~1 of the proof of \cref{thm:contr} and $J(s_n)\le(4\Upsilon+1)n\delta_n^2$. Since $s_n\log n\le4n\delta_n^2$, there is therefore a constant $C_0$ such that, for all sufficiently large $n$,
	\begin{align*}
		\Pi^+\big(\nrm{f-g_n}\le2\delta_n\big)\ge\tfrac12n^{-c_1s_n}2^{-s_n}\cdot n^{-C_\tau s_n}\cdot\mathrm e^{-Cn\delta_n^2}\ge\mathrm e^{-C_0n\delta_n^2},
	\end{align*}
and the same bound holds for $\Pi$.

\emph{Step 2: Posterior at $g_n$.} Let $M_0$ and $K_0$ be the constants of \cref{sep:lem-fast} for this $C_0$, which by \cref{A:rem:variants} serve both priors, and put $S_n:=\lceil K_0D_n\rceil$. Let $\Omega^{\rm ramp}_n$ be the event that $\Omega^{\rm noise}_n$ holds for $\epsilon:=Y-G_n$ and that, for each prior $\tilde\Pi\in\{\Pi,\Pi^+\}$ and its evidence $Z_{G_n}$,
	\begin{align*}
		Z_{G_n}\ge\mathrm e^{-(C_0+4)n\delta_n^2},\qquad\tilde\Pi\big(\cbr{\nrm{f-g_n}>M_0\delta_n}\cup\cbr{s>S_n}\mid Y\big)\le\mathrm e^{-n\delta_n^2}.
	\end{align*}
By \cref{sep:lem-fast} and \cref{A:eq:En}, we have
	\begin{align*}
		\mathsf P_{g_n}\big((\Omega^{\rm ramp}_n)^c\big)\le12n^{-1/2}+2n^{-0.8\Upsilon}.
	\end{align*}
The proof of \cref{lem:centre} uses the event $\Omega^+_n$ only through the bound on the noise, the lower bound on the evidence and the bound on the posterior probability of $U$. On $\Omega^{\rm ramp}_n$, it therefore applies to both priors with $\delta_n$, $M_0$ and $C_0$ in place of $\varepsilon_n$, $M$ and $C_{\rm pm}$, and for all sufficiently large $n$ it gives
	\begin{align*}
		\nrm{\hat f-g_n}\le2M_0\delta_n,\qquad\mathsf r_\alpha\le3M_0\delta_n,\qquad\nrm{\hat f^+-g_n}\le2M_0\delta_n,\qquad\mathsf r^+_\alpha\le3M_0\delta_n.
	\end{align*}
Moreover, since $J(s)\le n$ for all $s$ and $\mathrm e^{-n\delta_n^2}\le n^{-1}\le\delta_n^2$, under both posteriors,
	\begin{align*}
		\frac{J(s)}n&\le\frac{\Upsilon S_n\log n+1}n\le\big(\Upsilon(K_0+1)+1\big)\delta_n^2\qquad\text{for }s\le S_n,\\
		\E\sbr{\frac{J(s)}n\mid Y}&\le\big(\Upsilon(K_0+1)+1\big)\delta_n^2+\mathrm e^{-n\delta_n^2}\le\big(\Upsilon(K_0+1)+2\big)\delta_n^2.
	\end{align*}
By \cref{eq:corr} and Step~4 of the proof of \cref{thm:main}, with $g_n$, $\delta_n$ and $M_0$ in place of $f_\star$, $\varepsilon_n$ and $M$, there is therefore a constant $C_1$ such that, on $\Omega^{\rm ramp}_n$,
	\begin{align*}
		\max\cbr{\nrm{\hat f-g_n},\ \nrm{\hat f^+-g_n},\ \nrm{\hat g-g_n},\ \mathsf r^\sharp_\alpha,\ \mathsf r^+_\alpha,\ \mathsf r^+_\alpha(\hat g)}\le C_1\delta_n.
	\end{align*}

\emph{Step 3: Alternatives.} Let $\bar{\mathsf P}_n$ be the uniform mixture of the distributions $\mathsf P_{f_{\xi,n}}$ over $\xi\in\{\pm1\}^m$. As in the proof of \cref{dec:thm-lower}, for independent uniform $\xi$ and $\xi'$,
	\begin{align*}
		1+\chi^2(\bar{\mathsf P}_n,\mathsf P_{g_n})=\E\sbr{\exp\Big\{\frac{\log^2n}m\sum_{i=1}^m\xi_i\xi'_i\Big\}}=\cosh\Big(\frac{\log^2n}m\Big)^m\le\exp\Big\{\frac{\log^4n}{2m}\Big\},
	\end{align*}
so that $\mathrm{TV}(\bar{\mathsf P}_n,\mathsf P_{g_n})\to0$. By Step~2, we have $\bar{\mathsf P}_n((\Omega^{\rm ramp}_n)^c)\to0$, and we choose $\xi_n$ such that $\mathsf P_{f_{\xi_n,n}}((\Omega^{\rm ramp}_n)^c)\le\bar{\mathsf P}_n((\Omega^{\rm ramp}_n)^c)$. If one of the three balls with inflation $B_n$ contains $f_{\xi,n}$ on $\Omega^{\rm ramp}_n$, then
	\begin{align*}
		\frac{\log n}{\sqrt n}=\nrm{f_{\xi,n}-g_n}\le C_1(1+B_n)\delta_n,\qquad\text{that is,}\qquad\Big(\frac{\log n}{D_n}\Big)^{1/2}\le C_1(1+B_n).
	\end{align*}
Since $\log n/D_n\ge\frac12\log\log n$ for all sufficiently large $n$, this fails eventually when $B_n=o(\sqrt{\log\log n})$. The event in the claim is then contained in $(\Omega^{\rm ramp}_n)^c$, whose probability under $\mathsf P_{f_{\xi_n,n}}$ tends to zero.
\end{proof}

\section{Proofs for \cref{sec:eo}}\label{app:eo}

\subsection{Proof of \cref{prop:mr}}\label{A:app:eo}

\begin{proof}[Proof of \cref{prop:mr}]
Put $t_n:=\log n/n$, and let $n_2\ge3$ be such that $n^2>(C_{\rm clip}^2+d+3)n/\log n$ for all $n\ge n_2$. Let $r_0>0$, $0<c\le C$, $n\ge n_2$, $\ell_n\ge1$ and $\gimel_n\ge1$, and let $f_\star$ be a truth with $\|f_\star\|_\infty\le C_{\rm clip}$ that satisfies \cref{eq:mr} with an exponent $r\ge r_0$. Then $(\sqrt3C\iota/c)^{1/r}\le(\sqrt3C\iota/c)^{1/r_0}$ for every $\iota\ge1$, since $c\le C$ and $r\ge r_0$. Since $s^*\ge d+3\ge3$ is a parameter count, \cref{eq:oracle,eq:epsbound} give
	\begin{align*}
		3t_n\le s^*t_n\le\varepsilon_n^2\le C_{\rm clip}^2+(d+3)t_n,
	\end{align*}
and hence $s^*<n^2$.

\emph{Step 1: Balance.} Let $\bar s:=(C^2\ell_n^{-2r}/t_n)^{1/(2r+1)}$, the point at which the two terms of the envelope $s\mapsto C^2(s\ell_n)^{-2r}+st_n$ are equal, so that $C^2(\bar s\ell_n)^{-2r}=\bar st_n$. If $\bar s<1$, the envelope at $s=1$ is less than $2t_n$, and since $s_U$ minimizes it and \cref{eq:mr} holds at $s_U$, we have $\varepsilon_n^2\le\varpi^\circ_n(s_U)^2+s_Ut_n<2t_n$, which contradicts $\varepsilon_n^2\ge3t_n$. Therefore $\bar s\ge1$. Evaluating the envelope at $\lceil\bar s\rceil\le2\bar s$ and using the fact that $s_U$ minimizes it, we obtain
	\begin{align}\label{eq:eo:upper}
		\varepsilon_n^2\le\varpi^\circ_n(s_U)^2+s_Ut_n\le3\bar st_n=3C^2(\bar s\ell_n)^{-2r}.
	\end{align}
Both terms of the envelope at $s_U$ are at most $3\bar st_n$, and therefore $3^{-1/(2r)}\bar s\le s_U\le3\bar s$. Moreover, $s^*\le\varepsilon_n^2/t_n\le3\bar s$. By the lower bound in \cref{eq:mr} at $s^*$ and by \cref{eq:eo:upper},
	\begin{align*}
		c\,(s^*\ell_n\gimel_n)^{-r}\le\varpi_n(s^*)\le\varpi^\circ_n(s^*)\le\varepsilon_n\le\sqrt3\,C(\bar s\ell_n)^{-r},
	\end{align*}
so that $s^*\ge(c/(\sqrt3C))^{1/r}\bar s/\gimel_n$. Therefore the balance ratio satisfies
	\begin{align*}
		\Lambda_f:=\frac{\varepsilon_n^2}{s^*t_n}\le\frac{3\bar s}{s^*}\le3\gimel_n\Big(\frac{\sqrt3C}{c}\Big)^{1/r_0}.
	\end{align*}

\emph{Step 2: Separation.} For $\iota\ge1$, put
	\begin{align*}
		s_\iota:=\Big(\frac{c}{\sqrt3C\iota}\Big)^{1/r}\frac{\bar s}{\gimel_n},\qquad R_n(\iota):=\begin{cases}s^*/s_\iota&\text{if }3(\sqrt3C\iota/c)^{1/r}\le\frac12\log n,\\n^2&\text{otherwise}.\end{cases}
	\end{align*}
By Step~1, we have $s_\iota\le s^*$. In the second case, \cref{eq:cp:sep} holds vacuously, since $s^*<n^2$. In the first case, since $s^*\le3\bar s$, we have
	\begin{align*}
		\frac{s^*}{\gimel_n\log n}\le\frac{3\bar s}{\gimel_n\log n}\le\frac{s_\iota}2.
	\end{align*}
Let $s$ be an integer with $1\le s\le s^*/R_n(\iota)=s_\iota$, and put $s':=\max\{s,\lceil s^*/(\gimel_n\log n)\rceil\}$. If $s'>s$, then $s'\ge2$, so that
	\begin{align*}
		\frac{s^*}{\gimel_n\log n}>1\qquad\text{and}\qquad s'<\frac{2s^*}{\gimel_n\log n}\le s_\iota.
	\end{align*}
Hence, whether or not $s'>s$,
	\begin{align*}
		\frac{s^*}{\gimel_n\log n}\le s'\le s_\iota\le s^*,
	\end{align*}
so that \cref{eq:mr} holds at $s'$. By the monotonicity of $s\mapsto\varpi_n(s)$, the lower bound in \cref{eq:mr} at $s'$ and \cref{eq:eo:upper}, we have
	\begin{align}\label{eq:eo:sep}
		\varpi_n(s)\ge\varpi_n(s')\ge c\,(s_\iota\ell_n\gimel_n)^{-r}=\iota\sqrt3\,C(\bar s\ell_n)^{-r}\ge\iota\,\varepsilon_n,
	\end{align}
which is \cref{eq:cp:sep} at level $\iota$.

\emph{Step 3: Products.} Put $\Lambda_n:=\Lambda_f\ge1$, so that \cref{eq:cp:balance} holds with equality, and \cref{eq:mr:bal} follows from Step~1. Let $\iota\ge1$ satisfy $3(\sqrt3C\iota/c)^{1/r_0}\le\frac12\log n$. Then $\iota$ falls into the first case of Step~2, and
	\begin{align*}
		R_n(\iota)\Lambda_n=\frac{s^*}{s_\iota}\cdot\frac{\varepsilon_n^2}{s^*t_n}=\frac{\varepsilon_n^2}{s_\iota t_n}\le\frac{3\bar s}{s_\iota}=3\gimel_n\Big(\frac{\sqrt3C\iota}{c}\Big)^{1/r}\le3\gimel_n\Big(\frac{\sqrt3C\iota}{c}\Big)^{1/r_0},
	\end{align*}
which is \cref{eq:mr:prod}. Thus $f_\star\in\mathrm{CP}(R_n,\Lambda_n)$.
\end{proof}

\subsection{Proof of \cref{lem:smallball}}\label{A:app:generic}

\begin{proof}[Proof of \cref{lem:smallball}]
Let $j$ be the largest level with $2^{-j\beta}\ge2.07\,\mathrm e\,t/\sqrt{c_D}$. By the definition of $j$, we have $2^{jd}\le2^d(C_1t)^{-d/\beta}\le n/C_D$, so that \cref{A:design} applies at level $j$. By the maximality of $j$, we have $|\mathcal I_j|\ge2^{jd}\ge(C_1t)^{-d/\beta}$. Write $F_\star=aX_ju_j+R_j$, where $a:=2^{-j(\beta+d/2)}$, $X_j:=(\psi_{j\nu}(x_i))_{i,\nu}$, $u_j:=(u_{j\nu})_{\nu\in\mathcal I_j}$, and $R_j$ is independent of $u_j$. Projecting onto the column space of $X_j$ and using $\nrm{X_jw}^2=w^\top\Sigma_jw\ge c_D|w|_2^2$, we obtain
	\begin{align*}
		\nrm{F_\star-h}\ge\sqrt{c_D}\,|au_j-v|_2
	\end{align*}
for some $v$ that depends only on $(h,R_j)$. Conditionally on $R_j$, the vector $u_j\in\R^{\mathcal I_j}$ has density at most $2^{-|\mathcal I_j|}$. Writing $B(x)$ for the Euclidean ball of radius $x$ in $\R^{\mathcal I_j}$, it follows that
	\begin{align*}
		\mathsf P\del{|au_j-v|_2\le t/\sqrt{c_D}\mid R_j}&\le2^{-|\mathcal I_j|}\mathrm{vol}\,B\Big(\frac t{a\sqrt{c_D}}\Big)\\
		&\le\Big(\sqrt{\pi\mathrm e/2}\;\frac{t}{\sqrt{c_D}\,a|\mathcal I_j|^{1/2}}\Big)^{|\mathcal I_j|}\le\mathrm e^{-|\mathcal I_j|},
	\end{align*}
where we used $\mathrm{vol}\,B(x)\le(2\pi\mathrm e/|\mathcal I_j|)^{|\mathcal I_j|/2}x^{|\mathcal I_j|}$, $a|\mathcal I_j|^{1/2}\ge2^{-j\beta}\ge2.07\,\mathrm e\,t/\sqrt{c_D}$ and $\sqrt{\pi\mathrm e/2}\le2.07$. The claim follows from $\mathrm e^{-|\mathcal I_j|}\le\exp\{-(C_1t)^{-d/\beta}\}$.
\end{proof}

\subsection{Proof of \cref{thm:generic}}\label{A:app:genericproofs}

The upper bounds of \cref{thm:generic,thm:compgen} involve $\log s$. The next lemma locates the oracle complexity and turns the two-sided bounds into matching rates.

\begin{lemma}[Matching rates from two-sided bounds]\label{lem:tomr}
Let $0<r_-\le r_+$, $0<c_\varpi\le C_\varpi$, $c_{\rm win},C_{\rm win}>0$ and $b\in\{1,2\}$, and put $C_{\rm mr}:=C_\varpi(2(2r_++1))^{r_+}$ and $s_{\max}:=c_{\rm win}n^{1/(2r)\wedge1/(1+r)}/\log^bn$ for $r>0$. Then there is $n_1\in\mathbb N$ such that for all $n\ge n_1$ and $r\in[r_-,r_+]$, every truth with
	\begin{align}\label{eq:tomr}
		c_\varpi(s\log n)^{-r}\le\varpi_n(s)\le\varpi^\circ_n(s)\le C_\varpi(s\log s)^{-r}\quad\text{for all integers }C_{\rm win}\log n\le s\le s_{\max},
	\end{align}
satisfies $\mathrm{MR}(r_-;c_\varpi,C_{\rm mr};\log n)$ and
	\begin{align}\label{eq:tomr:rate}
		\frac14\Big(\frac{c_\varpi}{\sqrt3C_{\rm mr}}\Big)^{1/r}C_{\rm mr}^{2/(2r+1)}n^{-2r/(2r+1)}\le\varepsilon_n^2\le3C_{\rm mr}^{2/(2r+1)}n^{-2r/(2r+1)}.
	\end{align}
\end{lemma}

\begin{proof}
Put $t_n:=\log n/n$, $\gamma:=1/(2r)\wedge1/(1+r)$ and $\gamma_-:=1/(2(2r_++1))$, so that $C_{\rm mr}=C_\varpi\gamma_-^{-r_+}\ge C_\varpi\gamma_-^{-r}$ and $s_{\max}=c_{\rm win}n^\gamma/\log^bn$.

\emph{Step 1: Envelope.} Put $\bar s:=(C_{\rm mr}^2(\log n)^{-2r}/t_n)^{1/(2r+1)}=(C_{\rm mr}^2n)^{1/(2r+1)}/\log n$, so that $\bar st_n=C_{\rm mr}^{2/(2r+1)}n^{-2r/(2r+1)}$, and let $s_U$ be the smallest minimizer of the envelope $s\mapsto C_{\rm mr}^2(s\log n)^{-2r}+st_n$ over integers $s\ge1$. If $\bar s\ge1$, then, as in Step~1 of the proof of \cref{prop:mr}, the minimum of the envelope is at most $3\bar st_n$, and $3^{-1/(2r)}\bar s\le s_U\le3\bar s$.

\emph{Step 2: Conditions on $n$.} Let $n_1\ge3$ be such that for every $n\ge n_1$,
	\begin{align}\label{eq:gen:n}
		3^{-1/(2r)}\bar s\ge n^{\gamma_-}\ge C_{\rm win}\log n,\qquad3\bar s\le s_{\max},\qquad\tfrac12\Big(\frac{c_\varpi}{\sqrt3C_{\rm mr}}\Big)^{1/r}\bar s\ge n^{\gamma_-}\log n+1 .
	\end{align}
Each of these bounds follows from an inequality $n^{\gamma'}\ge\tilde K(\log n)^{b'}$ with $b'\in\R$, a constant $\tilde K>0$ and an exponent $\gamma'\in\{\gamma_-,\ 1/(2r+1)-\gamma_-,\ \gamma-1/(2r+1)\}$. Since $r_-\le r\le r_+$, we have
	\begin{align*}
		\frac1{2r+1}-\gamma_-\ge\gamma_-,\qquad\gamma-\frac1{2r+1}\ge\min\cbr{\frac1{2r_+(2r_++1)},\ \frac{r_-}{(1+r_+)(2r_++1)}}.
	\end{align*}
Moreover, $\tilde K$ is bounded uniformly in $r$ because $c_\varpi\le C_{\rm mr}$. Hence $n_1$ depends only on the constants in the statement. Let $n\ge n_1$.

\emph{Step 3: Matching rates.} By \cref{eq:gen:n}, $n^{\gamma_-}\le s_U\le s_{\max}$, so that $\log s_U\ge\gamma_-\log n$ and, by \cref{eq:tomr},
	\begin{align*}
		\varpi^\circ_n(s_U)\le C_\varpi(s_U\log s_U)^{-r}\le C_\varpi\gamma_-^{-r}(s_U\log n)^{-r}\le C_{\rm mr}(s_U\log n)^{-r}.
	\end{align*}
It follows that
	\begin{align*}
		\varepsilon_n^2\le\varpi^\circ_n(s_U)^2+s_Ut_n\le3\bar st_n=3C_{\rm mr}^{2/(2r+1)}n^{-2r/(2r+1)},\qquad s^*\le\frac{\varepsilon_n^2}{t_n}\le3\bar s\le s_{\max},
	\end{align*}
which gives the upper bound in \cref{eq:tomr:rate}. Let
	\begin{align*}
		s_{\rm lo}:=\Big\lfloor\tfrac12\Big(\frac{c_\varpi}{\sqrt3C_{\rm mr}}\Big)^{1/r}\bar s\Big\rfloor,
	\end{align*}
so that $n^{\gamma_-}\log n\le s_{\rm lo}\le s_{\max}$ by \cref{eq:gen:n}, and suppose that $s^*<s_{\rm lo}$. Since $s\mapsto\varpi_n(s)$ is nonincreasing, the lower bound in \cref{eq:tomr} at $s_{\rm lo}$ implies
	\begin{align*}
		c_\varpi(s_{\rm lo}\log n)^{-r}\le\varpi_n(s_{\rm lo})\le\varpi_n(s^*)\le\varpi^\circ_n(s^*)\le\varepsilon_n\le(3\bar st_n)^{1/2}=\sqrt3C_{\rm mr}(\bar s\log n)^{-r},
	\end{align*}
so that $s_{\rm lo}\ge(c_\varpi/(\sqrt3C_{\rm mr}))^{1/r}\bar s$, a contradiction. Hence $s^*\ge s_{\rm lo}$. By \cref{eq:gen:n}, we have $\frac12(c_\varpi/(\sqrt3C_{\rm mr}))^{1/r}\bar s\ge2$, so that
	\begin{align*}
		\varepsilon_n^2\ge s^*t_n\ge s_{\rm lo}t_n\ge\frac14\Big(\frac{c_\varpi}{\sqrt3C_{\rm mr}}\Big)^{1/r}\bar st_n,
	\end{align*}
which is the lower bound in \cref{eq:tomr:rate}. Moreover, the window $[s^*/\log n,s^*]\cup\{s_U\}$ of \cref{def:eo} with $\ell_n=\log n$ lies in $[n^{\gamma_-},s_{\max}]$, on which $\log s\ge\gamma_-\log n$ and $n^{\gamma_-}\ge C_{\rm win}\log n$. By \cref{eq:tomr}, every $s$ in the window satisfies
	\begin{align*}
		c_\varpi(s\log n)^{-r}\le\varpi_n(s)\le\varpi^\circ_n(s)\le C_\varpi(s\log s)^{-r}\le C_{\rm mr}(s\log n)^{-r},
	\end{align*}
and $s_U$ is the minimizer of \cref{def:eo} with $C_{\rm mr}$ as the upper constant and $\ell_n=\log n$. The truth $f_\star$ therefore satisfies $\mathrm{MR}(r_-;c_\varpi,C_{\rm mr};\log n)$, because $r\ge r_-$ and $c_\varpi\le C_{\rm mr}$.
\end{proof}

\begin{proof}[Proof of \cref{thm:generic}]
Fix $\beta$ as in the statement, let $C_1$ be as in \cref{lem:smallball}, put $\gamma:=d/(2\beta)\wedge d/(d+\beta)$, and set
	\begin{align*}
		c_\varpi:=(2C_1)^{-1}(2c_4)^{-\beta/d},\qquad c_{\rm win}:=\min\cbr{\tfrac12,\ (2^{d+1}c_4C_D)^{-1},\ c_\varpi^{d/\beta}},\qquad c':=c_4 .
	\end{align*}
Let $C_{\rm a}$ be the constant of \cref{lem:approx} for $(\beta_-,\beta_+,K)$, and put $C_{\rm win}:=C_{\rm a}/\log2$, $C_\varpi:=\max\{C_{\rm a},c_\varpi\}$ and $s_{\max}:=c_{\rm win}\,n^\gamma/\log n$, the upper end of the window in \cref{eq:gen:window}. Let $n\ge2$. Since $c_{\rm win}\le\frac12$ and $2\log n>1$, we have $s_{\max}\le n^\gamma\le n$, and every $s\le s_{\max}$ satisfies $s\log n\le c_{\rm win}\,n^\gamma$.

\emph{Step 1: Upper bound.} By \cref{A:smooth}, $f_\star\in \mathcal C^\beta([0,1]^d,K)$ and $\|f_\star\|_\infty\le K\le C_{\rm clip}$. \Cref{lem:approx} implies the upper bound for all $C_{\rm win}\log n\le s\le s_{\max}$, since $C_{\rm win}\log n\ge C_{\rm a}$ and $s_{\max}\le n\le n^{T_N}$.

\emph{Step 2: Lower bound for a fixed complexity.} Fix an integer $1\le s\le s_{\max}$ and let $\varepsilon_s:=c_\varpi(s\log n)^{-\beta/d}=(2C_1)^{-1}(2c_4s\log n)^{-\beta/d}$. Since $s\log n\le c_{\rm win}n^\gamma$, $\gamma\beta/d\le\frac12$ and $c_{\rm win}\le c_\varpi^{d/\beta}$, we have
	\begin{align*}
		\varepsilon_s\ge c_\varpi\,c_{\rm win}^{-\beta/d}\,n^{-\gamma\beta/d}\ge n^{-1/2}\ge n^{-1}.
	\end{align*}
Thus \cref{prop:count} applies with $\varepsilon=\varepsilon_s$. With $t=2\varepsilon_s$, we have $(C_1t)^{-d/\beta}=2c_4s\log n$, and the conditions of \cref{lem:smallball} hold:
	\begin{align*}
		C_1t\le1,\qquad2^d(C_1t)^{-d/\beta}=2^{d+1}c_4s\log n\le n/C_D,
	\end{align*}
the first because $2c_4s\log n\ge2\log2>1$, and the second because $s\log n\le c_{\rm win}n$ and $c_{\rm win}\le(2^{d+1}c_4C_D)^{-1}$. By \cref{prop:count} and the lemma, we therefore have
	\begin{align*}
		\mu\del{\varpi_n(s;f_\star)<\varepsilon_s}\le n^{c_4s}\sup_{h\in\F_s}\mu\del{\nrm{f_\star-h}\le2\varepsilon_s}\le n^{c_4s}\,\mathrm e^{-2c_4s\log n}=n^{-c_4s}.
	\end{align*}

\emph{Step 3: Union bound.} By Step 2 and $n^{c_4}\ge2$, we have
	\begin{align*}
		\mu\Big(\varpi_n(s;f_\star)<c_\varpi(s\log n)^{-\beta/d}\ \text{for some integer}\ 1\le s\le s_{\max}\Big)&\le\sum_{s\ge1}n^{-c_4s}\le2n^{-c'} .
	\end{align*}
Outside this event, both bounds hold for all $C_{\rm win}\log n\le s\le s_{\max}$.

\emph{Step 4: Uniformity in $\beta$ and matching rates.} Since $C_1\le2^{\beta_+}\cdot2.07\,\mathrm e/\sqrt{c_D}$ and $c_\varpi^{d/\beta}\ge\min\{1,c_\varpi\}^{d/\beta_-}$, the constants $c_\varpi$ and $c_{\rm win}$ are bounded below, and $C_\varpi$ is bounded above, by constants that are the same for all $\beta$ that satisfy \cref{A:smooth}. We may replace them by these constants, because decreasing $c_\varpi$ or $c_{\rm win}$ and increasing $C_\varpi$ preserve the bounds. \Cref{lem:tomr} with $r=\beta/d$, $r_\pm=\beta_\pm/d$ and $b=1$ gives $n_1$ and the remaining claims.
\end{proof}

\section{Proofs for \cref{sec:honest}}\label{app:honest}

The proofs of \cref{thm:contr} and \cref{lem:complexity} are written for the prior $\Pi^+$ of \cref{sec:pert}, and by \cref{A:rem:variants} they apply to $\Pi$, the prior without the perturbation. Under $\Pi^+$, we write the perturbation in the coordinates $z:=n^{-1}\Psi_{J(s)}^\top(f-\check f_\theta)$, so that $f=\check f_\theta+\Psi_{J(s)}z$ and $\nrm{\Psi_{J(s)}z}=|z|_2$. By \cref{eq:priorplus,eq:cond}, $\theta$ and $z$ are independent given $s$, and
	\begin{align}
		z\mid s&\sim\texttt{N}\big(0,n^{-1}I_{J(s)}\big),\nonumber\\
		z\mid(s,\theta,Y)&\sim\texttt{N}\del{m_{s,\theta},(2n)^{-1}I_{J(s)}},\qquad\Psi_{J(s)}m_{s,\theta}=\tfrac12Q_{J(s)}(Y-\check f_\theta).\label{A:eq:zcoord}
	\end{align}
The inner product $\langle\cdot,\cdot\rangle$ and the density $\mathsf p_F$ are those of \cref{app:dec}. For $F_0\in\R^n$ and a prior $\tilde\Pi$, the evidence of a measurable set $\mathcal B$ of parameters relative to $F_0$ is
	\begin{align}\label{eq:evid}
		Z_{F_0}(\mathcal B):=\int_{\mathcal B}\frac{\mathsf p_F(Y)}{\mathsf p_{F_0}(Y)}\,\mathrm d\tilde\Pi,
	\end{align}
where $F$ is the vector of values of the function given by the parameter at the design points, and $Z_{F_0}$ is the integral over all parameters. Thus $\tilde\Pi(\mathcal B\mid Y)=Z_{F_0}(\mathcal B)/Z_{F_0}$. Unless stated otherwise, the evidence is that of $\Pi^+$. As with $f_\star$, we write $\mathsf P_f$ and $\E_f$ for the distribution of $Y$ and its expectation when the regression function is $f$. For a $\chi^2_J$ variable, we use the Chernoff bounds
	\begin{align}\label{A:eq:chernoff}
		\mathsf P(\chi^2_J\ge xJ)&\le\del{x\mathrm e^{1-x}}^{J/2}\quad(x\ge1),&\mathsf P(\chi^2_J\le xJ)&\le\del{x\mathrm e^{1-x}}^{J/2}\quad(0<x\le1).
	\end{align}

\subsection{Tests, evidence and contraction}\label{A:app:contr}

\begin{lemma}[Tests]\label{lem:tests}
Let $\varepsilon>0$, $C_E>0$ and $M\ge8$, and let $\mathcal B\subset\R^n$ satisfy $\log \mathcal N(\varepsilon,\mathcal B,\nrm{\cdot})\le C_En\varepsilon^2$. Then there is a test $\phi$ such that
	\begin{align}
		\E_{f_\star}\sbr{\phi}&\le2\mathrm e^{(C_E-M^2/8)n\varepsilon^2},\\
		\sup\cbr{\E_f\sbr{1-\phi}:f\in\mathcal B,\ \nrm{f-f_\star}>M\varepsilon}&\le\mathrm e^{-M^2n\varepsilon^2/32}.
	\end{align}
\end{lemma}
\begin{proof}
For $f_1$ with $\Delta:=\nrm{f_1-f_\star}$, the test $\phi_{f_1}:=\mathbf 1\{\langle Y-F_\star,F_1-F_\star\rangle>n\Delta^2/2\}$ satisfies, by the Gaussian tail bound,
	\begin{align*}
		\E_{f_\star}\sbr{\phi_{f_1}}\le\mathrm e^{-n\Delta^2/8},\qquad\sup_{f:\nrm{f-f_1}\le\Delta/4}\E_f\sbr{1-\phi_{f_1}}\le\mathrm e^{-n\Delta^2/32}.
	\end{align*}
Cover $\mathcal B$ by $\mathcal N(\varepsilon,\mathcal B,\nrm\cdot)\le\mathrm e^{C_En\varepsilon^2}$ balls of radius $\varepsilon$. In each ball that meets $\mathcal B_M:=\{f\in\mathcal B:\nrm{f-f_\star}>M\varepsilon\}$, pick a point $f_k\in\mathcal B_M$, and let $\phi$ be the maximum of the tests $\phi_{f_k}$. Since $\nrm{f_k-f_\star}>M\varepsilon$ for every $k$, we have
	\begin{align*}
		\E_{f_\star}\sbr{\phi}\le\mathcal N(\varepsilon,\mathcal B,\nrm\cdot)\,\mathrm e^{-M^2n\varepsilon^2/8}.
	\end{align*}
Every $f\in\mathcal B_M$ lies in the same ball as some $f_k$, so that $\nrm{f-f_k}\le2\varepsilon<\nrm{f_k-f_\star}/4$ because $M\ge8$. Hence
	\begin{align*}
		\E_f\sbr{1-\phi}\le\E_f\sbr{1-\phi_{f_k}}\le\mathrm e^{-M^2n\varepsilon^2/32}.
	\end{align*}
\end{proof}

\begin{lemma}[Lower bound on the evidence]\label{lem:evidence}
Let $\tilde\Pi$ be a prior, $\varepsilon>0$ and $t>0$, let $\mathcal B_\star:=\{f:\nrm{f-f_\star}\le2\varepsilon\}$, and let $Z_{F_\star}$ be the evidence \cref{eq:evid}. Then
	\begin{align}
		\mathsf P_{f_\star}\big(Z_{F_\star}<\tilde\Pi(\mathcal B_\star)\mathrm e^{-(2+t)n\varepsilon^2}\big)\le\mathrm e^{-t^2n\varepsilon^2/8}.\label{eq:evid:lower}
	\end{align}
Moreover, for every measurable set $\mathcal B$ of parameters and all $a,b>0$,
	\begin{align}\label{eq:evid:ratio}
		\mathsf P_{f_\star}\big(\tilde\Pi(\mathcal B\mid Y)>\mathrm e^{-a}\big)\le\mathsf P_{f_\star}\big(Z_{F_\star}<\mathrm e^{-b}\big)+\mathrm e^{a+b}\,\tilde\Pi(\mathcal B).
	\end{align}
\end{lemma}
\begin{proof}
Let $\tilde\Pi_{\mathcal B_\star}$ be the normalized restriction of $\tilde\Pi$ to $\mathcal B_\star$. By Jensen's inequality, as in the proof of Lemma~8.1 of \citet{GhosalGhoshvanderVaart2000}, we have
	\begin{align*}
		\log\int\frac{\mathsf p_F(Y)}{\mathsf p_{F_\star}(Y)}\,\mathrm d\tilde\Pi_{\mathcal B_\star}(f)\ge-2n\varepsilon^2+\Big\langle Y-F_\star,\int(F-F_\star)\,\mathrm d\tilde\Pi_{\mathcal B_\star}(f)\Big\rangle,
	\end{align*}
where the last term is normal under $\mathsf P_{f_\star}$ with mean zero and variance at most $4n\varepsilon^2$. Since $Z_{F_\star}$ is at least $\tilde\Pi(\mathcal B_\star)$ times the integral against $\tilde\Pi_{\mathcal B_\star}$, the event in the first claim implies that this term is less than $-tn\varepsilon^2$. By the Gaussian tail bound, this inequality holds with probability at most $\mathrm e^{-t^2n\varepsilon^2/8}$.

For the second claim, we have $\E_{f_\star}\sbr[0]{Z_{F_\star}(\mathcal B)}=\tilde\Pi(\mathcal B)$ by Fubini's theorem. If $Z_{F_\star}\ge\mathrm e^{-b}$ and $\tilde\Pi(\mathcal B\mid Y)=Z_{F_\star}(\mathcal B)/Z_{F_\star}>\mathrm e^{-a}$, then $Z_{F_\star}(\mathcal B)>\mathrm e^{-a-b}$, an event of probability at most $\mathrm e^{a+b}\tilde\Pi(\mathcal B)$ by Markov's inequality.
\end{proof}

\begin{proof}[Proof of \cref{thm:contr}]
\emph{Step 1: Prior mass.} The infimum $\varpi^\circ_n(s^*)$ is attained, because $\Theta^\circ_{s^*}$ is a finite union of compact sets and $\theta\mapsto\nrm{\check f_\theta-f_\star}$ is continuous. Let $g=\check f_{\theta^\circ}\in\F_{s^*}^\circ$ be a minimizer. By the minimality of $s^*$, its architecture has exactly $s^*$ parameters. Since $\varpi^\circ_n(s^*)\le\varepsilon_n$, the event
	\begin{align*}
		\{s=s^*,\ \nrm{\check f_\theta-g}\le\varepsilon_n/4,\ |z|_2\le\varepsilon_n/4\}
	\end{align*}
is contained in $\{\nrm{f-f_\star}\le2\varepsilon_n\}$, and hence
	\begin{align*}
		\Pi^+(\nrm{f-f_\star}\le2\varepsilon_n)\ge\pi^+(s^*)\,\Pi_{s^*}\del{\nrm{\check f_\theta-g}\le\varepsilon_n/4}\,\mathsf P\del{\chi^2_{J(s^*)}\le n\varepsilon_n^2/16}.
	\end{align*}
We bound the first factor by \ref{it:A1}, the second by \ref{it:A2} with $\varepsilon=\varepsilon_n/4\ge n^{-1}$, and the third by the small-ball bound
	\begin{align*}
		\mathsf P(\chi^2_J\le x)\ge\mathsf P(\chi^2_1\le x/J)^J\ge\del{0.48\min\{1,\sqrt{x/J}\}}^J,
	\end{align*}
where the second inequality uses $\mathsf P(\chi^2_1\le a^2)\ge0.48\min\{1,a\}$. Using $J(s^*)\le(\Upsilon+1)n\varepsilon_n^2$ and $s^*\log n\le n\varepsilon_n^2$, we obtain, for $n\ge\max\{8,2^{1/\bar\lambda}\}$ and every $f_\star$,
	\begin{align}\label{A:eq:priormass}
		\Pi^+(\nrm{f-f_\star}\le2\varepsilon_n)\ge\mathrm e^{-C_{\rm pm}n\varepsilon_n^2},\qquad C_{\rm pm}:=c_1+c_3+C_J+1,
	\end{align}
where $C_J$ depends only on $\Upsilon$.

\emph{Step 2: Sieve.} Let $K'\ge2(d+2)$ and $K_z>0$, and let
	\begin{align*}
		\mathcal B_n:=\bigcup_{s\le\bar S}\cbr{\check f_\theta+\Psi_{J(s)}z:\theta\in\Theta_s,\ |z|_2\le K_z\varepsilon_n},\qquad\bar S:=\lceil K'n\varepsilon_n^2/\log n\rceil.
	\end{align*}
A prior draw lies outside $\mathcal B_n$ only if $s>\bar S$, or $\theta\notin\Theta_{P(\mathfrak a)}$ (some bias exceeds $n$ in absolute value), or $s\le\bar S$ and $|z|_2>K_z\varepsilon_n$. We bound the prior probabilities of these three events by \ref{it:A1} at $S=\bar S$ (which applies since $\bar S\ge K'\ge2(d+2)$), by \ref{it:A4} and by \cref{A:eq:chernoff}, which implies $\mathsf P(\chi^2_m>xm)\le\mathrm e^{-xm/4}$ for $x\ge8$. Since $n\varepsilon_n^2\le(C_{\rm clip}^2+1)n$ by \cref{eq:epsbound} if $(d+3)\log n\le n$, we obtain
	\begin{align*}
		\Pi^+(\{f\notin\mathcal B_n\}\cup\{s>\bar S\})&\le2\mathrm e^{-c_2K'n\varepsilon_n^2}+n^{T_L+T_N+1}\mathrm e^{-n^2/(2\tau^2)}+\mathsf P\del{\chi^2_{J(\bar S)}>K_z^2n\varepsilon_n^2}\\
		&\le\mathrm e^{-(C_{\rm pm}+6)n\varepsilon_n^2}
	\end{align*}
for all sufficiently large $K'$, all sufficiently large $K_z$ given $K'$, and all $n\ge n_0$. By \ref{it:A3} and a volume bound for the Euclidean ball of radius $K_z\varepsilon_n$ in $\R^{J(\bar S)}$, the sieve satisfies
	\begin{align*}
		\log \mathcal N(\varepsilon_n,\mathcal B_n,\nrm{\cdot})\le\log\bar S+c_4\bar S\log n+J(\bar S)\log(1+4K_z)\le C_En\varepsilon_n^2
	\end{align*}
for some constant $C_E$.

\emph{Step 3: Conclusion.} Let $U:=\{\nrm{f-f_\star}>M\varepsilon_n\}$, let $\phi$ be the test of \cref{lem:tests} for $\mathcal B_n$ and $\varepsilon=\varepsilon_n$, and let $\Omega^{\rm evid}_n$ be the complement of the event in \cref{eq:evid:lower} with $\varepsilon=\varepsilon_n$ and $t=2$. On $\Omega^{\rm evid}_n$, by \cref{A:eq:priormass}, we have
	\begin{align*}
		Z_{F_\star}\ge\mathrm e^{-(C_{\rm pm}+4)n\varepsilon_n^2}.
	\end{align*} The event $U\cup\{s>\bar S\}$ is contained in $(U\cap\{f\in\mathcal B_n\})\cup\{f\notin\mathcal B_n\}\cup\{s>\bar S\}$. As in the proof of Theorem~2.1 of \citet{GhosalGhoshvanderVaart2000}, combining Fubini's theorem, \cref{lem:tests} and Step~2 then yields
	\begin{align*}
		\E_{f_\star}\sbr{\Pi^+(U\cup\{s>\bar S\}\mid Y)\mathbf 1_{\Omega^{\rm evid}_n}}&\le\E_{f_\star}\sbr{\phi}+\mathrm e^{(C_{\rm pm}+4)n\varepsilon_n^2}\Pi^+(\{f\notin\mathcal B_n\}\cup\{s>\bar S\})\\
		&\quad+\mathrm e^{(C_{\rm pm}+4-M^2/32)n\varepsilon_n^2}\le4\mathrm e^{-2n\varepsilon_n^2}
	\end{align*}
for $M^2\ge\max\{8(C_E+2),\,32(C_{\rm pm}+6)\}$. By Markov's inequality, and since $\mathsf P_{f_\star}((\Omega^{\rm evid}_n)^c)\le\mathrm e^{-n\varepsilon_n^2/2}$ and $n\varepsilon_n^2\ge\log n$, we obtain
	\begin{align*}
		\mathsf P_{f_\star}\big(\Pi^+(U\cup\{s>\bar S\}\mid Y)>\mathrm e^{-n\varepsilon_n^2}\big)\le4n^{-1}+n^{-1/2}\le5n^{-1/2},
	\end{align*}
which bounds the probability in the claim.
\end{proof}

The evidence bound and \cref{A:eq:priormass} also show that the posterior puts negligible mass on neural networks outside the sieve, as stated in \cref{sec:setting}. This bound enters the definition of the event of \cref{lem:omega}.

\begin{lemma}[Posterior mass outside the sieve]\label{lem:sievepost}
There is $n_0'\in\mathbb N$ such that, for every $n\ge n_0'$ and every $f_\star$ with $\nrm{f_\star}\le C_{\rm clip}$,
	\begin{align}
		\mathsf P_{f_\star}\Big(\Pi^+\Big(\theta\notin\bigcup\nolimits_s\Theta_s\ \Big|\ Y\Big)>\mathrm e^{-n^2/(4\tau^2)}\Big)\le\mathrm e^{-n\varepsilon_n(f_\star)^2/2}.
	\end{align}
\end{lemma}
\begin{proof}
Let $\mathcal O:=\{\theta\notin\bigcup_s\Theta_s\}$ and let $C_{\rm pm}$ be the constant in \cref{A:eq:priormass}. We take $n_0'\ge4$ so large that, for $n\ge n_0'$, \cref{A:eq:priormass} holds, $(d+3)\log n\le n$, and
	\begin{align*}
		\frac{n^2}{4\tau^2}\ge(C_{\rm pm}+6)(C_{\rm clip}^2+1)n+(T_L+T_N+1)\log n .
	\end{align*}
By the bound after \cref{eq:oracle} and by \cref{eq:epsbound}, we then have $\log n\le n\varepsilon_n^2\le(C_{\rm clip}^2+1)n$.

By \cref{eq:evid:lower} with $\varepsilon=\varepsilon_n$ and $t=3$, and by \cref{A:eq:priormass}, we have
	\begin{align*}
		Z_{F_\star}\ge\Pi^+(\nrm{f-f_\star}\le2\varepsilon_n)\mathrm e^{-5n\varepsilon_n^2}\ge\mathrm e^{-(C_{\rm pm}+5)n\varepsilon_n^2}
	\end{align*}
outside an event of $\mathsf P_{f_\star}$-probability at most $\mathrm e^{-9n\varepsilon_n^2/8}$. By \cref{eq:evid:ratio} with $a=n^2/(4\tau^2)$ and $b=(C_{\rm pm}+5)n\varepsilon_n^2$, and by \ref{it:A4}, we therefore have
	\begin{align*}
		\mathsf P_{f_\star}\del{\Pi^+(\mathcal O\mid Y)>\mathrm e^{-n^2/(4\tau^2)}}&\le\mathrm e^{-9n\varepsilon_n^2/8}+n^{T_L+T_N+1}\mathrm e^{-n^2/(4\tau^2)+(C_{\rm pm}+5)n\varepsilon_n^2}\\
		&\le\mathrm e^{-9n\varepsilon_n^2/8}+\mathrm e^{-n\varepsilon_n^2}\le\mathrm e^{-n\varepsilon_n^2/2},
	\end{align*}
where the second inequality follows from $n\varepsilon_n^2\le(C_{\rm clip}^2+1)n$ and the choice of $n_0'$, and the last from $n\varepsilon_n^2\ge\log n$ and $n\ge4$.
\end{proof}

\subsection{The perturbation}\label{A:app:head}

Recall the coordinates $z$ of the perturbation and their conditional distribution \cref{A:eq:zcoord}. Let
	\begin{align*}
		\Omega^{\rm noise}_n:=\cbr{|\Psi_{J(s)}^\top\epsilon|_2^2\le4nJ(s)\ \text{for all}\ s\in\mathbb N}.
	\end{align*}
We have $|\Psi_J^\top\epsilon|_2^2/n\sim\chi^2_J$, and $\mathsf P(\chi^2_J>4J)\le\mathrm e^{-0.8J}$ by \cref{A:eq:chernoff}. Whenever $\Upsilon\log n\le n$, a union bound over the values $J$ of $J(s)$ therefore gives
	\begin{align}\label{A:eq:En}
		\mathsf P((\Omega^{\rm noise}_n)^c)\le\sum_{J\ge \Upsilon\log n}\mathrm e^{-0.8J}\le2n^{-0.8\Upsilon}.
	\end{align}

\begin{lemma}[The perturbation cannot rescue low complexity]\label{lem:head}
Let $(s,\theta)$ satisfy $\theta\in\Theta_s$. Then, on $\Omega^{\rm noise}_n$,
	\begin{align}
		\Pi^+\Big(\nrm{f-f_\star}<\tfrac12\varpi_n(s)-3\sqrt{J(s)/n}\ \Big|\ s,\theta,Y\Big)\le\mathrm e^{-2J(s)}.
	\end{align}
\end{lemma}
\begin{proof}
Write $J:=J(s)$ and $m:=m_{s,\theta}$. By \cref{A:eq:zcoord}, we have
	\begin{align}\label{A:eq:decomp}
		f-f_\star=(I-\tfrac12Q_J)(\check f_\theta-f_\star)+\tfrac12Q_J\epsilon+\Psi_J(z-m).
	\end{align}
Since $\theta\in\Theta_s$, we have $\check f_\theta\in\F_s$, and the first term has norm at least $\frac12\nrm{\check f_\theta-f_\star}\ge\frac12\varpi_n(s)$, since $Q_J$ is a projection. On $\Omega^{\rm noise}_n$, the second term has norm at most $\sqrt{J/n}$. The third term has norm $|z-m|_2\le2\sqrt{J/n}$, except with conditional probability $\mathsf P(\chi^2_J>8J)\le\mathrm e^{-2J}$ by \cref{A:eq:chernoff}. The claim follows from the triangle inequality.
\end{proof}

The proofs of \cref{lem:complexity}, \cref{thm:corr} and~\cref{thm:main} work on an event on which the noise, the evidence and the posterior mass outside the sieve are controlled.

\begin{lemma}[Event of high probability]\label{lem:omega}
Let $M$ and $n_0$ be the constants of \cref{thm:contr} for $\Pi^+$, let $n_0'$ be the constant of \cref{lem:sievepost}, and let $C_{\rm pm}$ be that of \cref{A:eq:priormass}. There is a constant $K'>0$ such that, with $\bar S:=\lceil K'n\varepsilon_n^2/\log n\rceil$, $U:=\{\nrm{f-f_\star}>M\varepsilon_n\}$, $\mathcal O:=\{\theta\notin\bigcup_{s'}\Theta_{s'}\}$ and
	\begin{align}
		\Omega^+_n:=\Omega^{\rm noise}_n&\cap\cbr{Z_{F_\star}\ge\mathrm e^{-(C_{\rm pm}+4)n\varepsilon_n^2}}\nonumber\\
		&\cap\cbr{\Pi^+(U\cup\{s>\bar S\}\mid Y)\le\mathrm e^{-n\varepsilon_n^2}}\cap\cbr{\Pi^+(\mathcal O\mid Y)\le\mathrm e^{-n^2/(4\tau^2)}},\label{A:eq:Omegadef}
	\end{align}
we have, for all $n\ge\max\{n_0,n_0'\}$ with $\Upsilon\log n\le n$ and all $f_\star$ with $\|f_\star\|_\infty\le C_{\rm clip}$,
	\begin{align}\label{A:eq:Omega}
		\mathsf P_{f_\star}((\Omega^+_n)^c)\le6n^{-1/2}+2n^{-0.8\Upsilon}.
	\end{align}
\end{lemma}
\begin{proof}
Let $K'$ be the constant chosen in Step~2 of the proof of \cref{thm:contr}. In Step~3 of that proof, the event $\Omega^{\rm evid}_n$ is contained in the second event of \cref{A:eq:Omegadef} and has probability at least $1-n^{-1/2}$. By Markov's inequality, its intersection with the complement of the third event has probability at most $4n^{-1}$. By \cref{lem:sievepost} and $\mathrm e^{-n\varepsilon_n^2/2}\le n^{-1/2}$, the complement of the fourth event has probability at most $n^{-1/2}$, and by \cref{A:eq:En}, we have $\mathsf P((\Omega^{\rm noise}_n)^c)\le2n^{-0.8\Upsilon}$. The union bound gives \cref{A:eq:Omega}.
\end{proof}

\begin{lemma}[Center and credible radius]\label{lem:centre}
Let $\alpha\in(0,1)$, let $M$, $n_0$, $n_0'$, $C_{\rm pm}$ and $\Omega^+_n$ be as in \cref{lem:omega}, and put $C_F:=16+4(C_{\rm pm}+4)(C_{\rm clip}^2+1)$. Then, for all $n\ge\max\{4,n_0,n_0',\alpha^{-1},\mathrm e^{C_F/M^2}\}$ and all $f_\star$ with $\|f_\star\|_\infty\le C_{\rm clip}$, on $\Omega^+_n$,
	\begin{align}\label{A:eq:centre}
		\nrm{\hat f^+-f_\star}\le\E_{\Pi^+}\sbr{\nrm{f-f_\star}\mid Y}\le2M\varepsilon_n,\qquad\mathsf r^+_\alpha\le3M\varepsilon_n.
	\end{align}
\end{lemma}
\begin{proof}
We have $|\epsilon|_2\le2\sqrt n$ on $\Omega^{\rm noise}_n$, because $J(s)=n$ for large $s$ and $|\Psi^\top\epsilon|_2^2=n|\epsilon|_2^2$. Since $Y=F_\star+\epsilon$ and $\langle\epsilon,F-F_\star\rangle\le|\epsilon|_2^2+\frac14|F-F_\star|_2^2$, we have
	\begin{align*}
		\frac n4\nrm{f-f_\star}^2+\log\frac{\mathsf p_F(Y)}{\mathsf p_{F_\star}(Y)}=\langle\epsilon,F-F_\star\rangle-\tfrac14|F-F_\star|_2^2\le|\epsilon|_2^2.
	\end{align*}
Taking exponentials, integrating against the prior and dividing by $Z_{F_\star}$, we apply Jensen's inequality to obtain
	\begin{align*}
		\frac n4\E_{\Pi^+}\sbr{\nrm{f-f_\star}^2\mid Y}\le\log\E_{\Pi^+}\sbr{\mathrm e^{n\nrm{f-f_\star}^2/4}\mid Y}\le|\epsilon|_2^2-\log Z_{F_\star}.
	\end{align*}
On $\Omega^+_n$, by \cref{eq:epsbound},
	\begin{align*}
		|\epsilon|_2^2\le4n,\qquad-\log Z_{F_\star}\le(C_{\rm pm}+4)n\varepsilon_n^2\le(C_{\rm pm}+4)(C_{\rm clip}^2+1)n,
	\end{align*}
and hence $\E_{\Pi^+}\sbr[0]{\nrm{f-f_\star}^2\mid Y}\le C_F$. By the Cauchy--Schwarz inequality and $\Pi^+(U\mid Y)\le\mathrm e^{-n\varepsilon_n^2}$, we have
	\begin{align*}
		\nrm{\hat f^+-f_\star}\le\E_{\Pi^+}\sbr{\nrm{f-f_\star}\mid Y}\le M\varepsilon_n+C_F^{1/2}\mathrm e^{-n\varepsilon_n^2/2}\le2M\varepsilon_n,
	\end{align*}
where the last inequality uses $\mathrm e^{-n\varepsilon_n^2/2}\le n^{-1/2}$, $\varepsilon_n\ge\sqrt{\log n/n}$ and $\log n\ge C_F/M^2$. Since $\nrm{f-\hat f^+}\le3M\varepsilon_n$ on $U^c$ and $n\ge\alpha^{-1}$, we have
	\begin{align*}
		\Pi^+\del{\nrm{f-\hat f^+}\le3M\varepsilon_n\mid Y}\ge1-\mathrm e^{-n\varepsilon_n^2}\ge1-n^{-1}\ge1-\alpha,
	\end{align*}
and therefore $\mathsf r^+_\alpha\le3M\varepsilon_n$.
\end{proof}

\begin{remark}[Results for the network-only prior]\label{A:rem:variants}
By \cref{A:rem:netprior}, \cref{lem:A} holds for the prior $\Pi$. The proofs of \cref{thm:contr} and \cref{lem:omega,lem:centre} therefore apply to $\Pi$ with the perturbation terms removed, that is, with $J(s)$ replaced by $0$ in Steps~1 and~2 of the proof of \cref{thm:contr}, and so does that of \cref{lem:sievepost}, which uses only \ref{it:A1}, \ref{it:A2}, \ref{it:A4} and the evidence bound. For $\Pi$, let $\Omega_n$ be the event \cref{A:eq:Omegadef} with $\Pi$ in place of $\Pi^+$ and with $\{|\epsilon|_2\le2\sqrt n\}$ in place of $\Omega^{\rm noise}_n$. Since $|\epsilon|_2^2\sim\chi^2_n$ and $\mathsf P(\chi^2_n>4n)\le\mathrm e^{-0.8n}\le n^{-1/2}$ by \cref{A:eq:chernoff}, the proof of \cref{lem:omega} gives, for all $n\ge\max\{n_0,n_0'\}$ and all $f_\star$ with $\|f_\star\|_\infty\le C_{\rm clip}$,
	\begin{align}\label{A:eq:OmegaPi}
		\mathsf P_{f_\star}(\Omega_n^c)\le7n^{-1/2}.
	\end{align}
On $\Omega_n$, the bounds of \cref{lem:centre} hold with $\hat f$, $\Pi$ and $\mathsf r_\alpha$ in place of $\hat f^+$, $\Pi^+$ and $\mathsf r^+_\alpha$. Since \cref{thm:contr} remains valid when $M$ is increased, one constant $M$ serves both priors.
\end{remark}

\subsection{Proof of \cref{lem:complexity}}\label{A:app:complexity}

\begin{proof}[Proof of \cref{lem:complexity}]
We first consider $\Pi^+$. Let $n_0$, $n_0'$, $U$, $\mathcal O$ and $\Omega^+_n$ be as in \cref{lem:omega}, and let $R^\dagger\ge4\Upsilon$ and $f_\star\in\mathcal F^{\rm sep}_{R^\dagger}$. Let $1\le s\le s^*/R^\dagger$. Then $\varpi_n(s)\ge2(M+3)\varepsilon_n$. Since $J(s)\le \Upsilon s\log n+1$, $R^\dagger\ge4\Upsilon$, $s^*\log n/n\le\varepsilon_n^2$, $n^{-1}\le\varepsilon_n^2/\log n$ and $n\ge4$, we have
	\begin{align*}
		J(s)/n\le \Upsilon s^*\log n/(nR^\dagger)+n^{-1}\le\del{\tfrac14+1/\log n}\varepsilon_n^2<\varepsilon_n^2.
	\end{align*}
On $\Omega^{\rm noise}_n$, for every $\theta\in\Theta_s$, \cref{lem:head} then gives
	\begin{align*}
		\nrm{f-f_\star}\ge\tfrac12\varpi_n(s)-3\sqrt{J(s)/n}>(M+3)\varepsilon_n-3\varepsilon_n=M\varepsilon_n,
	\end{align*}
outside an event of conditional probability at most $\mathrm e^{-2J(s)}\le\mathrm e^{-2J(1)}\le n^{-2\Upsilon}$, where the last inequality uses $\Upsilon\log n\le n$. Thus $\Pi^+(s\le s^*/R^\dagger\mid Y)\le\Pi^+(U\mid Y)+n^{-2\Upsilon}+\Pi^+(\mathcal O\mid Y)$ on $\Omega^{\rm noise}_n$, and on $\Omega^+_n$ we obtain
	\begin{align}\label{A:eq:lowcomp}
		\Pi^+(s\le s^*/R^\dagger\mid Y)\le\mathrm e^{-n\varepsilon_n^2}+n^{-2\Upsilon}+\mathrm e^{-n^2/(4\tau^2)}\le n^{-1}+n^{-2\Upsilon}+\mathrm e^{-n^2/(4\tau^2)}.
	\end{align}
Under $\Pi$, a draw is $f=\check f_\theta$, so that every $\theta\in\Theta_s$ with $s\le s^*/R^\dagger$ satisfies $\nrm{f-f_\star}\ge\varpi_n(s)>M\varepsilon_n$. Hence $\{s\le s^*/R^\dagger\}\subseteq U\cup\mathcal O$, and on the event $\Omega_n$ of \cref{A:rem:variants}, we have
	\begin{align}\label{A:eq:lowcompPi}
		\Pi(s\le s^*/R^\dagger\mid Y)\le\mathrm e^{-n\varepsilon_n^2}+\mathrm e^{-n^2/(4\tau^2)}.
	\end{align}
For $n\ge\max\{n_0,n_0'\}$ with $n\ge4\tau^2(C_{\rm clip}^2+1)$, the right-hand side is at most $2\mathrm e^{-n\varepsilon_n^2}$, since $\varepsilon_n^2\le C_{\rm clip}^2+1$ by \cref{eq:epsbound}. By \cref{A:eq:OmegaPi}, this event has probability at least $1-7n^{-1/2}$, uniformly over $R^\dagger\ge4\Upsilon$ and $f_\star\in\mathcal F^{\rm sep}_{R^\dagger}$.
\end{proof}

\subsection{Proof of \cref{thm:corr}}\label{A:app:corr}

\begin{proof}[Proof of \cref{thm:corr}]
Let $n_0$, $n_0'$, $C_{\rm pm}$, $U$, $\mathcal O$, $\bar S$, $K'$ and $\Omega_n$ be those of \cref{A:rem:variants} for the prior $\Pi$, and let $C_F$ be as in \cref{lem:centre}. Let $n_1\ge\max\{4,n_0,n_0',\alpha^{-1},\mathrm e^{C_F/M^2}\}$ be such that $n^{-1}+\mathrm e^{-n^2/(4\tau^2)}\le\frac12$ for all $n\ge n_1$. Fix $n\ge n_1$, $\bar\Lambda\ge4\Upsilon$ and $f_\star$ with $\|f_\star\|_\infty\le C_{\rm clip}$. By \cref{A:eq:OmegaPi}, we have $\mathsf P_{f_\star}(\Omega_n^c)\le7n^{-1/2}$, and we work on $\Omega_n$ in the following steps. Step~1 uses only the bound on $\|f_\star\|_\infty$, and Steps~2 and~3 additionally assume that $f_\star\in\mathcal F^{\rm CP}_n(\bar\Lambda)$.

\emph{Step 1: Center and size.} By \cref{lem:centre}, which applies to $\Pi$ by \cref{A:rem:variants}, we have
	\begin{align*}
		\nrm{\hat f-f_\star}\le\E_\Pi\sbr{\nrm{f-f_\star}\mid Y}\le2M\varepsilon_n,\qquad\mathsf r_\alpha\le3M\varepsilon_n.
	\end{align*}
Since $\bar S\le K'n\varepsilon_n^2/\log n+1$ and $\log n/n\le\varepsilon_n^2$, we have
	\begin{align}\label{A:eq:Jbound}
		J(s)/n\le(\Upsilon\bar S\log n+1)/n\le(\Upsilon(K'+1)+1)\varepsilon_n^2\qquad\text{for }s\le\bar S,
	\end{align}
and $J(s)/n\le1$ for all $s$. Since $\Pi(s>\bar S\mid Y)\le\mathrm e^{-n\varepsilon_n^2}\le n^{-1}\le\varepsilon_n^2$, it follows that
	\begin{align*}
		\frac{\E_\Pi\sbr{J(s)\mid Y}}{2n}\le\frac{\Upsilon(K'+1)+2}{2}\,\varepsilon_n^2,
	\end{align*}
and hence $\mathsf r^\sharp_\alpha\le M^\sharp\varepsilon_n$ with $M^\sharp:=\del[0]{9M^2+\tfrac12\Upsilon(K'+1)+1}^{1/2}$.

\emph{Step 2: Lower bound on the radius.} Let $(R_n,\Lambda_n)$ be a profile and a balance constant of $f_\star$ with $\bar R_n\Lambda_n\le\bar\Lambda$, and put $s_{\rm cut}:=\lfloor s^*/\bar R_n\rfloor+1$ and $\delta_{\rm cut}^2:=J(s_{\rm cut})/(4n)$. From \cref{eq:J} we have $J(s_{\rm cut})\ge\min\{n,\Upsilon s_{\rm cut}\log n\}$, and since $s_{\rm cut}>s^*/\bar R_n$, \cref{eq:cp:balance} gives
	\begin{align*}
		\delta_{\rm cut}^2&\ge\tfrac14\min\{1,\Upsilon s_{\rm cut}\log n/n\},\\
		\Upsilon s_{\rm cut}\log n/n&\ge\frac{\Upsilon}{\bar R_n}s^*\log n/n\ge\frac{\Upsilon}{\bar R_n\Lambda_n}\varepsilon_n^2\ge4\kappa(\bar\Lambda)^2\varepsilon_n^2,
	\end{align*}
where the last inequality holds because $\bar R_n\Lambda_n\le\bar\Lambda$ and $\kappa(\bar\Lambda)^2$ is at most the first term in its definition. By \cref{eq:epsbound}, we have $\varepsilon_n^2\le C_{\rm clip}^2+1$, since $n\ge n_0'$. Together with $\kappa(\bar\Lambda)^2\le1/(4(C_{\rm clip}^2+1))$, this implies $4\kappa(\bar\Lambda)^2\varepsilon_n^2\le1$, and hence
	\begin{align*}
		\delta_{\rm cut}^2\ge\frac14\min\{1,4\kappa(\bar\Lambda)^2\varepsilon_n^2\}=\kappa(\bar\Lambda)^2\varepsilon_n^2.
	\end{align*}
By \cref{eq:cp:sep} at level $2(M+3)$, we have $f_\star\in\mathcal F^{\rm sep}_{\bar R_n}$. Since $\{s<s_{\rm cut}\}=\{s\le s^*/\bar R_n\}$, \cref{A:eq:lowcompPi} with $R^\dagger=\bar R_n$ gives
	\begin{align*}
		\Pi(s<s_{\rm cut}\mid Y)\le\mathrm e^{-n\varepsilon_n^2}+\mathrm e^{-n^2/(4\tau^2)}\le n^{-1}+\mathrm e^{-n^2/(4\tau^2)}\le\tfrac12.
	\end{align*}
Since $J$ is nondecreasing, we have $\E_\Pi\sbr[0]{J(s)\mid Y}\ge J(s_{\rm cut})\,\Pi(s\ge s_{\rm cut}\mid Y)\ge\frac12J(s_{\rm cut})$, and therefore
	\begin{align*}
		(\mathsf r^\sharp_\alpha)^2\ge\frac{\E_\Pi\sbr{J(s)\mid Y}}{2n}\ge\frac{J(s_{\rm cut})}{4n}=\delta_{\rm cut}^2\ge\kappa(\bar\Lambda)^2\varepsilon_n^2.
	\end{align*}

\emph{Step 3: Coverage.} By Steps~1 and~2, we have $\nrm{\hat f-f_\star}\le2M\varepsilon_n=B(\bar\Lambda)\kappa(\bar\Lambda)\varepsilon_n\le B(\bar\Lambda)\mathsf r^\sharp_\alpha$. Thus the event in \cref{eq:corr:cov} contains $\Omega_n$ for every $f_\star\in\mathcal F^{\rm CP}_n(\bar\Lambda)$, and the event in \cref{eq:corr:size} contains $\Omega_n$ for every $f_\star$ with $\|f_\star\|_\infty\le C_{\rm clip}$. Neither $n_1$ nor $M^\sharp$ depends on $\bar\Lambda$ or on the profiles.
\end{proof}

\begin{proof}[Proof of \cref{eq:FCP:ssep}]
If $f_\star\in\mathrm{CP}(R_n,\Lambda_n)$ with $\bar R_n\Lambda_n\le\bar\Lambda$, then the separation part at level $2(M+3)$ gives $s^{\rm sep}>s^*/R_n(2(M+3))$, and with the balance part we obtain
	\begin{align*}
		\varepsilon_n^2\le\Lambda_n\,\frac{s^*\log n}n<\bar\Lambda\,\frac{s^{\rm sep}\log n}n,\qquad4\Upsilon\varepsilon_n^2\le4\Upsilon\Lambda_n\,\frac{s^*\log n}n\le\bar\Lambda\,\frac{s^*\log n}n.
	\end{align*}
Conversely, a function in the set on the right of \cref{eq:FCP:ssep} satisfies $\mathrm{CP}(R_n,\Lambda_n)$ with $\Lambda_n:=\varepsilon_n^2/(s^*\log n/n)$, $R_n(2(M+3)):=\bar\Lambda/\Lambda_n$ and $R_n(\iota):=s^*+1$ at the other levels, and then $\bar R_n\Lambda_n\le\bar\Lambda$.
\end{proof}

\subsection{Proof of \cref{cor:generic}}\label{A:app:genericcor}

\begin{proof}[Proof of \cref{cor:generic}]
By \cref{thm:generic}, for $n\ge n_1$, every $f_\star$ in the set of \cref{eq:gen:prob} satisfies $\mathrm{MR}(\beta_-/d;c_\varpi,C_{\rm mr};\log n)$ and $\|f_\star\|_\infty\le C_{\rm clip}$. For $n\ge\max\{n_1,n_3\}$, it follows from \cref{eq:mr:incl} that these truths lie in $\mathcal F^{\rm CP}_n(\bar\Lambda)$ with $\bar\Lambda:=\bar\Lambda^{\rm MR}(\beta_-/d,c_\varpi,C_{\rm mr})$, where $\bar\Lambda$ and $n_3$ are common to all $\beta$ satisfying \cref{A:smooth}. By \cref{lem:tomr} with $r=\beta/d$, they also satisfy \cref{eq:tomr:rate}. Let $n_1^{\rm main}$ be the threshold of \cref{thm:corr}, set $n_1':=\max\{n_1,n_3,n_1^{\rm main}\}$, and put
	\begin{align}\label{eq:gen:cC}
		c:=\frac{\kappa(\bar\Lambda)}2\inf_\beta\Big(\frac{c_\varpi}{\sqrt3C_{\rm mr}}\Big)^{d/(2\beta)}C_{\rm mr}^{d/(2\beta+d)},\qquad C:=\sqrt3\,M^\sharp\sup_\beta C_{\rm mr}^{d/(2\beta+d)},
	\end{align}
where the infimum and the supremum are taken over all $\beta$ that satisfy \cref{A:smooth}. By \cref{eq:corr:cov,eq:corr:size}, the union bound and \cref{eq:tomr:rate}, the event in the claim has probability at least $1-14n^{-1/2}$ for every such truth and all $n\ge n_1'$. For the credible balls under $\Pi^+$, the same argument applies with \cref{eq:main:cov,eq:main:size}, the threshold of \cref{thm:main}, $3M$ in place of $M^\sharp$ and the probability $1-16n^{-\min\{1/2,\,0.8\Upsilon\}}$.
\end{proof}

\subsection{Proofs of \cref{thm:rd} and \cref{cor:rd}}\label{A:app:rd}

\begin{lemma}[Norm comparison over neural networks]\label{lem:normcomp}
Let $X_1,\dots,X_n$ be i.i.d.\ with distribution $\mathsf P_X$, let $\|f_\star\|_\infty\le C_{\rm clip}$, and let $C_X$ be the constant of \cref{eq:rd:const}. Then, for every $n\ge2$,
	\begin{align}\label{eq:normcomp}
		\mathsf P\Big(\nrm{f-f_\star}^2\ge\tfrac18\|f-f_\star\|_{\mathcal L^2(\mathsf P_X)}^2-C_X\,\frac{s\log n}{n}\ \text{ for all }s\ge1\text{ and }f\in\F_s\Big)\ge1-2n^{-2}.
	\end{align}
Moreover, for every fixed function $g$ with $\|g\|_\infty\le C_{\rm clip}$ and every $u>0$,
	\begin{align}\label{eq:normcomp:one}
		\mathsf P\del{\nrm{g-f_\star}^2\ge\tfrac32\|g-f_\star\|_{\mathcal L^2(\mathsf P_X)}^2+u}\le\exp\cbr{-\frac{3nu}{56C_{\rm clip}^2}}.
	\end{align}
\end{lemma}

\begin{proof}
Let $h$ be a fixed function with $\|h\|_\infty\le b:=2C_{\rm clip}$. The variables $h(X_i)^2$ are independent, lie in $[0,b^2]$, and have mean $\|h\|_{\mathcal L^2(\mathsf P_X)}^2$ and variance at most $b^2\|h\|_{\mathcal L^2(\mathsf P_X)}^2$. Let $u>0$ and $t:=\frac12\|h\|_{\mathcal L^2(\mathsf P_X)}^2+u$. Since $\|h\|_{\mathcal L^2(\mathsf P_X)}^2\le2t$, Bernstein's inequality gives
	\begin{align*}
		\mathsf P\del{\nrm h^2\le\tfrac12\|h\|_{\mathcal L^2(\mathsf P_X)}^2-u}&\le\exp\cbr{-\frac{nt^2}{2b^2\|h\|_{\mathcal L^2(\mathsf P_X)}^2+\frac23b^2t}}\\
		&\le\exp\cbr{-\frac{3nt}{14b^2}}\le\exp\cbr{-\frac{3nu}{14b^2}},
	\end{align*}
and the same bound for $\mathsf P\del[0]{\nrm h^2\ge\tfrac32\|h\|_{\mathcal L^2(\mathsf P_X)}^2+u}$. With $h=g-f_\star$, the second bound is \cref{eq:normcomp:one}.

By \ref{it:A3} at $\varepsilon=n^{-1}$, for every $s$ there is a set $\mathcal N_s\subseteq\F_s$ with $|\mathcal N_s|\le n^{c_4s}$ such that every $f\in\F_s$ satisfies $\|f-f'\|_\infty\le n^{-1}$ for some $f'\in\mathcal N_s$. We apply the first bound to $h=f'-f_\star$ for every $f'\in\mathcal N_s$, with $u=u_s:=\frac{14}3b^2(c_4+2)s\log n/n$, so that the bound is $n^{-(c_4+2)s}$. By a union bound over $f'\in\mathcal N_s$ and $s\ge1$, the event that
	\begin{align*}
		\nrm{f'-f_\star}^2\ge\tfrac12\|f'-f_\star\|_{\mathcal L^2(\mathsf P_X)}^2-u_s\qquad\text{for all }s\ge1\text{ and }f'\in\mathcal N_s
	\end{align*}
has probability at least $1-\sum_{s\ge1}n^{-2s}\ge1-2n^{-2}$. On this event, let $f\in\F_s$ and $f'\in\mathcal N_s$ with $\|f-f'\|_\infty\le n^{-1}$. Since $(x-y)^2\ge\frac12x^2-y^2$ for real $x$ and $y$, we have
	\begin{align*}
		\nrm{f-f_\star}^2&\ge\tfrac12\nrm{f'-f_\star}^2-n^{-2}\ge\tfrac14\|f'-f_\star\|_{\mathcal L^2(\mathsf P_X)}^2-\tfrac12u_s-n^{-2}\\
		&\ge\tfrac18\|f-f_\star\|_{\mathcal L^2(\mathsf P_X)}^2-\tfrac12u_s-\tfrac54n^{-2}.
	\end{align*}
The claim follows, because $\frac12u_s=\frac{28}3C_{\rm clip}^2(c_4+2)s\log n/n$ and $\frac54n^{-2}\le\log n/n$ for $n\ge2$.
\end{proof}

\begin{proof}[Proof of \cref{thm:rd}]
The constants of \cref{A:rem:variants} for the prior $\Pi$ and of the proof of \cref{thm:corr} do not depend on the design points, since \cref{lem:A} is stated in the sup norm, and \cref{A:eq:OmegaPi} holds for every choice of the design points. Let $n_0$, $n_0'$, $K'$, $U$, $\mathcal O$, $\bar S$, $\Omega_n$ and $M^\sharp$ be as in that proof, where $U$, $\bar S$ and $\Omega_n$ are defined with the empirical norm and the empirical oracle rate $\varepsilon_n=\varepsilon_n(f_\star)$, and put
	\begin{align*}
		C_{\rm or}^2:=\tfrac32+\tfrac{112}3C_{\rm clip}^2,\qquad C_{\rm ctr}:=\del{8M^2+8C_X(K'+1)}^{1/2}+1,
	\end{align*}
$C_{\rm cov}:=C_{\rm or}C_{\rm ctr}$ and $M^X:=C_{\rm or}M^\sharp$, so that $\iota_0^2=8(M^2C_{\rm or}^2+2)$ in \cref{eq:rd:const}. Let $n_1$ be at least the threshold of \cref{thm:corr} and such that $2C_{\rm clip}\del[0]{n^{-1}+\mathrm e^{-n^2/(4\tau^2)}}\le n^{-1/2}$ for all $n\ge n_1$. Fix $n\ge n_1$, $\bar\Lambda\ge\max\{4\Upsilon,C_X\}$ and $f_\star$ with $\|f_\star\|_\infty\le C_{\rm clip}$, and write $\varepsilon^X_n$ and $s^X$ for $\varepsilon^X_n(f_\star)$ and $s^X(f_\star)$.

\emph{Step 1: Design event.} As in Step~1 of the proof of \cref{thm:contr}, there is $g\in\F^\circ_{s^X}$ with $\|g-f_\star\|_{\mathcal L^2(\mathsf P_X)}=\varpi^{\circ,X}_n(s^X)$. Let $\Omega^X_n$ be the intersection of the event in \cref{eq:normcomp} with $\{\nrm{g-f_\star}^2<\frac32\|g-f_\star\|_{\mathcal L^2(\mathsf P_X)}^2+\frac{112}3C_{\rm clip}^2\log n/n\}$. By \cref{lem:normcomp}, with $u=\frac{112}3C_{\rm clip}^2\log n/n$ in \cref{eq:normcomp:one}, we have $\mathsf P((\Omega^X_n)^c)\le3n^{-2}$. Since $g\in\F^\circ_{s^X}$ and $\log n/n\le(\varepsilon^X_n)^2$, on $\Omega^X_n$ we have
	\begin{align}\label{eq:rd:oracle}
		\varepsilon_n^2\le\nrm{g-f_\star}^2+\frac{s^X\log n}{n}\le\tfrac32(\varepsilon^X_n)^2+\tfrac{112}3C_{\rm clip}^2\frac{\log n}{n}\le C_{\rm or}^2(\varepsilon^X_n)^2.
	\end{align}
Since the errors are independent of the design points, given the design points $\Omega_n$ has probability at least $1-7n^{-1/2}$ by \cref{A:eq:OmegaPi}. Hence $\Omega^X_n\cap\Omega_n$ has probability at least $1-10n^{-1/2}$, and we work on this event.

\emph{Step 2: Size and center.} By Step~1 of the proof of \cref{thm:corr} and \cref{eq:rd:oracle}, we have $\mathsf r^\sharp_\alpha\le M^\sharp\varepsilon_n\le M^X\varepsilon^X_n$, which proves \cref{eq:rd:size}. Let $\mathcal K:=U^c\cap\{s\le\bar S\}\cap\mathcal O^c$. On $\mathcal K$, we have $f=\check f_\theta\in\F_s$ with $s\le\bar S$ and $\nrm{f-f_\star}\le M\varepsilon_n$, and the inequality in \cref{eq:normcomp} and $\bar S\log n/n\le(K'+1)\varepsilon_n^2$ give
	\begin{align*}
		\|f-f_\star\|_{\mathcal L^2(\mathsf P_X)}^2\le8\nrm{f-f_\star}^2+8C_X\frac{s\log n}{n}\le\del{8M^2+8C_X(K'+1)}\varepsilon_n^2.
	\end{align*}
Outside $\mathcal K$, we have $\|f-f_\star\|_{\mathcal L^2(\mathsf P_X)}\le2C_{\rm clip}$, and $\Pi(\mathcal K^c\mid Y)\le\mathrm e^{-n\varepsilon_n^2}+\mathrm e^{-n^2/(4\tau^2)}\le n^{-1}+\mathrm e^{-n^2/(4\tau^2)}$ on $\Omega_n$. Since $\hat f(x)=\E_\Pi\sbr[0]{\check f_\theta(x)\mid Y}$ for $x\in[0,1]^d$ and $\varepsilon_n\ge n^{-1/2}$, Minkowski's inequality, the choice of $n_1$ and \cref{eq:rd:oracle} give
	\begin{align}\label{eq:rd:centre}
		\|\hat f-f_\star\|_{\mathcal L^2(\mathsf P_X)}\le\E_\Pi\sbr{\|f-f_\star\|_{\mathcal L^2(\mathsf P_X)}\mid Y}\le C_{\rm ctr}\varepsilon_n\le C_{\rm or}C_{\rm ctr}\,\varepsilon^X_n.
	\end{align}

\emph{Step 3: Lower bound on the radius.} Let $f_\star\in\mathcal F^{{\rm CP},X}_n(\bar\Lambda)$, let $(R_n,\Lambda_n)$ be a profile and a balance constant with $f_\star\in\mathrm{CP}^X(R_n,\Lambda_n)$ and $\bar R^X_n\Lambda_n\le\bar\Lambda$, and put $s_{\rm cut}:=\lfloor s^X/\bar R^X_n\rfloor+1$ and $\delta_{\rm cut}^2:=J(s_{\rm cut})/(4n)$. The computation in Step~2 of the proof of \cref{thm:corr} uses only the balance part, $s_{\rm cut}>s^*/\bar R_n$ and \cref{eq:epsbound}, which holds for the $\mathcal L^2(\mathsf P_X)$-norm as well. With the $\mathcal L^2(\mathsf P_X)$ quantities, it gives $\delta_{\rm cut}^2\ge\kappa(\bar\Lambda)^2(\varepsilon^X_n)^2$. Let $s\le s^X/\bar R^X_n$ and $\theta\in\Theta_s$. Then $s\le s^X/R_n(\iota_0)$. By the separation part and since $\bar R^X_n\ge C_X$, we have
	\begin{align*}
		\|\check f_\theta-f_\star\|_{\mathcal L^2(\mathsf P_X)}\ge\varpi^X_n(s)\ge\iota_0\varepsilon^X_n,\qquad C_X\frac{s\log n}n\le\frac{s^X\log n}n\le(\varepsilon^X_n)^2.
	\end{align*}
By the inequality in \cref{eq:normcomp}, the definition of $\iota_0$ and \cref{eq:rd:oracle}, we obtain
	\begin{align*}
		\nrm{\check f_\theta-f_\star}^2\ge\del{\tfrac18\iota_0^2-1}(\varepsilon^X_n)^2=\del{M^2C_{\rm or}^2+1}(\varepsilon^X_n)^2>M^2\varepsilon_n^2.
	\end{align*}
Hence $\{s<s_{\rm cut}\}\subseteq U\cup\mathcal O$, and, as in Step~2 of the proof of \cref{thm:corr}, it follows that
	\begin{align*}
		\Pi(s<s_{\rm cut}\mid Y)\le\tfrac12,\qquad(\mathsf r^\sharp_\alpha)^2\ge\frac{J(s_{\rm cut})}{4n}=\delta_{\rm cut}^2\ge\kappa(\bar\Lambda)^2(\varepsilon^X_n)^2.
	\end{align*}

\emph{Step 4: Coverage.} By \cref{eq:rd:centre} and Step~3, we have $\|\hat f-f_\star\|_{\mathcal L^2(\mathsf P_X)}\le C_{\rm or}C_{\rm ctr}\,\varepsilon^X_n\le B^X(\bar\Lambda)\mathsf r^\sharp_\alpha$. Thus the event in \cref{eq:rd:cov} contains $\Omega^X_n\cap\Omega_n$. None of the constants depends on $\mathsf P_X$, on $\bar\Lambda$ or on the profiles.
\end{proof}

\begin{lemma}[Small-ball probability in $\mathcal L^2(\mathsf P_X)$]\label{lem:smallballpop}
Let $\mu$ be the distribution of \cref{eq:random} for some $\beta\in[\beta_-,\beta_+]$. Suppose that $\mathsf P_X$ has a density that is at least $p_{\min}>0$ on $[0,1]^d$, and let $C^X_{\rm sb}:=2^\beta\cdot2.07\,\mathrm e/\sqrt{p_{\min}}$. Then for every fixed $h\in \mathcal L^2([0,1]^d)$ and every $t>0$ with $C^X_{\rm sb}t\le1$,
	\begin{align}
		\mu\del{\|f_\star-h\|_{\mathcal L^2(\mathsf P_X)}\le t}\le\exp\{-(C^X_{\rm sb}t)^{-d/\beta}\}.
	\end{align}
\end{lemma}

\begin{proof}
Let $j$ be the largest level with $2^{-j\beta}\ge2.07\,\mathrm e\,t/\sqrt{p_{\min}}$, so that $|\mathcal I_j|\ge2^{jd}\ge(C^X_{\rm sb}t)^{-d/\beta}$ by the maximality of $j$. Let $a:=2^{-j(\beta+d/2)}$, $u_j:=(u_{j\nu})_{\nu\in\mathcal I_j}$ and $v:=(\langle h,\psi_{j\nu}\rangle_{\mathcal L^2([0,1]^d)})_{\nu\in\mathcal I_j}$. Since the density of $\mathsf P_X$ is at least $p_{\min}$ and the wavelets are orthonormal in $\mathcal L^2([0,1]^d)$, we have
	\begin{align*}
		\|f_\star-h\|_{\mathcal L^2(\mathsf P_X)}\ge\sqrt{p_{\min}}\,\|f_\star-h\|_{\mathcal L^2([0,1]^d)}\ge\sqrt{p_{\min}}\,|au_j-v|_2,
	\end{align*}
where $v$ does not depend on $f_\star$. The vector $u_j$ has density at most $2^{-|\mathcal I_j|}$, and the volume bound in the proof of \cref{lem:smallball}, with $p_{\min}$ in place of $c_D$, gives $\mu\del[0]{|au_j-v|_2\le t/\sqrt{p_{\min}}}\le\mathrm e^{-|\mathcal I_j|}\le\exp\{-(C^X_{\rm sb}t)^{-d/\beta}\}$.
\end{proof}

\begin{proof}[Proof of \cref{cor:rd}]
\emph{Step 1: Two-sided bounds.} We follow the proof of \cref{thm:generic} with the $\mathcal L^2(\mathsf P_X)$-norm. The upper bound holds because the approximants of \cref{lem:approx} are close to $f_\star$ in the sup norm. The proof of \cref{prop:count} uses the norm only through $\nrm{\cdot}\le\|\cdot\|_\infty$, so that \cref{eq:count} holds for $\varpi^X_n$ and $\|\cdot\|_{\mathcal L^2(\mathsf P_X)}$. With \cref{lem:smallballpop} in place of \cref{lem:smallball}, Step~2 of the proof of \cref{thm:generic} applies with $c_\varpi:=(2C^X_{\rm sb})^{-1}(2c_4)^{-\beta/d}$ and $c_{\rm win}:=\min\{\frac12,c_\varpi^{d/\beta}\}$, since the second condition of \cref{lem:smallball} is no longer needed. \Cref{lem:tomr} and \cref{prop:mr} use the approximation errors only through \cref{eq:oracle}, \cref{eq:epsbound} and their two-sided bounds, and they hold for the $\mathcal L^2(\mathsf P_X)$ quantities with the same constants. As in Steps~3 and~4 of the proof of \cref{thm:generic}, there are therefore constants $c_\varpi\le C_\varpi$, $c_{\rm win}$, $C_{\rm win}$, $c'\ge2$ and $n_1$, the same for all $\beta$ that satisfy \cref{A:smooth}, such that the set in the statement has $\mu$-probability at least $1-2n^{-c'}$ for $n\ge n_1$, and every $f_\star$ in it satisfies $\|f_\star\|_\infty\le C_{\rm clip}$, $\mathrm{MR}^X(\beta_-/d;c_\varpi,C_{\rm mr};\log n)$ and the bounds \cref{eq:tomr:rate} for $\varepsilon^X_n(f_\star)^2$ with $r=\beta/d$.

\emph{Step 2: Coverage.} Let $\iota_0$ and $C_X$ be the constants of \cref{eq:rd:const}. By \cref{prop:mr} for the $\mathcal L^2(\mathsf P_X)$ quantities, for all $n$ that are at least its threshold $n_2$ and satisfy $\log n\ge6(\sqrt3C_{\rm mr}\iota_0/c_\varpi)^{d/\beta_-}$, these truths lie in $\mathrm{CP}^X(R_n,\Lambda_n)$ for profiles and balance constants with
	\begin{align*}
		\bar R^X_n\Lambda_n\le\bar\Lambda^X:=3\max\cbr{\Big(\frac{\sqrt3\,C_{\rm mr}\iota_0}{c_\varpi}\Big)^{d/\beta_-},\ \max\{4\Upsilon,C_X\}\Big(\frac{\sqrt3\,C_{\rm mr}}{c_\varpi}\Big)^{d/\beta_-}}.
	\end{align*}
We apply \cref{thm:rd} with $\bar\Lambda=\bar\Lambda^X$ and define $B:=B^X(\bar\Lambda^X)$ and $c$ and $C$ by \cref{eq:gen:cC} with $\kappa(\bar\Lambda^X)$ and $M^X$ in place of $\kappa(\bar\Lambda)$ and $M^\sharp$. By \cref{eq:rd:cov,eq:rd:size}, the union bound and the bounds on $\varepsilon^X_n$ of Step~1, the event in the claim has probability at least $1-20n^{-1/2}$ for every such truth and all sufficiently large $n$, and we increase $n_1$ accordingly.
\end{proof}

\section{Proofs and additional results for \cref{sec:comp}}\label{app:comp}

\subsection{Lemmas for typical compositional truths}\label{B:app:complemmas}

\Cref{lem:comp} gives the upper bound of \cref{thm:compgen}, \cref{lem:pfsmall} replaces \cref{lem:smallball} in the proof of its lower bound, and \cref{lem:index} verifies \cref{A:pf} for affine index designs. We assume, as we may, that $c_{\mathcal Q}\le1$ in \cref{A:pf}.

\paragraph{Wavelet facts} We use two standard properties of the wavelet basis of \cref{eq:random} \citep{CohenDaubechiesVial1993}. First, there are $j_\psi$ and $A_\psi\ge1$ such that, for $j\ge j_\psi$, the basis contains every interior wavelet
	\begin{align}\label{eq:interior}
		\psi_{j\nu}(y)=2^{jk/2}\psi^{(\mathbf b)}(2^jy-\mathbf m),\qquad \nu=(\mathbf b,\mathbf m),
	\end{align}
with $\mathbf b\in\{0,1\}^k\setminus\{0\}$, $\mathbf m\in\mathbb Z^k$ and $2^{-j}(\mathbf m+[0,A_\psi]^k)\subseteq[0,1]^k$, where the functions $\psi^{(\mathbf b)}$ are continuous and supported in $[0,A_\psi]^k$. Second, the overlap constant
	\begin{align}\label{eq:overlap}
		M_\psi:=\sup_{j\ge0}\sup_{y\in[0,1]^k}\sum_{\nu\in \mathcal I_j}2^{-jk/2}|\psi_{j\nu}(y)|
	\end{align}
is finite. We take $C_\mu:=M_\psi/(1-2^{-\beta_-})$. Then $\|g\|_\infty\le C_\mu$ for every array of coefficients in $[-1,1]$ and every $\beta\ge\beta_-$.

Let
	\begin{align*}
		L_\psi:=\sup_{j\ge0}\sup_{y\in[0,1]^k}2^{-jk}\sum_{\nu\in \mathcal I_j}\psi_{j\nu}(y)^2 .
	\end{align*}
By \cref{eq:overlap},
	\begin{align*}
		L_\psi\le M_\psi\sup_{j\ge0,\,\nu\in \mathcal I_j}2^{-jk/2}\|\psi_{j\nu}\|_\infty,
	\end{align*}
which is finite.

\begin{lemma}[Regular fully connected approximants for compositions]\label{lem:comp}
Let $K\le C_{\rm clip}$ and $0<\beta_-\le\beta_+$, let $T_N$ be sufficiently large, and let $T_L$ and $T_0$ be sufficiently large given $(T_N,q,\mathbf d,\mathbf t,\beta_-,\beta_+,K)$. Then there is a constant $C>0$, which does not depend on $T_N$, $T_L$ or $T_0$, such that for all $\boldsymbol\beta\in[\beta_-,\beta_+]^{q+1}$, all $f\in\mathcal G(q,\mathbf d,\mathbf t,\boldsymbol\beta,K)$ and all integers $C\le s\le n^{T_N}$,
	\begin{align}
		\varpi^\circ_n(s;f)\le C\,(s\log s)^{-r^*}.
	\end{align}
\end{lemma}

\begin{proof}
\emph{Step 1: Components.} As in the proof of \citet[Theorem~1]{SchmidtHieber2020}, we write $f=A\circ h_q\circ\cdots\circ h_0$ with
	\begin{align*}
		h_0:=\frac{g_0}{2K}+\frac12,\qquad h_i:=\frac{g_i(2K\,\cdot-K)}{2K}+\frac12\quad(1\le i\le q),\qquad A(u):=2Ku-K.
	\end{align*}
Let $I_0:=[0,1]=:[\tilde a_0,\tilde b_0]$ and
	\begin{align*}
		I_i:=\Big[\frac{a_i+K}{2K},\frac{b_i+K}{2K}\Big]=:[\tilde a_i,\tilde b_i]\qquad\text{for }1\le i\le q+1,
	\end{align*}
so that $|I_i|\ge1/(2K^2)$. Each component $h_{ij}$ maps $I_i^{t_i}$ into $I_{i+1}\subseteq[0,1]$ and, as a function of its $t_i$ input coordinates, lies in $\mathcal C^{\beta_i}(I_i^{t_i},(2K)^{\beta_i})$, uniformly over the class. Let $\mathrm{clip}_{I_i}$ be the coordinatewise projection onto $I_i$, and put $\check h_{ij}:=h_{ij}\circ\mathrm{clip}_{I_i}$ on $[0,1]^{t_i}$. The function $\check h_{ij}$ maps $[0,1]^{t_i}$ into $[0,1]$ and coincides with $h_{ij}$ on $I_i^{t_i}$. Since $\mathrm{clip}_{I_i}$ is $1$-Lipschitz, $\check h_{ij}$ is also $(\beta_i\wedge1)$-H\"older with a constant that depends only on $(K,\beta_+,t_i)$. The function $u\mapsto h_{ij}(\tilde a_i+|I_i|u)$ lies in $\mathcal C^{\beta_i}([0,1]^{t_i},(2K\vee1)^{\beta_+})$, since $|I_i|\le1$. Let $C_{\rm blk}$ be the largest of the constants of \cref{lem:approx} for $(\beta_-,\beta_+,(2K\vee1)^{\beta_+})$ and the dimensions $t_i$, and let $P_{\rm blk}$ be an integer with $C_{\rm blk}\le P_{\rm blk}\le n^{T_N}$. By \cref{lem:approx}, there is a regular fully connected neural network $D_{ij}$ with at most $P_{\rm blk}$ parameters, a depth bounded by a constant and output bias zero, such that
	\begin{align*}
		\big|h_{ij}(\tilde a_i+|I_i|u)-D_{ij}(u)\big|\le C_{\rm blk}(P_{\rm blk}\log P_{\rm blk})^{-\beta_i/t_i}\qquad\text{for all }u\in[0,1]^{t_i}.
	\end{align*}
We precede $D_{ij}$ with the coordinatewise map $v\mapsto(\mathrm{clip}_{I_i}(v)-\tilde a_i)/|I_i|=(\sigma(v-\tilde a_i)-\sigma(v-\tilde b_i))/|I_i|$, realized by $\lceil1/|I_i|\rceil\le2K^2+1$ copies of the units $\sigma(v-\tilde a_i)$ and $\sigma(v-\tilde b_i)$, whose outputs enter the first layer of $D_{ij}$ with its weights multiplied by $\pm1/(|I_i|\lceil1/|I_i|\rceil)\in[-1,1]$. We follow $D_{ij}$ with the projection $u\mapsto\sigma(u)-\sigma(u-1)$ onto $[0,1]$, and write $\tilde D_{ij}$ for the result. Since this projection is $1$-Lipschitz and $h_{ij}$ takes values in $[0,1]$, we have
	\begin{align*}
		\|\check h_{ij}-\tilde D_{ij}\|_\infty\le C_{\rm blk}(P_{\rm blk}\log P_{\rm blk})^{-\beta_i/t_i}.
	\end{align*}

\emph{Step 2: Assembly.} Level $i$ runs $\tilde D_{i1},\dots,\tilde D_{id_{i+1}}$ in parallel, and its fully connected layers are block-diagonal, with cross weights equal to $0$. Let $F$ be the resulting neural network, followed by the final affine map $A$, which Step~3 realizes with weights in $[-1,1]$. We have $f=A\circ\check h_q\circ\cdots\circ\check h_0$ on $[0,1]^d$, because level $i$ of the composition receives only points of $I_i^{d_i}$. The proof of \citet[Lemma~3]{SchmidtHieber2020} uses the components only through their values in $[0,1]$ and their $(\beta_i\wedge1)$-H\"older continuity. Applying that proof, we obtain
	\begin{align*}
		\|f-F\|_\infty&\le C\sum_{i=0}^q\max_{1\le j\le d_{i+1}}\|\check h_{ij}-\tilde D_{ij}\|_\infty^{\prod_{l=i+1}^q(\beta_l\wedge1)}\\
		&\lesssim\max_{0\le i\le q}(P_{\rm blk}\log P_{\rm blk})^{-\beta_i^*/t_i}=(P_{\rm blk}\log P_{\rm blk})^{-r^*},
	\end{align*}
with constants that depend only on $(q,\mathbf d,\mathbf t,\beta_-,\beta_+,K)$.

\emph{Step 3: Size and path norm.} The blocks of a level share the architecture of \cref{lem:approx} for $(\beta_i,t_i)$, with widths $O(P_{\rm blk}^{1/2})$ and a depth bounded by a constant, and the layer of copies in front of them has bounded width. In each layer of level $i$, the width is at most $d_{i+1}$ times the width of one block. Consequently, $P(\mathfrak a)\le C_{\rm str}P_{\rm blk}$, where $C_{\rm str}$ depends only on $(q,\mathbf d,\mathbf t,\beta_-,\beta_+,K)$. Let $n^{T_0^{\rm blk}}$ bound the path norms of the blocks $D_{ij}$. A path crosses at most one block per level, the copies in front of a block multiply the total weight of the paths through it by at most $2/|I_i|\le4K^2$, and the projection after it at most doubles this weight. Therefore
	\begin{align*}
		\Gamma\le\prod_{i=0}^q\Big(16K^2d_{i+1}\max_{1\le j\le d_{i+1}}\Gamma(D_{ij})\Big)\lesssim n^{(q+1)T_0^{\rm blk}},
	\end{align*}
and the depth is bounded by a constant. The final affine map $A(u)=2K(u-\frac12)$ is realized, as in the proof of \cref{lem:approx}, by a hidden layer of $\lceil2K\rceil$ copies of $\sigma(u-\frac12)$ and of $\sigma(\frac12-u)$ with output weights $\pm2K/\lceil2K\rceil$. This construction keeps all weights and biases in $[-1,1]$ and multiplies the path norm by at most $\max\{1,4K\}$. Hence $F$ is regular for $T_0$ and $T_L$ sufficiently large. Clipping is $1$-Lipschitz, and it fixes $f$ because $\|f\|_\infty\le K\le C_{\rm clip}$; therefore $\varpi^\circ_n(s;f)\le\|F-f\|_\infty$ whenever $P(\mathfrak a)\le s$. We take $P_{\rm blk}:=\lfloor s/C_{\rm str}\rfloor$. If the constant $C$ in the statement satisfies $C\ge\max\{C_{\rm str}(C_{\rm blk}+1),(2C_{\rm str})^2\}$, then
	\begin{align*}
		P_{\rm blk}\ge C_{\rm blk},\qquad P(\mathfrak a)\le s,\qquad P_{\rm blk}\log P_{\rm blk}\ge\frac{s\log s}{4C_{\rm str}}.
	\end{align*}
By Step~2 and $r^*\le\beta_+$, we therefore have $\varpi^\circ_n(s;f)\lesssim(s\log s)^{-r^*}$ with a constant that depends only on $(q,\mathbf d,\mathbf t,\beta_-,\beta_+,K)$, and the claim follows after increasing $C$.
\end{proof}

\begin{lemma}[Small-ball probability for monotone compositions]\label{lem:pfsmall}
Let $f_\star$ be given by \cref{eq:bottleneck}, and suppose that \cref{A:bottleneck}\ref{it:comp-monotone} and \cref{A:pf} hold, with $c_{\mathcal Q}\le1$. Put
	\begin{align}
		C_{\rm v}:=\frac{2.07\,\mathrm e}{\sqrt{c_Dc_{\mathcal Q}}},\qquad C_{\rm pf}:=2^\beta C_{\rm v},\qquad c_{\rm pf}:=(c_{\mathcal Q}\mathrm{side}(\mathcal Q))^\beta\le1 .
	\end{align}
Then for every fixed $h\in\R^n$ and every $t>0$ such that $t':=t/c_G$ satisfies $C_{\rm pf}t'\le c_{\rm pf}$ and $2^k(C_{\rm pf}t')^{-k/\beta}\le n/(C_D\log n)$, we have
	\begin{align}
		\mu_k\big(\nrm{f_\star-h}\le t\big)\le\exp\{-c_{\mathcal Q}(C_{\rm pf}t')^{-k/\beta}\}.
	\end{align}
\end{lemma}

\begin{proof}
Put $G_i:=G(\cdot,x_i)$ and $x^H_i:=H(x_i)$. The value $f_\star(x_i)=G_i(g(x^H_i))$ lies in the interval $I_i:=G_i([-C_\mu,C_\mu])$, since $\|g\|_\infty\le C_\mu$. By \cref{A:bottleneck}\ref{it:comp-monotone}, $G_i$ is continuous and injective on $[-C_\mu,C_\mu]$, and it has an inverse on $I_i$. Let $\bar h_i$ be the projection of $h_i$ onto $I_i$, and put $v_i:=G_i^{-1}(\bar h_i)\in[-C_\mu,C_\mu]$. By \cref{A:bottleneck}\ref{it:comp-monotone}, we have
	\begin{align*}
		|G_i(g(x^H_i))-h_i|\ge|G_i(g(x^H_i))-\bar h_i|=|G_i(g(x^H_i))-G_i(v_i)|\ge c_G|g(x^H_i)-v_i|.
	\end{align*}
Thus $\nrm{f_\star-h}\ge c_G\nrm{g\circ H-v}$, where $v:=(v_i)_{i=1}^n$ depends only on $h$ and $G$. With $t'=t/c_G$, we obtain
	\begin{align}\label{B:eq:monored}
		\mu_k\big(\nrm{f_\star-h}\le t\big)\le\mu_k\big(\nrm{g\circ H-v}\le t'\big).
	\end{align}

Let $j$ be the largest integer with $2^{-j\beta}\ge C_{\rm v}t'$. By the maximality of $j$, we have $2^{-j\beta}<2^\beta C_{\rm v}t'=C_{\rm pf}t'\le c_{\rm pf}\le1$, and by the definition of $j$, we have $2^j\le(C_{\rm v}t')^{-1/\beta}=2(C_{\rm pf}t')^{-1/\beta}$. Hence $j\ge1$ and
	\begin{align*}
		2^{-j}<c_{\mathcal Q}\,\mathrm{side}(\mathcal Q),\qquad2^{jk}\le2^k(C_{\rm pf}t')^{-k/\beta}\le\frac n{C_D\log n},
	\end{align*}
so that \cref{A:pf} applies at level $j$.

Put $a:=2^{-j(\beta+k/2)}$. The proof of \cref{lem:smallball} applies at level $j$, with the design $(x^H_i)_{i=1}^n$, the center $v$, the coefficients $(u_{j\nu})_{\nu\in\mathcal I_j(\mathcal Q)}$ and the Gram matrix $\Sigma^{\mathcal Q}_j$ in place of the design $(x_i)_{i=1}^n$, the center $h$, the coefficients $u_j$ and $\Sigma_j$. The coefficients outside $\mathcal I_j(\mathcal Q)$ enter the remainder, which is independent of $(u_{j\nu})_{\nu\in\mathcal I_j(\mathcal Q)}$. The only change is the bound on $a|\mathcal I_j(\mathcal Q)|^{1/2}$. By \cref{A:pf} and the definition of $j$, we have $a|\mathcal I_j(\mathcal Q)|^{1/2}\ge\sqrt{c_{\mathcal Q}}\,2^{-j\beta}\ge\sqrt{c_{\mathcal Q}}\,C_{\rm v}t'$, and hence, by the definition of $C_{\rm v}$,
	\begin{align*}
		\mu_k\big(\nrm{g\circ H-v}\le t'\big)\le\Big(\sqrt{\pi\mathrm e/2}\;\frac{t'}{\sqrt{c_D}\,a|\mathcal I_j(\mathcal Q)|^{1/2}}\Big)^{|\mathcal I_j(\mathcal Q)|}\le\mathrm e^{-|\mathcal I_j(\mathcal Q)|}.
	\end{align*}
By the maximality of $j$, we also have $|\mathcal I_j(\mathcal Q)|\ge c_{\mathcal Q}2^{jk}>c_{\mathcal Q}(C_{\rm pf}t')^{-k/\beta}$. Together with \cref{B:eq:monored}, this gives
	\begin{align*}
		\mu_k\big(\nrm{f_\star-h}\le t\big)\le\mathrm e^{-|\mathcal I_j(\mathcal Q)|}\le\exp\{-c_{\mathcal Q}(C_{\rm pf}t')^{-k/\beta}\}.
	\end{align*}
\end{proof}

\begin{lemma}[Affine index designs]\label{lem:index}
Let $0<c_{\rm sv}\le C_{\rm sv}$, and let $x_1,\dots,x_n$ be i.i.d.\ uniform on $[0,1]^d$. Then there are $\rho\in(0,1]$ and $c_{\mathcal Q},c_D,C_D>0$ such that, for all $n\ge2$ and every affine map $H(x)=Ax+b$ with $A\in\R^{k\times d}$ of rank $k$, singular values in $[c_{\rm sv},C_{\rm sv}]$ and $H([0,1]^d)\subseteq[0,1]^k$,
	\begin{align}\label{B:eq:index}
		\mathsf P\big(\Omega^{\rm pf}_n(H;c_D,C_D)\big)\ge1-n^{-2},
	\end{align}
where, for $c,C>0$, $\Omega^{\rm pf}_n(H;c,C)$ is the event that \cref{A:pf} holds for $H$ with $\rho_{\mathcal Q}=\rho$, with $c_{\mathcal Q}$, and with $c$ and $C$ in place of $c_D$ and $C_D$.
The single-index maps $H_w$ of \cref{ex:singleindex}, $w\in\mathbb S^{d-1}$, satisfy these conditions with $k=1$, $c_{\rm sv}=d^{-1/2}$ and $C_{\rm sv}=1$. If, moreover, the wavelets are Lipschitz, then, with the constants for these values, there are $C_D'\ge C_D$ and $n_d\in\mathbb N$ such that, for all $n\ge n_d$,
	\begin{align}\label{B:eq:index:si}
		\mathsf P(\Omega^{\rm si}_n)\ge1-n^{-2},\qquad\text{where }\Omega^{\rm si}_n:=\bigcap_{w\in\mathbb S^{d-1}}\Omega^{\rm pf}_n(H_w;c_D/2,C_D').
	\end{align}
\end{lemma}

\begin{proof}
Let $c_{\rm lc}(k),r_{\rm lc}(k)>0$ be constants, depending only on $k$, such that every isotropic log-concave probability density on $\R^k$ is at least $c_{\rm lc}(k)$ on the ball of radius $r_{\rm lc}(k)$ about the origin \citep[Theorem~5.14]{LovaszVempala2007}. Put
	\begin{align*}
		c_H&:=c_{\rm lc}(k)\,12^{k/2}\,C_{\rm sv}^{-k},&\rho&:=2^{-\lceil\log_2(\sqrt{12k}/(r_{\rm lc}(k)\,c_{\rm sv}))\rceil},\\
		c_{\mathcal Q}&:=\min\big\{(\rho/2)^k,\ 2^{-j_\psi},\ (2A_\psi)^{-1}\big\},&c_D&:=c_H/2,\\
		C_D&:=\max\{1,\ 8(k+6)L_\psi/c_H\}.
	\end{align*}
These constants do not depend on $H$ or $n$.

\emph{Step 1: Density.} Put $x^H_i:=H(x_i)$ for $1\le i\le n$. The distribution of $x^H_1$ is the image of the uniform distribution on $[0,1]^d$ under an affine map of rank $k$. Since affine images of log-concave distributions are log-concave \citep{Prekopa1973}, it has a log-concave density $\mathsf p$ on $\R^k$, which vanishes outside $H([0,1]^d)\subseteq[0,1]^k$. Its mean is $\bar x^H:=H(\tfrac12\mathbf 1)$ and its covariance matrix is $\Sigma_H=AA^\top/12$, so that
	\begin{align*}
		\Sigma_H\succeq(c_{\rm sv}^2/12)I,\qquad\det\Sigma_H\le(C_{\rm sv}^2/12)^k.
	\end{align*}

The vector $\Sigma_H^{-1/2}(x^H_1-\bar x^H)$ is isotropic, with log-concave density $(\det\Sigma_H)^{1/2}\mathsf p(\bar x^H+\Sigma_H^{1/2}\,\cdot\,)$. Since $|\Sigma_H^{-1/2}(y-\bar x^H)|_2\le r_{\rm lc}(k)$ whenever $|y-\bar x^H|_2\le r_{\rm lc}(k)c_{\rm sv}/\sqrt{12}$, we obtain
	\begin{align*}
		\mathsf p(y)\ge c_{\rm lc}(k)(\det\Sigma_H)^{-1/2}\ge c_H\qquad\text{whenever }|y-\bar x^H|_2\le r_{\rm lc}(k)\,c_{\rm sv}/\sqrt{12}.
	\end{align*}

Because $\rho\le r_{\rm lc}(k)c_{\rm sv}/\sqrt{12k}$, this ball contains the cube $\bar x^H+[-\rho,\rho]^k$, on which $\mathsf p\ge c_H>0$. Since $\mathsf p$ vanishes outside $[0,1]^k$, the cube lies in $[0,1]^k$, and hence $\rho\le1/2$. Each interval $[\bar x^H_r-\rho,\bar x^H_r+\rho]$, $1\le r\le k$, contains a dyadic interval of length $\rho$, because $\rho$ is a power of $2$. Let $\mathcal Q$ be the product of these dyadic intervals.

\emph{Step 2: Counting.} Let $j$ be a level with $2^{-j}\le c_{\mathcal Q}\rho$. Since $c_{\mathcal Q}\le2^{-j_\psi}$, $\rho\le1$ and $c_{\mathcal Q}\le(2A_\psi)^{-1}$, we have
	\begin{align*}
		j\ge j_\psi,\qquad2^j\rho\ge1/c_{\mathcal Q}\ge2A_\psi.
	\end{align*}
Write $\mathcal Q=y_{\mathcal Q}+[0,\rho]^k$. Then $2^jy_{\mathcal Q}\in\mathbb Z^k$, since $\mathcal Q$ is dyadic and $2^j\rho\ge1$. By \cref{eq:interior}, for each $\mathbf b$, the interior wavelets $\psi_{j\nu}$ with $2^{-j}(\mathbf m+[0,A_\psi]^k)\subseteq \mathcal Q$ belong to $\mathcal I_j(\mathcal Q)$. In each coordinate, the possible entries of $\mathbf m$ are the integers in an interval of length $2^j\rho-A_\psi\ge0$ with an integer left endpoint. There are at least $2^j\rho-A_\psi\ge2^j\rho/2$ of them, and hence
	\begin{align*}
		|\mathcal I_j(\mathcal Q)|\ge(2^j\rho/2)^k\ge c_{\mathcal Q}2^{jk}.
	\end{align*}

\emph{Step 3: Gram matrices.} Fix a level $j\ge0$ with $2^{jk}\le n/(C_D\log n)$, and let $\psi(y):=(\psi_{j\nu}(y))_{\nu\in\mathcal I_j(\mathcal Q)}$. Then
	\begin{align*}
		\Sigma^{\mathcal Q}_j=\frac1n\sum_{i=1}^n\psi(x^H_i)\psi(x^H_i)^\top.
	\end{align*}
The summands are i.i.d.\ and positive semidefinite, with spectral norm $\|\psi(x^H_i)\psi(x^H_i)^\top\|=|\psi(x^H_i)|_2^2\le L_\psi2^{jk}$. The functions $\psi_{j\nu}$, $\nu\in\mathcal I_j(\mathcal Q)$, are orthonormal and supported in $\mathcal Q$, where $\mathsf p\ge c_H$. For $u\in\R^{\mathcal I_j(\mathcal Q)}$, we therefore have
	\begin{align*}
		\E\sbr{\big(u^\top\psi(x^H_1)\big)^2}=\int_{\mathcal Q}\Big(\sum_{\nu\in\mathcal I_j(\mathcal Q)}u_\nu\psi_{j\nu}(y)\Big)^2\mathsf p(y)\,\mathrm dy\ge c_H|u|_2^2,
	\end{align*}
and $\sum_{i=1}^n\E\sbr[0]{\psi(x^H_i)\psi(x^H_i)^\top}\succeq nc_HI$. By the matrix Chernoff bound \citep[Theorem~1.1]{Tropp2012}, applied at half the lower eigenvalue bound, and the inequality $\mathrm e^{-1/2}2^{1/2}\le\mathrm e^{-1/8}$, we obtain
	\begin{align*}
		\mathsf P\big(\Sigma^{\mathcal Q}_j\not\succ(c_H/2)I\big)&\le|\mathcal I_j(\mathcal Q)|\exp\Big(-\frac{nc_H}{8L_\psi2^{jk}}\Big)\\
		&\le|\mathcal I_j(\mathcal Q)|\,n^{-c_HC_D/(8L_\psi)}\le|\mathcal I_j(\mathcal Q)|\,n^{-(k+6)} .
	\end{align*}

Since $C_D\ge1$ and $n\ge2$, we have $2^{jk}\le n/\log2\le2n$. Thus
	\begin{align*}
		|\mathcal I_j(\mathcal Q)|\le|\mathcal I_j|<2^k2^{jk}\le2n^{k+1},
	\end{align*}
and there are at most $2+\log_2n\le2n$ such levels. By a union bound, the probability that $\Sigma^{\mathcal Q}_j\succeq c_DI$ fails for some level $j$ of \cref{A:pf} is at most
	\begin{align*}
		2n\cdot2n^{k+1}\cdot n^{-(k+6)}=4n^{-4}\le n^{-2}.
	\end{align*}
Together with Step~2, this proves the main claim.

For single-index maps, $H$ sends $[0,1]^d$ into $[0,1]$, because $w^\top x$ ranges over an interval of length $|w|_1$ with left endpoint $a_w$. The matrix $A=w^\top/|w|_1$ has the single singular value $|w|_2/|w|_1\in[d^{-1/2},1]$, by the Cauchy--Schwarz inequality $|w|_1\le\sqrt d|w|_2$ and by $|w|_2\le|w|_1$.

\emph{Step 4: Uniformity over directions.} Let $k=1$, and put
	\begin{align*}
		L'_\psi:=\sup_{j\ge0,\,\nu\in\mathcal I_j}2^{-3j/2}\mathrm{Lip}(\psi_{j\nu}),
	\end{align*}
which is finite for Lipschitz wavelets, since the wavelets of every sufficiently fine level are rescaled translates of finitely many functions. For $w,w'\in\mathbb S^{d-1}$, write $x^H_i:=H_w(x_i)$ and $\tilde x^H_i:=H_{w'}(x_i)$. Since $|w|_1\ge|w|_2=1$ and
	\begin{align*}
		|w^\top x_i-a_w|&\le|w|_1,\qquad|(w-w')^\top x_i|\le\sqrt d|w-w'|_2,\\
		|a_w-a_{w'}|&\le|w-w'|_1\le\sqrt d|w-w'|_2,
	\end{align*}
we have $|x^H_i-\tilde x^H_i|\le3\sqrt d\,|w-w'|_2$.

Fix a level $j$ of \cref{A:pf} and a dyadic interval $\mathcal Q$ of length $\rho$, and let $\psi$ be as in Step~3. Then
	\begin{align*}
		2^j&\le2n,\qquad|\mathcal I_j(\mathcal Q)|\le4n,\qquad|\psi(y)|_2^2\le L_\psi2^j,\\
		|\psi(y)-\psi(y')|_2&\le|\mathcal I_j(\mathcal Q)|^{1/2}L'_\psi2^{3j/2}|y-y'|,
	\end{align*}
and hence
	\begin{align*}
		\big\|\Sigma^{\mathcal Q}_j(w)-\Sigma^{\mathcal Q}_j(w')\big\|&\le\frac1n\sum_{i=1}^n\big(|\psi(x^H_i)|_2+|\psi(\tilde x^H_i)|_2\big)\,|\psi(x^H_i)-\psi(\tilde x^H_i)|_2\\
		&\le48\sqrt d\,L_\psi^{1/2}L'_\psi\,n^{5/2}\,|w-w'|_2,
	\end{align*}
where $\Sigma^{\mathcal Q}_j(w)$ is the Gram matrix of \cref{A:pf} for $H_w$.

Let $\mathcal N^{\rm sph}\subseteq\mathbb S^{d-1}$ be a $\delta$-net with
	\begin{align*}
		\delta:=\frac{c_H}{192\sqrt d\,L_\psi^{1/2}L'_\psi\,n^{5/2}},\qquad|\mathcal N^{\rm sph}|\le(3/\delta)^d,
	\end{align*}
and let $\mathcal Q(w')$ be the cube of Step~1 for $H_{w'}$. By Step~3 with $C_D':=\max\{1,\ 8(3d+7)L_\psi/c_H\}\ge C_D$ in place of $C_D$, for each $w'\in\mathcal N^{\rm sph}$ the probability that $\Sigma^{\mathcal Q(w')}_j(w')\succeq(c_H/2)I$ fails for some level $j$ is at most $4n^{-3d-4}$. By a union bound, this fails for some $w'\in\mathcal N^{\rm sph}$ with probability at most
	\begin{align*}
		4(3/\delta)^dn^{-3d-4}\le n^{-2}\qquad\text{for all }n\ge n_d.
	\end{align*}
Outside this event, every $w\in\mathbb S^{d-1}$ has some $w'\in\mathcal N^{\rm sph}$ with $|w-w'|_2\le\delta$, and then $\Sigma^{\mathcal Q(w')}_j(w)\succeq(c_H/2-c_H/4)I=(c_H/4)I$ for every level $j$. Together with Step~2 for $\mathcal Q(w')$, this proves \cref{B:eq:index:si}, since $c_H/4=c_D/2$.
\end{proof}

\subsection{Proofs of \cref{thm:compgen} and \cref{cor:comp}}\label{B:app:compgen}

\begin{proof}[Proof of \cref{thm:compgen}]
Let $\gamma:=k/(2\beta)\wedge k/(k+\beta)$, so that $\gamma<1$. Let $C_{\rm pf}$ and $c_{\rm pf}=(c_{\mathcal Q}\,\mathrm{side}(\mathcal Q))^\beta$ be as in \cref{lem:pfsmall}, and let $c_4\ge2$ be the constant of \ref{it:A3} in \cref{lem:A}. Let $C_{\rm comp}$ be the constant of \cref{lem:comp} for $(q,\mathbf d,\mathbf t,K_{\mathcal G})$, with $\beta_-$ replaced by the smaller of $\beta_-$ and the lower smoothness bound of the other components, and $\beta_+$ by the larger of $\beta_+$ and their upper smoothness bound. Put
	\begin{align*}
		c_\varpi&:=\frac{c_G}{2C_{\rm pf}}\Big(\frac{2c_4}{c_{\mathcal Q}}\Big)^{-\beta/k},&C_\varpi&:=\max\{C_{\rm comp},c_\varpi\},\\
		C_{\rm lo}&:=\frac{c_{\mathcal Q}^{1-k}\rho_{\mathcal Q}^{-k}}{2c_4},&c'&:=c_4,\\
		c_{\rm win}&:=\min\Big\{1,\ \frac{c_{\mathcal Q}}{2^{k+1}c_4C_D},\ c_\varpi^{k/\beta}\Big\},&C_{\rm win}&:=\max\{C_{\rm comp},C_{\rm lo}\}.
	\end{align*}
These constants depend only on those in the assumptions. We take $T_N\ge1$ and put $s_{\max}:=c_{\rm win}\,n^\gamma/\log^2n$, the upper end of the window in \cref{eq:comp:window}. Let $n\ge3$, so that $\log n\ge1$ and $s_{\max}\le c_{\rm win}n/\log^2n\le n\le n^{T_N}$.

\emph{Step 1: Upper bound.} By \cref{A:bottleneck}\ref{it:comp-rate}, $f_\star\in\mathcal G(q,\mathbf d,\mathbf t,\boldsymbol\beta,K_{\mathcal G})$ for every $g$ in the support of $\mu_k$, with $r^*=\beta/k$. By \cref{lem:comp}, we have $\varpi^\circ_n(s;f_\star)\le C_\varpi(s\log s)^{-\beta/k}$ for every such $g$ and all $C_{\rm comp}\le s\le n^{T_N}$, and in particular for all $C_{\rm win}\log n\le s\le s_{\max}$.

\emph{Step 2: Lower bound.} We apply \cref{prop:count} as in Steps~2 and~3 of the proof of \cref{thm:generic}, with \cref{lem:pfsmall} in place of \cref{lem:smallball}. Fix an integer $s$ with $C_{\rm lo}\log n\le s\le s_{\max}$, and set
	\begin{align*}
		\varepsilon_s:=c_\varpi(s\log n)^{-\beta/k}=\frac{c_G}{2C_{\rm pf}}\Big(\frac{2c_4s\log n}{c_{\mathcal Q}}\Big)^{-\beta/k},\qquad t:=2\varepsilon_s .
	\end{align*}
Then
	\begin{align}\label{B:eq:tchoice}
		C_{\rm pf}t/c_G=\Big(\frac{2c_4s\log n}{c_{\mathcal Q}}\Big)^{-\beta/k},\qquad c_{\mathcal Q}\,(C_{\rm pf}t/c_G)^{-k/\beta}=2c_4s\log n .
	\end{align}
The argument uses three conditions, which hold for all such $s$.
\begin{enumerate}[label=(\roman*),leftmargin=*]
\item\label{it:thm:compgen-i}\emph{Entropy.} \Cref{prop:count} needs $\varepsilon_s\ge n^{-1}$. Since
	\begin{align*}
		s\log n\le s_{\max}\log n\le c_{\rm win}\,n^{k/(2\beta)}/\log n\le c_\varpi^{k/\beta}n^{k/(2\beta)},
	\end{align*}
we have $\varepsilon_s\ge n^{-1/2}\ge n^{-1}$.
\item\label{it:thm:compgen-ii}\emph{Coarse level.} By \cref{B:eq:tchoice}, the condition $C_{\rm pf}t/c_G\le c_{\rm pf}=(c_{\mathcal Q}\mathrm{side}(\mathcal Q))^\beta$ of \cref{lem:pfsmall} is equivalent to $s\log n\ge c_{\mathcal Q}^{1-k}\mathrm{side}(\mathcal Q)^{-k}/(2c_4)$, which holds because the right-hand side is at most $C_{\rm lo}$ and $s\log n\ge C_{\rm lo}\log^2n\ge C_{\rm lo}$.
\item\label{it:thm:compgen-iii}\emph{Fine level.} By \cref{B:eq:tchoice}, we have
	\begin{align*}
		2^k(C_{\rm pf}t/c_G)^{-k/\beta}=\frac{2^{k+1}c_4s\log n}{c_{\mathcal Q}}\le\frac{n}{C_D\log n},
	\end{align*}
since $s\le s_{\max}\le c_{\rm win}n/\log^2n$ and $c_{\rm win}\le c_{\mathcal Q}/(2^{k+1}c_4C_D)$.
\end{enumerate}
By \ref{it:thm:compgen-ii} and \ref{it:thm:compgen-iii}, \cref{lem:pfsmall} applies with this $t$, and together with \cref{B:eq:tchoice} it yields $\mu_k(\nrm{f_\star-h}\le t)\le n^{-2c_4s}$ for every fixed $h\in\R^n$, the same bound that \cref{lem:smallball} gives in the proof of \cref{thm:generic}. By \ref{it:thm:compgen-i}, \cref{prop:count} applies at $\varepsilon=\varepsilon_s$ to the distribution of $f_\star$ under $g\sim\mu_k$. Using $n^{c_4}\ge2$ and a union bound over $s$, we obtain
	\begin{align*}
		\mu_k\big(\exists s\in[C_{\rm lo}\log n,s_{\max}]:\ \varpi_n(s;f_\star)<c_\varpi(s\log n)^{-\beta/k}\big)\le\sum_{s\ge1}n^{-c_4s}\le2n^{-c'} .
	\end{align*}
Outside this event, the lower bound holds for all $C_{\rm win}\log n\le s\le s_{\max}$, since $C_{\rm win}\ge C_{\rm lo}$. Together with Step~1 and $\varpi_n(s)\le\varpi^\circ_n(s)$, this proves the claim for the given $\beta$.

\emph{Step 3: Uniformity in $\beta$ and matching rates.} As functions of $\beta$, $c_\varpi$ and $c_{\rm win}$ are continuous and positive, while $C_{\rm comp}$ and $C_{\rm lo}$ do not depend on $\beta$. Thus $c_\varpi$ and $c_{\rm win}$ are bounded below, and $C_\varpi$ is bounded above, by positive constants that are the same for all $\beta\in[\beta_-,\beta_+]$. Since decreasing $c_\varpi$ or $c_{\rm win}$ and increasing $C_\varpi$ preserve the bounds, we may replace the three quantities by these constants. \Cref{lem:tomr} with $r=\beta/k$, $r_\pm=\beta_\pm/k$ and $b=2$ gives $n_1$ and the remaining claims.
\end{proof}

\begin{proof}[Proof of \cref{cor:comp}]
The proof of \cref{cor:generic} applies with \cref{thm:compgen} in place of \cref{thm:generic} and $k$ in place of $d$. The bound is uniform over $(H,G)$, because the constants of \cref{thm:compgen} are the same for all $(H,G)$ that satisfy its assumptions with given constants, and \cref{prop:mr} and~\cref{thm:corr}, and \cref{thm:main} for $\Pi^+$, apply uniformly to all truths with given matching rates.
\end{proof}

\subsection{Single-index and generalized additive models}\label{B:app:examples}

The next two corollaries make \cref{ex:singleindex,ex:gam} precise.

\paragraph{Single-index models} The first corollary specializes \cref{cor:comp} to single-index models. For the upper bound, we compose the approximants of \cref{lem:approx} directly with the index, so that the constants do not depend on the direction.

\begin{corollary}[Single-index models]\label{cor:singleindex}
Let $x_1,\dots,x_n$ be i.i.d.\ uniform on $[0,1]^d$, let $\beta$ satisfy \cref{A:smooth} with $d=1$, let the wavelets be Lipschitz, and let $\Omega^{\rm si}_n$ be the event of \cref{B:eq:index:si}. For constants $0<c_\varpi\le C_\varpi$ and $c_{\rm win},C_{\rm win}>0$, let $\mathcal F^{\rm si}_n(\beta;c_\varpi,C_\varpi,c_{\rm win},C_{\rm win})$ be the set of functions $g\circ H_w$, with $w\in\mathbb S^{d-1}$ and $g$ in the support of $\mu_1$, that satisfy \cref{eq:comp:window} with $k=1$. Then there are constants $0<c_\varpi\le C_\varpi$, $c_{\rm win},C_{\rm win}>0$, $c'\ge2$ and $n_1\in\mathbb N$, which do not depend on $\beta$, such that, for every $n\ge n_1$, on $\Omega^{\rm si}_n$,
	\begin{align}\label{B:eq:si}
		\inf_{w\in\mathbb S^{d-1}}\mu_1\big(g\circ H_w\in\mathcal F^{\rm si}_n(\beta;c_\varpi,C_\varpi,c_{\rm win},C_{\rm win})\big)\ge1-2n^{-c'}.
	\end{align}
Moreover, for $n\ge n_1$, every $f_\star$ in this set satisfies $\mathrm{MR}(\beta_-;c_\varpi,C_{\rm mr};\log n)$ with $C_{\rm mr}:=C_\varpi(2(2\beta_++1))^{\beta_+}$ and \cref{eq:comp:rate} with $k=1$, and \cref{cor:comp} holds with $k=1$ and with $\mathcal F^{\rm si}_n(\beta;c_\varpi,C_\varpi,c_{\rm win},C_{\rm win})$ in place of $\mathcal F^{\rm comp}_n(\beta;c_\varpi,C_\varpi,c_{\rm win},C_{\rm win})$.
\end{corollary}

\begin{proof}
Work on $\Omega^{\rm si}_n$, fix $w$, and put $H:=H_w$. Here $k=1$, and $G(v,x):=v$, which satisfies \cref{A:bottleneck}\ref{it:comp-monotone} with $c_G=1$. On $\Omega^{\rm si}_n$, \cref{A:pf} holds for $H$ with constants that do not depend on $w$. Steps~2 and~3 of the proof of \cref{thm:compgen} therefore show that, outside a set of $\mu_1$-probability at most $2n^{-c'}$,
	\begin{align*}
		\varpi_n(s;f_\star)\ge c_\varpi(s\log n)^{-\beta}\qquad\text{for all }C_{\rm lo}\log n\le s\le s_{\max},
	\end{align*}
where $c_\varpi$, $C_{\rm lo}$, $c'$ and the factor $c_{\rm win}$ in $s_{\max}$ do not depend on $w$ and are the same for all these $\beta$.

For the upper bound, we build the approximants directly. Since $H\ge0$ on $[0,1]^d$, we have exactly
	\begin{align*}
		H(x)=\sigma\Big(\sum_{i=1}^d\frac{w_i}{|w|_1}x_i-\frac{a_w}{|w|_1}\Big),
	\end{align*}
one ReLU unit with weights in $[-1,1]$ whose absolute values sum to $1$, and with bias $a_w/|w|_1\in[-1,0]$. Let $C_{\rm a}$ be the constant of \cref{lem:approx} for $d=1$ and $(\beta_-,\beta_+,K)$. By \cref{lem:approx}, for every integer $s'$ with $C_{\rm a}\le s'\le n^{T_N}$, there is a regular fully connected neural network $D$ with one input, at most $s'$ parameters and a depth bounded by a constant, such that
	\begin{align*}
		\|D-g\|_\infty\le C_{\rm a}(s'\log s')^{-\beta}.
	\end{align*}
Prepending the index unit to $D$, we obtain a fully connected neural network $\tilde D$ with $\tilde D(x)=D(H(x))$, which has $d+1$ more parameters and one more layer than $D$. Its path norm is at most $\Gamma(D)$. Indeed, any block of consecutive layers of $\tilde D$ that omits the index layer is a block of $D$. A block containing that layer takes the form $|\tilde W|_{m:2}|W_1|$, where $W_1=w^\top/|w|_1$ and $|\tilde W|_{m:2}$ is a block of $D$ or the identity, and therefore has $\infty\to\infty$ norm at most $\Gamma(D)\|W_1\|_{\infty\to\infty}=\Gamma(D)$. Since $H(x_i)\in[0,1]$, $\|g\|_\infty\le K\le C_{\rm clip}$ and clipping is $1$-Lipschitz, we have $\nrm{\mathrm{clip}(\tilde D)-f_\star}\le\|D-g\|_\infty$.

Now let $C_{\rm si}:=\max\{C_{\rm lo},\,2C_{\rm a},\,2(d+1)\}$, let $n\ge3$ and $C_{\rm si}\log n\le s\le s_{\max}$, and put $s':=s-d-1$. Then $s'\ge s/2\ge C_{\rm a}$ and $s'\le n^{T_N}$, and the depth of $\tilde D$ is bounded by a constant, which is at most $L_n$ for $T_L$ sufficiently large. Thus $\tilde D$ is a regular neural network with at most $s$ parameters, and, since $s\ge4$ implies $s'\log s'\ge\frac14s\log s$,
	\begin{align*}
		\varpi^\circ_n(s;f_\star)\le C_{\rm a}(s'\log s')^{-\beta}\le4^{\beta_+}C_{\rm a}\,(s\log s)^{-\beta}
	\end{align*}
uniformly in $w$. Thus, outside a set of $\mu_1$-probability at most $2n^{-c'}$, the function $f_\star$ satisfies \cref{eq:comp:window} with $k=1$, $C_{\rm win}:=C_{\rm si}$ and $C_\varpi:=\max\{4^{\beta_+}C_{\rm a},c_\varpi\}$, none of which depends on $w$. This proves \cref{B:eq:si}. Since \cref{eq:comp:window} with $k=1$ is \cref{eq:tomr} with $r=\beta$ and $b=2$, \cref{lem:tomr} gives the matching rates and \cref{eq:comp:rate} with a threshold $n_1$ that does not depend on $w$. Since $\|f_\star\|_\infty\le K\le C_{\rm clip}$, the proof of \cref{cor:comp} then applies to $\mathcal F^{\rm si}_n(\beta;c_\varpi,C_\varpi,c_{\rm win},C_{\rm win})$.
\end{proof}

\paragraph{Generalized additive models} In the next corollary, the fixed components enter through the second argument of $G$.

\begin{corollary}[Generalized additive models with a monotone link]\label{cor:gam}
Let $x_1,\dots,x_n$ be i.i.d.\ uniform on $[0,1]^d$, let $\beta$ satisfy \cref{A:smooth} with $d=1$, let $g_1\sim\mu_1$, and let $g_2,\dots,g_d$ be fixed functions in $\mathcal C^\beta([0,1],K)$ with $\|g_j\|_\infty\le C_\mu$. Let $\varphi$ be infinitely differentiable on an open interval containing $[-dC_\mu,dC_\mu]$, with $|\varphi'|\ge c_G>0$ on $[-dC_\mu,dC_\mu]$, and let
	\begin{align}
		f_\star(x)=\varphi\Big(\sum_{j=1}^dg_j(x_j)\Big).
	\end{align}
Let $C_{\rm clip}$ be sufficiently large given $(\varphi,d,\beta_-,\beta_+,K)$ and the wavelet basis, and let $\Omega^{\rm pf}_n:=\Omega^{\rm pf}_n(H;c_D,C_D)$ be the event of \cref{B:eq:index} for $H(x):=x_1$. Then there are constants $0<c_\varpi\le C_\varpi$, $c_{\rm win},C_{\rm win}>0$, $c'\ge2$ and $n_1\in\mathbb N$, which do not depend on $(g_2,\dots,g_d)$ or on $\beta$, such that, for every $n\ge n_1$, on $\Omega^{\rm pf}_n$,
	\begin{align}\label{B:eq:gam}
		\mu_1\big(f_\star\in\mathcal F^{\rm comp}_n(\beta;c_\varpi,C_\varpi,c_{\rm win},C_{\rm win})\big)\ge1-2n^{-c'}
	\end{align}
with $k=1$, and \cref{cor:comp} holds with $k=1$. If $g_1,\dots,g_d$ are i.i.d.\ with distribution $\mu_1$ and independent of the design, then the event $\Omega^{\rm pf}_n\cap\{f_\star\in\mathcal F^{\rm comp}_n(\beta;c_\varpi,C_\varpi,c_{\rm win},C_{\rm win})\}$ has probability at least $1-n^{-2}-2n^{-c'}$.
\end{corollary}

\begin{proof}
We represent $f_\star$ by the two levels
	\begin{align*}
		x\mapsto\big(g_1(x_1),\dots,g_d(x_d)\big),\qquad v\mapsto\varphi\Big(\sum_{j=1}^dv_j\Big).
	\end{align*}
Each component of level $0$ depends on $t_0=1$ coordinate and has smoothness $\beta$. Level $1$ is infinitely differentiable on the relevant domain, so that we may use the smoothness $\beta_1:=\max\{1,d\beta_+\}$, with a radius that depends only on $(\varphi,d,\beta_+,C_\mu)$. The intervals of this representation are $[0,1]$ for level $0$ and $[-C_\mu,C_\mu]$ for level $1$, which do not depend on $(g_2,\dots,g_d)$, and the condition $b_1-a_1\ge1/K_{\mathcal G}$ of the class holds for $K_{\mathcal G}\ge1/(2C_\mu)$. Then $r^*=\min(\beta,\beta_1/d)=\beta$ for every $\beta\le\beta_+$, and \cref{A:bottleneck}\ref{it:comp-rate} holds with $k=1$ and constants that do not depend on $(g_2,\dots,g_d)$.

Put $H(x):=x_1$ and $G(v,x):=\varphi\big(v+\sum_{j=2}^dg_j(x_j)\big)$. Then $f_\star(x)=G(g_1(H(x)),x)$. Since $\varphi'$ is continuous and $|\varphi'|\ge c_G$ on $[-dC_\mu,dC_\mu]$, it has a constant sign there. Together with $|\sum_{j=2}^dg_j(x_j)|\le(d-1)C_\mu$, this gives $|G(u,x)-G(v,x)|\ge c_G|u-v|$ for all $u,v\in[-C_\mu,C_\mu]$ and $x\in[0,1]^d$. Thus \cref{A:bottleneck}\ref{it:comp-monotone} holds.

By \cref{lem:index} with $A=(1,0,\dots,0)$ and $c_{\rm sv}=C_{\rm sv}=1$, the event $\Omega^{\rm pf}_n$ has probability at least $1-n^{-2}$, and on it \cref{A:pf} holds with constants that depend only on the wavelet basis. Therefore \cref{thm:compgen} and~\cref{cor:comp} apply with $k=1$ and constants that do not depend on $(g_2,\dots,g_d)$. The final claim follows by conditioning on $(g_2,\dots,g_d)$ and the design.
\end{proof}

\subsection{Comparison with Gaussian processes}\label{D:sub:gp}

In the $d$-dimensional white noise model, let $\mathcal G^{\rm GP}$ be the class of generalized additive functions $\varphi(\sum_{j=1}^dg_j(x_j))$ on $[0,1]^d$ whose components and link have sup norms and Lipschitz constants at most one, and let $\mathcal G^{\rm GP}_n\subseteq\mathcal G^{\rm GP}$ be the finite set of functions $f_a$ from \cref{rem:gpcomp}. We write $\|\cdot\|_{\mathcal L^2}$ for the norm of $\mathcal L^2([0,1]^d)$. \citet[Theorem~1]{GiordanoRaySchmidtHieber2022} state their lower bound with a supremum over $\mathcal G^{\rm GP}$, and the proof applies their Lemma~6 to $\mathcal G^{\rm GP}_n$. For every mean-zero Gaussian process prior (possibly depending on $n$) and every $\delta\in(0,\frac14)$, this argument shows that for all sufficiently large $n$,
	\begin{align*}
		\max_{f_\star\in\mathcal G^{\rm GP}_n}\E_{f_\star}\sbr{\Pi^{\rm GP}\big(\|f-f_\star\|_{\mathcal L^2}\ge\rho_n\mid Y\big)}\ge\tfrac14-\delta,\qquad\rho_n:=C_dn^{-(2+d)/(4+4d)},
	\end{align*}
where $C_d>0$ depends only on $d$.

\paragraph{Honest Gaussian process balls} Let $\mathsf C_n(\tilde f,B\,\mathsf r_\alpha(\tilde f))$ be the credible ball of the Gaussian process posterior, with $\|\cdot\|_{\mathcal L^2}$ in place of $\nrm{\cdot}$, any center $\tilde f$ and any $B\ge1$. Suppose that, for every $f_\star\in\mathcal G^{\rm GP}_n$, this ball covers $f_\star$ with $\mathsf P_{f_\star}$-probability at least $1-\gamma$. On the event $f_\star\in\mathsf C_n(\tilde f,B\,\mathsf r_\alpha(\tilde f))$, the ball of radius $\mathsf r_\alpha(\tilde f)$ about $\tilde f$ lies in the ball of radius $(B+1)\mathsf r_\alpha(\tilde f)$ about $f_\star$. Since the former has posterior mass at least $1-\alpha$, this implies $\Pi^{\rm GP}(\|f-f_\star\|_{\mathcal L^2}\ge\rho_n\mid Y)\le\alpha$ unless $(B+1)\mathsf r_\alpha(\tilde f)\ge\rho_n$. By the first display and $B+1\le2B$, we have, for all sufficiently large $n$,
	\begin{align*}
		\max_{f_\star\in\mathcal G^{\rm GP}_n}\mathsf P_{f_\star}\big(B\mathsf r_\alpha(\tilde f)\ge\rho_n/2\big)\ge\tfrac14-\delta-\alpha-\gamma.
	\end{align*}
For $\alpha+\gamma<\frac14$ and $d\ge3$, the radius $B\mathsf r_\alpha(\tilde f)$ of an honest Gaussian process credible ball is therefore polynomially larger than the minimax rate $n^{-1/3}$ at some functions in $\mathcal G^{\rm GP}_n$, with probability bounded away from zero, for any center and inflation.

\paragraph{Regular neural networks are complexity-polished} Every regular neural network $g\in\F^\circ_{s_0}$ has $\varepsilon_n(g)^2\le s_0\log n/n$, hence $d+3\le s^*\le s_0$, and therefore lies in $\mathrm{CP}(R_n,\Lambda_n)$ with $R_n\equiv s_0+1$ and $\Lambda_n=s_0/(d+3)$. The functions $f_a$ of \cref{rem:gpcomp} have the representation
	\begin{align*}
		f_a(x)=\sigma\Big(\frac1{2k}-\sum_{j=1}^d\big\{\sigma(x_j-a_j)+\sigma(a_j-x_j)\big\}\Big),
	\end{align*}
with two hidden layers, $s_0=2d^2+4d+3$ weights and biases in $[-1,1]$ and path norm at most $2d$, for all $a$ and $k$. They are therefore regular neural networks for all $n$ with $2d\le n^{T_0}$ and $2d\le n^{T_N}$. Moreover, $|f_a|\le\frac12\le C_{\rm clip}$.

\paragraph{Other Gaussian process priors} For Gaussian wavelet-series priors, \citet[Theorem~3]{GiordanoRaySchmidtHieber2022} establish the worst-case bound $n^{-1/(d+2)}$, and the proof uses ridge functions $\varphi(x_1+\dots+x_d)$. For single-index functions, under an isotropic stationary prior (Mat\'ern with smoothness matched to $\beta$, or squared exponential with lengthscale matched to $\beta$), a concentration-function computation gives only the upper bound $n^{-\beta/(2\beta+d)}$ on the rate up to logarithmic factors, since the small-ball exponent involves the ambient dimension $d$ even for ridge functions. In contrast, the posterior under a prior that composes a Gaussian process with a random linear projection contracts at the rate set by the intrinsic dimension up to logarithmic factors, for smoothness greater than one \citep[Theorem~1]{Tokdar2011}. The lower bounds above are worst-case over classes, and, to our knowledge, none covers Gaussian processes with hyperparameters chosen from the data.

\section{Proof of \cref{deep:prop:line}}\label{app:deep}

Throughout this appendix, $d=1$, $x_i=(i-\frac12)/n$, $\Pi$ is the prior \cref{eq:prior} with $\lambda>0$, $b$, $\gamma$, $f_{\star,n}$ and $\delta_n$ are as in \cref{eq:line}, and $f_b(x):=bx$. We write $\Pi(\,\cdot\mid\mathfrak a)$ for the conditional prior of $\theta$ given the architecture $\mathfrak a$, $F_{\star,n}$ for the vector of values of $f_{\star,n}$, and $\epsilon:=Y-F_{\star,n}$ for the noise vector. We put $\varepsilon_n:=\varepsilon_n(f_{\star,n})$ and fix a constant $M\ge8$ such that \cref{thm:contr} holds for $\Pi$. As in \cref{app:honest}, $\langle\cdot,\cdot\rangle$ is the Euclidean inner product on $\R^n$, $\mathsf p_F$ is the density of $\texttt{N}(F,I)$, and $Z_{F_0}(\mathcal B)$ is the evidence \cref{eq:evid}.

Let $X_n\in\R^{n\times2}$ be the matrix with rows $(x_i,1)$, the design matrix of the linear model with a slope and an intercept. Since $n^{-1}X_n^\top X_n$ converges to a positive definite matrix, we fix $c_X>0$ such that $|X_n\vartheta|_2^2\ge c_Xn|\vartheta|_2^2$ for all $\vartheta\in\R^2$ and all sufficiently large $n$. Let
	\begin{align*}
		a^\star_n:=(X_n^\top X_n)^{-1}X_n^\top F_{\star,n},\qquad G_n:=X_na^\star_n,\qquad F^{\rm res}_n:=F_{\star,n}-G_n,
	\end{align*}
the coefficients and the vector of values of the least squares line $g_n$ fitted to $f_{\star,n}$, and the residual, so that $X_n^\top F^{\rm res}_n=0$. Then
	\begin{align}\label{line:eq:res}
		|F^{\rm res}_n|_2^2=\gamma\log n+O(\log n/n),\qquad a^\star_n\to(b,0)^\top .
	\end{align}
Indeed, let $h^{\rm res}(x):=(x-\frac12)_+-\frac x2+\frac18$, and let $H^{\rm res}$ be the vector of values of $h^{\rm res}$. A direct computation gives $\int_0^1h^{\rm res}(x)\,\mathrm dx=\int_0^1xh^{\rm res}(x)\,\mathrm dx=0$ and $\int_0^1h^{\rm res}(x)^2\,\mathrm dx=\frac1{192}$. Since $h^{\rm res}$, $x\mapsto xh^{\rm res}(x)$ and $(h^{\rm res})^2$ are Lipschitz on $[0,1]$, their sums over the design points differ from $n$ times their integrals by $O(1)$, so that $|X_n^\top H^{\rm res}|_2=O(1)$ and $|H^{\rm res}|_2^2=n/192+O(1)$. Since $x\mapsto\frac x2-\frac18$ is affine, we have $F^{\rm res}_n=\delta_n(I-Q_{\mathrm{col}\,X_n})H^{\rm res}$, and
	\begin{align*}
		|F^{\rm res}_n|_2^2=\delta_n^2\big(|H^{\rm res}|_2^2-|Q_{\mathrm{col}\,X_n}H^{\rm res}|_2^2\big),\qquad|Q_{\mathrm{col}\,X_n}H^{\rm res}|_2^2\le\frac{|X_n^\top H^{\rm res}|_2^2}{c_Xn}=O(n^{-1}),
	\end{align*}
which gives the first part of \cref{line:eq:res}. For the second, $a^\star_n-(b,0)^\top$ is $\delta_n$ times the least squares coefficients of $x\mapsto(x-\frac12)_+$, which are bounded.

Write $a^\star_n=(a^\star_{n,1},a^\star_{n,0})^\top$. Since $a^\star_n\to(b,0)^\top$ and $0<b<\min\{1,C_{\rm clip}\}$, the line $g_n(x)=\sigma(a^\star_{n,1}x+\frac12)-\frac12+a^\star_{n,0}$, $x\in[0,1]$, is a regular neural network with four parameters for all sufficiently large $n$. Every architecture has at least four parameters, and every architecture other than $(1;1)$ at least six. By \cref{line:eq:res}, and since $s^*(f_{\star,n})$ is a parameter count with $s^*(f_{\star,n})\log n\le n\varepsilon_n^2$, we have, for all sufficiently large $n$,
	\begin{align}\label{line:eq:rate}
		4\log n\le n\varepsilon_n^2\le4\log n+|F^{\rm res}_n|_2^2\le5\log n,\qquad s^*(f_{\star,n})=4 .
	\end{align}

\subsection{Prior mass near a line}\label{line:sub:mass}

A hidden unit of a neural network is \emph{active} at $x$ if its pre-activation, the corresponding entry of $W_lx^{(l-1)}-v_l$ in \cref{eq:net}, is positive. On an interval on which no hidden unit changes its state, the neural network is affine. The next lemma shows that a neural network close to the line $x\mapsto bx$ has a long affine piece whose slope and intercept are close to those of this line, and that, for every architecture, the prior probability of this event is at most a multiple of the squared distance.

\begin{lemma}[Prior mass near a line]\label{line:lem:mass}
For an architecture $\mathfrak a=(L;N_1,\dots,N_L)$, put $K_{\mathfrak a}:=3\prod_{l=1}^L(N_l+1)$ and $C_{\mathfrak a}:=9K_{\mathfrak a}^{3/2}$. Then there is $n_{\mathfrak a}\in\mathbb N$ such that the following hold for all $n\ge n_{\mathfrak a}$ and all $0<\delta\le b/(2C_{\mathfrak a})$.
\begin{enumerate}[label=(\roman*),leftmargin=*]
\item\label{it:mass:piece}For every $\theta$ with architecture $\mathfrak a$ and $\nrm{\check f_\theta-f_b}\le\delta$, there are $a_1,a_0\in\R$ and an interval $I\subseteq[0,1]$ of length at least $1/K_{\mathfrak a}$ on which no hidden unit of $\theta$ changes its state, such that
	\begin{align}
		\check f_\theta(x)=f_\theta(x)=a_1x+a_0\quad\text{for all }x\in I,\qquad|a_1-b|\le C_{\mathfrak a}\delta,\qquad|a_0|\le C_{\mathfrak a}\delta.
	\end{align}
\item\label{it:mass:prob}The prior satisfies
	\begin{align}
		\Pi\big(\nrm{\check f_\theta-f_b}\le\delta\mid\mathfrak a\big)\le2^{N_1+\dots+N_L+2}\,\big(C_{\mathfrak a}\delta/b\big)^2.
	\end{align}
\end{enumerate}
\end{lemma}

\begin{proof}
\emph{Step 1: Pieces.} Let $\theta$ have architecture $\mathfrak a$. On an interval where no unit before layer $l$ changes its state, the pre-activations of that layer are affine in $x$. Since each of its units changes its state at most once, the interval splits into at most $N_l+1$ subintervals where no unit of the first $l$ layers changes its state. By induction, $[0,1]$ is the union of at most $\prod_{l=1}^L(N_l+1)$ intervals on which no hidden unit changes its state. On each such interval $f_\theta$ is affine, and clipping therefore divides it into at most three subintervals where $\check f_\theta$ either equals $f_\theta$ or is constant. Hence $[0,1]$ is the union of at most $K_{\mathfrak a}$ intervals of this kind, and one of them, $I$, has length at least $1/K_{\mathfrak a}$.

\emph{Step 2: Coefficients.} Let $\nrm{\check f_\theta-f_b}\le\delta$, let $\check f_\theta(x)=a_1x+a_0$ on $I$, and put $p(x):=(a_1-b)x+a_0$. Let $m$ be the number of design points in $I$ and $\bar x$ their mean. For $n\ge4K_{\mathfrak a}$, we have $m\ge n/K_{\mathfrak a}-1\ge3n/(4K_{\mathfrak a})\ge2$, and since the design points are equally spaced,
	\begin{align*}
		n\delta^2\ge\sum_{i:x_i\in I}p(x_i)^2=m\,p(\bar x)^2+(a_1-b)^2\,\frac{m^3-m}{12n^2}\ge m\,p(\bar x)^2+(a_1-b)^2\,\frac{m^3}{16n^2}.
	\end{align*}
Therefore $|a_1-b|\le4(n/m)^{3/2}\delta\le7K_{\mathfrak a}^{3/2}\delta$ and $|p(\bar x)|\le(n/m)^{1/2}\delta\le2K_{\mathfrak a}^{1/2}\delta$, and, since $\bar x\in[0,1]$,
	\begin{align*}
		|a_0|\le|p(\bar x)|+|a_1-b|\le C_{\mathfrak a}\delta.
	\end{align*}
Since $C_{\mathfrak a}\delta\le b/2$, we have $a_1\ge b/2>0$. Thus $\check f_\theta$ is not constant on $I$, and hence $\check f_\theta=f_\theta$ on $I$, which proves \ref{it:mass:piece}.

\emph{Step 3: Probability.} A \emph{pattern} is a tuple $\mathfrak p=(D_1,\dots,D_L)$ of diagonal matrices $D_l\in\{0,1\}^{N_l\times N_l}$. On an interval where the active units of each layer $l$ are those selected by $D_l$, we have $x^{(l)}=D_l(W_lx^{(l-1)}-v_l)$, and hence $f_\theta(x)=a^{\mathfrak p}_1x+a^{\mathfrak p}_0$ with
	\begin{align*}
		a^{\mathfrak p}_1:=c_{\mathfrak p}^\top W_1,\qquad a^{\mathfrak p}_0:=-c_{\mathfrak p}^\top v_1+e_{\mathfrak p},\qquad c_{\mathfrak p}^\top:=W_{L+1}D_LW_L\cdots D_2W_2D_1,
	\end{align*}
where $e_{\mathfrak p}:=-v_{L+1}-\sum_{l=2}^LW_{L+1}D_LW_L\cdots D_{l+1}W_{l+1}D_lv_l$, and $c_{\mathfrak p}$ and $e_{\mathfrak p}$ do not depend on $(W_1,v_1)$. By \ref{it:mass:piece}, the event $\{\nrm{\check f_\theta-f_b}\le\delta\}$ is contained in the union, over the $2^{N_1+\dots+N_L}$ patterns, of the events
	\begin{align*}
		\Omega_{\mathfrak p}:=\cbr{|a^{\mathfrak p}_1-b|\le C_{\mathfrak a}\delta,\ |a^{\mathfrak p}_0|\le C_{\mathfrak a}\delta}.
	\end{align*}
Let the entries of $\theta$ be independent $\texttt{N}(0,\tau^2)$ variables, with $W_1\in\R^{N_1\times1}$. Given all entries of $\theta$ other than $(W_1,v_1)$, the variables $a^{\mathfrak p}_1$ and $a^{\mathfrak p}_0$ are therefore independent and normal with means $0$ and $e_{\mathfrak p}$ and common variance $\tau^2|c_{\mathfrak p}|_2^2$. If $c_{\mathfrak p}=0$, then $a^{\mathfrak p}_1=0$ and $\Omega_{\mathfrak p}$ does not occur. Otherwise, since $|a^{\mathfrak p}_1|\ge b/2$ on $\Omega_{\mathfrak p}$, a bound on the two normal densities shows that the conditional probability of $\Omega_{\mathfrak p}$ is at most
	\begin{align*}
		(2C_{\mathfrak a}\delta)^2\,\sup_{y>0}\frac{\mathrm e^{-b^2/(8y)}}{2\pi y}=(2C_{\mathfrak a}\delta)^2\,\frac{4}{\pi\mathrm e\,b^2}\le2\,\big(C_{\mathfrak a}\delta/b\big)^2.
	\end{align*}
The prior $\Pi(\,\cdot\mid\mathfrak a)$ is this normal distribution truncated to $\Theta(\mathfrak a)$. Since $\Gamma(\theta)$ is finite, the probability of $\Theta(\mathfrak a)=\{\Gamma(\theta)\le n^{T_\Gamma}\}$ under this normal distribution is at least $\frac12$ for all sufficiently large $n$, and the union bound over the patterns gives \ref{it:mass:prob}.
\end{proof}

\subsection{The smallest architecture}\label{line:sub:local}

We write the neural networks of the architecture $(1;1)$ as $f_\theta(x)=u\,\sigma(wx-v_1)-v_2$ with $\theta=(w,v_1,u,v_2)$, and we put
	\begin{align*}
		\varepsilon^{\rm near}_n:=M\varepsilon_n+\delta_n/2,\qquad\Theta^{\rm near}_n:=\cbr{\theta\in\Theta(1;1):\nrm{\check f_\theta-f_{\star,n}}\le M\varepsilon_n},
	\end{align*}
and we let $\Theta^{\rm loc}_n$ be the set of $\theta\in\Theta^{\rm near}_n$ whose hidden unit is active at every design point. Since $0\le f_{\star,n}(x)-bx\le\delta_n/2$ on $[0,1]$, every neural network within $\nrm{\cdot}$-distance $M\varepsilon_n$ of $f_{\star,n}$ is within distance $\varepsilon^{\rm near}_n$ of the line $x\mapsto bx$, and $\varepsilon^{\rm near}_n\to0$ by \cref{line:eq:rate}. The next lemma shows that the neural networks in $\Theta^{\rm loc}_n$ agree with lines at the design points, and that the rest of $\Theta^{\rm near}_n$, in which the hidden unit is inactive on a short interval at one end of $[0,1]$, has small prior probability.

\begin{lemma}[Lines and knots in the smallest architecture]\label{line:lem:local}
There is a constant $C_{\rm knot}>0$ such that the following hold for all sufficiently large $n$.
\begin{enumerate}[label=(\roman*),leftmargin=*]
\item\label{it:local:line}Every $\theta=(w,v_1,u,v_2)\in\Theta^{\rm near}_n$ has $uw\ne0$, and $a(\theta):=(uw,\,-uv_1-v_2)^\top$ satisfies $|a(\theta)-(b,0)^\top|_\infty\le C_{(1;1)}\varepsilon^{\rm near}_n$. If $\theta\in\Theta^{\rm loc}_n$, then the vector of values of $\check f_\theta$ is $X_na(\theta)$.
\item\label{it:local:knot}The prior satisfies
	\begin{align}
		\Pi\big(\Theta^{\rm near}_n\setminus\Theta^{\rm loc}_n\mid(1;1)\big)\le C_{\rm knot}\Big(\frac{\log n}n\Big)^{4/3}.
	\end{align}
\end{enumerate}
\end{lemma}

\begin{proof}
\emph{Step 1: Proof of \ref{it:local:line}.} Let $\theta\in\Theta^{\rm near}_n$, so that $\nrm{\check f_\theta-f_b}\le\varepsilon^{\rm near}_n$. For the architecture $(1;1)$, we have $K_{(1;1)}=6$, and by \cref{line:lem:mass}\ref{it:mass:piece}, for all sufficiently large $n$, there is an interval $I$ of length at least $\frac16$ on which the hidden unit does not change its state and
	\begin{align*}
		f_\theta(x)=a_1x+a_0,\qquad|a_1-b|\le C_{(1;1)}\varepsilon^{\rm near}_n,\qquad|a_0|\le C_{(1;1)}\varepsilon^{\rm near}_n.
	\end{align*}
Since $a_1\ne0$, the unit is active on $I$, so that $a_1=uw$ and $a_0=-uv_1-v_2$, which is the first claim. If the unit is active at every design point, then $f_\theta(x_i)=a_1x_i+a_0$ for all $i$, and $|f_\theta(x_i)|\le b+2C_{(1;1)}\varepsilon^{\rm near}_n<C_{\rm clip}$ for all sufficiently large $n$, so that $\check f_\theta(x_i)=f_\theta(x_i)$.

\emph{Step 2: Inactive design points.} Let $\theta\in\Theta^{\rm near}_n\setminus\Theta^{\rm loc}_n$, and let $m\ge1$ be the number of design points at which the hidden unit is inactive. Since $w\ne0$, the pre-activation $wx-v_1$ is monotone in $x$ and vanishes at $t:=v_1/w$, so that these are the $m$ smallest design points if $w>0$ and the $m$ largest if $w<0$. On these points, $\check f_\theta$ is constant, whereas $f_{\star,n}(x)-f_{\star,n}(y)\ge b(x-y)$ for $x\ge y$. Summing over the design points at which the unit is inactive and writing $\bar x$ for the mean of these points, we therefore obtain
	\begin{align*}
		nM^2\varepsilon_n^2\ge\sum_i\big(\check f_\theta-f_{\star,n}\big)(x_i)^2&\ge\frac1{2m}\sum_{i,j}\big(f_{\star,n}(x_i)-f_{\star,n}(x_j)\big)^2\\
		&\ge\frac{b^2}{2m}\sum_{i,j}(x_i-x_j)^2=b^2\sum_i(x_i-\bar x)^2=b^2\,\frac{m^3-m}{12n^2}.
	\end{align*}
Hence $m\le nt^{\max}_n$ with $t^{\max}_n:=(16M^2\varepsilon_n^2/b^2)^{1/3}$, for all sufficiently large $n$, and
	\begin{align*}
		t\in\mathcal T_n:=\big(0,\ t^{\max}_n+n^{-1}\big]\cup\big[1-t^{\max}_n-n^{-1},\ 1\big),
	\end{align*}
a set of Lebesgue measure at most $4t^{\max}_n$, since $nt^{\max}_n\ge1$ for all sufficiently large $n$.

\emph{Step 3: Proof of \ref{it:local:knot}.} By Steps~1 and~2, $\Theta^{\rm near}_n\setminus\Theta^{\rm loc}_n$ is contained in
	\begin{align*}
		\cbr{|uw-b|\le C_{(1;1)}\varepsilon^{\rm near}_n,\ |uv_1+v_2|\le C_{(1;1)}\varepsilon^{\rm near}_n,\ v_1/w\in\mathcal T_n}.
	\end{align*}
Let the entries of $\theta$ be independent $\texttt{N}(0,\tau^2)$ variables, with density $\varphi_\tau$. Given $(w,v_1,u)$, the second condition has probability at most $2C_{(1;1)}\varepsilon^{\rm near}_n\varphi_\tau(0)$. Given $(w,u)$, the third has probability at most $4t^{\max}_n|w|\varphi_\tau(0)$. Given $w\ne0$, the first has probability at most $2C_{(1;1)}\varepsilon^{\rm near}_n\varphi_\tau(0)/|w|$. Hence the probability of this set under this normal distribution is at most $16C_{(1;1)}^2\varphi_\tau(0)^3(\varepsilon^{\rm near}_n)^2t^{\max}_n$, and its probability under $\Pi(\,\cdot\mid(1;1))$ is at most twice as large for all sufficiently large $n$, as in Step~3 of the proof of \cref{line:lem:mass}. By \cref{line:eq:rate}, $(\varepsilon^{\rm near}_n)^2t^{\max}_n$ is at most a multiple of $(\log n/n)^{4/3}$.
\end{proof}

For $\theta\in\Theta^{\rm near}_n$, let $\vartheta(\theta):=a(\theta)-a^\star_n$. We put $\hat\vartheta:=(X_n^\top X_n)^{-1}X_n^\top\epsilon$, so that $X_n\hat\vartheta=Q_{\mathrm{col}\,X_n}\epsilon$ and $|X_n\hat\vartheta|_2^2$ has the $\chi^2_2$ distribution. Let $\Pi^{\rm loc}(\,\cdot\mid Y)$ be the posterior distribution of $\theta$ given $\mathfrak a=(1;1)$ and $\theta\in\Theta^{\rm loc}_n$, and put
	\begin{align*}
		\zeta(\theta):=(X_n^\top X_n)^{1/2}\big(\vartheta(\theta)-\hat\vartheta\big),\qquad\text{so that}\qquad|\zeta(\theta)|_2=|X_n(\vartheta(\theta)-\hat\vartheta)|_2 .
	\end{align*}

\begin{lemma}[Posterior on the lines]\label{line:lem:gauss}
In $\mathsf P_{f_{\star,n}}$-probability,
	\begin{align}
		\sup_{\psi}\Big|\E_{\Pi^{\rm loc}}\sbr{\psi(\zeta(\theta))\mid Y}-\frac1{2\pi}\int_{\R^2}\psi(\zeta)\,\mathrm e^{-|\zeta|_2^2/2}\,\mathrm d\zeta\Big|\to0,\label{line:eq:gauss}
	\end{align}
where the supremum is over the measurable functions $\psi:\R^2\to\R$ with $|\psi(\zeta)|\le1+|\zeta|_2^2$. Moreover, for every $\eta>0$,
	\begin{align}
		\mathsf P_{f_{\star,n}}\Big(Z_{F_{\star,n}}\big(\{\mathfrak a=(1;1),\ \theta\in\Theta^{\rm loc}_n\}\big)\ge\pi(4)\,n^{-1-\gamma/2-\eta}\Big)\to1.\label{line:eq:evid}
	\end{align}
\end{lemma}

\begin{proof}
\emph{Step 1: Density of the coefficients.} Let $p_{(1;1)}$ be the value of $p_{\mathfrak a}$ in \cref{rem:joint} for $\mathfrak a=(1;1)$, namely the probability under the normal distribution of $\Theta(1;1)=\{\max\{|w|,|u|,|uw|\}\le n^{T_\Gamma}\}$, so that $p_{(1;1)}\to1$. Let $\mathcal U_n$ be the set of $(w,v_1)$ with $w\ne0$ for which the hidden unit is active at every design point,
	\begin{align*}
		\mathcal U_n:=\cbr{w>0,\ v_1<wx_1}\cup\cbr{w<0,\ v_1<wx_n}.
	\end{align*}
On $\{w\ne0\}$, the map $(w,v_1,u,v_2)\mapsto(w,v_1,uw,-uv_1-v_2)$ is one-to-one with Jacobian determinant of absolute value $|w|$. Hence, under $\Pi(\,\cdot\mid(1;1))$, the restriction of the distribution of $a(\theta)=(a_1,a_0)$ to $\{(w,v_1)\in\mathcal U_n\}$ has the Lebesgue density
	\begin{align*}
		\mathsf q_n(a_1,a_0)&:=\frac1{p_{(1;1)}}\int_{\mathcal U_n}\varphi_\tau(w)\,\varphi_\tau(v_1)\,\varphi_\tau\Big(\frac{a_1}w\Big)\,\varphi_\tau\Big(a_0+\frac{a_1v_1}w\Big)\,\mathbf 1_n(w,a_1)\,\frac{\mathrm dw\,\mathrm dv_1}{|w|},\\
		\mathbf 1_n(w,a_1)&:=\mathbf 1\cbr{\max\{|w|,|a_1/w|,|a_1|\}\le n^{T_\Gamma}}.
	\end{align*}
Let $\mathsf q$ be defined in the same way without the factor $1/p_{(1;1)}$ and the indicator $\mathbf 1_n$, and with $\{w>0,v_1<0\}\cup\{w<0,v_1<w\}$ in place of $\mathcal U_n$. For $b/2\le a_1\le2$, the integrand is at most $\varphi_\tau(0)\varphi_\tau(w)\varphi_\tau(v_1)\varphi_\tau(b/(2w))/|w|$, which is integrable and does not depend on $(a_1,a_0)$. By dominated convergence, $\mathsf q$ is continuous on $[b/2,2]\times\R$. For $b/2\le a_1\le2$, the indicator $\mathbf 1_n(w,a_1)$ equals one if $2n^{-T_\Gamma}\le|w|\le n^{T_\Gamma}$, and the indicator of $\mathcal U_n$ converges almost everywhere. Hence the integrands of $p_{(1;1)}\mathsf q_n$ and $\mathsf q$ differ only on a set of $(w,v_1)$ that does not depend on $(a_1,a_0)$ and whose indicator tends to zero almost everywhere, and by dominated convergence, $\mathsf q_n\to\mathsf q$ uniformly on $[b/2,2]\times\R$. Since $\mathsf q(b,0)>0$ and $\varepsilon^{\rm near}_n\to0$, it follows that
	\begin{align}\label{line:eq:q}
		\sup\cbr{\Big|\frac{\mathsf q_n(a)}{\mathsf q(b,0)}-1\Big|:\ |a-(b,0)^\top|_\infty\le C_{(1;1)}\varepsilon^{\rm near}_n}\to0 .
	\end{align}

\emph{Step 2: Local coordinates.} Let $\mathcal H_n:=\{\vartheta(\theta):\theta\in\Theta^{\rm loc}_n\}$. By \cref{line:lem:local}\ref{it:local:line}, the vector of values of $\check f_\theta$ is $\check F_\theta=G_n+X_n\vartheta(\theta)$ for $\theta\in\Theta^{\rm loc}_n$. Since $Y-G_n=\epsilon+F^{\rm res}_n$ and $X_n^\top F^{\rm res}_n=0$, we have, with $\vartheta=\vartheta(\theta)$,
	\begin{align*}
		\log\frac{\mathsf p_{\check F_\theta}(Y)}{\mathsf p_{G_n}(Y)}=\langle\epsilon,X_n\vartheta\rangle-\tfrac12|X_n\vartheta|_2^2=\tfrac12|X_n\hat\vartheta|_2^2-\tfrac12|X_n(\vartheta-\hat\vartheta)|_2^2 .
	\end{align*}
For $(w,v_1)\in\mathcal U_n$, the values of $\check f_\theta$ at the design points depend on $\theta$ only through $a(\theta)$, and so does the condition $\nrm{\check f_\theta-f_{\star,n}}\le M\varepsilon_n$. Since $uw\ne0$ on $\Theta^{\rm near}_n$, the distribution of $\vartheta(\theta)$ under the restriction of $\Pi(\,\cdot\mid(1;1))$ to $\Theta^{\rm loc}_n$ has the Lebesgue density $\mathsf q_n(a^\star_n+\vartheta)$ on $\mathcal H_n$. With the substitution $\zeta=(X_n^\top X_n)^{1/2}(\vartheta-\hat\vartheta)$, every measurable $\psi\ge0$ therefore satisfies
	\begin{align}\label{line:eq:int}
	\begin{split}
		&\int_{\Theta^{\rm loc}_n}\psi(\zeta(\theta))\,\frac{\mathsf p_{\check F_\theta}(Y)}{\mathsf p_{G_n}(Y)}\,\mathrm d\Pi(\theta\mid(1;1))\\
		&\qquad=\frac{\mathsf q(b,0)\,\mathrm e^{|X_n\hat\vartheta|_2^2/2}}{\det(X_n^\top X_n)^{1/2}}\int_{\zeta(\mathcal H_n)}\psi(\zeta)\,(1+\nu_n(\zeta))\,\mathrm e^{-|\zeta|_2^2/2}\,\mathrm d\zeta,
	\end{split}
	\end{align}
where $\zeta(\mathcal H_n)$ is the image of $\mathcal H_n$ under the substitution and $1+\nu_n$ is $\mathsf q_n(a^\star_n+\vartheta)/\mathsf q(b,0)$ in these coordinates. By \cref{line:lem:local}\ref{it:local:line} and \cref{line:eq:q}, we have $\sup_{\zeta\in\zeta(\mathcal H_n)}|\nu_n(\zeta)|\to0$.

\emph{Step 3: Range of the local coordinates.} We show that, with probability tending to one,
	\begin{align}\label{line:eq:range}
		\cbr{\zeta\in\R^2:|\zeta|_2\le\sqrt{\log n}}\subseteq\zeta(\mathcal H_n).
	\end{align}
Since $|X_n\hat\vartheta|_2^2$ has the $\chi^2_2$ distribution, $|X_n\hat\vartheta|_2^2\le\log n$ with probability tending to one. On this event, let $\vartheta$ satisfy $|X_n(\vartheta-\hat\vartheta)|_2\le\sqrt{\log n}$, and put $a=(a_1,a_0)^\top:=a^\star_n+\vartheta$. Then
	\begin{align*}
		|X_n\vartheta|_2\le2\sqrt{\log n},\qquad|\vartheta|_2\le2\Big(\frac{\log n}{c_Xn}\Big)^{1/2},
	\end{align*}
so that $a\to(b,0)^\top$ by \cref{line:eq:res}, uniformly in $\vartheta$. For all sufficiently large $n$, the parameter $\theta:=(a_1,-1,1,1-a_0)$ lies in $\Theta(1;1)$, its hidden unit is active on $[0,1]$, and $\check f_\theta(x)=f_\theta(x)=a_1x+a_0$ on $[0,1]$, since $|a_1|+|a_0|<C_{\rm clip}$. By \cref{line:eq:res,line:eq:rate},
	\begin{align*}
		|X_na-F_{\star,n}|_2\le|X_n\vartheta|_2+|F^{\rm res}_n|_2\le\big(2+\sqrt\gamma\big)\sqrt{\log n}+1\le M\sqrt n\,\varepsilon_n
	\end{align*}
for all sufficiently large $n$, since $M\ge8$. Hence $\theta\in\Theta^{\rm loc}_n$ and $\vartheta=\vartheta(\theta)\in\mathcal H_n$, which proves \cref{line:eq:range}.

\emph{Step 4: Conclusion.} Let $|\psi(\zeta)|\le1+|\zeta|_2^2$. Applying \cref{line:eq:int} to the positive and negative parts of $\psi$ and to $\psi\equiv1$, we obtain $\E_{\Pi^{\rm loc}}\sbr{\psi(\zeta(\theta))\mid Y}$ as the ratio of the integrals of $\psi(1+\nu_n)\mathrm e^{-|\zeta|_2^2/2}$ and of $(1+\nu_n)\mathrm e^{-|\zeta|_2^2/2}$ over $\zeta(\mathcal H_n)$. On the event \cref{line:eq:range}, the first integral differs from $\int_{\R^2}\psi(\zeta)\mathrm e^{-|\zeta|_2^2/2}\mathrm d\zeta$ by at most
	\begin{align*}
		\sup_{\zeta\in\zeta(\mathcal H_n)}|\nu_n(\zeta)|\int_{\R^2}(1+|\zeta|_2^2)\,\mathrm e^{-|\zeta|_2^2/2}\,\mathrm d\zeta+\int_{|\zeta|_2>\sqrt{\log n}}(1+|\zeta|_2^2)\,\mathrm e^{-|\zeta|_2^2/2}\,\mathrm d\zeta,
	\end{align*}
which tends to zero and does not depend on $\psi$. With $\psi\equiv1$, the second integral tends to $2\pi$, and \cref{line:eq:gauss} follows.

For \cref{line:eq:evid}, the architecture $(1;1)$ has prior probability $\pi(4)$, and
	\begin{align*}
		\log\frac{\mathsf p_{G_n}(Y)}{\mathsf p_{F_{\star,n}}(Y)}=-\langle\epsilon,F^{\rm res}_n\rangle-\tfrac12|F^{\rm res}_n|_2^2 .
	\end{align*}
By \cref{line:eq:res}, the bound $\det(X_n^\top X_n)\le n^2$ and \cref{line:eq:int} with $\psi\equiv1$, we have, with probability tending to one,
	\begin{align*}
		Z_{F_{\star,n}}\big(\{\mathfrak a=(1;1),\ \theta\in\Theta^{\rm loc}_n\}\big)\ge\pi(4)\,\frac{3\mathsf q(b,0)}{n}\,\exp\cbr{-\tfrac\gamma2\log n-1-|\langle\epsilon,F^{\rm res}_n\rangle|}.
	\end{align*}
Since $\langle\epsilon,F^{\rm res}_n\rangle$ is normal with mean zero and variance $|F^{\rm res}_n|_2^2\le\gamma\log n+1$, it is at most $\frac\eta2\log n$ in absolute value with probability tending to one, and \cref{line:eq:evid} follows.
\end{proof}

\subsection{Proof of \cref{deep:prop:line}}\label{line:sub:proof}

\begin{proof}[Proof of \cref{deep:prop:line}]
Put $\eta_\gamma:=\frac18\min\{4\lambda-\gamma,\ \frac23-\gamma\}>0$.

\emph{Step 1: Posterior mass outside $\Theta^{\rm loc}_n$.} Let $S_0\ge6$ be an integer with $\lambda(S_0-3)\ge\gamma/2+\eta_\gamma+4$, and let
	\begin{align*}
		\mathcal B^{\rm far}_n&:=\cbr{\nrm{f-f_{\star,n}}>M\varepsilon_n},\qquad\mathcal B^{\rm big}_n:=\cbr{s>S_0},\\
		\mathcal B^{\rm mid}_n&:=\cbr{6\le s\le S_0,\ \nrm{f-f_{\star,n}}\le M\varepsilon_n},\qquad\mathcal B^{\rm knot}_n:=\cbr{\mathfrak a=(1;1),\ \theta\in\Theta^{\rm near}_n\setminus\Theta^{\rm loc}_n}.
	\end{align*}
Since $(1;1)$ is the only architecture with fewer than six parameters, the complement of the union of these four sets is $\{\mathfrak a=(1;1),\theta\in\Theta^{\rm loc}_n\}$. For all sufficiently large $n$, we have $\|f_{\star,n}\|_\infty\le C_{\rm clip}$, and by \cref{thm:contr} and \cref{line:eq:rate}, $\Pi(\mathcal B^{\rm far}_n\mid Y)\le n^{-4}$ with probability at least $1-5n^{-1/2}$. For the other three sets, we use \cref{eq:evid:ratio} with the lower bound $\pi(4)n^{-1-\gamma/2-\eta_\gamma}$ on the evidence, for which $\mathsf P_{f_{\star,n}}(Z_{F_{\star,n}}<\pi(4)n^{-1-\gamma/2-\eta_\gamma})\to0$ by \cref{line:eq:evid}. Since $\pi(s)=\pi(4)n^{-\lambda(s-4)}$ for $s\in P(\mathcal A)$, we have $\Pi(\mathcal B^{\rm big}_n)\le2\pi(4)n^{-\lambda(S_0-3)}$ for $n^\lambda\ge2$, and \cref{eq:evid:ratio} with threshold $n^{-2}$ for the posterior probability gives
	\begin{align*}
		\mathsf P_{f_{\star,n}}\big(\Pi(\mathcal B^{\rm big}_n\mid Y)>n^{-2}\big)\le o(1)+2n^{\gamma/2+\eta_\gamma+3-\lambda(S_0-3)}\to0 .
	\end{align*}
For all sufficiently large $n$, the set of architectures with at most $S_0$ parameters is finite and does not depend on $n$, and every architecture with $s\ge6$ parameters has prior probability at most $\pi(s)\le\pi(4)n^{-2\lambda}$. By \cref{line:eq:rate} and \cref{line:lem:mass}\ref{it:mass:prob} with $\delta=\varepsilon^{\rm near}_n$, there is therefore a constant $C$ such that $\Pi(\mathcal B^{\rm mid}_n)\le C\pi(4)n^{-2\lambda-1}\log n$ for all sufficiently large $n$. Moreover, by \cref{line:lem:local}\ref{it:local:knot}, we have $\Pi(\mathcal B^{\rm knot}_n)\le C_{\rm knot}\pi(4)(\log n/n)^{4/3}$. Applying \cref{eq:evid:ratio} with threshold $n^{-\eta_\gamma}$, we obtain
	\begin{align*}
		\mathsf P_{f_{\star,n}}\big(\Pi(\mathcal B^{\rm mid}_n\mid Y)>n^{-\eta_\gamma}\big)&\le o(1)+Cn^{2\eta_\gamma+\gamma/2-2\lambda}\log n\to0,\\
		\mathsf P_{f_{\star,n}}\big(\Pi(\mathcal B^{\rm knot}_n\mid Y)>n^{-\eta_\gamma}\big)&\le o(1)+C_{\rm knot}n^{2\eta_\gamma+\gamma/2-1/3}(\log n)^{4/3}\to0,
	\end{align*}
since $2\eta_\gamma+\gamma/2-2\lambda\le-2\eta_\gamma$ and $2\eta_\gamma+\gamma/2-\frac13\le-2\eta_\gamma$ by the choice of $\eta_\gamma$. Hence, with probability tending to one,
	\begin{align}\label{line:eq:bad}
		\Pi\big(\mathcal B^{\rm far}_n\cup\mathcal B^{\rm big}_n\mid Y\big)\le2n^{-2},\qquad\Pi\big(\mathcal B^{\rm mid}_n\cup\mathcal B^{\rm knot}_n\mid Y\big)\le2n^{-\eta_\gamma}.
	\end{align}
Since the hidden unit of every $\theta\in\Theta^{\rm loc}_n$ is active at every design point, \cref{eq:line:arch} follows.

\emph{Step 2: Posterior mean.} Let $\tilde F:=G_n+X_n\hat\vartheta$, and write $F$ and $\hat F$ for the vectors of values of $f$ and $\hat f$. By \cref{line:eq:res}, $|\tilde F-F_{\star,n}|_2\le|F^{\rm res}_n|_2+|X_n\hat\vartheta|_2\le(1+\sqrt\gamma)\sqrt{\log n}+1$ with probability tending to one. Every prior draw satisfies $|F-F_{\star,n}|_2\le2C_{\rm clip}\sqrt n$, and on $\mathcal B^{\rm mid}_n\cup\mathcal B^{\rm knot}_n$ we have $|F-F_{\star,n}|_2\le M(5\log n)^{1/2}$ by \cref{line:eq:rate}. By \cref{line:eq:bad}, we therefore have
	\begin{align}\label{line:eq:badmoment}
		\E_\Pi\sbr{|F-\tilde F|_2^2\,\mathbf 1\{\theta\notin\Theta^{\rm loc}_n\text{ or }\mathfrak a\ne(1;1)\}\mid Y}\to0
	\end{align}
in probability. For $\mathfrak a=(1;1)$ and $\theta\in\Theta^{\rm loc}_n$, \cref{line:lem:local}\ref{it:local:line} gives
	\begin{align}\label{line:eq:locdev}
		F-\tilde F=X_n\big(\vartheta(\theta)-\hat\vartheta\big),\qquad|F-\tilde F|_2=|\zeta(\theta)|_2 .
	\end{align}
By \cref{line:eq:gauss} with the coordinates of $\zeta$ as $\psi$, the posterior mean of $\zeta(\theta)$ under $\Pi^{\rm loc}$ tends to zero, and hence so does that of $X_n(\vartheta(\theta)-\hat\vartheta)=X_n(X_n^\top X_n)^{-1/2}\zeta(\theta)$, since $X_n(X_n^\top X_n)^{-1/2}$ is an isometry. Combining this with \cref{line:eq:badmoment} and the Cauchy--Schwarz inequality, we obtain
	\begin{align}\label{line:eq:mean}
		|\hat F-\tilde F|_2\to0\qquad\text{in probability}.
	\end{align}

\emph{Step 3: Spread and radius.} Since $\hat F$ is the posterior mean of $F$, we have $n\widehat V=\E_\Pi\sbr[0]{|F-\tilde F|_2^2\mid Y}-|\hat F-\tilde F|_2^2$. By \cref{line:eq:gauss} with $\psi(\zeta)=|\zeta|_2^2$, the posterior mean of $|\zeta(\theta)|_2^2$ under $\Pi^{\rm loc}$ tends to $2$. Together with \cref{line:eq:locdev,line:eq:bad,line:eq:badmoment,line:eq:mean}, this gives \cref{eq:line:spread}.

By \cref{line:eq:locdev}, we have $\big||F-\hat F|_2-|\zeta(\theta)|_2\big|\le|\hat F-\tilde F|_2$ for $\mathfrak a=(1;1)$ and $\theta\in\Theta^{\rm loc}_n$. For $x>0$, it follows that, on the event \cref{line:eq:bad},
	\begin{align*}
		\Pi\big(n\nrm{f-\hat f}^2\le x\mid Y\big)&\ge\Pi^{\rm loc}\big(|\zeta(\theta)|_2\le\sqrt x-|\hat F-\tilde F|_2\mid Y\big)-2n^{-\eta_\gamma}-2n^{-2},\\
		\Pi\big(n\nrm{f-\hat f}^2\le x\mid Y\big)&\le\Pi^{\rm loc}\big(|\zeta(\theta)|_2\le\sqrt x+|\hat F-\tilde F|_2\mid Y\big)+2n^{-\eta_\gamma}+2n^{-2}.
	\end{align*}
By \cref{line:eq:gauss} with indicators of balls as $\psi$, $\Pi^{\rm loc}(|\zeta(\theta)|_2\le y\mid Y)$ tends to $1-\mathrm e^{-y^2/2}$ in probability, uniformly in $y\ge0$. By \cref{line:eq:mean}, we therefore have, for every $x>0$,
	\begin{align*}
		\Pi\big(n\nrm{f-\hat f}^2\le x\mid Y\big)\to1-\mathrm e^{-x/2}\qquad\text{in probability}.
	\end{align*}
The limit is continuous and increasing in $x$ and equals $1-\alpha$ at $x=2\log(1/\alpha)$, which gives \cref{eq:line:radius}.

\emph{Step 4: Error and coverage.} Since $X_n^\top F^{\rm res}_n=0$, we have
	\begin{align*}
		|\tilde F-F_{\star,n}|_2^2=|X_n\hat\vartheta-F^{\rm res}_n|_2^2=|X_n\hat\vartheta|_2^2+|F^{\rm res}_n|_2^2=\gamma\log n+O_{\mathsf P}(1)
	\end{align*}
by \cref{line:eq:res}, and \cref{eq:line:error} follows from \cref{line:eq:mean}. Finally, by \cref{eq:line:radius,eq:line:error}, the ratio $\nrm{\hat f-f_{\star,n}}^2/\mathsf r_\alpha^2$ divided by $\log n$ tends to $\gamma/(2\log(1/\alpha))$ in probability, which gives \cref{eq:line:fail,eq:line:cover}.
\end{proof}

For the corrected ball, let \cref{line:eq:bad} hold. Then $\Pi(s>S_0\mid Y)\le2n^{-2}$ and $\Pi(6\le s\le S_0\mid Y)\le2n^{-2}+2n^{-\eta_\gamma}$. Since $J$ is nondecreasing, $J(S_0)\le\Upsilon S_0\log n+1$ and $J(s)\le n$ for all $s$, we have
	\begin{align*}
		J(4)\le\E_\Pi\sbr{J(s)\mid Y}\le J(4)+(\Upsilon S_0\log n+1)\del{2n^{-2}+2n^{-\eta_\gamma}}+2n^{-1}.
	\end{align*}
Since $J(4)=\lceil4\Upsilon\log n\rceil$ for all sufficiently large $n$, \cref{eq:corr}, \cref{eq:line:radius} and \cref{eq:line:error} give, in $\mathsf P_{f_{\star,n}}$-probability,
	\begin{align*}
		\frac{n(\mathsf r^\sharp_\alpha)^2}{\log n}\to2\Upsilon,\qquad\frac{\nrm{\hat f-f_{\star,n}}^2}{(\mathsf r^\sharp_\alpha)^2}\to\frac{\gamma}{2\Upsilon}.
	\end{align*}

\section{Proofs for \cref{sec:pert}}\label{app:pert}\label{A:app:main}

\Cref{thm:contr} and the complexity lower bound \cref{A:eq:lowcomp} are proved for $\Pi^+$ in \cref{A:app:contr,A:app:complexity}. The lower bound on the credible radius under $\Pi^+$ follows from the conditional distribution \cref{eq:cond} of the perturbation.

\begin{lemma}[Anti-concentration via Anderson's inequality]\label{lem:spread}
Let $\delta>0$ and $S\ge1$. Then for every $Y$ and every center $\tilde f$, which may depend on $Y$,
	\begin{align}
		\Pi^+(\nrm{f-\tilde f}\le\delta\mid Y)\le\Pi^+(s<S\mid Y)+\mathsf P\del{\chi^2_{J(S)}\le2n\delta^2}.
	\end{align}
\end{lemma}
\begin{proof}
Fix $(s,\theta)$ with $s\ge S$, and write $J:=J(s)$. Let $w:=\check f_\theta+\Psi_J m_{s,\theta}-\tilde f$ and $c:=\Psi_J^\top w/n$. By \cref{A:eq:zcoord}, given $(s,\theta,Y)$, we have $z-m_{s,\theta}\sim \texttt{N}(0,(2n)^{-1}I_J)$ and
	\begin{align*}
		\nrm{f-\tilde f}^2=\nrm{(I-Q_J)w}^2+|c+z-m_{s,\theta}|_2^2.
	\end{align*}
By Anderson's inequality \citep{Anderson1955}, the conditional probability of $\{\nrm{f-\tilde f}\le\delta\}$ given $(s,\theta,Y)$ is at most
	\begin{align*}
		\mathsf P(|c+z-m_{s,\theta}|_2\le\delta)\le\mathsf P(|z-m_{s,\theta}|_2\le\delta)=\mathsf P(\chi^2_J\le2n\delta^2)\le\mathsf P(\chi^2_{J(S)}\le2n\delta^2),
	\end{align*}
where the last inequality holds because $J\ge J(S)$ and $\mathsf P(\chi^2_J\le x)$ is nonincreasing in $J$. Integrating over $(s,\theta)$ proves the claim.
\end{proof}

\begin{proof}[Proof of \cref{thm:main}]
Let $n_0$, $n_0'$, $C_{\rm pm}$, $U$, $\bar S$, $K'$ and $\Omega^+_n$ be those of \cref{lem:omega}, let $C_F$ be as in \cref{lem:centre}, and put
	\begin{align*}
		p_n:=n^{-1}+n^{-2\Upsilon}+\mathrm e^{-n^2/(4\tau^2)}+n^{-\Upsilon(\log2-1/2)/2}.
	\end{align*}
Let $n_1\ge\max\{4,n_0,n_0',\alpha^{-1},\mathrm e^{C_F/M^2}\}$ be such that $\Upsilon\log n\le n$ and $p_n<1-\alpha$ for all $n\ge n_1$. Fix $n\ge n_1$, $\bar\Lambda\ge4\Upsilon$ and $f_\star$ with $\|f_\star\|_\infty\le C_{\rm clip}$. By \cref{A:eq:Omega}, we have $\mathsf P_{f_\star}((\Omega^+_n)^c)\le6n^{-1/2}+2n^{-0.8\Upsilon}\le8n^{-\min\{1/2,\,0.8\Upsilon\}}$, and we work on $\Omega^+_n$ in the following steps.

\emph{Step 1: Center and size.} By \cref{lem:centre}, we have $\nrm{\hat f^+-f_\star}\le\E_{\Pi^+}\sbr[0]{\nrm{f-f_\star}\mid Y}\le2M\varepsilon_n$ and $\mathsf r^+_\alpha\le3M\varepsilon_n$.

\emph{Step 2: Lower bound on the radius.} Let $f_\star\in\mathcal F^{\rm CP}_n(\bar\Lambda)$, and let $s_{\rm cut}$ and $\delta_{\rm cut}^2=J(s_{\rm cut})/(4n)$ be as in Step~2 of the proof of \cref{thm:corr}, so that $f_\star\in\mathcal F^{\rm sep}_{\bar R_n}$ and $\delta_{\rm cut}^2\ge\kappa(\bar\Lambda)^2\varepsilon_n^2$. Since $\{s<s_{\rm cut}\}=\{s\le s^*/\bar R_n\}$, \cref{A:eq:lowcomp} gives
	\begin{align*}
		\Pi^+(s<s_{\rm cut}\mid Y)\le n^{-1}+n^{-2\Upsilon}+\mathrm e^{-n^2/(4\tau^2)}.
	\end{align*}
Let $\tilde f$ be any center, which may depend on $Y$. Since $J(s_{\rm cut})\ge J(1)\ge\Upsilon\log n$ and $\mathsf P(\chi^2_J\le J/2)\le(\mathrm e^{1/2}/2)^{J/2}$ by \cref{A:eq:chernoff}, \cref{lem:spread} with $S=s_{\rm cut}$ and $\delta=\delta_{\rm cut}$ yields
	\begin{align*}
		\Pi^+(\nrm{f-\tilde f}\le\delta_{\rm cut}\mid Y)\le p_n<1-\alpha,\qquad\text{and hence}\qquad\mathsf r^+_\alpha(\tilde f)\ge\delta_{\rm cut}\ge\kappa(\bar\Lambda)\varepsilon_n.
	\end{align*}

\emph{Step 3: The posterior mean as center.} By Steps~1 and~2, we have
	\begin{align*}
		\nrm{\hat f^+-f_\star}\le2M\varepsilon_n=B(\bar\Lambda)\kappa(\bar\Lambda)\varepsilon_n\le B(\bar\Lambda)\mathsf r^+_\alpha.
	\end{align*}
Thus, for $n\ge n_1$, the event in \cref{eq:main:cov} contains $\Omega^+_n$ for every $f_\star\in\mathcal F^{\rm CP}_n(\bar\Lambda)$, and the event in \cref{eq:main:size} contains $\Omega^+_n$ for every $f_\star$ with $\|f_\star\|_\infty\le C_{\rm clip}$. The threshold $n_1$ does not depend on $\bar\Lambda$ or on the profiles.

\emph{Step 4: The network part as center.} Let $w:=\check f_\theta-f_\star$ and $J:=J(s)$. By \cref{A:eq:decomp} and $\nrm{(I-\frac12Q_J)w}\ge\frac12\nrm w$, we have on $\Omega^{\rm noise}_n$
	\begin{align*}
		\nrm{\check f_\theta-f_\star}\le2\del{\nrm{f-f_\star}+\sqrt{J(s)/n}+|z-m_{s,\theta}|_2},
	\end{align*}
and $\E_{\Pi^+}\sbr[0]{|z-m_{s,\theta}|_2\mid s,\theta,Y}\le\sqrt{J(s)/(2n)}$ by \cref{A:eq:zcoord}. By \cref{A:eq:Jbound} with the constants $\bar S$ and $K'$ of $\Pi^+$, Jensen's inequality and Step~1, and since $\Pi^+(s>\bar S\mid Y)\le\mathrm e^{-n\varepsilon_n^2}\le\varepsilon_n$ on $\Omega^+_n$, we have
	\begin{align*}
		\nrm{\hat g-f_\star}&\le2\E_{\Pi^+}\sbr{\nrm{f-f_\star}\mid Y}+(2+\sqrt2)\,\E_{\Pi^+}\sbr{\sqrt{J(s)/n}\mid Y}\le C_g\varepsilon_n,\\
		C_g&:=4M+4\del{1+\sqrt{\Upsilon(K'+1)+1}}.
	\end{align*}
On $U^c$, we have $\nrm{f-\hat g}\le(M+C_g)\varepsilon_n$. As in the proof of \cref{lem:centre}, it follows that $\mathsf r^+_\alpha(\hat g)\le M'\varepsilon_n$ with $M':=M+C_g$. If moreover $f_\star\in\mathcal F^{\rm CP}_n(\bar\Lambda)$, Step~2 with $\tilde f=\hat g$ shows that $\mathsf r^+_\alpha(\hat g)\ge\kappa(\bar\Lambda)\varepsilon_n$. Therefore $\nrm{\hat g-f_\star}\le C_g\varepsilon_n\le B'(\bar\Lambda)\mathsf r^+_\alpha(\hat g)$, and the events of part \ref{it:main-net} contain $\Omega^+_n$.
\end{proof}

\section{Details of the numerical experiments}\label{app:sim}

This appendix describes the samplers and the competing procedures of \cref{sec:sim}, defines the six regression functions, and reports further results.

\subsection{Samplers}\label{F:app:samplers}

\paragraph{Neural network priors} For each width, the sampler of \cref{sec:sim} draws $N_{\rm part}$ particles of the inner weights and biases from the prior and tempers the integrated likelihood, choosing each temperature so that the conditional effective sample size is a fixed fraction of $N_{\rm part}$. At each temperature, it performs systematic resampling and applies $K$ Hamiltonian Monte Carlo moves with $10$ leapfrog steps, a diagonal inverse mass matrix given by the particle variances, and a step size adapted to a target acceptance rate of $0.7$. The product of the mean incremental weights estimates the marginal likelihood of the width. We perform a screening run with $N_{\rm part}=128$, $K=4$ and fraction $0.6$ for every width, followed by a final run with $N_{\rm part}=256$, $K=12$ and fraction $0.8$ for the widths whose screening weight is within $80$ nats of the best. For the additive function, the composition and the bumps, the screening runs underestimate the marginal likelihood by up to about $60$ nats. At $n=1000$, repeated final runs agree to within $20$ nats, and their posterior mean is at least as accurate as the best of $16$ optimization runs of the same neural network. For the perturbation, the columns of $\Psi$ are the orthonormal DCT-II basis vectors of length $n$, multiplied by $\sqrt n$ so that $\Psi^\top\Psi=nI$, with their coordinates randomly permuted and multiplied by random signs, both drawn once for each data set independently of the data. The columns are ordered from the highest frequency down, so that the column spaces of $\Psi_J$ are nested in $J$. Since the coordinates are permuted at random, the frequency of a column has no geometric meaning on $[0,1]^5$, and for fixed $J$ and $v\in\R^n$ the average over the permutation and the signs is $\E\sbr[0]{\nrm{Q_Jv}^2}=(J/n)\nrm{v}^2$. Posterior draws of $f$ are obtained by sampling the output layer and the perturbation, eight times per particle, from their conditional Gaussian distributions.

\paragraph{Competing procedures} The three neural network procedures of \cref{sec:sim} use a fully connected neural network with three hidden layers of width $64$. They train on a random $90\%$ of the data and hold out the remaining $10\%$ for early stopping, using full-batch Adam with learning rate $3\cdot10^{-3}$, weight decay $10^{-5}$, at most $3000$ steps and patience $300$. Errors and radii are computed on the full design. The center of the deep ensemble is the mean of its members. Monte Carlo dropout uses dropout probability $0.1$ after every hidden layer and $200$ stochastic forward passes, whose mean is the center. The bootstrap refits the neural network $20$ times on resampled training pairs, with the fit on the original training data as center. The Gaussian process is centered at the sample mean of the responses and uses the known noise variance, with lengthscale and amplitude chosen to maximize the marginal likelihood, and its radius is computed from $400$ draws of the exact posterior.

\subsection{Truths and further results}\label{F:app:main}

\begin{figure}[t]
\centering
\includegraphics[width=\textwidth]{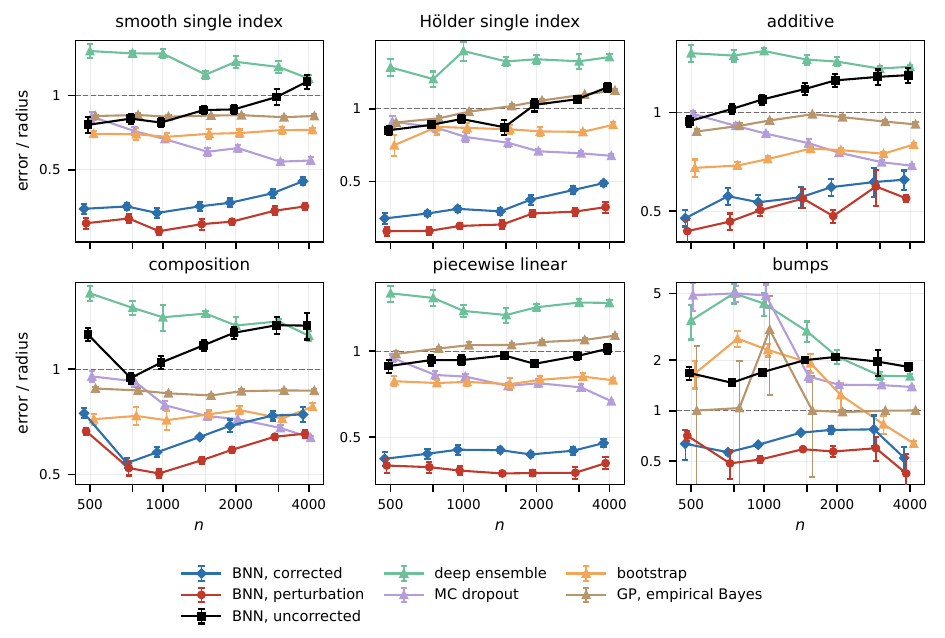}
\caption{Median ratio of error to radius against $n$ of the corrected, perturbation and uncorrected balls and of the four competing procedures, over $20$ data sets per $n$. Error bars show $\pm1$ bootstrap standard error of the median, and medians above $5$ are drawn at the upper edge.}
\label{F:fig:ratio}
\end{figure}

The two single-index functions are $g\big(\sqrt{12}\,(w_\star^\top x-\frac12\sum_{j=1}^5w_{\star,j})\big)$, whose index is standardized to mean zero and variance one, for the unit vector $w_\star\propto(1,0.8,0.6,-0.5,0.3)$. The smooth one uses the link $g(t)=0.7\sin1.3t+0.25\cos2.1t$. For the H\"older one, $g$ is a single draw from a multiscale cubic B-spline series with levels $j=0,\dots,9$ and coefficients $1.5\cdot2^{-1.5j}\,\texttt{Unif}[-1,1]$, evaluated at the index truncated to $[-3,3]$. The additive function is $0.5\sin2\pi x_1+1.5(x_2-\frac12)^2+0.3\cos3\pi x_3-\frac18$, and the composition is $0.8\sin\{\pi(x_1x_2+x_3x_4+x_5^2)\}$. The piecewise linear function is $\max_{k\le3}(a_k^\top x+a_{k0})-\max_{k\le3}(b_k^\top x+b_{k0})$, with standard Gaussian coefficients drawn once, and it is centered and rescaled so that the range between its $1\%$ and $99\%$ quantiles is $2$. The bumps are $\sum_{m=1}^{22}A_m\,h\{(\sqrt{12}\,(w_1^\top x-\frac12\sum_{j=1}^5w_{1,j})-c_m)/0.075\}$, where $h(t):=(1-|t|)_+$, $w_1\propto(-0.4,0.9,0.2,0.7,-0.6)$ is a unit vector, and $A_m=\pm m^{-3/2}$ with random signs. Each hat function occupies its own slot in a randomly ordered partition of $[-2,2]$ into $22$ intervals, with its center $c_m$ drawn uniformly from the points of that slot at distance at least $0.075$ from the endpoints. The signs, the order of the slots and the centers are drawn once. For the corrected ball, $\E_\Pi\sbr[0]{J\mid Y}$ is the average of $J$ at the parameter counts of the widths, weighted by their posterior probabilities. \Cref{F:fig:ratio} shows the median ratio of error to radius.

\FloatBarrier

\putbib[refs]
\end{bibunit}
\end{appendices}

\begin{thebibliography}{60}
\providecommand{\natexlab}[1]{#1}
\providecommand{\url}[1]{\texttt{#1}}
\expandafter\ifx\csname urlstyle\endcsname\relax
  \providecommand{\doi}[1]{doi: #1}\else
  \providecommand{\doi}{doi: \begingroup \urlstyle{rm}\Url}\fi

\bibitem[Bartlett et~al.(2019)Bartlett, Harvey, Liaw, and
  Mehrabian]{BartlettHarveyLiawMehrabian2019}
Peter~L. Bartlett, Nick Harvey, Christopher Liaw, and Abbas Mehrabian.
\newblock Nearly-tight {VC}-dimension and pseudodimension bounds for piecewise
  linear neural networks.
\newblock \emph{Journal of Machine Learning Research}, 20\penalty0
  (63):\penalty0 1--17, 2019.
\newblock URL \url{http://jmlr.org/papers/v20/17-612.html}.

\bibitem[Bauer and Kohler(2019)]{BauerKohler2019}
Benedikt Bauer and Michael Kohler.
\newblock On deep learning as a remedy for the curse of dimensionality in
  nonparametric regression.
\newblock \emph{The Annals of Statistics}, 47\penalty0 (4):\penalty0
  2261--2285, 2019.
\newblock \doi{10.1214/18-AOS1747}.

\bibitem[Belitser(2017)]{Belitser2017}
Eduard Belitser.
\newblock On coverage and local radial rates of credible sets.
\newblock \emph{The Annals of Statistics}, 45\penalty0 (3):\penalty0
  1124--1151, 2017.
\newblock \doi{10.1214/16-AOS1477}.

\bibitem[Belitser(2025)]{Belitser2025}
Eduard Belitser.
\newblock Bayesian one- and two-sided inference on the local effective
  dimension.
\newblock \emph{Electronic Journal of Statistics}, 19\penalty0 (1):\penalty0
  2343--2363, 2025.
\newblock \doi{10.1214/25-EJS2389}.

\bibitem[Belitser and Ghosal(2020)]{BelitserGhosal2020}
Eduard Belitser and Subhashis Ghosal.
\newblock Empirical {B}ayes oracle uncertainty quantification for regression.
\newblock \emph{The Annals of Statistics}, 48\penalty0 (6):\penalty0
  3113--3137, 2020.
\newblock \doi{10.1214/19-AOS1845}.

\bibitem[Belitser and Nurushev(2019)]{BelitserNurushev2019}
Eduard Belitser and Nurzhan Nurushev.
\newblock General framework for projection structures.
\newblock {arXiv}:1904.01003, 2019.

\bibitem[Belitser and Nurushev(2020)]{BelitserNurushev2020}
Eduard Belitser and Nurzhan Nurushev.
\newblock Needles and straw in a haystack: Robust confidence for possibly
  sparse sequences.
\newblock \emph{Bernoulli}, 26\penalty0 (1):\penalty0 191--225, 2020.
\newblock \doi{10.3150/19-BEJ1122}.

\bibitem[Bieringer et~al.(2026)Bieringer, Kasieczka, Steffen, and
  Trabs]{Bieringer2026}
Sebastian Bieringer, Gregor Kasieczka, Maximilian~F. Steffen, and Mathias
  Trabs.
\newblock The surrogate {Gibbs}-posterior of a corrected stochastic {MALA}:
  Towards uncertainty quantification for neural networks.
\newblock \emph{Journal of Machine Learning Research}, 27\penalty0
  (1):\penalty0 1--50, 2026.
\newblock URL \url{http://jmlr.org/papers/v27/22-0483.html}.

\bibitem[Blundell et~al.(2015)Blundell, Cornebise, Kavukcuoglu, and
  Wierstra]{BlundellEtAl2015}
Charles Blundell, Julien Cornebise, Koray Kavukcuoglu, and Daan Wierstra.
\newblock Weight uncertainty in neural network.
\newblock In \emph{Proceedings of the 32nd International Conference on Machine
  Learning}, volume~37 of \emph{Proceedings of Machine Learning Research},
  pages 1613--1622. PMLR, 2015.

\bibitem[B{\"o}lcskei et~al.(2019)B{\"o}lcskei, Grohs, Kutyniok, and
  Petersen]{BolcskeiGrohsKutyniokPetersen2019}
Helmut B{\"o}lcskei, Philipp Grohs, Gitta Kutyniok, and Philipp Petersen.
\newblock Optimal approximation with sparsely connected deep neural networks.
\newblock \emph{SIAM Journal on Mathematics of Data Science}, 1\penalty0
  (1):\penalty0 8--45, 2019.
\newblock \doi{10.1137/18M118709X}.

\bibitem[Bull(2012)]{Bull2012}
Adam~D. Bull.
\newblock Honest adaptive confidence bands and self-similar functions.
\newblock \emph{Electronic Journal of Statistics}, 6:\penalty0 1490--1516,
  2012.
\newblock \doi{10.1214/12-EJS720}.

\bibitem[Bull and Nickl(2013)]{BullNickl2013}
Adam~D. Bull and Richard Nickl.
\newblock Adaptive confidence sets in {$L^2$}.
\newblock \emph{Probability Theory and Related Fields}, 156\penalty0
  (3--4):\penalty0 889--919, 2013.
\newblock \doi{10.1007/s00440-012-0446-z}.

\bibitem[Cai and Low(2006)]{CaiLow2006}
T.~Tony Cai and Mark~G. Low.
\newblock Adaptive confidence balls.
\newblock \emph{The Annals of Statistics}, 34\penalty0 (1):\penalty0 202--228,
  2006.
\newblock \doi{10.1214/009053606000000146}.

\bibitem[Castillo and Egels(2025)]{CastilloEgels2025}
Isma{\"e}l Castillo and Paul Egels.
\newblock Posterior and variational inference for deep neural networks with
  heavy-tailed weights.
\newblock \emph{Journal of Machine Learning Research}, 26\penalty0
  (122):\penalty0 1--58, 2025.
\newblock URL \url{http://jmlr.org/papers/v26/24-0894.html}.

\bibitem[Castillo and Randrianarisoa(2025)]{CastilloRandrianarisoa2025}
Isma{\"e}l Castillo and Thibault Randrianarisoa.
\newblock Deep horseshoe {Gaussian} processes.
\newblock \emph{The Annals of Statistics}, 53\penalty0 (5):\penalty0
  1886--1912, 2025.
\newblock \doi{10.1214/25-AOS2522}.

\bibitem[Castillo and Ro{\v{c}}kov{\'a}(2021)]{CastilloRockova2021}
Isma{\"e}l Castillo and Veronika Ro{\v{c}}kov{\'a}.
\newblock Uncertainty quantification for {Bayesian} {CART}.
\newblock \emph{The Annals of Statistics}, 49\penalty0 (6):\penalty0
  3482--3509, 2021.
\newblock \doi{10.1214/21-AOS2093}.

\bibitem[Castillo and Szab{\'o}(2020)]{CastilloSzabo2020}
Isma{\"e}l Castillo and Botond Szab{\'o}.
\newblock Spike and slab empirical {Bayes} sparse credible sets.
\newblock \emph{Bernoulli}, 26\penalty0 (1):\penalty0 127--158, 2020.
\newblock \doi{10.3150/19-BEJ1119}.

\bibitem[Cohen et~al.(1993)Cohen, Daubechies, and
  Vial]{CohenDaubechiesVial1993}
Albert Cohen, Ingrid Daubechies, and Pierre Vial.
\newblock Wavelets on the interval and fast wavelet transforms.
\newblock \emph{Applied and Computational Harmonic Analysis}, 1\penalty0
  (1):\penalty0 54--81, 1993.
\newblock \doi{10.1006/acha.1993.1005}.

\bibitem[Del~Moral et~al.(2006)Del~Moral, Doucet, and
  Jasra]{DelMoralDoucetJasra2006}
Pierre Del~Moral, Arnaud Doucet, and Ajay Jasra.
\newblock Sequential {Monte Carlo} samplers.
\newblock \emph{Journal of the Royal Statistical Society: Series B (Statistical
  Methodology)}, 68\penalty0 (3):\penalty0 411--436, 2006.
\newblock \doi{10.1111/j.1467-9868.2006.00553.x}.

\bibitem[Efron(1979)]{Efron1979}
Bradley Efron.
\newblock Bootstrap methods: Another look at the jackknife.
\newblock \emph{The Annals of Statistics}, 7\penalty0 (1):\penalty0 1--26,
  1979.
\newblock \doi{10.1214/aos/1176344552}.

\bibitem[Finocchio and Schmidt-Hieber(2023)]{FinocchioSchmidtHieber2023}
Gianluca Finocchio and Johannes Schmidt-Hieber.
\newblock Posterior contraction for deep {Gaussian} process priors.
\newblock \emph{Journal of Machine Learning Research}, 24\penalty0
  (66):\penalty0 1--49, 2023.
\newblock URL \url{http://jmlr.org/papers/v24/21-0556.html}.

\bibitem[Franssen and Szab{\'o}(2022)]{FranssenSzabo2022}
Stefan Franssen and Botond Szab{\'o}.
\newblock Uncertainty quantification for nonparametric regression using
  empirical {Bayesian} neural networks.
\newblock {arXiv}:2204.12735, 2022.

\bibitem[Gal and Ghahramani(2016)]{GalGhahramani2016}
Yarin Gal and Zoubin Ghahramani.
\newblock Dropout as a {Bayesian} approximation: Representing model uncertainty
  in deep learning.
\newblock In \emph{Proceedings of the 33rd International Conference on Machine
  Learning}, volume~48 of \emph{Proceedings of Machine Learning Research},
  pages 1050--1059. PMLR, 2016.

\bibitem[Gin{\'e} and Nickl(2010)]{GineNickl2010}
Evarist Gin{\'e} and Richard Nickl.
\newblock Confidence bands in density estimation.
\newblock \emph{The Annals of Statistics}, 38\penalty0 (2):\penalty0
  1122--1170, 2010.
\newblock \doi{10.1214/09-AOS738}.

\bibitem[Giordano et~al.(2022)Giordano, Ray, and
  Schmidt-Hieber]{GiordanoRaySchmidtHieber2022}
Matteo Giordano, Kolyan Ray, and Johannes Schmidt-Hieber.
\newblock On the inability of {Gaussian} process regression to optimally learn
  compositional functions.
\newblock In \emph{Advances in Neural Information Processing Systems},
  volume~35, pages 22341--22353, 2022.
\newblock \doi{10.52202/068431-1623}.

\bibitem[Grohs et~al.(2023)Grohs, Klotz, and
  Voigtlaender]{GrohsKlotzVoigtlaender2023}
Philipp Grohs, Andreas Klotz, and Felix Voigtlaender.
\newblock Phase transitions in rate distortion theory and deep learning.
\newblock \emph{Foundations of Computational Mathematics}, 23\penalty0
  (1):\penalty0 329--392, 2023.
\newblock \doi{10.1007/s10208-021-09546-4}.

\bibitem[Hadji and Szab{\'o}(2021)]{HadjiSzabo2021}
Amine Hadji and Botond Szab{\'o}.
\newblock Can we trust {Bayesian} uncertainty quantification from {Gaussian}
  process priors with squared exponential covariance kernel?
\newblock \emph{SIAM/ASA Journal on Uncertainty Quantification}, 9\penalty0
  (1):\penalty0 185--230, 2021.
\newblock \doi{10.1137/19M1253010}.

\bibitem[Hoffmann and Nickl(2011)]{HoffmannNickl2011}
Marc Hoffmann and Richard Nickl.
\newblock On adaptive inference and confidence bands.
\newblock \emph{The Annals of Statistics}, 39\penalty0 (5):\penalty0
  2383--2409, 2011.
\newblock \doi{10.1214/11-AOS903}.

\bibitem[Izmailov et~al.(2021)Izmailov, Vikram, Hoffman, and
  Wilson]{IzmailovEtAl2021}
Pavel Izmailov, Sharad Vikram, Matthew~D. Hoffman, and Andrew~Gordon Wilson.
\newblock What are {Bayesian} neural network posteriors really like?
\newblock In \emph{Proceedings of the 38th International Conference on Machine
  Learning}, volume 139 of \emph{Proceedings of Machine Learning Research},
  pages 4629--4640. PMLR, 2021.

\bibitem[Kohler and Krzy{\.z}ak(2017)]{KohlerKrzyzak2017}
Michael Kohler and Adam Krzy{\.z}ak.
\newblock Nonparametric regression based on hierarchical interaction models.
\newblock \emph{IEEE Transactions on Information Theory}, 63\penalty0
  (3):\penalty0 1620--1630, 2017.
\newblock \doi{10.1109/TIT.2016.2634401}.

\bibitem[Kohler and Langer(2021)]{KohlerLanger2021}
Michael Kohler and Sophie Langer.
\newblock On the rate of convergence of fully connected deep neural network
  regression estimates.
\newblock \emph{The Annals of Statistics}, 49\penalty0 (4):\penalty0
  2231--2249, 2021.
\newblock \doi{10.1214/20-AOS2034}.

\bibitem[Kong and Kim(2025)]{KongKim2025}
Insung Kong and Yongdai Kim.
\newblock Posterior concentrations of fully-connected {Bayesian} neural
  networks with general priors on the weights.
\newblock \emph{Journal of Machine Learning Research}, 26\penalty0
  (94):\penalty0 1--60, 2025.
\newblock URL \url{http://jmlr.org/papers/v26/24-0425.html}.

\bibitem[Kong et~al.(2023)Kong, Yang, Lee, Ohn, Baek, and Kim]{KongEtAl2023}
Insung Kong, Dongyoon Yang, Jongjin Lee, Ilsang Ohn, Gyuseung Baek, and Yongdai
  Kim.
\newblock Masked {Bayesian} neural networks: Theoretical guarantee and its
  posterior inference.
\newblock In \emph{Proceedings of the 40th International Conference on Machine
  Learning}, volume 202 of \emph{Proceedings of Machine Learning Research},
  pages 17462--17491. PMLR, 2023.

\bibitem[Lakshminarayanan et~al.(2017)Lakshminarayanan, Pritzel, and
  Blundell]{LakshminarayananPritzelBlundell2017}
Balaji Lakshminarayanan, Alexander Pritzel, and Charles Blundell.
\newblock Simple and scalable predictive uncertainty estimation using deep
  ensembles.
\newblock In \emph{Advances in Neural Information Processing Systems},
  volume~30, pages 6402--6413, 2017.

\bibitem[Li(1989)]{Li1989}
Ker-Chau Li.
\newblock Honest confidence regions for nonparametric regression.
\newblock \emph{The Annals of Statistics}, 17\penalty0 (3):\penalty0
  1001--1008, 1989.
\newblock \doi{10.1214/aos/1176347253}.

\bibitem[Lu et~al.(2021)Lu, Shen, Yang, and Zhang]{LuShenYangZhang2021}
Jianfeng Lu, Zuowei Shen, Haizhao Yang, and Shijun Zhang.
\newblock Deep network approximation for smooth functions.
\newblock \emph{SIAM Journal on Mathematical Analysis}, 53\penalty0
  (5):\penalty0 5465--5506, 2021.
\newblock \doi{10.1137/20M134695X}.

\bibitem[MacKay(1992)]{MacKay1992}
David J.~C. MacKay.
\newblock A practical {Bayesian} framework for backpropagation networks.
\newblock \emph{Neural Computation}, 4\penalty0 (3):\penalty0 448--472, 1992.
\newblock \doi{10.1162/neco.1992.4.3.448}.

\bibitem[Nagler(2026)]{Nagler2026}
Thomas Nagler.
\newblock Optimal approximation of smooth functions by {ReLU} neural networks.
\newblock {arXiv}:2610.22693, 2026.

\bibitem[Neal(1996)]{Neal1996}
Radford~M. Neal.
\newblock \emph{Bayesian Learning for Neural Networks}, volume 118 of
  \emph{Lecture Notes in Statistics}.
\newblock Springer, New York, 1996.
\newblock \doi{10.1007/978-1-4612-0745-0}.

\bibitem[Neal(2011)]{Neal2011}
Radford~M. Neal.
\newblock {MCMC} using {Hamiltonian} dynamics.
\newblock In Steve Brooks, Andrew Gelman, Galin~L. Jones, and Xiao-Li Meng,
  editors, \emph{Handbook of {Markov} Chain {Monte Carlo}}, pages 113--162.
  Chapman and Hall/CRC, Boca Raton, FL, 2011.

\bibitem[Neyshabur et~al.(2015)Neyshabur, Tomioka, and
  Srebro]{NeyshaburTomiokaSrebro2015}
Behnam Neyshabur, Ryota Tomioka, and Nathan Srebro.
\newblock Norm-based capacity control in neural networks.
\newblock In \emph{Proceedings of the 28th Conference on Learning Theory},
  volume~40 of \emph{Proceedings of Machine Learning Research}, pages
  1376--1401. PMLR, 2015.

\bibitem[Nickl and Szab{\'o}(2016)]{NicklSzabo2016}
Richard Nickl and Botond Szab{\'o}.
\newblock A sharp adaptive confidence ball for self-similar functions.
\newblock \emph{Stochastic Processes and their Applications}, 126\penalty0
  (12):\penalty0 3913--3934, 2016.
\newblock \doi{10.1016/j.spa.2016.04.017}.

\bibitem[Nickl and van~de Geer(2013)]{NicklvandeGeer2013}
Richard Nickl and Sara van~de Geer.
\newblock Confidence sets in sparse regression.
\newblock \emph{The Annals of Statistics}, 41\penalty0 (6):\penalty0
  2852--2876, 2013.
\newblock \doi{10.1214/13-AOS1170}.

\bibitem[Ohn and Lin(2024)]{OhnLin2024}
Ilsang Ohn and Lizhen Lin.
\newblock Adaptive variational {Bayes}: Optimality, computation and
  applications.
\newblock \emph{The Annals of Statistics}, 52\penalty0 (1):\penalty0 335--363,
  2024.
\newblock \doi{10.1214/23-AOS2349}.

\bibitem[Petersen and Voigtlaender(2018)]{PetersenVoigtlaender2018}
Philipp Petersen and Felix Voigtlaender.
\newblock Optimal approximation of piecewise smooth functions using deep {ReLU}
  neural networks.
\newblock \emph{Neural Networks}, 108:\penalty0 296--330, 2018.
\newblock \doi{10.1016/j.neunet.2018.08.019}.

\bibitem[Poggio et~al.(2017)Poggio, Mhaskar, Rosasco, Miranda, and
  Liao]{PoggioEtAl2017}
Tomaso Poggio, Hrushikesh Mhaskar, Lorenzo Rosasco, Brando Miranda, and Qianli
  Liao.
\newblock Why and when can deep-but not shallow-networks avoid the curse of
  dimensionality: {A} review.
\newblock \emph{International Journal of Automation and Computing}, 14\penalty0
  (5):\penalty0 503--519, 2017.
\newblock \doi{10.1007/s11633-017-1054-2}.

\bibitem[Polson and Ro{\v{c}}kov{\'a}(2018)]{PolsonRockova2018}
Nicholas~G. Polson and Veronika Ro{\v{c}}kov{\'a}.
\newblock Posterior concentration for sparse deep learning.
\newblock In \emph{Advances in Neural Information Processing Systems},
  volume~31, pages 930--941, 2018.

\bibitem[Ray(2017)]{Ray2017}
Kolyan Ray.
\newblock Adaptive {Bernstein}--von {Mises} theorems in {Gaussian} white noise.
\newblock \emph{The Annals of Statistics}, 45\penalty0 (6):\penalty0
  2511--2536, 2017.
\newblock \doi{10.1214/16-AOS1533}.

\bibitem[Robins and van~der Vaart(2006)]{RobinsvanderVaart2006}
James Robins and Aad van~der Vaart.
\newblock Adaptive nonparametric confidence sets.
\newblock \emph{The Annals of Statistics}, 34\penalty0 (1):\penalty0 229--253,
  2006.
\newblock \doi{10.1214/009053605000000877}.

\bibitem[Rousseau and Szab{\'o}(2020)]{RousseauSzabo2020}
Judith Rousseau and Botond Szab{\'o}.
\newblock Asymptotic frequentist coverage properties of {Bayesian} credible
  sets for sieve priors.
\newblock \emph{The Annals of Statistics}, 48\penalty0 (4):\penalty0
  2155--2179, 2020.
\newblock \doi{10.1214/19-AOS1881}.

\bibitem[Schmidt-Hieber(2020)]{SchmidtHieber2020}
Johannes Schmidt-Hieber.
\newblock Nonparametric regression using deep neural networks with {ReLU}
  activation function.
\newblock \emph{The Annals of Statistics}, 48\penalty0 (4):\penalty0
  1875--1897, 2020.
\newblock \doi{10.1214/19-AOS1875}.

\bibitem[Sniekers and van~der Vaart(2015)]{SniekersvanderVaart2015}
Suzanne Sniekers and Aad van~der Vaart.
\newblock Adaptive {Bayesian} credible sets in regression with a {Gaussian}
  process prior.
\newblock \emph{Electronic Journal of Statistics}, 9\penalty0 (2):\penalty0
  2475--2527, 2015.
\newblock \doi{10.1214/15-EJS1078}.

\bibitem[Steffen and Trabs(2022)]{SteffenTrabs2022}
Maximilian~F. Steffen and Mathias Trabs.
\newblock {PAC-Bayes} training for neural networks: Sparsity and uncertainty
  quantification.
\newblock arXiv:2204.12392v1, 2022.
\newblock The published version, A {PAC-Bayes} oracle inequality for sparse
  neural networks, Springer Proceedings in Mathematics \& Statistics 515,
  131--151, 2026, does not contain the credible sets.

\bibitem[Szab{\'o} et~al.(2015)Szab{\'o}, van~der Vaart, and van
  Zanten]{SzaboVaartZanten2015}
Botond Szab{\'o}, Aad~W. van~der Vaart, and Harry van Zanten.
\newblock Frequentist coverage of adaptive nonparametric {Bayesian} credible
  sets.
\newblock \emph{The Annals of Statistics}, 43\penalty0 (4):\penalty0
  1391--1428, 2015.
\newblock \doi{10.1214/14-AOS1270}.

\bibitem[van~der Pas et~al.(2017)van~der Pas, Szab{\'o}, and van~der
  Vaart]{vanderPasSzaboVaart2017}
St{\'e}phanie van~der Pas, Botond Szab{\'o}, and Aad van~der Vaart.
\newblock Uncertainty quantification for the horseshoe (with discussion).
\newblock \emph{Bayesian Analysis}, 12\penalty0 (4):\penalty0 1221--1274, 2017.
\newblock \doi{10.1214/17-BA1065}.

\bibitem[Wang and Ro{\v{c}}kov{\'a}(2020)]{WangRockova2020}
Yuexi Wang and Veronika Ro{\v{c}}kov{\'a}.
\newblock Uncertainty quantification for sparse deep learning.
\newblock In \emph{Proceedings of the Twenty Third International Conference on
  Artificial Intelligence and Statistics}, volume 108 of \emph{Proceedings of
  Machine Learning Research}, pages 298--308. PMLR, 2020.

\bibitem[Yang and Zhou(2025)]{YangZhou2024}
Yunfei Yang and Ding-Xuan Zhou.
\newblock Optimal rates of approximation by shallow {ReLU$^k$} neural networks
  and applications to nonparametric regression.
\newblock \emph{Constructive Approximation}, 62\penalty0 (2):\penalty0
  329--360, 2025.
\newblock \doi{10.1007/s00365-024-09679-z}.

\bibitem[Yarotsky(2017)]{Yarotsky2017}
Dmitry Yarotsky.
\newblock Error bounds for approximations with deep {ReLU} networks.
\newblock \emph{Neural Networks}, 94:\penalty0 103--114, 2017.
\newblock \doi{10.1016/j.neunet.2017.07.002}.

\bibitem[Yarotsky(2018)]{Yarotsky2018}
Dmitry Yarotsky.
\newblock Optimal approximation of continuous functions by very deep {ReLU}
  networks.
\newblock In \emph{Proceedings of the 31st Conference on Learning Theory},
  volume~75 of \emph{Proceedings of Machine Learning Research}, pages 639--649.
  PMLR, 2018.

\bibitem[Yoo and Ghosal(2016)]{YooGhosal2016}
William~Weimin Yoo and Subhashis Ghosal.
\newblock Supremum norm posterior contraction and credible sets for
  nonparametric multivariate regression.
\newblock \emph{The Annals of Statistics}, 44\penalty0 (3):\penalty0
  1069--1102, 2016.
\newblock \doi{10.1214/15-AOS1398}.

\end{thebibliography}


\begin{thebibliography}{19}
\providecommand{\natexlab}[1]{#1}
\providecommand{\url}[1]{\texttt{#1}}
\expandafter\ifx\csname urlstyle\endcsname\relax
  \providecommand{\doi}[1]{doi: #1}\else
  \providecommand{\doi}{doi: \begingroup \urlstyle{rm}\Url}\fi

\bibitem[Anderson(1955)]{Anderson1955}
Theodore~W. Anderson.
\newblock The integral of a symmetric unimodal function over a symmetric convex
  set and some probability inequalities.
\newblock \emph{Proceedings of the American Mathematical Society}, 6\penalty0
  (2):\penalty0 170--176, 1955.
\newblock \doi{10.1090/S0002-9939-1955-0069229-1}.

\bibitem[Baraud(2004)]{Baraud2004}
Yannick Baraud.
\newblock Confidence balls in {Gaussian} regression.
\newblock \emph{The Annals of Statistics}, 32\penalty0 (2):\penalty0 528--551,
  2004.
\newblock \doi{10.1214/009053604000000085}.

\bibitem[Belitser(2017)]{Belitser2017}
Eduard Belitser.
\newblock On coverage and local radial rates of credible sets.
\newblock \emph{The Annals of Statistics}, 45\penalty0 (3):\penalty0
  1124--1151, 2017.
\newblock \doi{10.1214/16-AOS1477}.

\bibitem[Castillo and Szab{\'o}(2020)]{CastilloSzabo2020}
Isma{\"e}l Castillo and Botond Szab{\'o}.
\newblock Spike and slab empirical {Bayes} sparse credible sets.
\newblock \emph{Bernoulli}, 26\penalty0 (1):\penalty0 127--158, 2020.
\newblock \doi{10.3150/19-BEJ1119}.

\bibitem[Cohen et~al.(1993)Cohen, Daubechies, and
  Vial]{CohenDaubechiesVial1993}
Albert Cohen, Ingrid Daubechies, and Pierre Vial.
\newblock Wavelets on the interval and fast wavelet transforms.
\newblock \emph{Applied and Computational Harmonic Analysis}, 1\penalty0
  (1):\penalty0 54--81, 1993.
\newblock \doi{10.1006/acha.1993.1005}.

\bibitem[Ghosal et~al.(2000)Ghosal, Ghosh, and van~der
  Vaart]{GhosalGhoshvanderVaart2000}
Subhashis Ghosal, Jayanta~K. Ghosh, and Aad~W. van~der Vaart.
\newblock Convergence rates of posterior distributions.
\newblock \emph{The Annals of Statistics}, 28\penalty0 (2):\penalty0 500--531,
  2000.
\newblock \doi{10.1214/aos/1016218228}.

\bibitem[Giordano et~al.(2022)Giordano, Ray, and
  Schmidt-Hieber]{GiordanoRaySchmidtHieber2022}
Matteo Giordano, Kolyan Ray, and Johannes Schmidt-Hieber.
\newblock On the inability of {Gaussian} process regression to optimally learn
  compositional functions.
\newblock In \emph{Advances in Neural Information Processing Systems},
  volume~35, pages 22341--22353, 2022.
\newblock \doi{10.52202/068431-1623}.

\bibitem[Hoeffding(1963)]{Hoeffding1963}
Wassily Hoeffding.
\newblock Probability inequalities for sums of bounded random variables.
\newblock \emph{Journal of the American Statistical Association}, 58\penalty0
  (301):\penalty0 13--30, 1963.
\newblock \doi{10.1080/01621459.1963.10500830}.

\bibitem[Li(1989)]{Li1989}
Ker-Chau Li.
\newblock Honest confidence regions for nonparametric regression.
\newblock \emph{The Annals of Statistics}, 17\penalty0 (3):\penalty0
  1001--1008, 1989.
\newblock \doi{10.1214/aos/1176347253}.

\bibitem[Lov{\'a}sz and Vempala(2007)]{LovaszVempala2007}
L{\'a}szl{\'o} Lov{\'a}sz and Santosh Vempala.
\newblock The geometry of logconcave functions and sampling algorithms.
\newblock \emph{Random Structures \& Algorithms}, 30\penalty0 (3):\penalty0
  307--358, 2007.
\newblock \doi{10.1002/rsa.20135}.

\bibitem[Lu et~al.(2021)Lu, Shen, Yang, and Zhang]{LuShenYangZhang2021}
Jianfeng Lu, Zuowei Shen, Haizhao Yang, and Shijun Zhang.
\newblock Deep network approximation for smooth functions.
\newblock \emph{SIAM Journal on Mathematical Analysis}, 53\penalty0
  (5):\penalty0 5465--5506, 2021.
\newblock \doi{10.1137/20M134695X}.

\bibitem[Nagler(2026)]{Nagler2026}
Thomas Nagler.
\newblock Optimal approximation of smooth functions by {ReLU} neural networks.
\newblock {arXiv}:2610.22693, 2026.

\bibitem[Nickl and van~de Geer(2013)]{NicklvandeGeer2013}
Richard Nickl and Sara van~de Geer.
\newblock Confidence sets in sparse regression.
\newblock \emph{The Annals of Statistics}, 41\penalty0 (6):\penalty0
  2852--2876, 2013.
\newblock \doi{10.1214/13-AOS1170}.

\bibitem[Pr{\'e}kopa(1973)]{Prekopa1973}
Andr{\'a}s Pr{\'e}kopa.
\newblock On logarithmic concave measures and functions.
\newblock \emph{Acta Scientiarum Mathematicarum (Szeged)}, 34:\penalty0
  335--343, 1973.

\bibitem[Schmidt-Hieber(2020)]{SchmidtHieber2020}
Johannes Schmidt-Hieber.
\newblock Nonparametric regression using deep neural networks with {ReLU}
  activation function.
\newblock \emph{The Annals of Statistics}, 48\penalty0 (4):\penalty0
  1875--1897, 2020.
\newblock \doi{10.1214/19-AOS1875}.

\bibitem[Szab{\'o} et~al.(2015)Szab{\'o}, van~der Vaart, and van
  Zanten]{SzaboVaartZanten2015}
Botond Szab{\'o}, Aad~W. van~der Vaart, and Harry van Zanten.
\newblock Frequentist coverage of adaptive nonparametric {Bayesian} credible
  sets.
\newblock \emph{The Annals of Statistics}, 43\penalty0 (4):\penalty0
  1391--1428, 2015.
\newblock \doi{10.1214/14-AOS1270}.

\bibitem[Tokdar(2011)]{Tokdar2011}
Surya~T. Tokdar.
\newblock Dimension adaptability of {Gaussian} process models with variable
  selection and projection.
\newblock {arXiv}:1112.0716, 2011.

\bibitem[Tropp(2012)]{Tropp2012}
Joel~A. Tropp.
\newblock User-friendly tail bounds for sums of random matrices.
\newblock \emph{Foundations of Computational Mathematics}, 12\penalty0
  (4):\penalty0 389--434, 2012.
\newblock \doi{10.1007/s10208-011-9099-z}.

\bibitem[Yarotsky(2018)]{Yarotsky2018}
Dmitry Yarotsky.
\newblock Optimal approximation of continuous functions by very deep {ReLU}
  networks.
\newblock In \emph{Proceedings of the 31st Conference on Learning Theory},
  volume~75 of \emph{Proceedings of Machine Learning Research}, pages 639--649.
  PMLR, 2018.

\end{thebibliography}
\end{document}